\documentclass{article}

\usepackage[preprint]{icml2027}

\usepackage{microtype}
\usepackage{graphicx}
\usepackage{subcaption}
\usepackage{booktabs} 
\usepackage{multirow}

\usepackage{hyperref}

\let\paperaddcontentsline\addcontentsline

\let\addcontentsline\paperaddcontentsline
\AddToHook{env/abstract/begin}{\phantomsection\addcontentsline{toc}{section}{\abstractname}}
\AddToHook{cmd/bibsection/after}{\addcontentsline{toc}{section}{\refname}}

\DeclareRobustCommand{\focus}{\mbox{\normalfont\fontfamily{lmr}\scshape focus}}

\makeatletter
\newcommand{\relatedparagraph}{%
  \@startsection{paragraph}{4}{\z@}{\z@}{-1em}{\normalfont\normalsize\bfseries}}
\newcommand{\algorithmlinelabel}[1]{%
  \begingroup
  \phantomsection
  \edef\@currentlabel{\arabic{ALC@line}}%
  \label{#1}%
  \endgroup}
\makeatother

\usepackage{amsmath}
\usepackage{amssymb}
\usepackage{pifont}
\usepackage{dsfont}
\usepackage{mathtools}
\usepackage{amsthm}
\usepackage[skins,breakable]{tcolorbox}

\usepackage[capitalize,noabbrev]{cleveref}

\DeclareCaptionFont{smalltablecaption}{\fontsize{8}{9}\selectfont}
\newcommand{\Obound}[1]{\mathcal{O}\left(#1\right)}
\newcommand{\OboundTilde}[1]{\tilde{\mathcal{O}}\left(#1\right)}
\newcommand{\acceleratedbound}[1]{\textcolor{theoremFrame}{#1}}
\definecolor{PineGreen}{HTML}{008B72}
\newcommand{\greencheck}{\textcolor{PineGreen}{\ding{51}}}
\newcommand{\redx}{\textcolor{red}{\ding{55}}}

\DeclareRobustCommand{\proofstep}[1]{\leavevmode\ding{\numexpr171+#1\relax}}
\newcommand{\steprel}[2]{\overset{\text{\proofstep{#1}}}{#2}}
\newcommand{\eqsteprel}[2]{\overset{\text{\eqref{#1}}}{#2}}

\newcommand{\proofheading}[1]{\noindent\textbf{\ifdefined\XeTeXversion\usefont{OT1}{cmr}{bx}{n}\fi#1}}

\AddToHook{env/subequations/begin}{}

\theoremstyle{plain}
\newtheorem{theorem}{Theorem}[section]
\newtheorem{proposition}[theorem]{Proposition}
\newtheorem{lemma}[theorem]{Lemma}

\newtheorem{definition}[theorem]{Definition}
\newtheorem{assumption}[theorem]{Assumption}
\theoremstyle{definition}
\newtheorem{remark}[theorem]{Remark}

\definecolor{definitionFrame}{HTML}{546C7F}
\definecolor{definitionFill}{HTML}{F1F5F8}
\definecolor{assumptionFrame}{HTML}{287A46}
\definecolor{assumptionFill}{HTML}{F0F8F2}
\definecolor{theoremFrame}{HTML}{2F6FA3}
\definecolor{theoremFill}{HTML}{E7F1FA}
\definecolor{lemmaFrame}{HTML}{7A4E9D}
\definecolor{lemmaFill}{HTML}{F7F1FA}
\definecolor{propositionFrame}{HTML}{00858C}
\definecolor{propositionFill}{HTML}{EFF8F8}
\definecolor{corollaryFrame}{HTML}{788A25}
\definecolor{corollaryFill}{HTML}{F7F8ED}
\definecolor{remarkFrame}{HTML}{B06A00}
\definecolor{remarkFill}{HTML}{FCF6EB}

\tcbset{
  statement box/.style={
    enhanced, breakable, boxsep=0pt,
    left=5pt, right=5pt, top=3pt, bottom=3pt,
    before skip=5pt, after skip=5pt
  },
  ruled statement box/.style={
    statement box, frame hidden, boxrule=0pt, sharp corners
  }
}

\tcolorboxenvironment{definition}{
  statement box, colback=definitionFill, colframe=definitionFrame,
  boxrule=0.4pt, sharp corners
}
\tcolorboxenvironment{assumption}{
  ruled statement box, colback=assumptionFill,
  borderline west={1.5pt}{0pt}{assumptionFrame}
}
\tcolorboxenvironment{theorem}{
  statement box, colback=theoremFill, colframe=theoremFrame,
  boxrule=1.6pt, arc=1.5pt
}
\tcolorboxenvironment{lemma}{
  ruled statement box, colback=lemmaFill,
  borderline west={1.5pt}{0pt}{lemmaFrame},
  borderline east={0.4pt}{0pt}{lemmaFrame}
}
\tcolorboxenvironment{proposition}{
  ruled statement box, colback=propositionFill,
  borderline north={0.9pt}{0pt}{propositionFrame},
  borderline south={0.9pt}{0pt}{propositionFrame}
}
\tcolorboxenvironment{corollary}{
  ruled statement box, colback=corollaryFill,
  borderline west={1.5pt}{0pt}{corollaryFrame}
}
\tcolorboxenvironment{remark}{
  statement box, colback=remarkFill, frame hidden,
  boxrule=0pt, arc=1.5pt,
  borderline={0.4pt}{0pt}{remarkFrame},
  borderline north={1.1pt}{0pt}{remarkFrame}
}

\usepackage[textsize=tiny]{todonotes}

\icmltitlerunning{A Few Accelerated Results When the Oracle Can Only Compare Function Values}

\begin{document}

\twocolumn[
  \icmltitle{A Few Accelerated Results When the Oracle Can Only Compare Function Values}



  \icmlsetsymbol{equal}{*}

  \begin{icmlauthorlist}
    \icmlauthor{Aleksandr Lobanov}{MSU}
  \end{icmlauthorlist}

  \icmlaffiliation{MSU}{MSU AI Center}

  \icmlcorrespondingauthor{}{lobbsasha@mail.ru}

  \icmlkeywords{Machine Learning, ICML}

  \vskip 0.3in
]



\printAffiliationsAndNotice{}  

\begin{abstract}
  We introduce \focus{} (\emph{\textbf{FO}ur-\textbf{C}omparison \textbf{U}pdates for Accelerated \textbf{S}earch}), a randomized method that accelerates smooth convex minimization with four comparisons of objective values per iteration and no line search. For $L$-smooth convex functions on $\mathbb{R}^d$, \focus{} reduces the expected objective gap to $\varepsilon$ in $O\!\left(d\sqrt{LR^2/\varepsilon}\right)$ comparisons, where $R$ is the initial distance to a minimizer. Knowing either $L$ or $R$ suffices for this bound, which is optimal up to constants in a high-dimensional regime and unattainable uniformly when both are unknown. Under $\mu$-strong convexity, \focus{} needs $O\!\left(d\sqrt{L/\mu}\log(F_0/\varepsilon)\right)$ comparisons, where $F_0$ is the initial gap. We also prove accelerated rates and comparison lower bounds under two generalized smoothness models. Experiments on synthetic regression and reward modeling with GPT-2 demonstrate the advantages of \focus{} over competing methods.
\end{abstract}

\section{Introduction}
\label{sec:introduction}

In large language model post-training, human annotators often rank responses to the same prompt according to how well they satisfy the user's request. InstructGPT converts these rankings into pairwise comparisons for reward modeling \citep{ouyang2022training}. Direct Preference Optimization builds a training loss from pairs of preferred and rejected responses \citep{rafailov2023direct}. Standard reinforcement learning from AI feedback uses preferences supplied by another language model to train a reward model \citep{lee2024rlaif}.

Pairwise comparisons can also guide the search for better candidates. In prompt optimization, \citet{wu2026prompt} use a language-model judge to compare responses generated under two candidate prompts. The optimizer uses the replies to decide which pairs to evaluate next under a fixed comparison budget. The comparisons thus shape the search as it proceeds.

The same kind of feedback can inform a parameter update. In the basic scheme of ComPO, \citet{chen2025compo} compare the current model parameters with randomly perturbed parameters and use the outcomes to estimate an update direction. For smooth objectives, \citet{zhang2024comparisons} show how to approximate the normalized gradient with a comparison oracle given a positive lower bound on the gradient norm at the query point. They also raise the question of acceleration, because classical accelerated gradient methods use the gradient magnitude to scale their updates. Multiplying the objective by a positive constant changes that magnitude and preserves every comparison \citep{richtarik2026near}. An estimate of the direction therefore leaves the optimizer with a separate decision about how far to move using comparisons alone.

One way to choose the step length is to use the comparison oracle to search along a direction. \citet{lobanov2024acceleration} use this approach in their accelerated coordinate method for strongly convex objectives, performing two coordinate line searches per iteration. For smooth convex objectives, \citet{richtarik2026near} perform a line search along an estimated gradient direction and then approximately minimize over an affine subspace of dimension at most two. Their analysis prescribes tighter tolerances for these inner solves as the target error decreases, and the comparisons spent on the solves contribute logarithmic factors to the total comparison bound. The cost of these inner searches matters when each comparison is itself expensive. In the prompt-optimization setting of \citet{wu2026prompt}, each additional comparison requires another call to the judge model. The benefit of taking fewer iterations must therefore be assessed together with the cost of choosing each step. This brings us to the central question of this work.

\begin{center}\emph{Can smooth (strongly) convex minimization achieve the accelerated rate with a constant number of comparisons per iteration and without line search?}\end{center}

We introduce \focus{} (\emph{\textbf{FO}ur-\textbf{C}omparison \textbf{U}pdates for Accelerated \textbf{S}earch}), a randomized method that makes exactly four calls to a comparison oracle per iteration and requires no line search. Its direct-search step adapts the symmetric trials of the Stochastic Three Points method \citep{bergou2020stochastic}. Three comparisons select the best of the current iterate, an extrapolated point, and two symmetric perturbations of that point. A fourth comparison between the extrapolated point and a nearby probe determines the orientation of a randomized auxiliary step. Under exact comparisons, coupling these updates gives an inverse-square rate in expected objective error for smooth convex objectives. For smooth strongly convex objectives, \focus{} achieves an accelerated linear rate with the same four~comparisons~per~iteration.
\subsection{Main Contributions}

More specifically, our contributions are the following:

\textbf{(Section~\ref{sec:accelerated-comparison}).} Four comparisons per iteration suffice for acceleration over the entire class of $L$-smooth convex objectives. To our knowledge, \focus{} is the first line-search-free method to reach a desired accuracy $\varepsilon$ in $O(dR\sqrt{L/\varepsilon})$ comparisons using only a comparison oracle and an absolute constant number of calls per iteration.

\textbf{(Section~\ref{sec:strongly-convex}).} \focus{} achieves accelerated linear convergence for $L$-smooth, $\mu$-strongly convex objectives using the same four-comparison iteration. To our knowledge, this is the first line-search-free guarantee of $O(d\sqrt{L/\mu}\log(F_0/\varepsilon))$ calls to a comparison oracle.

\textbf{(Section~\ref{sec:gap-dependent-smoothness}).} As a complementary result, \focus{} gives, to our knowledge, the first accelerated guarantee for convex $(H_0,H_1)$-smooth objectives using only four comparison oracle calls per iteration, with no line search and a total comparison complexity of $O(dR\sqrt{H_0/\varepsilon}+dR\sqrt{H_1}\log(F_0/\varepsilon))$.

\textbf{(Section~\ref{sec:gradient-dependent-smoothness}).} As a complementary result, \focus{} gives, to our knowledge, the first accelerated guarantee for convex $(L_0,L_1)$-smooth objectives using only four comparison oracle calls per iteration, with no line search and a total comparison complexity of $O(dR\sqrt{L_0/\varepsilon}+d(L_1R)^{2/3}\log(F_0/\varepsilon))$.

\subsection{Problem Setup and Notation}
\label{sec:problem-setup}

Before discussing related work, we formalize the optimization problem and introduce the notation.

Given an initial point $x^0\in\mathbb{R}^d$, we consider the unconstrained minimization problem
\begin{equation}
  \label{eq:optimization-problem}
  \min_{x\in\mathbb{R}^d} f(x),
\end{equation}
where $d\geq 1$ and $f\colon\mathbb{R}^d\to\mathbb{R}$ attains its minimum at some $x^\star$, with optimal value $f^\star\coloneqq f(x^\star)$.

\emph{Notation.} We write $\langle\cdot,\cdot\rangle$ for the Euclidean inner product, $\|\cdot\|$ for the associated norm, and $\mathbb{S}^{d-1}$ for the unit sphere in $\mathbb{R}^d$. We denote the objective gap by $F(x)\coloneqq f(x)-f^\star$, the initial gap by $F_0\coloneqq F(x^0)$, and the initial distance to $x^\star$ by $R\coloneqq\|x^0-x^\star\|$. In the known-distance setting, a supplied upper bound on $R$ can be used in place of $R$, with the corresponding complexity stated in terms of that bound. Throughout the paper, bounds involving $\log(F_0/\varepsilon)$ are stated for $0<\varepsilon\leq F_0/2$, unless otherwise specified.

Throughout this work, we assume that the algorithm accesses $f$ only through the comparison oracle.

\begin{definition}[Comparison oracle]
  \label{def:comparison-oracle}
  For any two query points $x,y\in\mathbb{R}^d$, the comparison oracle returns
  \begin{equation}
    \label{eq:comparison-oracle}
    \mathcal{C}_f(x,y)=\mathds{1}\{f(x)\geq f(y)\}.
  \end{equation}
\end{definition}

Here $\mathds{1}\{P\}$ equals $1$ if $P$ is true and $0$ otherwise. The form of pairwise feedback described in \cref{def:comparison-oracle} is widely used in optimization under names such as \emph{comparison oracle} \citep{ren2026riemannian}, \emph{function comparison oracle} \citep{jamieson2012query}, \emph{order oracle} \citep{lobanov2024acceleration}, and \emph{dueling oracle} \citep{sho2026submodular}.

The results in \cref{sec:accelerated-comparison,sec:extensions} rely on convexity and smoothness of the objective.

\begin{assumption}[Convexity]
  \label{ass:convexity}
  The objective $f$ is differentiable and convex, so that
  \[
    f(y)\geq f(x)+\langle\nabla f(x),y-x\rangle,
    \qquad \forall x,y\in\mathbb{R}^d.
  \]
\end{assumption}

\begin{assumption}[$L$-smoothness]
  \label{ass:standard-smoothness}
  The gradient of $f$ is Lipschitz continuous with constant $L>0$, i.e.,
  \[
    \|\nabla f(x)-\nabla f(y)\|\leq L\|x-y\|,
    \qquad \forall x,y\in\mathbb{R}^d.
  \]
\end{assumption}

Assumptions~\ref{ass:convexity} and~\ref{ass:standard-smoothness} define the classical smooth convex setting treated by \citet{nesterov2018lectures} and \citet{beck2017first}. They are standard in analyses of gradient descent \citep{martinezrubio2026beyond}, accelerated gradient methods \citep{levy2018online}, and optimization using only exact pairwise comparisons of function values \citep{saha2021dueling}.

\begin{table*}
  \captionsetup{font=smalltablecaption,labelfont={it,smalltablecaption}}
  \caption{Comparison of oracle complexity for the methods proposed in this work with SOTA methods under $L$-smoothness. \emph{Notation:} $d=\text{dimension of problem~\eqref{eq:optimization-problem}};$ $\mu=\text{strong convexity constant}$ $\left(\mu>0\ \text{and}\ f(y)\geq f(x)+\langle\nabla f(x),y-x\rangle+\frac{\mu}{2}\|y-x\|^2,\ \forall x,y\in\mathbb{R}^d\right);$ $F_0=f(x^0)-f(x^\star);$ $\varepsilon=\text{desired accuracy};$ $R=\|x^0-x^\star\|;$ $R_{\mathrm{lev}}=\sup_{x\in\mathbb{R}^d:\, f(x)\leq f(x^0)}\|x-x^\star\|$. \textsuperscript{$\dagger$}\,Acceleration only under strong convexity.}
  \label{tab:comparison-complexity}
  \centering
  \resizebox{\linewidth}{!}{%
    \hypersetup{citecolor=black}%
    \begin{tabular}{|l|c|c|c|c|c|c|}\toprule
      \multirow{2}{*}{Reference}
      & \multirow{2}{*}{\cite{jamieson2012query}}
      & \multirow{2}{*}{\cite{saha2021dueling}}
      & \cite{zhang2024comparisons}
      & \multirow{2}{*}{\cite{lobanov2024acceleration}}
      & \multirow{2}{*}{\cite{richtarik2026near}}
      & \multirow{2}{*}{This work} \\
      & & & \cite{richtarik2026near} & & & \\ \midrule
      Convex
      & \redx
      & $\Obound{\frac{dLR^2}{\varepsilon}}$
      & $\OboundTilde{d^2\log\frac{LR^2}{\varepsilon}}$
      & $\OboundTilde{\frac{dLR_{\mathrm{lev}}^2}{\varepsilon}}$
      & $\OboundTilde{\acceleratedbound{d\sqrt{\frac{LR^2}{\varepsilon}}}}$
      & $\acceleratedbound{\Obound{d\sqrt{\frac{LR^2}{\varepsilon}}}}$ \\
      Strongly convex
      & $\OboundTilde{\frac{dL}{\mu}\log\frac{F_0}{\varepsilon}}$
      & $\Obound{\frac{dL}{\mu}\left[R^2+\log\frac{\mu}{\varepsilon}\right]}$
      & $\OboundTilde{d^2\log\frac{LF_0}{\mu\varepsilon}}$
      & $\OboundTilde{\acceleratedbound{d\sqrt{\frac{L}{\mu}}\log\frac{F_0}{\varepsilon}}}$
      & \redx
      & $\acceleratedbound{\Obound{d\sqrt{\frac{L}{\mu}}\log\frac{F_0}{\varepsilon}}}$ \\ \midrule
      No inner minimization?
      & \redx & \greencheck & \greencheck & \redx & \redx & \greencheck \\ \midrule
      Acceleration?
      & \redx & \redx & \redx & \greencheck\textsuperscript{$\dagger$} & \greencheck & \greencheck \\ \midrule
      No additional
      & \multirow{2}{*}{\redx} & \multirow{2}{*}{\greencheck}
      & \multirow{2}{*}{\redx} & \multirow{2}{*}{\redx}
      & \multirow{2}{*}{\redx} & \multirow{2}{*}{\greencheck} \\
      $\log(1/\varepsilon)$ factors? & & & & & & \\ \bottomrule
    \end{tabular}%
  }
\end{table*}

\section{Related Work}

The literature on comparison oracles is already extensive and still very active. We present the most relevant contributions for our work below and display a selection in Table~\ref{tab:comparison-complexity}.

\relatedparagraph{The concept of a comparison oracle~\eqref{eq:comparison-oracle}} in multidimensional convex optimization dates back at least to \citet{yudin1989computational}. This oracle has since become the focus of an active line of research on smooth convex and strongly convex optimization \citep[][among others]{golovin2020gradientless,gorbunov2020momentum,akimoto2022global,morinaga2024convergence}. For example, \citet{jamieson2012query} use comparisons in coordinate line searches and obtain $\widetilde O\!\left(\frac{dL}{\mu}\log\frac{F_0}{\varepsilon}\right)$ comparisons for smooth strongly convex objectives. Random Pursuit applies the same line-search principle along randomly sampled directions \citep{stich2013optimization}. The Stochastic Three Points method uses comparisons to select the best of the current point and two symmetric trial points, and its fixed-step variant requires $O\!\left(\frac{dLR_{\mathrm{lev}}^2}{\varepsilon}\log\frac{F_0}{\varepsilon}\right)$ comparisons for smooth convex objectives \citep{bergou2020stochastic}. In the same class, \citet{saha2021dueling} obtain $O\!\left(\frac{dLR^2}{\varepsilon}\right)$ comparisons by estimating descent directions through pairwise comparisons of perturbed points. Comparisons can also guide cuts that localize a minimizer. \citet{karabag2021smooth} use this approach in an ellipsoid method on compact convex domains, and \citet{zhang2024comparisons} develop a cutting-plane method with quadratic dependence on dimension. The explicit analysis of \citet{richtarik2026near} gives $O\!\left(d^2\log\frac{LR^2}{\varepsilon}\log\frac{dLR^2}{\varepsilon}\right)$ comparisons for the latter approach. Accelerated methods with a leading factor linear in dimension use comparisons to solve inner optimization problems. Under strong convexity, \citet{lobanov2024acceleration} report $\widetilde O\!\left(d\sqrt{\frac{L}{\mu}}\log\frac{F_0}{\varepsilon}\right)$ comparisons, using two coordinate line searches per iteration. For smooth convex objectives, \citet{richtarik2026near} use comparisons to estimate gradient directions and solve one- and two-dimensional subproblems, obtaining $O\!\left(\sqrt{\frac{LR^2}{\varepsilon}}\left[d\log\frac{dLR^2}{\varepsilon}+\log^2\frac{LR^2}{\varepsilon}\right]\right)$ comparisons. \citet{tyurin2026longtails} also attain the accelerated rate up to logarithmic factors via approximate minimization over low-dimensional boxes. \emph{In this work, we introduce \focus{}, which makes four comparisons per iteration. To our knowledge, \focus{} is the first line-search-free method with a constant number of oracle calls per iteration to achieve bounds of $O\!\left(d\sqrt{\frac{LR^2}{\varepsilon}}\right)$ for smooth convex objectives and $O\!\left(d\sqrt{\frac{L}{\mu}}\log\frac{F_0}{\varepsilon}\right)$ for smooth strongly convex objectives.}

\relatedparagraph{Generalized smoothness} extends classical $L$-smoothness to objectives with potentially unbounded curvature. Measurements during neural-network training motivated the $(L_0,L_1)$-smoothness bound $\|\nabla^2 f(x)\|\leq L_0+L_1\|\nabla f(x)\|$ of J.~\citet{zhang2020gradientclipping}, which B.~\citet{zhang2020improvedclipping} formulated in first-order terms. A strictly weaker assumption is $(H_0,H_1)$-smoothness, $\|\nabla^2 f(x)\|\leq H_0+H_1(f(x)-f^\star)$, motivated by studies of learning-rate warm-up \citep{liu2025warmup,alimisis2026warmup}. Under these two models, \citet{lobanov2026fastinitial} and \citet{lobanov2026avoidingbias} show that gradient descent can exhibit geometric decrease followed by sublinear convergence, with first-order oracle complexities of $O(L_0R^2/\varepsilon+L_1R\log(F_0/\varepsilon))$ and $O(H_0R^2/\varepsilon+H_1R^2\log(F_0/\varepsilon))$, respectively. \citet{vankov2025optimizing} obtain an accelerated first-order oracle bound of $\widetilde O\!\left(\sqrt{L_0R^2/\varepsilon}+(L_1R)^{2/3}\log(F_0/\varepsilon)\right)$ under $(L_0,L_1)$-smoothness, assuming logarithmic query cost per line search. \citet{lobanov2026fewaccelerated} avoids the logarithmic overhead of line search under $(L_0,L_1)$-smoothness, obtaining $O\!\left(\sqrt{L_0R^2/\varepsilon}+(L_1R)^{2/3}\log^{2/3}(F_0/\varepsilon)\right)$ full-gradient queries, and gives an accelerated bound of $O\!\left(\sqrt{H_0R^2/\varepsilon}+\sqrt{H_1R^2}\log(F_0/\varepsilon)\right)$ full-gradient queries under $(H_0,H_1)$-smoothness. These results raise the question of whether the comparison oracle~\eqref{eq:comparison-oracle} also suffices for acceleration under generalized smoothness. Under coordinate-wise $(L_0,L_1)$-smoothness, \citet{lobanov2026fastinitial} report a nonaccelerated bound of $\widetilde O\!\left(dL_0R^2/\varepsilon+dL_1R\log(F_0/\varepsilon)\right)$ comparisons, likewise accounting for logarithmic query cost per line search. Under $(L_0,L_1)$-smoothness, \citet{kovalev2026normalized} analyze nonaccelerated normalized descent with approximate gradient directions, whose estimation from comparisons can introduce a logarithmic factor \citep{zhang2024comparisons}. To our knowledge, prior analyses of convex minimization with a comparison oracle have yet to address the full $(H_0,H_1)$-smooth class. \emph{In this work, we extend \focus{} to both models and obtain asymptotic bounds of $O\!\left(d\sqrt{L_0R^2/\varepsilon}+d(L_1R)^{2/3}\log(F_0/\varepsilon)\right)$ and $O\!\left(d\sqrt{H_0R^2/\varepsilon}+d\sqrt{H_1R^2}\log(F_0/\varepsilon)\right)$, using four comparisons per iteration and no line search.}

\section{Accelerated Method}
\label{sec:accelerated-comparison}

In this section, we introduce \focus{}, an optimization method that uses only the comparison oracle~\eqref{eq:comparison-oracle}. For $L$-smooth convex objectives, we show that \focus{} achieves an accelerated convergence rate with four comparisons per iteration. Section~\ref{sec:extensions} extends the convergence analysis to $L$-smooth strongly convex objectives and to convex objectives satisfying either $(H_0,H_1)$- or $(L_0,L_1)$-smoothness.

\focus{} combines the two-sequence coupling of Nesterov's monotone accelerated gradient scheme \citep{nesterov2018lectures} with the symmetric random trials of the Stochastic Three Points method \citep{bergou2020stochastic}. The auxiliary update uses a single comparison to orient a random direction, following the approach of \citet{saha2021dueling}. The resulting accelerated method is presented in Algorithm~\ref{alg:focus}.

\begingroup
\setlength{\intextsep}{5pt}
\begin{algorithm}[H]
  \caption{\textbf{FO}ur-\textbf{C}omparison \textbf{U}pdates for Accelerated \textbf{S}earch Method~(\focus{})}
  \label{alg:focus}
  \small
  \begin{algorithmic}[1]
    \item[\textbf{Input.}] $x^0\in\mathbb{R}^d$, $N$, and rules for $\beta_k,s_k,\lambda_k,\delta_k,\eta_k,\gamma_k$.
    \item[\textbf{Initialize.}] $z^0\gets x^0$, $\sigma\coloneqq\frac{\sqrt{\pi}\,\Gamma((d+1)/2)}{\Gamma(d/2)}$.
    \FOR{$k=0,\ldots,N-1$}
      \STATE $y^k\gets(1-\beta_k)x^k+\beta_k z^k$
      \STATE $u^k,p^k\overset{\mathrm{iid}}{\sim}\operatorname{Unif}(\mathbb S^{d-1})$
      \STATE \algorithmlinelabel{line:focus-best}$x^{k+1}\gets\operatorname{Best}\{x^k,y^k,y^k\pm s_k\sigma u^k\}$ \hfill (3 comparisons)
      \STATE $A_k\gets I+(y^k-z^k)(y^k-z^k)^\top/\lambda_k^2$
      \STATE $\widetilde p^k\gets p^k\operatorname{sign}\langle p^k,A_k^{-1/2}(y^k-x^0)\rangle$ \hfill ($\operatorname{sign}(0)=1$)
      \STATE $w^k\gets y^k+\delta_k A_k^{1/2}\widetilde p^k/\|A_k^{1/2}\widetilde p^k\|$
      \STATE $\widehat g^k\gets\sigma(2\mathcal C_f(w^k,y^k)-1)A_k^{-1/2}\widetilde p^k$ \hfill (1 comparison)
      \STATE $z^{k+1}\gets(1-\gamma_k)(z^k-\eta_k\widehat g^k)+\gamma_k x^0$
    \ENDFOR
    \item[\textbf{Return}] $x^N$.
  \end{algorithmic}
\end{algorithm}
\vspace{-\intextsep}
\endgroup

The coupling point $y^k$ lets the auxiliary iterate $z^k$ influence where the main sequence searches next. Three comparisons implement $\operatorname{Best}$, setting $x^{k+1}=\operatorname*{arg\,min}\{f(x^k), f(y^k), f(y^k+s_k\sigma u^k), f(y^k-s_k\sigma u^k)\}$. Keeping $x^k$ among the candidates ensures monotone descent. For the auxiliary update, \focus{} uses $A_k^{1/2}$ to stretch an independent random direction along $y^k-z^k$ and places a probe at distance $\delta_k$ from $y^k$, on a side chosen relative to $x^0$. The fourth comparison checks whether the probe improves on $y^k$ and determines the sign of the auxiliary step. The inverse transform $A_k^{-1/2}$ aligns the mean direction estimate with the gradient in the linearized analysis. The final averaging with $x^0$ controls the distance of the auxiliary iterate from the starting point.

Line~2 of Algorithm~\ref{alg:focus} uses the same convex combination as Nesterov's monotone accelerated gradient scheme \citep{nesterov2018lectures}. Line~4 applies the Stochastic Three Points rule \citep{bergou2020stochastic} at $y^k$ and includes $x^k$ as an additional candidate, as in the monotone selection step of \citet[p.~98, step~(e) of (2.2.32)]{nesterov2018lectures}. Lines~5--8 build on the signed spherical direction estimate of \citet{saha2021dueling}. Line~8 uses the one-sided directional-preference query $\mathcal C_f(w^k,y^k)$ to orient the auxiliary step \citep{tao2026gradient}, and lines~7--8 pair the probe transform $A_k^{1/2}$ with the inverse transform $A_k^{-1/2}$ in the signed estimate, as in the ellipsoidal estimator of \citet{kumagai2017regret}. Line~9 uses Halpern-type anchoring by averaging the auxiliary step with $x^0$ \citep{halpern1967fixed}. \citet{stich2014low} reported empirical acceleration for a one-comparison random search scheme, \citet{cheng2021prior} couple two randomized updates using numerical directional information, and \citet{lobanov2024acceleration} and \citet{richtarik2026near} establish acceleration from comparisons through inner searches. The distinctive feature of \focus{} is that the displacement $y^k-z^k$ defines the rank-one geometry of a single auxiliary probe. This probe couples an anchored auxiliary update with monotone direct search, using four comparisons per iteration and no line search.

We now state the convergence guarantee for \focus{}.

\begin{theorem}[Convergence under $L$-smoothness]
  \label{thm:focus-standard-smoothness}
  \relpenalty=10000\relax
  \binoppenalty=10000\relax
  If $R>0$ and Assumptions~\ref{ass:convexity} and~\ref{ass:standard-smoothness} hold, then Algorithm~\ref{alg:focus} with the parameter choices $q_k=k+32$, $\beta_k=8/(q_k+5)$, $\gamma_k=3/q_k$, $\eta_k=2R/(\sigma\sqrt{q_k})$, $\lambda_k=5R\sigma/\sqrt{q_k}$, $s_k=\beta_k\lambda_k/(1-\beta_k)$, and $\delta_k=\min\bigl\{R,\allowbreak \frac{R^3\sigma^4}{640q_k^{5/2}\|A_k^{1/2}\|_{\mathrm{op}}(R+\|y^k-x^0\|)(R+\|z^k-x^0\|)}\bigr\}$ guarantees the following convergence rate
  \[
    \mathbb{E}[f(x^N)-f^\star]\leq \frac{32\pi^2d^2LR^2}{(N+1)^2}.
  \]
\end{theorem}

For a desired accuracy $\varepsilon>0$, we require $\mathbb{E}[f(x^N)-f^\star]\leq\varepsilon$, where the expectation is over the two independent spherical directions sampled at each iteration. It is not difficult to see from Theorem~\ref{thm:focus-standard-smoothness} that $N=O\!\left(d\sqrt{LR^2/\varepsilon}\right)$ iterations suffice, with $4N$ comparisons in total, so the iteration and oracle complexities have the same order. Theorem~\ref{thm:focus-standard-smoothness} gives a comparison bound with $1/\sqrt{\varepsilon}$ dependence, improving on the $1/\varepsilon$ dependence in the smooth convex bound of \citet{saha2021dueling} and in the constant-stepsize bound for Stochastic Three Points \citep{bergou2020stochastic}, which also includes a logarithmic factor. The theorem matches the order of the function-value query bound of \citet{nesterov2017random} using only comparisons. Theorem~\ref{thm:focus-standard-smoothness} avoids the logarithmic factors from gradient-direction estimation and inner searches in the $\widetilde O\!\left(d\sqrt{LR^2/\varepsilon}\right)$ comparison bound of \citet{richtarik2026near}. Moreover, the oracle complexity in Theorem~\ref{thm:focus-standard-smoothness} matches the lower bound in Theorem~\ref{thm:focus-standard-lower-bound}\textup{(i)} up to absolute constants for $LR^2/d^2\leq\varepsilon\leq LR^2/32$, even when both $R$ and $F_0$ are known. This range widens with dimension, which is often large in ML applications such as text classification, where logistic regression on RCV1 and News20-b uses $47{,}236$ and $1{,}355{,}191$ features, respectively \citep{teo2010bundle}.

\relatedparagraph*{Proof sketch.} Let $V_k=F(x^k)\bigl(1+\|z^k-x^\star\|^2/(2R^2)\bigr)$. Conditional independence of the updates lets us factor $\mathbb{E}_k[V_{k+1}]$. Since $\mathbb{E}_k[F(x^{k+1})]\leq F(y^k)\leq\|\nabla f(y^k)\|\|y^k-x^\star\|$, weighting the bias bound in Lemma~\ref{lem:focus-directional-estimate} by the expected gap cancels the inverse gradient norm. The rank-one identity $\lambda_k^2\|A_k^{1/2}\nabla f(y^k)\|^2=\lambda_k^2\|\nabla f(y^k)\|^2+\langle\nabla f(y^k),y^k-z^k\rangle^2$ links the auxiliary step to two descent bounds. By convexity, comparing $x^k$ and $y^k$ controls the positive part of this inner product, while the symmetric trials yield expected descent proportional to the gradient norm up to a smoothness error. After completing the square, we combine both bounds with anchoring to obtain $\mathbb{E}_k[V_{k+1}]\leq(1-3/q_k)V_k+125LR^2\sigma^4/q_k^3$. After taking expectations, the recursion telescopes with weights $q_k(q_k-1)(q_k-2)$ since $q_k=k+32$. The claim follows from $V_0\leq3LR^2/4$, $F(x^N)\leq V_N$, and $\sigma^2\leq\pi d/2$.

Appendix~\ref{app:focus-convergence} gives the detailed proof of Theorem~\ref{thm:focus-standard-smoothness} and extends the result to the case of unknown initial distance.

\section{Extensions}
\label{sec:extensions}

In the previous section, we presented our main result, the accelerated method \focus{} (Algorithm~\ref{alg:focus}), which uses only four comparisons per iteration, and established its convergence rate for $L$-smooth convex objectives (Theorem~\ref{thm:focus-standard-smoothness}). We now ask how far these advantages carry over to the classical, more restrictive setting of $L$-smooth strongly convex objectives (Section~\ref{sec:strongly-convex}) and to the more recently studied, broader settings of convex objectives satisfying either $(H_0,H_1)$- or $(L_0,L_1)$-smoothness (Sections~\ref{sec:gap-dependent-smoothness} and~\ref{sec:gradient-dependent-smoothness}).

\subsection{Strongly Convex Setting}
\label{sec:strongly-convex}

In this section we consider strongly-convex functions $f$.

\begin{assumption}[Strong convexity]
  \label{ass:strong-convexity}
  There exists a constant $\mu>0$ such that function $f$ satisfies for all $x,y\in\mathbb{R}^d$
  \begin{equation*}
    f(y)\geq f(x)+\langle\nabla f(x),y-x\rangle+\frac{\mu}{2}\|y-x\|^2.
  \end{equation*}
\end{assumption}

Strong convexity allows \focus{} to achieve linear convergence by adapting its radius between stages.

\begin{theorem}[Strongly convex]
  \label{thm:focus-strongly-convex}
  If Assumptions~\ref{ass:standard-smoothness} and~\ref{ass:strong-convexity} hold, then \focus{}, initialized at $x^0$ with radius $r=R>0$ and run in stages of $m=\lceil 256\,\sigma^2\sqrt{L/\mu}\rceil$ iterations of Algorithm~\ref{alg:focus}, using the parameters of Theorem~\ref{thm:focus-standard-smoothness} with $r$ in place of $R$ and continuing from each stage's output with radius $2r$ if that stage moved at least $r/2$ and $r/2$ otherwise, needs at most
  \begin{equation*}
    N=O\!\left(d\sqrt{\frac{L}{\mu}}\log\frac{F_0}{\varepsilon}\right)
  \end{equation*}
  iterations to return a point $x^N$ satisfying $\mathbb{E}[f(x^N)-f^\star]\leq\varepsilon$, where $0<\varepsilon\leq F_0/2$. For $F_0/2<\varepsilon<F_0$, one stage suffices.
\end{theorem}

It is not hard to see from Theorem~\ref{thm:focus-strongly-convex} that the staged application of Algorithm~\ref{alg:focus} achieves accelerated iteration and comparison complexities. Each iteration uses exactly four comparisons, so $N$ iterations require $T=4N$ oracle calls. To our knowledge, \citet{lobanov2024acceleration} gave the first accelerated comparison-based guarantee for smooth strongly convex objectives. Their accelerated method performs two coordinate line searches per iteration, and their reported comparison bound includes the logarithmic overhead of those searches. We combine Theorem~\ref{thm:focus-standard-smoothness} with restarts and an adaptive radius update to obtain acceleration with a fixed comparison cost per iteration. The resulting oracle bound contains only the logarithmic dependence on $F_0/\varepsilon$ associated with linear convergence. Moreover, for $d\geq2$, Theorem~\ref{thm:focus-strongly-convex} attains the minimax comparison complexity in two regimes. For $L/\mu\leq d^2$, it achieves the optimal order $d\sqrt{L/\mu}$ on the class $F_0\leq128\mu R^2$ at accuracy $\varepsilon=\mu R^2/100$ (Theorem~\ref{thm:focus-standard-lower-bound}\textup{(ii)}). For bounded $L/\mu$ and $0<\varepsilon\leq F_0/16$, it achieves the optimal order $d\log(F_0/\varepsilon)$ (Theorem~\ref{thm:focus-standard-lower-bound}\textup{(iii)}). We prove Theorem~\ref{thm:focus-strongly-convex} in Appendix~\ref{app:focus-strongly-convex} and the corresponding lower bounds in Appendix~\ref{app:focus-standard-lower-bound}.

\subsection{\texorpdfstring{$(H_0,H_1)$}{(H0,H1)}-Smooth Convex Setting}
\label{sec:gap-dependent-smoothness}

In this section we consider convex $(H_0,H_1)$-smooth functions $f$, following work on loss-dependent smoothness \citep{liu2025warmup,alimisis2026warmup,lobanov2026avoidingbias,vaswani2026nonuniform,lobanov2026fewaccelerated}.

\begin{assumption}[$(H_0,H_1)$-smoothness]
  \label{ass:gap-dependent-smoothness}
  A differentiable function $f\colon\mathbb{R}^d\to\mathbb{R}$ is said to be $(H_0,H_1)$-smooth, with $H_0>0$ and $H_1\geq0$, if, for all $x,y\in\mathbb{R}^d$ with $\|x-y\|\leq r_1\coloneqq 1/((2\sqrt{3}+\sqrt{6})\sqrt{H_1})$, it satisfies
  \begin{equation*}
    f(y)\leq f(x)+\langle\nabla f(x),y-x\rangle+(H_0+H_1F(x))\|y-x\|^2.
  \end{equation*}
\end{assumption}

Assumption~\ref{ass:gap-dependent-smoothness} recovers standard $L$-smoothness (Assumption~\ref{ass:standard-smoothness}) at $H_1=0$, with $L=2H_0$ and $r_1=\infty$. For convex objectives, $(H_0,H_1)$-smoothness is strictly weaker than $(L_0,L_1)$-smoothness. Starting from the Hessian formulation of $(L_0,L_1)$-smoothness, one can take $H_1=4L_1^2$ and $H_0=2L_0$ when $L_0>0$, or any $H_0>0$ when $L_0=0$ \citep[Appendix~A.1]{lobanov2026fewaccelerated}. The one- and multidimensional examples of \citet[Examples~3 and~4]{lobanov2026fewaccelerated} establish strict inclusion in every dimension. The $(L_0,L_1)$ condition is in turn strictly weaker than standard $L$-smoothness \citep[Appendix~B]{gorbunov2025methods}.

We now state the accelerated convergence guarantee for \focus{} on convex $(H_0,H_1)$-smooth objectives.

\begin{theorem}[$(H_0,H_1)$-smoothness]
  \label{thm:focus-gap-dependent-smoothness}
  \relpenalty=10000\relax
  \binoppenalty=10000\relax
  If Assumptions~\ref{ass:convexity} and~\ref{ass:gap-dependent-smoothness} hold, then Algorithm~\ref{alg:focus} with the parameter choices $m=\lceil\max\{64,160\sigma^2R\sqrt{H_1}\}\rceil$, $q_k=\frac{m}{2}+\allowbreak\max\{0,k+1-\lceil\frac65\,2^{\lfloor\log_2(k+1)\rfloor}\rceil\}$ and $\delta_k=\min\bigl\{R,r_1,\allowbreak \frac{R^3\sigma^4}{640\sqrt{q_k}(q_k^2+H_1R^2\sigma^4)\|A_k^{1/2}\|_{\mathrm{op}}(R+\|y^k-x^0\|)(R+\|z^k-x^0\|)}\bigr\}$, with all other parameters set as in Theorem~\ref{thm:focus-standard-smoothness}, guarantees the following convergence rate
  \[
    \mathbb{E}[f(x^N)-f^\star]\leq \frac{1000\pi^2d^2H_0R^2}{(N+1)^2}+\bigl(1-\tfrac{3}{4m}\bigr)^N\tfrac32 F_0.
  \]
\end{theorem}

It is not hard to see from Theorem~\ref{thm:focus-gap-dependent-smoothness} that $N=O\!\left(d\sqrt{H_0R^2/\varepsilon}+d\sqrt{H_1R^2}\log(F_0/\varepsilon)\right)$ iterations suffice to reach the desired accuracy $\varepsilon$ in expectation, with an oracle complexity of $T=4N$ comparisons, as in Theorems~\ref{thm:focus-standard-smoothness} and~\ref{thm:focus-strongly-convex}. For $H_1=0$, this bound recovers the oracle complexity of Theorem~\ref{thm:focus-standard-smoothness} with $L=2H_0$. The comparison bound derived from Theorem~\ref{thm:focus-gap-dependent-smoothness} is a factor of $d$ larger than the full-gradient oracle complexity of \citet[Theorem~5]{lobanov2026fewaccelerated}, whose dependence on $H_1$ is optimal up to logarithmic factors for full-gradient linear-span methods \citep[Theorem~7]{lobanov2026fewaccelerated}. Such a factor of $d$ is standard in accelerated zeroth-order optimization \citep{nesterov2017random,dorn2026lowerbounds}. Moreover, we establish lower bounds for comparison-based methods showing that both terms in Theorem~\ref{thm:focus-gap-dependent-smoothness} are optimal in their respective high-dimensional regimes. Specifically, the dependence on $d\sqrt{H_0R^2/\varepsilon}$ is optimal up to absolute constants, while the dependence on $d\sqrt{H_1R^2}$ is optimal up to a single logarithmic factor. The proof of Theorem~\ref{thm:focus-gap-dependent-smoothness} and the corresponding lower bounds are provided in Appendices~\ref{app:focus-gap-dependent-smoothness} and~\ref{app:focus-h-lower-bound}.

\subsection{\texorpdfstring{$(L_0,L_1)$}{(L0,L1)}-Smooth Convex Setting}
\label{sec:gradient-dependent-smoothness}

In Section~\ref{sec:gap-dependent-smoothness}, we established convergence guarantees for Algorithm~\ref{alg:focus} under $(H_0,H_1)$-smoothness, a strictly weaker assumption than $(L_0,L_1)$-smoothness for convex objectives. In particular, as discussed earlier, the Hessian formulation of $(L_0,L_1)$-smoothness implies Assumption~\ref{ass:gap-dependent-smoothness} with $H_0=2L_0$ and $H_1=4L_1^2$. However, substituting these constants into Theorem~\ref{thm:focus-gap-dependent-smoothness} yields a linear dependence on $L_1R$, missing the sharper $(L_1R)^{2/3}$ dependence. To recover this dependence, we follow the approach of \citet[Proposition~15]{lobanov2026fewaccelerated} and analyze Algorithm~\ref{alg:focus} directly under the following assumption.

\begin{assumption}[$(L_0,L_1)$-smoothness]
  \label{ass:gradient-dependent-smoothness}
  A differentiable function $f\colon\mathbb{R}^d\to\mathbb{R}$ is said to be $(L_0,L_1)$-smooth, with $L_0>0$ and $L_1\geq0$, if, $\forall x,y\in\mathbb{R}^d$ with $\|x-y\|\leq 1/L_1$, it satisfies
  \begin{equation*}
    f(y)\leq f(x)+\langle\nabla f(x),y-x\rangle+\tfrac{L_0+L_1\|\nabla f(x)\|}{2}\|y-x\|^2.
  \end{equation*}
\end{assumption}

Analogously to $(H_0,H_1)$-smoothness (Assumption~\ref{ass:gap-dependent-smoothness}), Assumption~\ref{ass:gradient-dependent-smoothness} recovers standard $L$-smoothness (Assumption~\ref{ass:standard-smoothness}) for convex objectives when $L_1=0$, with $L=L_0$ and $1/L_1$ interpreted as $+\infty$. Despite its relatively recent introduction in the analysis of gradient clipping \citep{zhang2020improvedclipping,zhang2020gradientclipping}, $(L_0,L_1)$-smoothness has become widely used in optimization, including in the analysis of accelerated gradient methods \citep{gorbunov2025methods,vankov2025optimizing} and stochastic first- and zeroth-order methods \citep{lobanov2025power}. As discussed in Section~\ref{sec:gap-dependent-smoothness}, Assumption~\ref{ass:gradient-dependent-smoothness} is strictly weaker than Assumption~\ref{ass:standard-smoothness}, allowing local curvature to grow with the gradient norm. For instance, the convex functions $f(x)=\|x\|^{2n}$, $n\geq2$, satisfy Assumption~\ref{ass:gradient-dependent-smoothness} for suitable constants, yet their unbounded Hessians preclude global $L$-smoothness for any finite $L$ \citep[Example~B.1]{gorbunov2025methods}.

We now state the accelerated convergence guarantee for \focus{} on convex $(L_0,L_1)$-smooth objectives.

\begin{theorem}[$(L_0,L_1)$-smoothness]
  \label{thm:focus-gradient-dependent-smoothness}
  \relpenalty=10000\relax
  \binoppenalty=10000\relax
  If Assumptions~\ref{ass:convexity} and~\ref{ass:gradient-dependent-smoothness} hold, then Algorithm~\ref{alg:focus} with the parameter choices $m=\lceil64\max\{1,\sigma^2(L_1R)^{2/3}\}\rceil$ and $q_k=\frac{m}{2}+\allowbreak\max\{0,k+1-\lceil\frac65\,2^{\lfloor\log_2(k+1)\rfloor}\rceil\}$, with all other parameters set as in Theorem~\ref{thm:focus-standard-smoothness}, guarantees the following convergence rate
  \[
    \mathbb{E}[f(x^N)-f^\star]\leq \frac{500\pi^2d^2L_0R^2}{(N+1)^2}+\bigl(1-\tfrac{3}{4m}\bigr)^N\tfrac32 F_0.
  \]
\end{theorem}

It is not hard to see from Theorem~\ref{thm:focus-gradient-dependent-smoothness} that $N=O\!\left(d\sqrt{L_0R^2/\varepsilon}+d(L_1R)^{2/3}\log(F_0/\varepsilon)\right)$ iterations suffice to reach the desired accuracy $\varepsilon$ in expectation, with an oracle complexity of $T=4N$ comparisons. For $L_1=0$, this bound recovers the oracle complexity of Theorem~\ref{thm:focus-standard-smoothness} with $L=L_0$. The direct analysis of Algorithm~\ref{alg:focus} improves the linear dependence on $L_1R$ obtained from Theorem~\ref{thm:focus-gap-dependent-smoothness} to $(L_1R)^{2/3}$. Compared with the full-gradient oracle complexity of \citet[Proposition~15]{lobanov2026fewaccelerated}, Theorem~\ref{thm:focus-gradient-dependent-smoothness} incurs the standard factor of $d$ in both terms and an additional factor of $\log^{1/3}(F_0/\varepsilon)$ in the second term. Under coordinate-wise $(L_0,L_1)$-smoothness, \citet{lobanov2026fastinitial} report a nonaccelerated bound of $\widetilde O\!\left(dL_0R^2/\varepsilon+dL_1R\log(F_0/\varepsilon)\right)$ comparisons, with logarithmic overhead from coordinate line searches. \citet{kovalev2026normalized} establish a bound of $O\!\left(L_0R^2/\varepsilon+(L_1R)^2\right)$ approximate gradient-direction queries for normalized gradient descent. Estimating these directions from comparisons introduces an additional logarithmic dependence on the required precision \citep{zhang2024comparisons}. \focus{} achieves acceleration using only four comparisons per iteration without line search or gradient-direction reconstruction. Moreover, we establish lower bounds for comparison-based methods showing that both terms in Theorem~\ref{thm:focus-gradient-dependent-smoothness} are optimal in their respective high-dimensional regimes. Specifically, the dependence on $d\sqrt{L_0R^2/\varepsilon}$ is optimal up to absolute constants. Building on the hard instances of \citet[Appendix~B]{rudomanov2026descending}, we further establish in Appendix~\ref{app:focus-l-lower-bound} a comparison lower bound of $\Omega\!\left(d(L_1R)^{2/3}/\log^{2/3}(2+L_1R)\right)$, showing that the joint dependence on $d$ and $L_1R$ in the second term is optimal up to a logarithmic factor. The detailed proof of Theorem~\ref{thm:focus-gradient-dependent-smoothness} is provided in the supplementary materials (Appendix~\ref{app:focus-gradient-dependent-smoothness}).

\section{Discussion and Future Work}
\label{sec:discussion}

Algorithm~\ref{alg:focus} uses four comparisons per iteration, so $T=4N$ in Theorems~\ref{thm:focus-standard-smoothness}, \ref{thm:focus-strongly-convex}, \ref{thm:focus-gap-dependent-smoothness}, and~\ref{thm:focus-gradient-dependent-smoothness}. Consequently, the factor $d$, unavoidable in the oracle complexity in the regimes discussed above, also appears in the iteration complexity. One possible way to improve the iteration complexity while preserving the order of the oracle complexity is to incorporate mini-batching into Algorithm~\ref{alg:focus}. In line~3, one could sample $u_i^k,p_i^k\overset{\mathrm{iid}}{\sim}\operatorname{Unif}(\mathbb S^{d-1})$, $i=1,\ldots,B$. Line~4 could then be modified by computing $c_i^k=2\mathcal C_f(y^k+\frac{s_k\sigma}{B}u_i^k,\allowbreak y^k-\frac{s_k\sigma}{B}u_i^k)-1$ and setting $x^{k+1}=\operatorname{Best}\{x^k,y^k,\allowbreak y^k-\frac{s_k\sigma}{B}\sum_{i=1}^B c_i^ku_i^k\}$. Similarly, lines~6--8 could be performed for each $p_i^k$, averaging the resulting estimates as $\widehat g^k=\frac1B\sum_{i=1}^B\widehat g_i^k$. With appropriately adjusted parameters, this modification could replace $d$ by $d/B$ in all four iteration bounds. Lines~4 and~8 would require $B+2$ and $B$ comparisons, respectively, giving $T=(2B+2)N$ with only two parallel rounds per iteration. Thus, $B=1$ would recover Algorithm~\ref{alg:focus}, while $B=d$ could eliminate the explicit dependence on dimension from the iteration complexity.

Theorem~\ref{thm:focus-standard-smoothness} shows that Algorithm~\ref{alg:focus} achieves an oracle complexity of $O\!\left(d\sqrt{LR^2/\varepsilon}\right)$ without prior knowledge of the smoothness constant $L$, matching the lower bound up to absolute constants in the high-dimensional regime discussed in Section~\ref{sec:accelerated-comparison}. To our knowledge, \focus{} is the first accelerated method to attain this bound using only a comparison oracle and updates independent of $L$. However, the parameter choices in Theorem~\ref{thm:focus-standard-smoothness} still require an upper bound on the initial distance $R$. Remark~\ref{rem:focus-unknown-distance} removes this requirement while preserving the same order of oracle complexity at the cost of knowing $L$. Interestingly, this trade-off is fundamental. Proposition~\ref{prop:focus-unknown-smoothness-distance} establishes that no comparison method can uniformly attain this bound when both $L$ and $R$ are unknown, even for one-dimensional strongly convex quadratics. We leave for future work the question of whether a fully adaptive method using only a comparison oracle can preserve acceleration and, if so, what the optimal price of such adaptivity is.

The comparison bounds derived from Theorems~\ref{thm:focus-gap-dependent-smoothness} and~\ref{thm:focus-gradient-dependent-smoothness} contain a logarithmic factor of $\log(F_0/\varepsilon)$. As observed by \citet{lobanov2026fewaccelerated}, the initial gap $F_0$ can grow exponentially in $R\sqrt{H_1}$ or $L_1R$, potentially introducing additional polynomial dependence on the smoothness parameters. This motivates \citet[Appendix~F]{lobanov2026fewaccelerated} to complement the full-gradient methods initialized with an upper bound on $F_0$ with variants admitting guarantees independent of $F_0$. Importantly, the parameter choices in Theorems~\ref{thm:focus-gap-dependent-smoothness} and~\ref{thm:focus-gradient-dependent-smoothness} already require neither $F_0$ nor an upper bound on it. The initial gap enters our convergence guarantees solely through the geometrically decaying term. Thus, retaining $F_0$ explicitly captures how the duration of the geometric phase depends on the initial objective gap, which can vary substantially even for a fixed initial distance $R$. Moreover, for bounded $F_0/\varepsilon$, the dependence on $d\sqrt{H_1R^2}$ and $d(L_1R)^{2/3}$ is optimal up to logarithmic factors in the respective high-dimensional regimes established in Theorems~\ref{thm:focus-h-lower-bound} and~\ref{thm:focus-l-lower-bound}. The situation is less clear when $F_0/\varepsilon$ can grow. We leave it to future work to determine whether the $F_0$-independent full-gradient bounds of \citet[Appendix~F]{lobanov2026fewaccelerated} can be matched up to a factor of $d$ using only a comparison oracle.

\section{Numerical Experiments}
\label{sec:numerical-experiments}

In this section, we investigate how the theoretical guarantees of \focus{} translate into practice. We first evaluate Algorithm~\ref{alg:focus} with the parameter choices of Theorem~\ref{thm:focus-standard-smoothness} on a synthetic $L$-smooth convex problem. We then propose and evaluate, on a second synthetic problem, a practical variant of \focus{} that requires neither the smoothness constants nor the initial distance to a minimizer. Finally, we evaluate both variants on a real-world reward modeling task using frozen representations from four GPT-2 models.

\relatedparagraph{Synthetic example.} We study regression in \mbox{$d=1024$} dimensions with the following group pseudo-Huber loss $f(x)=\delta\sum_{j=1}^{8}\bigl(\sqrt{\delta^2+\|A_j x\|^2}-\delta\bigr)$, where $\delta=0.16$ and $x$ denotes the parameter error relative to the ground truth. The matrices $A_j\in\mathbb{R}^{128\times d}$ have unit operator norm and act on disjoint sets of coordinates. Thus, $f$ is convex and $L$-smooth with $L=1$. We set $R=1$ and compare \focus{} (Algorithm~\ref{alg:focus}) with the parameter choices of Theorem~\ref{thm:focus-standard-smoothness} against the nonaccelerated $\beta$-NGD of \citet{saha2021dueling} and the accelerated CNSM of \citet{richtarik2026near}. Figure~\ref{fig:focus-group} reports the relative objective gap $F(x^k)/F_0$ as a function of the number of iterations, comparisons, and wall-clock time. Curves and bands show medians and interquartile ranges over six independent runs. Filled markers denote the median cost to reach $F(x^k)/F_0\leq 10^{-3}$.

\begingroup
\setlength{\intextsep}{3pt}
\begin{figure}[htbp]
  \vspace{-4pt}
  \centering
  \captionsetup{skip=3pt}
  \includegraphics[width=\linewidth]{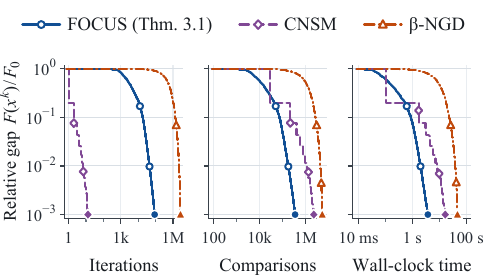}
  \caption{Comparison of optimization methods on a synthetic $L$-smooth convex regression problem.}
  \label{fig:focus-group}
\end{figure}
\endgroup

Figure~\ref{fig:focus-group} shows the acceleration of \focus{} over $\beta$-NGD on all six instances. Although \focus{} uses twice as many comparisons per step, the $30.5$-fold reduction in median iterations yields a $15.2$-fold reduction in median comparisons. The per-step cost favors \focus{} over CNSM, whose 13 outer iterations involve costly direction estimation and inner searches. With just four comparisons per step, \focus{} reaches the same target in a median of $352{,}962$ comparisons, a $6.5$-fold reduction. These savings translate into wall-clock speedups of $4.4\times$ over CNSM and $12.6\times$ over $\beta$-NGD.

\relatedparagraph{Practical \focus{}.} Motivated by Section~\ref{sec:discussion}, we propose a practical variant of Algorithm~\ref{alg:focus} that requires neither the smoothness constants nor the initial distance to a minimizer. As in Theorems~\ref{thm:focus-standard-smoothness}, \ref{thm:focus-gap-dependent-smoothness}, and~\ref{thm:focus-gradient-dependent-smoothness}, we link the two updates via \mbox{$s_k=\beta_k\lambda_k/(1-\beta_k)$}. Setting $\beta_k=1/(8d)$ gives \mbox{$\lambda_k=(8d-1)s_k$}. We set $\gamma_k=0$, $\eta_k=4s_k$, and $\delta_k=10^{-3}\sigma s_k$, where $s_0=1/(\sigma\sqrt{d})$ and \mbox{$s_{k+1}=s_k\exp((I_k-1/2)/\sqrt{d})$} with \mbox{$I_k=\mathds{1}\{\min_{\pm}f(y^k\pm s_k\sigma u^k)<f(y^k)\}$}. After each nonoverlapping block of $d$ iterations, we reset the auxiliary iterate to the main iterate if more than half of the successful trials ($I_k=1$) were rejected in favor of $x^k$. This heuristic reuses the comparisons in line~\ref{line:focus-best} at no extra oracle cost.

We evaluate Practical \focus{} against the parameter choices of Theorems~\ref{thm:focus-standard-smoothness}, \ref{thm:focus-gap-dependent-smoothness}, and~\ref{thm:focus-gradient-dependent-smoothness} on Poisson regression with bounded curvature, $f(x)=\sum_{i=1}^{d}w_i\phi((Qx)_i)$, where $Q$ is a normalized Hadamard matrix with random column signs, \mbox{$w_i\in\{1/4,1/2,3/4,1\}$}, and $\phi(t)=e^t-1-t$ for $t\leq 3$, extended by its second-order Taylor polynomial at $t=3$ for $t>3$. This objective satisfies all three smoothness assumptions with $L=e^3$, $H_0=H_1=2$, and $L_0=L_1=4/3$. We set $d=1024$, $R=6$, and follow the protocol of Figure~\ref{fig:focus-group} with a target of $F(x^k)/F_0\leq 10^{-5}$.

\begingroup
\setlength{\intextsep}{3pt}
\begin{figure}[htbp]
  \centering
  \captionsetup{skip=3pt}
  \includegraphics[width=\linewidth]{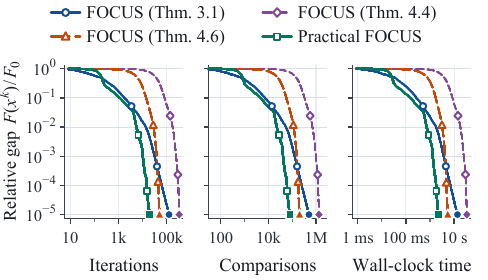}
  \caption{Comparing \focus{} variants on Poisson regression.}
  \label{fig:focus-bounded}
\end{figure}
\endgroup

Figure~\ref{fig:focus-bounded} shows that Practical \focus{} leads on all three metrics. It reaches the target in a median of $78{,}764$ comparisons, improving on the schedules in Theorems~\ref{thm:focus-standard-smoothness}, \ref{thm:focus-gap-dependent-smoothness}, and~\ref{thm:focus-gradient-dependent-smoothness} by factors of $6.4$, $16.9$, and $2.6$, respectively. Without knowing $R$ or the smoothness constants, it achieves a $2.4\times$ wall-clock speedup over the fastest theoretical variant (Theorem~\ref{thm:focus-gradient-dependent-smoothness}).

\relatedparagraph{Reward modeling with GPT-2.} Returning to the motivation in Section~\ref{sec:introduction}, we consider learning a reward model from human preferences over text summaries. We use $n=4096$ preference pairs from the TL;DR dataset \citep{stiennon2020learning} and train linear reward heads on frozen representations of the Small, Medium, Large, and XL variants of GPT-2 \mbox{\citep{radford2019language}}, with feature dimensions $d=768$, $1024$, $1280$, and $1600$, respectively. Given the feature differences $a_i$ between preferred and rejected summaries, we minimize the smooth convex pairwise logistic loss $f(x)=\frac{1}{n}\sum_{i=1}^{n}\log(1+\exp(-\langle a_i,x\rangle))$. Each call to the comparison oracle~(\ref{eq:comparison-oracle}) determines which of two candidate reward heads achieves a lower training loss over all $4096$ pairs, without requiring additional human feedback.

We compare \focus{} (Theorem~\ref{thm:focus-standard-smoothness}), Practical \focus{}, \mbox{$\beta$-NGD}, and CNSM under a common budget of $450{,}000$ comparisons. Table~\ref{tab:focus-gpt2} reports the relative training loss gap $F(x^N)/F_0$ in percent, where $N$ is the number of iterations completed within the budget and $f^\star$ is estimated numerically using Newton's method. For randomized methods, we report medians over five runs with distinct random seeds, excluding the pilot seed used for parameter selection.

\begingroup
\setlength{\intextsep}{0pt}
\begin{table}[htbp]
  \vspace{3pt}
  \captionsetup{font=smalltablecaption,labelfont={it,smalltablecaption},skip=3pt}
  \caption{Relative training loss gap (\%) for GPT-2 reward heads.}
  \label{tab:focus-gpt2}
  \centering
  \setlength{\tabcolsep}{3pt}
  \resizebox{\linewidth}{!}{%
    \begin{tabular}{|l|c|c|c|c|c|}\toprule
      \multirow{2}{*}{Model} & \multirow{2}{*}{$d$} & \multirow{2}{*}{$\beta$-NGD} & \multirow{2}{*}{CNSM} & \focus{} & Practical \\
      & & & & (Thm.~\ref{thm:focus-standard-smoothness}) & \focus{} \\ \midrule
      GPT-2 Small & 768 & $66.0999$ & $63.1744$ & $0.0831$ & $\mathbf{0.0023}$ \\
      GPT-2 Medium & 1024 & $74.9952$ & $68.9687$ & $0.7932$ & $\mathbf{0.1096}$ \\
      GPT-2 Large & 1280 & $81.8196$ & $73.4969$ & $0.9736$ & $\mathbf{0.0449}$ \\
      GPT-2 XL & 1600 & $86.8111$ & $78.3739$ & $7.4705$ & $\mathbf{0.1169}$ \\ \bottomrule
    \end{tabular}%
  }
\end{table}
\endgroup

Table~\ref{tab:focus-gpt2} shows that across all four models, \focus{} reduces the training loss gap to less than $7.5\%$ of its initial value, while \mbox{$\beta$-NGD} and CNSM retain more than $63\%$. The cost of inner searches limits CNSM to two outer iterations within the budget. Compared with the parameter choices of Theorem~\ref{thm:focus-standard-smoothness}, Practical \focus{} reduces the median relative gap by factors ranging from $7.2$ to $63.9$, bringing it below $0.12\%$.

Appendix~\ref{app:focus-experiments} provides reproducibility details and two additional convergence plots for Algorithm~\ref{alg:focus} with parameters from Theorems~\ref{thm:focus-strongly-convex} and~\ref{thm:focus-gradient-dependent-smoothness}.
\section{Conclusion}

By coupling monotone direct search with a randomized auxiliary step, \focus{} accelerates smooth convex minimization without line search. Its comparison complexity is optimal up to constants in a high-dimensional regime. The same update yields accelerated linear convergence under strong convexity and extends to two generalized smoothness models. On a synthetic regression problem, \focus{} reduced the median comparison count by a factor of $6.5$ relative to CNSM. At a fixed comparison budget, both \focus{} variants achieved lower training losses than the baselines on all four GPT-2 models. Our results demonstrate that acceleration is possible even when each iteration reveals only four bits of information about the objective function.

\bibliography{3_references}

@inproceedings{ouyang2022training,
  author    = {Long Ouyang and Jeffrey Wu and Xu Jiang and Diogo Almeida and
               Carroll Wainwright and Pamela Mishkin and Chong Zhang and
               Sandhini Agarwal and Katarina Slama and Alex Ray and John Schulman
               and Jacob Hilton and Fraser Kelton and Luke Miller and Maddie Simens
               and Amanda Askell and Peter Welinder and Paul F. Christiano and
               Jan Leike and Ryan Lowe},
  title     = {Training Language Models to Follow Instructions with Human Feedback},
  booktitle = {Advances in Neural Information Processing Systems},
  volume    = {35},
  pages     = {27730--27744},
  year      = {2022},
  doi       = {10.52202/068431-2011},
  url       = {https://arxiv.org/abs/2203.02155}
}

@inproceedings{rafailov2023direct,
  author    = {Rafael Rafailov and Archit Sharma and Eric Mitchell and
               Stefano Ermon and Christopher D. Manning and Chelsea Finn},
  title     = {Direct Preference Optimization: Your Language Model Is Secretly a Reward Model},
  booktitle = {Advances in Neural Information Processing Systems},
  volume    = {36},
  pages     = {53728--53741},
  year      = {2023},
  doi       = {10.52202/075280-2338},
  url       = {https://arxiv.org/abs/2305.18290}
}

@inproceedings{lee2024rlaif,
  author    = {Harrison Lee and Samrat Phatale and Hassan Mansoor and Thomas Mesnard
               and Johan Ferret and Kellie Ren Lu and Colton Bishop and Ethan Hall
               and Victor Carbune and Abhinav Rastogi and Sushant Prakash},
  title     = {{RLAIF} vs.\ {RLHF}: Scaling Reinforcement Learning from Human
               Feedback with {AI} Feedback},
  booktitle = {Proceedings of the 41st International Conference on Machine Learning},
  series    = {Proceedings of Machine Learning Research},
  volume    = {235},
  pages     = {26874--26901},
  publisher = {PMLR},
  year      = {2024},
  url       = {https://proceedings.mlr.press/v235/lee24t.html}
}

@inproceedings{wu2026prompt,
  author    = {Yuanchen Wu and Saurabh Verma and Justin Lee and Fangzhou Xiong and
               Poppy Zhang and Amel Awadelkarim and Xu Chen and Yubai Yuan and
               Shawndra Hill},
  title     = {{LLM} Prompt Duel Optimizer: Efficient Label-Free Prompt Optimization},
  booktitle = {Findings of the Association for Computational Linguistics: ACL 2026},
  pages     = {10066--10089},
  publisher = {Association for Computational Linguistics},
  year      = {2026},
  doi       = {10.18653/v1/2026.findings-acl.490},
  url       = {https://aclanthology.org/2026.findings-acl.490/}
}

@inproceedings{chen2025compo,
  author    = {Peter Chen and Xi Chen and Wotao Yin and Tianyi Lin},
  title     = {{ComPO}: Preference Alignment via Comparison Oracles},
  booktitle = {Advances in Neural Information Processing Systems},
  volume    = {38},
  year      = {2025},
  doi       = {10.52202/085713-4065},
  url       = {https://arxiv.org/abs/2505.05465}
}

@article{zhang2024comparisons,
  author  = {Chenyi Zhang and Tongyang Li},
  title   = {Comparisons Are All You Need for Optimizing Smooth Functions},
  journal = {arXiv preprint arXiv:2405.11454v1},
  year    = {2024},
  url     = {https://arxiv.org/abs/2405.11454v1}
}

@article{richtarik2026near,
  author  = {Peter Richt{\'a}rik and Ammar Mahran},
  title   = {Near-Optimal Smooth Convex Optimization with a Comparison Oracle},
  journal = {arXiv preprint arXiv:2611.29533v1},
  year    = {2026},
  url     = {https://arxiv.org/abs/2611.29533v1}
}

@article{tyurin2026longtails,
  author  = {Alexander Tyurin and QuocViet Pham and Valentin Khrulkov and Ivan Oseledets},
  title   = {{LongTails}: Automated Research in Optimization},
  journal = {arXiv preprint arXiv:2611.13872},
  year    = {2026},
  url     = {https://arxiv.org/abs/2611.13872}
}

@inproceedings{lobanov2024acceleration,
  author    = {Aleksandr Lobanov and Alexander Gasnikov and Andrei Krasnov},
  title     = {Acceleration Exists! Optimization Problems When Oracle Can Only
               Compare Objective Function Values},
  booktitle = {Advances in Neural Information Processing Systems},
  volume    = {37},
  year      = {2024},
  doi       = {10.52202/079017-0676},
  url       = {https://openreview.net/forum?id=kxBsNEWB42}
}

@incollection{askey2010gamma,
  author    = {Richard A. Askey and Ranjan Roy},
  title     = {Gamma Function},
  booktitle = {{NIST} Handbook of Mathematical Functions},
  editor    = {Frank W. J. Olver and Daniel W. Lozier and Ronald F. Boisvert and Charles W. Clark},
  publisher = {Cambridge University Press},
  chapter   = {5},
  year      = {2010},
  url       = {https://dlmf.nist.gov/5}
}

@article{fu2023minimax,
  author  = {Weibo Fu and Guanyang Wang and Jun Yan},
  title   = {On the Minimax Spherical Designs},
  journal = {Random Structures \& Algorithms},
  volume  = {62},
  number  = {1},
  pages   = {131--154},
  year    = {2023},
  doi     = {10.1002/rsa.21087},
  url     = {https://doi.org/10.1002/rsa.21087}
}

@article{bergou2020stochastic,
  author  = {El Houcine Bergou and Eduard Gorbunov and Peter Richt{\'a}rik},
  title   = {Stochastic Three Points Method for Unconstrained Smooth Minimization},
  journal = {SIAM Journal on Optimization},
  volume  = {30},
  number  = {4},
  pages   = {2726--2749},
  year    = {2020},
  doi     = {10.1137/19M1244378},
  url     = {https://doi.org/10.1137/19M1244378}
}

@inproceedings{ren2026riemannian,
  author    = {Yuxuan Ren and Abhishek Roy and Shiqian Ma},
  title     = {Riemannian Dueling Optimization},
  booktitle = {Proceedings of the 43rd International Conference on Machine Learning},
  series    = {Proceedings of Machine Learning Research},
  volume    = {306},
  pages     = {104656--104681},
  publisher = {PMLR},
  year      = {2026},
  url       = {https://proceedings.mlr.press/v306/ren26m.html}
}

@inproceedings{jamieson2012query,
  author    = {Kevin G. Jamieson and Robert D. Nowak and Benjamin Recht},
  title     = {Query Complexity of Derivative-Free Optimization},
  booktitle = {Advances in Neural Information Processing Systems},
  volume    = {25},
  pages     = {2672--2680},
  year      = {2012},
  url       = {https://arxiv.org/abs/1209.2434}
}

@inproceedings{sho2026submodular,
  author    = {Kaien Sho and Shinji Ito},
  title     = {Submodular Function Minimization with Dueling Oracle},
  booktitle = {Proceedings of the 14th International Conference on Learning Representations},
  year      = {2026},
  url       = {https://openreview.net/pdf?id=BeMtzSH1d7}
}

@article{nesterov2017random,
  author  = {Yurii Nesterov and Vladimir Spokoiny},
  title   = {Random Gradient-Free Minimization of Convex Functions},
  journal = {Foundations of Computational Mathematics},
  volume  = {17},
  number  = {2},
  pages   = {527--566},
  year    = {2017},
  doi     = {10.1007/s10208-015-9296-2},
  url     = {https://doi.org/10.1007/s10208-015-9296-2}
}

@book{nesterov2018lectures,
  author    = {Yurii Nesterov},
  title     = {Lectures on Convex Optimization},
  edition   = {2nd},
  publisher = {Springer},
  year      = {2018},
  doi       = {10.1007/978-3-319-91578-4},
  url       = {https://doi.org/10.1007/978-3-319-91578-4}
}

@book{beck2017first,
  author    = {Amir Beck},
  title     = {First-Order Methods in Optimization},
  publisher = {Society for Industrial and Applied Mathematics},
  year      = {2017},
  doi       = {10.1137/1.9781611974997},
  url       = {https://doi.org/10.1137/1.9781611974997}
}

@inproceedings{martinezrubio2026beyond,
  author    = {David Mart{\'i}nez-Rubio and Sebastian Pokutta},
  title     = {Beyond Short Steps in {Frank--Wolfe} Algorithms},
  booktitle = {Proceedings of the 14th International Conference on Learning Representations},
  year      = {2026},
  url       = {https://openreview.net/forum?id=HBmZlcD8Ue}
}

@inproceedings{levy2018online,
  author    = {Kfir Y. Levy and Alp Yurtsever and Volkan Cevher},
  title     = {Online Adaptive Methods, Universality and Acceleration},
  booktitle = {Advances in Neural Information Processing Systems},
  volume    = {31},
  pages     = {6500--6509},
  year      = {2018},
  url       = {https://arxiv.org/abs/1809.02864}
}

@inproceedings{saha2021dueling,
  author    = {Aadirupa Saha and Tomer Koren and Yishay Mansour},
  title     = {Dueling Convex Optimization},
  booktitle = {Proceedings of the 38th International Conference on Machine Learning},
  series    = {Proceedings of Machine Learning Research},
  volume    = {139},
  pages     = {9245--9254},
  publisher = {PMLR},
  year      = {2021},
  url       = {https://proceedings.mlr.press/v139/saha21b.html}
}

@book{yudin1989computational,
  author    = {David B. Yudin},
  title     = {Computational Methods in Decision-Making Theory},
  publisher = {Nauka},
  address   = {Moscow},
  year      = {1989},
  isbn      = {5-02-014109-7},
  note      = {In Russian},
  url       = {https://mtas.ipu.ru/library/991}
}

@inproceedings{golovin2020gradientless,
  author    = {Daniel Golovin and John Karro and Greg Kochanski and Chansoo Lee and Xingyou Song and Qiuyi Zhang},
  title     = {Gradientless Descent: High-Dimensional Zeroth-Order Optimization},
  booktitle = {Proceedings of the 8th International Conference on Learning Representations},
  year      = {2020},
  url       = {https://openreview.net/forum?id=Skep6TVYDB}
}

@inproceedings{gorbunov2020momentum,
  author    = {Eduard Gorbunov and Adel Bibi and Ozan Sener and El Houcine Bergou and Peter Richt{\'a}rik},
  title     = {A Stochastic Derivative Free Optimization Method with Momentum},
  booktitle = {Proceedings of the 8th International Conference on Learning Representations},
  year      = {2020},
  url       = {https://openreview.net/forum?id=HylAoJSKvH}
}

@article{akimoto2022global,
  author  = {Youhei Akimoto and Anne Auger and Tobias Glasmachers and Daiki Morinaga},
  title   = {Global Linear Convergence of Evolution Strategies on More than Smooth Strongly Convex Functions},
  journal = {SIAM Journal on Optimization},
  volume  = {32},
  number  = {2},
  pages   = {1402--1429},
  year    = {2022},
  doi     = {10.1137/20M1373815},
  url     = {https://doi.org/10.1137/20M1373815}
}

@article{morinaga2024convergence,
  author  = {Daiki Morinaga and Kazuto Fukuchi and Jun Sakuma and Youhei Akimoto},
  title   = {Convergence Rate of the {(1+1)-ES} on Locally Strongly Convex and Lipschitz Smooth Functions},
  journal = {IEEE Transactions on Evolutionary Computation},
  volume  = {28},
  number  = {2},
  pages   = {501--515},
  year    = {2024},
  doi     = {10.1109/TEVC.2023.3266955},
  url     = {https://doi.org/10.1109/TEVC.2023.3266955}
}

@article{stich2013optimization,
  author  = {Sebastian U. Stich and Christian L. M{\"u}ller and Bernd G{\"a}rtner},
  title   = {Optimization of Convex Functions with Random Pursuit},
  journal = {SIAM Journal on Optimization},
  volume  = {23},
  number  = {2},
  pages   = {1284--1309},
  year    = {2013},
  doi     = {10.1137/110853613},
  url     = {https://doi.org/10.1137/110853613}
}

@inproceedings{karabag2021smooth,
  author    = {Mustafa O. Karabag and Cyrus Neary and Ufuk Topcu},
  title     = {Smooth Convex Optimization Using Sub-Zeroth-Order Oracles},
  booktitle = {Proceedings of the AAAI Conference on Artificial Intelligence},
  volume    = {35},
  pages     = {3815--3822},
  year      = {2021},
  doi       = {10.1609/aaai.v35i5.16499},
  url       = {https://doi.org/10.1609/aaai.v35i5.16499}
}

@inproceedings{zhang2020gradientclipping,
  author    = {Jingzhao Zhang and Tianxing He and Suvrit Sra and Ali Jadbabaie},
  title     = {Why Gradient Clipping Accelerates Training: A Theoretical Justification for Adaptivity},
  booktitle = {Proceedings of the 8th International Conference on Learning Representations},
  year      = {2020},
  url       = {https://openreview.net/forum?id=BJgnXpVYwS}
}

@inproceedings{zhang2020improvedclipping,
  author    = {Bohang Zhang and Jikai Jin and Cong Fang and Liwei Wang},
  title     = {Improved Analysis of Clipping Algorithms for Non-convex Optimization},
  booktitle = {Advances in Neural Information Processing Systems},
  volume    = {33},
  pages     = {15511--15521},
  year      = {2020},
  url       = {https://arxiv.org/abs/2010.02519}
}

@inproceedings{vaswani2026nonuniform,
  author    = {Vaswani, Sharan and Sun, Yifan and Babanezhad Harikandeh, Reza},
  title     = {Convergence of Steepest Descent and {Adam} under Non-Uniform Smoothness},
  booktitle = {Proceedings of the 43rd International Conference on Machine Learning},
  series    = {Proceedings of Machine Learning Research},
  volume    = {306},
  pages     = {123538--123595},
  publisher = {PMLR},
  year      = {2026},
  url       = {https://proceedings.mlr.press/v306/vaswani26a.html}
}

@article{liu2025warmup,
  author  = {Yuxing Liu and Yuze Ge and Rui Pan and Kang An and Tong Zhang},
  title   = {Theoretical Analysis on How Learning Rate Warmup Accelerates Convergence},
  journal = {arXiv preprint arXiv:2509.07972},
  year    = {2025},
  url     = {https://arxiv.org/abs/2509.07972}
}

@inproceedings{alimisis2026warmup,
  author    = {Foivos Alimisis and Rustem Islamov and Aurelien Lucchi},
  title     = {Why Do We Need Warm-up? A Theoretical Perspective},
  booktitle = {Proceedings of the 43rd International Conference on Machine Learning},
  series    = {Proceedings of Machine Learning Research},
  volume    = {306},
  pages     = {1909--1980},
  publisher = {PMLR},
  year      = {2026},
  url       = {https://proceedings.mlr.press/v306/alimisis26a.html}
}

@article{lobanov2025power,
  author  = {Aleksandr Lobanov and Alexander Gasnikov},
  title   = {Power of Generalized Smoothness in Stochastic Convex Optimization: First- and Zero-Order Algorithms},
  journal = {arXiv preprint arXiv:2501.18198v2},
  year    = {2025},
  url     = {https://arxiv.org/abs/2501.18198v2}
}

@article{lobanov2026fastinitial,
  author  = {Aleksandr Lobanov and Alexander Gasnikov and Eduard Gorbunov and Martin Tak{\'a}{\v{c}}},
  title   = {Fast Initial Convergence Under {$(L_0,L_1)$}-Smoothness: Gradient and Coordinate Methods},
  journal = {IEEE Access},
  volume  = {14},
  pages   = {161146--161158},
  year    = {2026},
  doi     = {10.1109/ACCESS.2026.3741944},
  url     = {https://doi.org/10.1109/ACCESS.2026.3741944}
}

@article{lobanov2026avoidingbias,
  author  = {Aleksandr Lobanov and Anastasia Koloskova},
  title   = {Avoiding Bias in Clipped {SGD} for Overparameterized Models under Generalized Smoothness},
  journal = {arXiv preprint arXiv:2605.14800v2},
  year    = {2026},
  url     = {https://arxiv.org/abs/2605.14800v2}
}

@inproceedings{gorbunov2025methods,
  author    = {Eduard Gorbunov and Nazarii Tupitsa and Sayantan Choudhury and Alen Aliev and Peter Richt{\'a}rik and Samuel Horv{\'a}th and Martin Tak{\'a}{\v{c}}},
  title     = {Methods for Convex {$(L_0,L_1)$}-Smooth Optimization: Clipping, Acceleration, and Adaptivity},
  booktitle = {Proceedings of the 13th International Conference on Learning Representations},
  year      = {2025},
  url       = {https://openreview.net/forum?id=0wmfzWPAFu}
}

@inproceedings{vankov2025optimizing,
  author    = {Daniil Vankov and Anton Rodomanov and Angelia Nedi{\'c} and Lalitha Sankar and Sebastian U. Stich},
  title     = {Optimizing {$(L_0,L_1)$}-Smooth Functions by Gradient Methods},
  booktitle = {Proceedings of the 13th International Conference on Learning Representations},
  year      = {2025},
  url       = {https://openreview.net/forum?id=GQ1Tc3vHbt}
}

@article{lobanov2026fewaccelerated,
  author  = {Aleksandr Lobanov},
  title   = {A Few Accelerated Algorithms for Convex Optimization under {$(H_0,H_1)$}-Smoothness},
  journal = {arXiv preprint arXiv:2608.04884v3},
  year    = {2026},
  url     = {https://arxiv.org/abs/2608.04884v3}
}

@article{kovalev2026normalized,
  author  = {Evgeniy Kovalev and Fedor Stonyakin},
  title   = {Normalized First-Order Methods for Convex {$(L_0,L_1)$}-Smooth Optimization with Inexact Gradients},
  journal = {arXiv preprint arXiv:2607.26969v2},
  year    = {2026},
  url     = {https://arxiv.org/abs/2607.26969v2}
}

@article{rudomanov2026descending,
  author  = {Mikhail Rudomanov and Ivan Fomin and Alexander V. Gasnikov and Fedor S. Stonyakin},
  title   = {Descending {Everest}, {Part I}: Oracle Complexity of Convex Optimization under {$(L_0,L_1)$}-Smoothness},
  journal = {arXiv preprint arXiv:2610.21461v3},
  year    = {2026},
  url     = {https://arxiv.org/abs/2610.21461v3}
}

@inproceedings{tao2026gradient,
  author    = {Xiwen Tao and Chenyi Zhang and Helin Wang and Yexin Zhang and Tongyang Li},
  title     = {Gradient Testing and Estimation by Comparisons},
  booktitle = {Proceedings of the 43rd International Conference on Machine Learning},
  series    = {Proceedings of Machine Learning Research},
  volume    = {306},
  pages     = {119683--119711},
  publisher = {PMLR},
  year      = {2026},
  url       = {https://proceedings.mlr.press/v306/tao26g.html}
}

@inproceedings{kumagai2017regret,
  author    = {Wataru Kumagai},
  title     = {Regret Analysis for Continuous Dueling Bandit},
  booktitle = {Advances in Neural Information Processing Systems},
  volume    = {30},
  pages     = {1489--1498},
  year      = {2017},
  url       = {https://arxiv.org/abs/1711.07693}
}

@article{halpern1967fixed,
  author  = {Benjamin Halpern},
  title   = {Fixed Points of Nonexpanding Maps},
  journal = {Bulletin of the American Mathematical Society},
  volume  = {73},
  number  = {6},
  pages   = {957--961},
  year    = {1967},
  doi     = {10.1090/S0002-9904-1967-11864-0},
  url     = {https://doi.org/10.1090/S0002-9904-1967-11864-0}
}

@inproceedings{stich2014low,
  author    = {Sebastian Urban Stich},
  title     = {On Low Complexity Acceleration Techniques for Randomized Optimization},
  booktitle = {Parallel Problem Solving from Nature -- {PPSN XIII}},
  series    = {Lecture Notes in Computer Science},
  volume    = {8672},
  pages     = {130--140},
  publisher = {Springer},
  year      = {2014},
  doi       = {10.1007/978-3-319-10762-2_13},
  url       = {https://doi.org/10.1007/978-3-319-10762-2_13}
}

@inproceedings{cheng2021prior,
  author    = {Shuyu Cheng and Guoqiang Wu and Jun Zhu},
  title     = {On the Convergence of Prior-Guided Zeroth-Order Optimization Algorithms},
  booktitle = {Advances in Neural Information Processing Systems},
  volume    = {34},
  pages     = {14620--14631},
  year      = {2021},
  url       = {https://arxiv.org/abs/2107.10110}
}

@article{teo2010bundle,
  author  = {Choon Hui Teo and S. V. N. Vishwanathan and Alex J. Smola and Quoc V. Le},
  title   = {Bundle Methods for Regularized Risk Minimization},
  journal = {Journal of Machine Learning Research},
  volume  = {11},
  pages   = {311--365},
  year    = {2010},
  url     = {https://www.jmlr.org/papers/v11/teo10a.html}
}

@article{dorn2026lowerbounds,
  author  = {Yuriy Dorn and Darina Dvinskikh and Timofei Loginov and Osman Osmanov and Aleksandr Shestakov and Nazarii Tupitsa and Alexander Gasnikov},
  title   = {Lower Bounds for Gradient-Free Convex Optimization and Convex-Concave Saddle-Point Problems},
  journal = {arXiv preprint arXiv:2610.00345},
  year    = {2026},
  url     = {https://arxiv.org/abs/2610.00345}
}

@article{anikin2026greedy,
  author  = {Anton Anikin and Alexander Gornov and Tatiana Zarodnyuk and Alexander Gasnikov},
  title   = {Greedy Sign-Based Box Splitting: Exact Solvable Classes, Sharp Thresholds and Order-Oracle Complexity},
  journal = {arXiv preprint arXiv:2609.37444},
  year    = {2026},
  url     = {https://arxiv.org/abs/2609.37444}
}

@inproceedings{stiennon2020learning,
  author    = {Nisan Stiennon and Long Ouyang and Jeff Wu and Daniel M. Ziegler and Ryan Lowe and Chelsea Voss and Alec Radford and Dario Amodei and Paul Christiano},
  title     = {Learning to Summarize from Human Feedback},
  booktitle = {Advances in Neural Information Processing Systems},
  volume    = {33},
  pages     = {3008--3021},
  year      = {2020},
  url       = {https://arxiv.org/abs/2009.01325}
}

@techreport{radford2019language,
  author      = {Alec Radford and Jeffrey Wu and Rewon Child and David Luan and Dario Amodei and Ilya Sutskever},
  title       = {Language Models are Unsupervised Multitask Learners},
  institution = {OpenAI},
  year        = {2019},
  url         = {https://cdn.openai.com/better-language-models/language_models_are_unsupervised_multitask_learners.pdf}
}
\bibliographystyle{icml2027}

\newpage
\appendix
\onecolumn
\allowdisplaybreaks[2]
\icmltitle{\texorpdfstring{APPENDIX\\\large}{}A Few Accelerated Results When the Oracle Can Only Compare Function Values}
\vspace*{-16pt}

\begingroup
\setlength{\parskip}{2pt plus 1pt minus 1pt}
\tableofcontents
\endgroup
\clearpage

\section{Missing Proofs for the Main Result}
\label{app:focus-convergence}

\subsection{Proof of Theorem~\ref{thm:focus-standard-smoothness}}
\label{app:focus-known-distance}

We first establish an auxiliary result characterizing the accuracy of the directional estimate used in Algorithm~\ref{alg:focus}. Throughout this appendix, we denote by $\mathbb{E}_k[\cdot]$ the conditional expectation given the history of Algorithm~\ref{alg:focus} prior to sampling $u^k$ and $p^k$.

\begin{lemma}
  \label{lem:focus-directional-estimate}
  Suppose that Assumption~\ref{ass:standard-smoothness} holds and that $\lambda_k,\delta_k>0$ are determined before sampling $u^k$ and $p^k$. Then the directional estimate in line~8 of Algorithm~\ref{alg:focus} satisfies
  \begin{subequations}
    \begin{equation}
      \label{eq:focus-directional-norm}
      \|\widehat g^k\|\leq\sigma,
      \qquad
      \mathbb{E}_k\|\widehat g^k\|^2\leq\sigma^2\leq\frac{\pi d}{2},
    \end{equation}
    and, whenever $\nabla f(y^k)\neq0$,
    \begin{equation}
      \label{eq:focus-directional-bias}
      \left\|\mathbb{E}_k[\widehat g^k]
      -\frac{\nabla f(y^k)}{\|A_k^{1/2}\nabla f(y^k)\|}\right\|
      \leq\frac{\sigma L\delta_k\|A_k^{1/2}\|_{\mathrm{op}}}{\|\nabla f(y^k)\|}.
    \end{equation}
  \end{subequations}
\end{lemma}

\begin{proof}
\setlength{\jot}{2pt}
By the initialization and lines~5, 6, and~8 of Algorithm~\ref{alg:focus},
\begin{gather}
  \sigma\coloneqq\frac{\sqrt{\pi}\,\Gamma((d+1)/2)}{\Gamma(d/2)},\label{eq:focus-sigma}\\[2pt]
  \|\widehat g^k\|^2
  \steprel{1}{=}\sigma^2\|A_k^{-1/2}\widetilde p^k\|^2
  \steprel{2}{\leq}\sigma^2
  \eqsteprel{eq:focus-sigma}{=}\pi\frac{\Gamma((d+1)/2)^2}{\Gamma(d/2)^2}
  \steprel{3}{\leq}\pi\frac{\Gamma(d/2+1)}{\Gamma(d/2)}
  \steprel{4}{=}\frac{\pi d}{2},\notag
\end{gather}
where \proofstep{1} uses $(2\mathcal C_f(w^k,y^k)-1)^2=1$ (line~8) and \proofstep{2} uses $A_k\succeq I$ and $\|\widetilde p^k\|=1$ (lines~5--6). For $x=d/2$, \proofstep{3} uses Cauchy--Schwarz in Euler's integral, $\Gamma(x+1/2)^2\leq\Gamma(x)\Gamma(x+1)$, and \proofstep{4} uses $\Gamma(x+1)=x\Gamma(x)$ \citep[Eqs.~(5.2.1) and~(5.5.1)]{askey2010gamma}. Thus $\|\widehat g^k\|\leq\sigma$ and $\mathbb E_k\|\widehat g^k\|^2\leq\sigma^2$.

Suppose $\nabla f(y^k)\neq0$. To express the normalized gradient in~\eqref{eq:focus-directional-bias} as an expectation, we will multiply the second identity below by $\sigma A_k^{-1/2}$ with $v=A_k^{1/2}\nabla f(y^k)$. For $p\sim\operatorname{Unif}(\mathbb S^{d-1})$ and $v\neq0$,
\begin{subequations}
  \label{eq:focus-spherical-identities}
  \begin{align}
    \mathbb{E}|\langle v,p\rangle|
    &\steprel{1}{=}\|v\|\,\mathbb{E}|p_1|\steprel{2}{=}\frac{\|v\|\Gamma(d/2)}{\sqrt{\pi}\,\Gamma((d+1)/2)}
    \eqsteprel{eq:focus-sigma}{=}\frac{\|v\|}{\sigma},\label{eq:focus-spherical-moment}\\
    \mathbb{E}\big[\operatorname{sign}\langle v,p\rangle p\big]
    &\steprel{3}{=}\frac12\,\mathbb{E}\left[\operatorname{sign}\langle v,p\rangle
    \left(p+\left(2\frac{\langle v,p\rangle}{\|v\|^2}v-p\right)\right)\right]
    \steprel{4}{=}\frac{v}{\|v\|^2}\,\mathbb{E}|\langle v,p\rangle|
    \eqsteprel{eq:focus-spherical-moment}{=}\frac{v}{\sigma\|v\|},\label{eq:focus-signed-moment}
  \end{align}
\end{subequations}
where \proofstep{1} uses rotational invariance, \proofstep{2} follows from \citet[Eq.~(3.3)]{fu2023minimax}, \proofstep{3} averages over $p$ and its reflection about $\operatorname{span}\{v\}$ \citep[proof sketch of Lemma~2]{saha2021dueling}, and \proofstep{4} uses $t\operatorname{sign}(t)=|t|$.

Consider a sign disagreement in line~8. With $\operatorname{sign}(0)=1$, we have
\begin{gather*}
  2\mathcal C_f(w^k,y^k)-1
  \eqsteprel{eq:comparison-oracle}{=}\operatorname{sign}\bigl(f(w^k)-f(y^k)\bigr)
  \steprel{1}{\neq}\operatorname{sign}\langle A_k^{1/2}\nabla f(y^k),\widetilde p^k\rangle
  \steprel{2}{=}\operatorname{sign}\langle\nabla f(y^k),w^k-y^k\rangle\\
  \Longrightarrow\quad
  \bigl(f(w^k)-f(y^k)\bigr)\langle\nabla f(y^k),w^k-y^k\rangle\steprel{3}{\leq}0,
\end{gather*}
where \proofstep{1} is the sign disagreement, \proofstep{2} uses $\delta_k/\|A_k^{1/2}\widetilde p^k\|>0$ (line~7), and \proofstep{3} uses $\operatorname{sign}(a)\neq\operatorname{sign}(b)\Rightarrow ab\leq0$. On this event,
\begin{align}
  &\big|\langle A_k^{1/2}\nabla f(y^k),p^k\rangle\big|
  \steprel{1}{=}\big|\langle A_k^{1/2}\nabla f(y^k),\widetilde p^k\rangle\big|
  \steprel{2}{=}\big|\langle\nabla f(y^k),A_k^{1/2}\widetilde p^k\rangle\big|\notag\\
  &\steprel{3}{=}\frac{\|A_k^{1/2}\widetilde p^k\|}{\delta_k}
  \big|\langle\nabla f(y^k),w^k-y^k\rangle\big|\notag\\
  &\steprel{4}{\leq}\frac{\|A_k^{1/2}\widetilde p^k\|}{\delta_k}
  \big|f(w^k)-f(y^k)-\langle\nabla f(y^k),w^k-y^k\rangle\big|\notag\\
  &\steprel{5}{\leq}\frac{L\|A_k^{1/2}\widetilde p^k\|}{2\delta_k}\|w^k-y^k\|^2
  \steprel{6}{=}\frac{L\delta_k}{2}\|A_k^{1/2}\widetilde p^k\|
  \steprel{7}{\leq}\frac{L\delta_k}{2}\|A_k^{1/2}\|_{\mathrm{op}},
  \label{eq:focus-sign-disagreement}
\end{align}
where \proofstep{1} uses line~6, \proofstep{2} uses symmetry of $A_k^{1/2}$, \proofstep{3} uses line~7, \proofstep{4} uses $ab\leq0\Rightarrow|b|\leq|a-b|$, \proofstep{5} applies the Taylor bound under Assumption~\ref{ass:standard-smoothness} \citep[Lemma~1.2.3]{nesterov2018lectures}, \proofstep{6} uses $\|w^k-y^k\|=\delta_k$, and \proofstep{7} uses $\|\widetilde p^k\|=1$.

To bound the contribution of the directions in~\eqref{eq:focus-sign-disagreement}, fix $a\in\mathbb R^d$ and $\tau\geq0$. For $d\geq2$, choose coordinates with $v=\|v\|e_1$ and $a\in\operatorname{span}\{e_1,e_2\}$. Let $\rho\coloneqq\sqrt{p_1^2+p_2^2}$. Then
\begin{equation*}
  (|p_1|,|p_2|)\steprel{1}{=}\rho(\sin\theta,\cos\theta),
  \qquad \theta\mid\rho\steprel{2}{\sim}\operatorname{Unif}([0,\pi/2]),
\end{equation*}
where \proofstep{1} uses polar coordinates in the first quadrant and \proofstep{2} follows from rotational invariance. Hence
\begin{align}
  \mathbb{E}\left[|\langle a,p\rangle|\mathds{1}\{|\langle v,p\rangle|\leq\tau\}\right]
  &\steprel{1}{\leq}\mathbb{E}\left[\rho\|a\|\,\mathbb{P}\left(\rho\|v\|\sin\theta\leq\tau\mid\rho\right)\right]\notag\\
  &\steprel{2}{\leq}\mathbb{E}\left[\rho\|a\|\,\mathbb{P}\left(\frac{2\rho\|v\|\theta}{\pi}\leq\tau\mid\rho\right)\right]\notag\\
  &\steprel{3}{=}\frac{\|a\|}{\|v\|}\mathbb{E}\left[\min\{\rho\|v\|,\tau\}\right]
  \steprel{4}{\leq}\frac{\tau\|a\|}{\|v\|},
  \label{eq:focus-spherical-strip}
\end{align}
where \proofstep{1} conditions on $\rho$ and uses $|\langle a,p\rangle|\leq\rho\|a\|$, \proofstep{2} uses $\sin\theta\geq2\theta/\pi$, \proofstep{3} uses $2\theta/\pi\mid\rho\sim\operatorname{Unif}([0,1])$, and \proofstep{4} uses $\min\{\rho\|v\|,\tau\}\leq\tau$. For $d=1$, the left-hand side is $\|a\|\mathds{1}\{\|v\|\leq\tau\}\leq\tau\|a\|/\|v\|$.

Combining~\eqref{eq:focus-spherical-identities}--\eqref{eq:focus-spherical-strip} conditionally on the history with $v=A_k^{1/2}\nabla f(y^k)$ and $\tau=L\delta_k\|A_k^{1/2}\|_{\mathrm{op}}/2$, we obtain
\begin{align*}
  &\left\|\mathbb E_k[\widehat g^k]-\frac{\nabla f(y^k)}{\|A_k^{1/2}\nabla f(y^k)\|}\right\|\\
  &\steprel{1}{=}\sigma\left\|A_k^{-1/2}\left(\mathbb E_k\big[(2\mathcal C_f(w^k,y^k)-1)\widetilde p^k\big]
  -\frac{A_k^{1/2}\nabla f(y^k)}{\sigma\|A_k^{1/2}\nabla f(y^k)\|}\right)\right\|\\
  &\eqsteprel{eq:focus-signed-moment}{=}\sigma\left\|A_k^{-1/2}\left(\mathbb E_k\big[(2\mathcal C_f(w^k,y^k)-1)\widetilde p^k\big]
  -\mathbb E_k\big[\operatorname{sign}\langle A_k^{1/2}\nabla f(y^k),p^k\rangle p^k\big]\right)\right\|\\
  &\steprel{2}{=}\sigma\left\|A_k^{-1/2}\left(\mathbb E_k\big[(2\mathcal C_f(w^k,y^k)-1)\widetilde p^k\big]
  -\mathbb E_k\big[\operatorname{sign}\langle A_k^{1/2}\nabla f(y^k),\widetilde p^k\rangle\widetilde p^k\big]\right)\right\|\\
  &\steprel{3}{=}\sigma\left\|A_k^{-1/2}\mathbb E_k\left[
  \Big(2\mathcal C_f(w^k,y^k)-1-\operatorname{sign}\langle A_k^{1/2}\nabla f(y^k),\widetilde p^k\rangle\Big)\widetilde p^k\right]\right\|\\
  &\steprel{4}{\leq}\sigma\sup_{\|a\|=1}\left|\mathbb E_k\left[
  \Big(2\mathcal C_f(w^k,y^k)-1-\operatorname{sign}\langle A_k^{1/2}\nabla f(y^k),\widetilde p^k\rangle\Big)
  \langle a,\widetilde p^k\rangle\right]\right|\\
  &\steprel{5}{\leq}\sigma\sup_{\|a\|=1}\mathbb E_k\left[
  \left|2\mathcal C_f(w^k,y^k)-1-\operatorname{sign}\langle A_k^{1/2}\nabla f(y^k),\widetilde p^k\rangle\right|
  |\langle a,p^k\rangle|\right]\\
  &\steprel{6}{=}2\sigma\sup_{\|a\|=1}\mathbb E_k\left[
  |\langle a,p^k\rangle|\mathds{1}\left\{2\mathcal C_f(w^k,y^k)-1\neq
  \operatorname{sign}\langle A_k^{1/2}\nabla f(y^k),\widetilde p^k\rangle\right\}\right]\\
  &\eqsteprel{eq:focus-sign-disagreement}{\leq}2\sigma\sup_{\|a\|=1}\mathbb E_k\left[
  |\langle a,p^k\rangle|\mathds{1}\left\{|\langle A_k^{1/2}\nabla f(y^k),p^k\rangle|
  \leq\frac{L\delta_k}{2}\|A_k^{1/2}\|_{\mathrm{op}}\right\}\right]\\
  &\eqsteprel{eq:focus-spherical-strip}{\leq}\frac{\sigma L\delta_k\|A_k^{1/2}\|_{\mathrm{op}}}{\|A_k^{1/2}\nabla f(y^k)\|}
  \steprel{7}{\leq}\frac{\sigma L\delta_k\|A_k^{1/2}\|_{\mathrm{op}}}{\|\nabla f(y^k)\|},
\end{align*}
where \proofstep{1} uses line~8 and $A_k^{-1/2}A_k^{1/2}=I$, \proofstep{2} uses $\widetilde p^k=\pm p^k$ and $\operatorname{sign}(-t)(-p^k)=\operatorname{sign}(t)p^k$ since $t=\langle v,p^k\rangle\neq0$ almost surely, and \proofstep{3} combines the expectations by linearity. In \proofstep{4}, $\|A_k^{-1/2}u\|\leq\|u\|=\sup_{\|a\|=1}|\langle a,u\rangle|$. Next, \proofstep{5} uses $|\mathbb E_k X|\leq\mathbb E_k|X|$ and $|\langle a,\widetilde p^k\rangle|=|\langle a,p^k\rangle|$, \proofstep{6} uses $|s-t|=2\mathds{1}\{s\neq t\}$ for $s,t\in\{-1,1\}$, and \proofstep{7} follows from $A_k\succeq I$.
\end{proof}

\begin{proof}[Proof of Theorem~\ref{thm:focus-standard-smoothness}]
\setlength{\jot}{2pt}
Consider the following potential function
\begin{equation}
  \label{eq:focus-potential}
  V_k\coloneqq F(x^k)\left(1+\frac{\|z^k-x^\star\|^2}{2R^2}\right).
\end{equation}
We first establish the expected decrease in the objective achieved by the main update of Algorithm~\ref{alg:focus}. By the definition of the $\operatorname{Best}$ operation,
\begin{align}
  \mathbb{E}_k[F(x^{k+1})]
  &\steprel{1}{=}\mathbb{E}_k\left[\min\left\{F(x^k),F(y^k),F(y^k+s_k\sigma u^k),F(y^k-s_k\sigma u^k)\right\}\right]\notag\\
  &\steprel{2}{\leq}\mathbb{E}_k\left[\min\left\{F(y^k+s_k\sigma u^k),F(y^k-s_k\sigma u^k)\right\}\right]\notag\\
  &\steprel{3}{\leq}F(y^k)-s_k\sigma\mathbb{E}_k|\langle\nabla f(y^k),u^k\rangle|+\frac{Ls_k^2\sigma^2}{2}\notag\\
  &\eqsteprel{eq:focus-spherical-moment}{=}F(y^k)-s_k\|\nabla f(y^k)\|+\frac{Ls_k^2\sigma^2}{2}\notag\\
  &\steprel{4}{\leq}F(x^k)-\langle\nabla f(y^k),x^k-y^k\rangle-s_k\|\nabla f(y^k)\|+\frac{Ls_k^2\sigma^2}{2}\notag\\
  &\steprel{5}{=}F(x^k)-\frac{\beta_k}{1-\beta_k}
  \left(\langle\nabla f(y^k),y^k-z^k\rangle+\lambda_k\|\nabla f(y^k)\|\right)+\frac{Ls_k^2\sigma^2}{2},
  \label{eq:focus-main-descent}
\end{align}
where \proofstep{1} follows from line~4 of Algorithm~\ref{alg:focus}, \proofstep{2} follows from $\min\{a_1,a_2,a_3,a_4\}\leq\min\{a_3,a_4\}$, \proofstep{3} follows from Assumption~\ref{ass:standard-smoothness} and the identity $\min\{a+b,a-b\}=a-|b|$, \proofstep{4} follows from Assumption~\ref{ass:convexity}, and \proofstep{5} follows from $x^k-y^k=\frac{\beta_k}{1-\beta_k}(y^k-z^k)$ and $s_k=\frac{\beta_k\lambda_k}{1-\beta_k}$. The other two candidates, $x^k$ and $y^k$, give
\begin{align}
  \mathbb{E}_k[F(x^{k+1})]
  &\steprel{1}{=}\mathbb{E}_k\left[\min\left\{F(x^k),F(y^k),F(y^k+s_k\sigma u^k),F(y^k-s_k\sigma u^k)\right\}\right]\notag\\
  &\steprel{2}{\leq}\mathbb{E}_k\left[\min\{F(x^k),F(y^k)\}\right]
  \steprel{3}{=}\min\{F(x^k),F(y^k)\}\notag\\
  &\steprel{4}{\leq}\min\left\{F(x^k),F(x^k)-\langle\nabla f(y^k),x^k-y^k\rangle\right\}\notag\\
  &\steprel{5}{=}F(x^k)-\frac{\beta_k}{1-\beta_k}\bigl(\langle\nabla f(y^k),y^k-z^k\rangle\bigr)_+,
  \label{eq:focus-monotone-descent}
\end{align}
where \proofstep{1} follows from line~4 of Algorithm~\ref{alg:focus}, \proofstep{2} uses $\min\{a_1,a_2,a_3,a_4\}\leq\min\{a_1,a_2\}$, \proofstep{3} holds because $x^k$ and $y^k$ are fixed given the history, \proofstep{4} follows from Assumption~\ref{ass:convexity}, and \proofstep{5} uses $\min\{a,a-b\}=a-(b)_+$ and $x^k-y^k=\frac{\beta_k}{1-\beta_k}(y^k-z^k)$, with $(b)_+\coloneqq\max\{b,0\}$.

We next show that the multiplicative structure of the potential in~\eqref{eq:focus-potential} allows us to control the bias introduced by the finite probe radius. If $\nabla f(y^k)=0$, then $y^k$ is a global minimizer and $V_{k+1}=0$. Otherwise,
\begingroup
\small
\setlength{\jot}{1pt}
\begin{align}
  &\frac{\eta_k}{R^2}\mathbb{E}_k[F(x^{k+1})]
  \left|\left\langle\mathbb{E}_k[\widehat g^k]-\frac{\nabla f(y^k)}{\|A_k^{1/2}\nabla f(y^k)\|},z^k-x^\star\right\rangle\right|\notag\\
  &\steprel{1}{\leq}\frac{\eta_k}{R^2}F(y^k)
  \left|\left\langle\mathbb E_k[\widehat g^k]-\frac{\nabla f(y^k)}{\|A_k^{1/2}\nabla f(y^k)\|},z^k-x^\star\right\rangle\right|
  \steprel{2}{\leq}\frac{\eta_k}{R^2}F(y^k)
  \left\|\mathbb E_k[\widehat g^k]-\frac{\nabla f(y^k)}{\|A_k^{1/2}\nabla f(y^k)\|}\right\|\|z^k-x^\star\|\notag\\
  &\eqsteprel{eq:focus-directional-bias}{\leq}\frac{\eta_k}{R^2}F(y^k)
  \frac{\sigma L\delta_k\|A_k^{1/2}\|_{\mathrm{op}}}{\|\nabla f(y^k)\|}\|z^k-x^\star\|
  \steprel{3}{\leq}\frac{\eta_k\sigma L\delta_k\|A_k^{1/2}\|_{\mathrm{op}}}{R^2}\|y^k-x^\star\|\|z^k-x^\star\|\notag\\
  &\steprel{4}{=}\frac{2R}{\sigma\sqrt{q_k}}\cdot
  \frac{\sigma L\delta_k\|A_k^{1/2}\|_{\mathrm{op}}}{R^2}\|y^k-x^\star\|\|z^k-x^\star\|
  \steprel{5}{=}\frac{2L\delta_k\|A_k^{1/2}\|_{\mathrm{op}}}{R\sqrt{q_k}}\|y^k-x^\star\|\|z^k-x^\star\|\notag\\
  &\steprel{6}{\leq}\frac{2L\delta_k\|A_k^{1/2}\|_{\mathrm{op}}}{R\sqrt{q_k}}
  (R+\|y^k-x^0\|)(R+\|z^k-x^0\|)\notag\\
  &\steprel{7}{\leq}\frac{2L\|A_k^{1/2}\|_{\mathrm{op}}}{R\sqrt{q_k}}
  (R+\|y^k-x^0\|)(R+\|z^k-x^0\|)\cdot
  \frac{R^3\sigma^4}{640q_k^{5/2}\|A_k^{1/2}\|_{\mathrm{op}}(R+\|y^k-x^0\|)(R+\|z^k-x^0\|)}\notag\\
  &\steprel{8}{=}\frac{2LR^3\sigma^4}{640R\sqrt{q_k}\,q_k^{5/2}}
  \steprel{9}{=}\frac{LR^2\sigma^4}{320q_k^3},
  \label{eq:focus-weighted-bias}
\end{align}
\endgroup
where \proofstep{1} uses $F(x^{k+1})\leq F(y^k)$ from line~4 of Algorithm~\ref{alg:focus}, \proofstep{2} uses Cauchy--Schwarz, and \proofstep{3} uses $F(y^k)\leq\langle\nabla f(y^k),y^k-x^\star\rangle\leq\|\nabla f(y^k)\|\|y^k-x^\star\|$ by Assumption~\ref{ass:convexity}. Next, \proofstep{4} substitutes $\eta_k$ from Theorem~\ref{thm:focus-standard-smoothness}, \proofstep{5} cancels $R\sigma$, and \proofstep{6} applies the triangle inequality $\|u-x^\star\|\leq R+\|u-x^0\|$ for $u\in\{y^k,z^k\}$. Finally, \proofstep{7} uses the second argument of the minimum as an upper bound on $\delta_k$, \proofstep{8} cancels $\|A_k^{1/2}\|_{\mathrm{op}}(R+\|y^k-x^0\|)(R+\|z^k-x^0\|)$, and \proofstep{9} uses $\sqrt{q_k}\,q_k^{5/2}=q_k^3$ and $2/640=1/320$.

We can now establish the main recursion.
\begingroup
\small
\setlength{\jot}{1pt}
\begin{align}
  \mathbb{E}_k[V_{k+1}]
  &\eqsteprel{eq:focus-potential}{=}\mathbb{E}_k\left[F(x^{k+1})\left(1+\frac{\|z^{k+1}-x^\star\|^2}{2R^2}\right)\right]\notag\\
  &=\mathbb{E}_k[F(x^{k+1})]+\frac{1}{2R^2}\mathbb{E}_k\left[F(x^{k+1})\|z^{k+1}-x^\star\|^2\right]\notag\\
  &\steprel{1}{=}\mathbb{E}_k[F(x^{k+1})]+\frac{1}{2R^2}\mathbb{E}_k[F(x^{k+1})]\,\mathbb{E}_k\|z^{k+1}-x^\star\|^2\notag\\
  &=\mathbb{E}_k[F(x^{k+1})]\left(1+\frac{\mathbb{E}_k\|z^{k+1}-x^\star\|^2}{2R^2}\right)\notag\\
  &\steprel{2}{\leq}\mathbb{E}_k[F(x^{k+1})]\left(1+\frac{1-\gamma_k}{2R^2}
  \mathbb{E}_k\|z^k-x^\star-\eta_k\widehat g^k\|^2+\frac{\gamma_k}{2}\right)\notag\\
  &\steprel{3}{\leq}\mathbb{E}_k[F(x^{k+1})]\Bigg(1+\frac{(1-\gamma_k)\|z^k-x^\star\|^2}{2R^2}
  +\frac{\gamma_k}{2}+\frac{(1-\gamma_k)\eta_k^2\sigma^2}{2R^2}\notag\\
  &\hspace{12em}{}-\frac{(1-\gamma_k)\eta_k}{R^2}\langle\mathbb{E}_k[\widehat g^k],z^k-x^\star\rangle\Bigg)\notag\\
  &\steprel{4}{\leq}(1-\gamma_k)V_k-(1-\gamma_k)\left(F(x^k)-\mathbb{E}_k[F(x^{k+1})]\right)\notag\\
  &\quad{}+\mathbb{E}_k[F(x^{k+1})]\left(\frac{3\gamma_k}{2}+\frac{(1-\gamma_k)\eta_k^2\sigma^2}{2R^2}
  -\frac{(1-\gamma_k)\eta_k}{R^2}\langle\mathbb{E}_k[\widehat g^k],z^k-x^\star\rangle\right)\notag\\
  &\steprel{5}{\leq}(1-\gamma_k)V_k-(1-\gamma_k)\left(F(x^k)-\mathbb{E}_k[F(x^{k+1})]\right)\notag\\
  &\quad{}+\frac{1-\gamma_k}{q_k}\mathbb{E}_k[F(x^{k+1})]\left(7-
  \frac{10\langle\nabla f(y^k),z^k-x^\star\rangle}{\lambda_k\|A_k^{1/2}\nabla f(y^k)\|}\right)
  +\frac{LR^2\sigma^4}{320q_k^3}\notag\\
  &\steprel{6}{\leq}(1-\gamma_k)V_k-(1-\gamma_k)\left(F(x^k)-\mathbb{E}_k[F(x^{k+1})]\right)\notag\\
  &\quad{}+\frac{1-\gamma_k}{q_k}\Bigl(6\bigl(\langle\nabla f(y^k),y^k-z^k\rangle\bigr)_+
  +\frac{49}{40}\left(\langle\nabla f(y^k),y^k-z^k\rangle+
  \lambda_k\|\nabla f(y^k)\|\right)_+\Bigr)+\frac{LR^2\sigma^4}{320q_k^3}\notag\\
  &\steprel{7}{\leq}(1-\gamma_k)V_k-(1-\gamma_k)\left(1-\frac{289(1-\beta_k)}{40q_k\beta_k}\right)
  \left(F(x^k)-\mathbb{E}_k[F(x^{k+1})]\right)\notag\\
  &\quad{}+\frac{49(1-\gamma_k)(1-\beta_k)}{80q_k\beta_k}Ls_k^2\sigma^2
  +\frac{LR^2\sigma^4}{320q_k^3}\notag\\
  &\steprel{8}{\leq}(1-\gamma_k)V_k+\frac{49(1-\gamma_k)}{80q_k}L\lambda_ks_k\sigma^2+\frac{LR^2\sigma^4}{320q_k^3}\notag\\
  &\steprel{9}{=}\left(1-\frac{3}{q_k}\right)V_k+
  \left(\frac{245}{2}+\frac{1}{320}\right)\frac{LR^2\sigma^4}{q_k^3}\notag\\
  &\steprel{10}{\leq}\left(1-\frac{3}{q_k}\right)V_k+\frac{125LR^2\sigma^4}{q_k^3},
  \label{eq:focus-potential-recursion}
\end{align}
\endgroup
where we first expand the conditional expectation by linearity and then use the following steps.
\begin{list}{}{%
  \setlength{\leftmargin}{1.5em}\setlength{\labelwidth}{1em}\setlength{\labelsep}{0.5em}%
  \setlength{\topsep}{3pt}\setlength{\itemsep}{4pt}\setlength{\parsep}{0pt}%
}
  \item[\proofstep{1}] Given the history before line~3 of Algorithm~\ref{alg:focus}, $y^k$ is fixed by line~2. Thus $F(x^{k+1})$ depends only on $u^k$ (line~4), whereas $z^{k+1}$ depends only on $p^k$ (lines~5--9). Since line~3 draws $u^k$ and $p^k$ independently, $F(x^{k+1})$ and $\|z^{k+1}-x^\star\|^2$ are conditionally independent. We then factor out $\mathbb E_k[F(x^{k+1})]$.
  \item[\proofstep{2}] Apply convexity of the squared norm to the update in line~9 and use $\|x^0-x^\star\|^2=R^2$.
  \item[\proofstep{3}] Expand the squared norm and apply~\eqref{eq:focus-directional-norm}.
  \item[\proofstep{4}] Use the definition of $V_k$ in~\eqref{eq:focus-potential} and monotonicity, $F(x^{k+1})\leq F(x^k)$.
  \item[\proofstep{5}] Apply~\eqref{eq:focus-weighted-bias} and the parameter choices in Theorem~\ref{thm:focus-standard-smoothness}, which give
  \begin{equation*}
    \frac{q_k\eta_k\lambda_k}{R^2}=10,
    \qquad
    \frac{q_k\eta_k^2\sigma^2}{2R^2}=2,
    \qquad\text{and}\qquad
    \frac{3q_k\gamma_k}{2(1-\gamma_k)}+\frac{q_k\eta_k^2\sigma^2}{2R^2}
    =\frac{9}{2(1-3/q_k)}+2\leq7,
  \end{equation*}
  since $q_k\geq32$.
  \item[\proofstep{6}] Use Assumption~\ref{ass:convexity} and the rank-one structure of $A_k$. By line~5 of Algorithm~\ref{alg:focus},
  \begin{align*}
    \lambda_k^2\|A_k^{1/2}\nabla f(y^k)\|^2
    &=\lambda_k^2\langle\nabla f(y^k),A_k\nabla f(y^k)\rangle\\
    &=\lambda_k^2\|\nabla f(y^k)\|^2+\langle\nabla f(y^k),y^k-z^k\rangle^2.
  \end{align*}
  Consequently,
  \begin{align*}
    &\mathbb{E}_k[F(x^{k+1})]\left(7-
    \frac{10\langle\nabla f(y^k),z^k-x^\star\rangle}{\lambda_k\|A_k^{1/2}\nabla f(y^k)\|}\right)\\[2pt]
    &\overset{\mathrm{(i)}}{\leq}\mathbb{E}_k[F(x^{k+1})]\left(7+
    \frac{10\langle\nabla f(y^k),y^k-z^k\rangle-10\mathbb{E}_k[F(x^{k+1})]}{\lambda_k\|A_k^{1/2}\nabla f(y^k)\|}\right)\\[2pt]
    &\overset{\mathrm{(ii)}}{\leq}\frac{\left(7\lambda_k\|A_k^{1/2}\nabla f(y^k)\|
    +10\langle\nabla f(y^k),y^k-z^k\rangle\right)_+^2}{40\lambda_k\|A_k^{1/2}\nabla f(y^k)\|}\\[2pt]
    &\overset{\mathrm{(iii)}}{\leq}\frac{7}{40}\left(7\lambda_k\|A_k^{1/2}\nabla f(y^k)\|
    +10\langle\nabla f(y^k),y^k-z^k\rangle\right)_+
    +\frac{17}{4}\bigl(\langle\nabla f(y^k),y^k-z^k\rangle\bigr)_+\\[2pt]
    &\overset{\mathrm{(iv)}}{\leq}\frac{49}{40}\left(\lambda_k\|\nabla f(y^k)\|
    +\langle\nabla f(y^k),y^k-z^k\rangle\right)_+
    +6\bigl(\langle\nabla f(y^k),y^k-z^k\rangle\bigr)_+,
  \end{align*}
  where we use the following steps.
  \begin{list}{(\roman{enumii})}{%
    \usecounter{enumii}%
    \settowidth{\labelwidth}{(iii)}\setlength{\labelsep}{0.5em}%
    \setlength{\leftmargin}{\dimexpr\labelwidth+\labelsep\relax}%
    \setlength{\topsep}{3pt}\setlength{\itemsep}{3pt}\setlength{\parsep}{0pt}%
  }
    \item Use convexity and the bound on $\mathbb E_k[F(x^{k+1})]$ to obtain
    \begin{align*}
      \langle\nabla f(y^k),z^k-x^\star\rangle
      &=\langle\nabla f(y^k),y^k-x^\star\rangle-\langle\nabla f(y^k),y^k-z^k\rangle\\
      &\geq F(y^k)-\langle\nabla f(y^k),y^k-z^k\rangle\\
      &\eqsteprel{eq:focus-monotone-descent}{\geq}\mathbb{E}_k[F(x^{k+1})]-\langle\nabla f(y^k),y^k-z^k\rangle.
    \end{align*}
    \item Complete the square with respect to the nonnegative quantity $\mathbb{E}_k[F(x^{k+1})]$.
    \item Use the identity $(v)_+^2=v(v)_+$ and
    \begin{equation*}
      \big|\langle\nabla f(y^k),y^k-z^k\rangle\big|\leq\lambda_k\|A_k^{1/2}\nabla f(y^k)\|.
    \end{equation*}
    \item Use $7\sqrt{2}\leq10$ and the triangle inequality, which gives
    \begin{align*}
      &\lambda_k\|A_k^{1/2}\nabla f(y^k)\|\\
      &\quad=\sqrt{\lambda_k^2\|\nabla f(y^k)\|^2+\langle\nabla f(y^k),y^k-z^k\rangle^2}\\
      &\quad\leq\left(\lambda_k\|\nabla f(y^k)\|+\langle\nabla f(y^k),y^k-z^k\rangle\right)_+
      +\sqrt{2}\bigl(\langle\nabla f(y^k),z^k-y^k\rangle\bigr)_+.
    \end{align*}
    Indeed, when the inner product $\langle\nabla f(y^k),y^k-z^k\rangle$ is nonnegative, the inequality follows directly from $\|\cdot\|_2\leq\|\cdot\|_1$. Otherwise, reducing the first coordinate under the Euclidean norm to at most the absolute value of the second coordinate incurs an error bounded by the first positive part, while the remaining norm is bounded by the second term.
  \end{list}
  \item[\proofstep{7}] Substitute the following bounds and collect terms. Since $F(x^k)-\mathbb E_k[F(x^{k+1})]\geq0$, we have
  \begin{align*}
    \bigl(\langle\nabla f(y^k),y^k-z^k\rangle\bigr)_+
    &\eqsteprel{eq:focus-monotone-descent}{\leq}\frac{1-\beta_k}{\beta_k}\left(F(x^k)-\mathbb{E}_k[F(x^{k+1})]\right),\\[3pt]
    \left(\langle\nabla f(y^k),y^k-z^k\rangle+\lambda_k\|\nabla f(y^k)\|\right)_+
    &\eqsteprel{eq:focus-main-descent}{\leq}\frac{1-\beta_k}{\beta_k}\left(F(x^k)-\mathbb{E}_k[F(x^{k+1})]+\frac{Ls_k^2\sigma^2}{2}\right).
  \end{align*}
  \item[\proofstep{8}] Use monotonicity, $s_k=\beta_k\lambda_k/(1-\beta_k)$, and
  \begin{equation*}
    1-\frac{289(1-\beta_k)}{40q_k\beta_k}
    =1-\frac{289(q_k-3)}{320q_k}\geq0.
  \end{equation*}
  \item[\proofstep{9}] Substitute the values of $\gamma_k$, $\lambda_k$, and $s_k$ from Theorem~\ref{thm:focus-standard-smoothness} to obtain
  \begin{equation*}
    \frac{49(1-\gamma_k)}{80q_k}L\lambda_ks_k\sigma^2
    =\frac{49}{80q_k}\frac{q_k-3}{q_k}\frac{8}{q_k-3}\frac{25LR^2\sigma^4}{q_k}
    =\frac{245LR^2\sigma^4}{2q_k^3}.
  \end{equation*}
  \item[\proofstep{10}] Use $245/2+1/320\leq125$.
\end{list}

Taking full expectations, multiplying by $q_k(q_k-1)(q_k-2)$, and using $q_k=k+32$, we obtain
\begin{align}
  &(k+32)(k+31)(k+30)\mathbb{E}[V_{k+1}]\notag\\
  &\qquad\eqsteprel{eq:focus-potential-recursion}{\leq}(k+31)(k+30)(k+29)\mathbb{E}[V_k]
  +125LR^2\sigma^4\frac{(k+31)(k+30)}{(k+32)^2}\notag\\
  &\qquad\leq(k+31)(k+30)(k+29)\mathbb{E}[V_k]+125LR^2\sigma^4.
  \label{eq:focus-telescoping}
\end{align}

\proofheading{Final convergence bound.} Summing over $k=0,\ldots,N-1$ and rearranging the terms, we conclude that
\begin{align*}
  \mathbb{E}[f(x^N)-f^\star]
  &\eqsteprel{eq:focus-potential}{\leq}\mathbb{E}[V_N]\\
  &\eqsteprel{eq:focus-telescoping}{\leq}\frac{31\cdot30\cdot29\,V_0+125NLR^2\sigma^4}{(N+31)(N+30)(N+29)}\\[2pt]
  &\steprel{1}{\leq}\frac{\frac{3}{4}\cdot31\cdot30\cdot29+125N\sigma^4}{(N+31)(N+30)(N+29)}LR^2\\[2pt]
  &\eqsteprel{eq:focus-directional-norm}{\leq}\frac{\frac{3}{4}\cdot31\cdot30\cdot29+\frac{125}{4}\pi^2d^2N}{(N+31)(N+30)(N+29)}LR^2\\[2pt]
  &\steprel{2}{\leq}\frac{32\pi^2d^2(N+88)}{(N+1)^2(N+88)}LR^2\\[2pt]
  &=\frac{32\pi^2d^2LR^2}{(N+1)^2},
\end{align*}
where \proofstep{1} follows from $z^0=x^0$ and Assumption~\ref{ass:standard-smoothness}, which imply
\begin{equation*}
  V_0\eqsteprel{eq:focus-potential}{=}F_0\left(1+\frac{\|x^0-x^\star\|^2}{2R^2}\right)=\frac{3}{2}F_0\leq\frac{3}{4}LR^2,
\end{equation*}
and \proofstep{2} follows from
\begin{equation*}
  (N+31)(N+30)(N+29)\geq(N+1)^2(N+88)
  \qquad\text{and}\qquad
  \frac{3}{4}\cdot31\cdot30\cdot29\leq88\cdot32\pi^2d^2.
\end{equation*}
This completes the proof of Theorem~\ref{thm:focus-standard-smoothness}.
\end{proof}

\subsection{Adaptation to an Unknown Initial Distance and Its Limits}
\label{app:focus-unknown-distance}

The parameter choices in Theorem~\ref{thm:focus-standard-smoothness} depend explicitly on $R$, which may be unavailable in practice. Remark~\ref{rem:focus-unknown-distance} extends the guarantee to the case of unknown $R$ and achieves the same order of oracle complexity.

\begin{remark}[Unknown $R$]
  \label{rem:focus-unknown-distance}
  If Assumptions~\ref{ass:convexity} and~\ref{ass:standard-smoothness} hold, then for any desired accuracy $\varepsilon>0$, Algorithm~\ref{alg:focus} with $B_0=2\lceil256\sigma^2\rceil$, $r_k=\sqrt{2\varepsilon/L}\max\{1,k/B_0\}$, $q_k=64+\min\{k-a,b-k\}$ for the consecutive checkpoints $a\leq k<b$ in $\{0,B_0,2B_0,4B_0,\ldots\}$, and the remaining parameters of Theorem~\ref{thm:focus-standard-smoothness} evaluated with $r_k$ in place of $R$, guarantees $\mathbb{E}[f(x^N)-f^\star]\leq\varepsilon$ with oracle complexity (comparison)
  \[
    T=4N=O\!\left(d\sqrt{\frac{LR^2}{\varepsilon}}\right).
  \]
\end{remark}

\begin{proof}[Proof of Remark~\ref{rem:focus-unknown-distance}]
\setlength{\jot}{1pt}
\setlength{\abovedisplayskip}{6pt plus 2pt minus 2pt}
\setlength{\belowdisplayskip}{6pt plus 2pt minus 2pt}
If $r_0\geq R$, then Assumption~\ref{ass:standard-smoothness} gives $F_0\leq LR^2/2\leq Lr_0^2/2=\varepsilon$, so the claim holds with $N=0$. Henceforth, assume that $r_0<R$.

We first show that the anchoring step in line~9 of Algorithm~\ref{alg:focus} ensures
\begin{equation}
  \label{eq:focus-unknown-anchor}
  \|z^k-x^0\|\leq r_k\sqrt{q_k},\qquad \forall k\geq0.
\end{equation}
Since $z^0=x^0$, \eqref{eq:focus-unknown-anchor} holds for $k=0$. Assuming that it holds at iteration $k$, we obtain
\begin{align*}
  \|z^{k+1}-x^0\|
  &\steprel{1}{=}(1-\gamma_k)\|z^k-x^0-\eta_k\widehat g^k\|\\
  &\steprel{2}{\leq}(1-\gamma_k)\left(\|z^k-x^0\|+\eta_k\|\widehat g^k\|\right)\\
  &\overset{\mathclap{\text{\eqref{eq:focus-directional-norm}, \eqref{eq:focus-unknown-anchor}}}}{\leq}
  (1-\gamma_k)\left(r_k\sqrt{q_k}+\eta_k\sigma\right)\\
  &\steprel{3}{=}\left(1-\frac{3}{q_k}\right)\left(r_k\sqrt{q_k}+\frac{2r_k}{\sqrt{q_k}}\right)\\
  &=r_k\sqrt{q_k}\left(1-\frac{1}{q_k}-\frac{6}{q_k^2}\right)\\
  &\leq r_k\frac{q_k-1}{\sqrt{q_k}}\\
  &\steprel{4}{\leq}r_k\sqrt{q_k-1}\\
  &\steprel{5}{\leq}r_{k+1}\sqrt{q_{k+1}},
\end{align*}
where \proofstep{1} uses line~9 of Algorithm~\ref{alg:focus}, \proofstep{2} uses the triangle inequality, \proofstep{3} substitutes $\gamma_k=3/q_k$ and $\eta_k=2r_k/(\sigma\sqrt{q_k})$, \proofstep{4} uses $(q_k-1)^2\leq q_k(q_k-1)$, and \proofstep{5} uses $r_{k+1}\geq r_k$ and $q_{k+1}\geq q_k-1$. This proves~\eqref{eq:focus-unknown-anchor} by induction.

Let $a$ be the first checkpoint in $\{B_0,2B_0,4B_0,\ldots\}$ such that $r_a\geq R$, and set $m=a/2$ and $N=a+m$. The choice of $a$ is used only in the analysis. Since $r_{B_0}=r_0$, the preceding checkpoint $a/2$ satisfies $r_{a/2}<R$. Thus,
\begin{equation}
  \label{eq:focus-unknown-checkpoint}
  R\leq r_a=\frac{a}{B_0}\sqrt{\frac{2\varepsilon}{L}}=2r_{a/2}<2R.
\end{equation}
The next checkpoint is $2a$. Since $r_k$ is nondecreasing and $k-a\leq2a-k$ for $k=a,\ldots,N$, we obtain
\begin{equation}
  \label{eq:focus-unknown-interval}
  R\leq r_a\leq r_k\leq r_N=\frac{3}{2}r_a\eqsteprel{eq:focus-unknown-checkpoint}{<}3R,
  \qquad q_k=64+k-a.
\end{equation}

Replacing $R$ in~\eqref{eq:focus-potential} with $r_k$ gives the potential
\begin{equation}
  \label{eq:focus-unknown-potential}
  V_k\coloneqq F(x^k)\left(1+\frac{\|z^k-x^\star\|^2}{2r_k^2}\right).
\end{equation}
At the checkpoint $a$, we have $q_a=64$ and hence
\begingroup
\postdisplaypenalty=10000
\begin{align}
  V_a
  &\eqsteprel{eq:focus-unknown-potential}{=}F(x^a)\left(1+\frac{\|z^a-x^\star\|^2}{2r_a^2}\right)\notag\\
  &\steprel{1}{\leq}F_0\left(1+\frac{(\|z^a-x^0\|+R)^2}{2r_a^2}\right)\notag\\
  &\eqsteprel{eq:focus-unknown-anchor}{\leq}F_0\left(1+\frac{(r_a\sqrt{q_a}+R)^2}{2r_a^2}\right)\notag\\
  &\eqsteprel{eq:focus-unknown-checkpoint}{\leq}F_0\left(1+\frac{(8r_a+r_a)^2}{2r_a^2}\right)\notag\\
  &=\frac{83}{2}F_0\notag\\
  &\steprel{2}{\leq}\frac{83}{4}LR^2\notag\\
  &\leq21LR^2,
  \label{eq:focus-unknown-initial}
\end{align}
\endgroup
where \proofstep{1} uses $F(x^a)\leq F_0$ by line~4 of Algorithm~\ref{alg:focus} and the triangle inequality, and \proofstep{2} follows from Assumption~\ref{ass:standard-smoothness}.

We can now establish the main recursion. For $k=a,\ldots,N-1$, we obtain
\begin{align}
  \mathbb{E}_k[V_{k+1}]
  &\eqsteprel{eq:focus-unknown-potential}{=}\mathbb{E}_k\left[F(x^{k+1})\left(1+\frac{\|z^{k+1}-x^\star\|^2}{2r_{k+1}^2}\right)\right]\notag\\
  &\steprel{1}{\leq}\mathbb{E}_k\left[F(x^{k+1})\left(1+\frac{\|z^{k+1}-x^\star\|^2}{2r_k^2}\right)\right]\notag\\
  &\steprel{2}{\leq}\left(1-\frac{3}{q_k}\right)V_k+\frac{125Lr_k^2\sigma^4}{q_k^3}\notag\\
  &\eqsteprel{eq:focus-unknown-interval}{\leq}\left(1-\frac{3}{q_k}\right)V_k+\frac{1125LR^2\sigma^4}{q_k^3},
  \label{eq:focus-unknown-recursion}
\end{align}
where \proofstep{1} uses $r_{k+1}\geq r_k$, and \proofstep{2} follows by repeating the derivation of~\eqref{eq:focus-potential-recursion} with the radius fixed at $r_k$ for this iteration. Indeed, \eqref{eq:focus-main-descent} and~\eqref{eq:focus-monotone-descent} remain unchanged. In~\eqref{eq:focus-weighted-bias}, we use $\|u-x^\star\|\leq r_k+\|u-x^0\|$ for $u\in\{y^k,z^k\}$, and in~\eqref{eq:focus-potential-recursion}, we use $\|x^0-x^\star\|^2\leq r_k^2$ by~\eqref{eq:focus-unknown-interval} and $q_k\geq64$ by definition.

Taking full expectations, multiplying by $q_k(q_k-1)(q_k-2)$, and using $q_k=64+k-a$, we obtain
\begin{align}
  q_k(q_k-1)(q_k-2)\mathbb{E}[V_{k+1}]
  &\eqsteprel{eq:focus-unknown-recursion}{\leq}(q_k-1)(q_k-2)(q_k-3)\mathbb{E}[V_k]
  +1125LR^2\sigma^4\frac{(q_k-1)(q_k-2)}{q_k^2}\notag\\
  &\leq(q_k-1)(q_k-2)(q_k-3)\mathbb{E}[V_k]+1125LR^2\sigma^4.
  \label{eq:focus-unknown-telescoping}
\end{align}

\proofheading{Final convergence bound.} Summing over $k=a,\ldots,N-1$ and rearranging the terms, we conclude that
\begin{align*}
  \mathbb{E}[f(x^N)-f^\star]
  &\eqsteprel{eq:focus-unknown-potential}{\leq}\mathbb{E}[V_N]\\
  &\eqsteprel{eq:focus-unknown-telescoping}{\leq}\frac{63\cdot62\cdot61\,\mathbb{E}[V_a]+1125mLR^2\sigma^4}{(m+63)(m+62)(m+61)}\\[2pt]
  &\eqsteprel{eq:focus-unknown-initial}{\leq}\frac{21\cdot63\cdot62\cdot61+1125m\sigma^4}{(m+63)(m+62)(m+61)}LR^2\\[2pt]
  &\leq\left(\frac{21\cdot64^3}{m}+1125\sigma^4\right)\frac{LR^2}{m^2}\\[2pt]
  &\steprel{1}{\leq}\left(\frac{21\cdot64^3}{256}+1125\right)\frac{LR^2\sigma^4}{m^2}\\[2pt]
  &\leq\frac{24576LR^2\sigma^4}{m^2}\\[2pt]
  &\steprel{2}{\leq}\frac{24576LR^2\sigma^4}{256^2\sigma^4 LR^2/(2\varepsilon)}\\[2pt]
  &=\frac{3}{4}\varepsilon\\
  &\leq\varepsilon,
\end{align*}
where \proofstep{1} uses $m\geq256\sigma^2$ by the choice of $B_0$ and $\sigma\geq1$ by~\eqref{eq:focus-spherical-moment}, and \proofstep{2} uses $m\geq256\sigma^2\sqrt{LR^2/(2\varepsilon)}$, which follows from~\eqref{eq:focus-unknown-checkpoint} and $m=a/2$.

Finally, since Algorithm~\ref{alg:focus} uses four comparisons per iteration, its oracle complexity satisfies
\begin{equation*}
  T=4N=6a\eqsteprel{eq:focus-unknown-checkpoint}{\leq}12B_0\sqrt{\frac{LR^2}{2\varepsilon}}
  =24\lceil256\sigma^2\rceil\sqrt{\frac{LR^2}{2\varepsilon}}
  \eqsteprel{eq:focus-directional-norm}{=}O\!\left(d\sqrt{\frac{LR^2}{\varepsilon}}\right).
\end{equation*}
This completes the proof of Remark~\ref{rem:focus-unknown-distance}.
\end{proof}

The parameter choices in Theorem~\ref{thm:focus-standard-smoothness} require knowledge of $R$, whereas Remark~\ref{rem:focus-unknown-distance} removes this requirement at the cost of knowing $L$. A natural question is whether both parameters can be eliminated simultaneously while preserving the same oracle complexity. The following proposition gives a negative answer even for one-dimensional strongly convex quadratic objectives.

\begin{proposition}[Unknown smoothness and initial distance]
  \label{prop:focus-unknown-smoothness-distance}
  For any $F_0>0$, $0<\varepsilon\leq F_0/8$, and integer $M\geq2$, there exists a family of $M$ one-dimensional strongly convex quadratic functions satisfying Assumptions~\ref{ass:convexity} and~\ref{ass:standard-smoothness} with a common initial point $x^0=0$ and initial objective gap $F_0$. The smoothness constant $L_j$ and initial distance $R_j$ of each function satisfy $L_jR_j^2=2F_0$. Suppose a randomized algorithm accesses the objective only through the comparison oracle~\eqref{eq:comparison-oracle} and is given neither $L$ nor $R$. If it guarantees $\mathbb{E}[f(x_{\mathrm{out}})-f^\star]\leq\varepsilon$ for every objective in the family using at most $T$ comparisons, then even when $F_0$ is known,
  \begin{equation*}
    T\geq\lceil\log_2 M\rceil-1.
  \end{equation*}
  Consequently, no such algorithm admits a uniform oracle complexity bound of
  \begin{equation*}
    T=O\!\left(d\sqrt{\frac{LR^2}{\varepsilon}}\right).
  \end{equation*}
\end{proposition}

\begin{proof}[Proof of Proposition~\ref{prop:focus-unknown-smoothness-distance}]
\setlength{\jot}{2pt}
\setlength{\abovedisplayskip}{6pt plus 2pt minus 2pt}
\setlength{\belowdisplayskip}{6pt plus 2pt minus 2pt}
Consider the following family of one-dimensional quadratic functions
\begin{equation}
  \label{eq:focus-scale-family}
  f_j(x)\coloneqq F_0\left(1-\frac{x}{4^j}\right)^2,\qquad j=1,\ldots,M.
\end{equation}
By direct differentiation, we obtain
\begin{equation*}
  f_j'(x)=\frac{2F_0}{16^j}(x-4^j),
  \qquad f_j''(x)=\frac{2F_0}{16^j}>0.
\end{equation*}
Thus, each $f_j$ satisfies Assumptions~\ref{ass:convexity}, \ref{ass:standard-smoothness}, and~\ref{ass:strong-convexity} with
\begin{equation}
  \label{eq:focus-scale-parameters}
  L_j=\mu_j=\frac{2F_0}{16^j},\qquad x_j^\star=4^j,\qquad f_j^\star=0.
\end{equation}
Since $x^0=0$, we have
\begin{equation*}
  R_j\coloneqq|x^0-x_j^\star|\eqsteprel{eq:focus-scale-parameters}{=}4^j,
  \qquad f_j(x^0)-f_j^\star\eqsteprel{eq:focus-scale-family}{=}F_0.
\end{equation*}
Consequently,
\begin{equation}
  \label{eq:focus-scale-product}
  L_jR_j^2\eqsteprel{eq:focus-scale-parameters}{=}\frac{2F_0}{16^j}(4^j)^2=2F_0,\qquad j=1,\ldots,M.
\end{equation}

We first show that attaining the desired accuracy requires the algorithm to distinguish between the minimizers. Let $X_j$ denote its random output on $f_j$. By the accuracy guarantee,
\begin{equation*}
  \varepsilon\geq\mathbb{E}[f_j(X_j)-f_j^\star]
  \eqsteprel{eq:focus-scale-family}{=}F_0\mathbb{E}\left[\left(1-\frac{X_j}{4^j}\right)^2\right]
  \eqsteprel{eq:focus-scale-parameters}{=}\frac{F_0}{R_j^2}\mathbb{E}\left[|X_j-x_j^\star|^2\right].
\end{equation*}
Rearranging the terms, we obtain
\begin{equation}
  \label{eq:focus-scale-distance}
  \mathbb{E}\left[|X_j-x_j^\star|^2\right]\leq\frac{\varepsilon R_j^2}{F_0}\steprel{1}{\leq}\frac{R_j^2}{8},
\end{equation}
where \proofstep{1} uses $\varepsilon\leq F_0/8$. Consider the intervals
\begin{equation}
  \label{eq:focus-scale-intervals}
  I_j\coloneqq\left[x_j^\star-\frac{R_j}{2},x_j^\star+\frac{R_j}{2}\right]
  =\left[\frac{4^j}{2},\frac{3\cdot4^j}{2}\right].
\end{equation}
These intervals are pairwise disjoint since, for $j=1,\ldots,M-1$,
\begin{equation}
  \label{eq:focus-scale-disjoint}
  \max I_j\eqsteprel{eq:focus-scale-intervals}{=}\frac{3\cdot4^j}{2}<\frac{4^{j+1}}{2}\eqsteprel{eq:focus-scale-intervals}{=}\min I_{j+1}.
\end{equation}
We now bound the probability that $X_j$ lies in $I_j$. We have
\begingroup
\postdisplaypenalty=10000
\begin{align}
  \mathbb{P}(X_j\in I_j)
  &\eqsteprel{eq:focus-scale-intervals}{=}\mathbb{P}\left(|X_j-x_j^\star|\leq\frac{R_j}{2}\right)\notag\\
  &=1-\mathbb{P}\left(|X_j-x_j^\star|>\frac{R_j}{2}\right)\notag\\
  &=1-\mathbb{P}\left(|X_j-x_j^\star|^2>\frac{R_j^2}{4}\right)\notag\\
  &\steprel{1}{\geq}1-\frac{4}{R_j^2}\mathbb{E}\left[|X_j-x_j^\star|^2\right]\notag\\
  &\eqsteprel{eq:focus-scale-distance}{\geq}1-\frac{4}{R_j^2}\cdot\frac{R_j^2}{8}\notag\\
  &=\frac{1}{2},
  \label{eq:focus-scale-success}
\end{align}
\endgroup
where \proofstep{1} follows from Markov's inequality.

We next count how many of these intervals the algorithm can reach. Fix the same realization $\omega$ of its internal randomness for all $M$ objectives. Even if the algorithm knows the entire family, its only information about the index $j$ comes from the replies of the comparison oracle~\eqref{eq:comparison-oracle}. Each reply has two possible values, so the resulting deterministic algorithm defines a binary decision tree of depth at most $T$. Since each leaf determines a single output, we have
\begin{equation}
  \label{eq:focus-scale-outputs}
  \left|\{X_1(\omega),\ldots,X_M(\omega)\}\right|\leq2^T.
\end{equation}
By the disjointness of the intervals, we obtain
\begin{equation}
  \label{eq:focus-scale-count}
  \postdisplaypenalty=10000
  \sum_{j=1}^{M}\mathds{1}\{X_j(\omega)\in I_j\}
  \eqsteprel{eq:focus-scale-disjoint}{\leq}\left|\{X_1(\omega),\ldots,X_M(\omega)\}\right|
  \eqsteprel{eq:focus-scale-outputs}{\leq}2^T,
\end{equation}
where the first inequality holds because each distinct output belongs to at most one interval.

\proofheading{Final lower bound.} Taking expectations over the internal randomness of the algorithm, we obtain
\begin{equation*}
  \frac{M}{2}
  \eqsteprel{eq:focus-scale-success}{\leq}\sum_{j=1}^{M}\mathbb{P}(X_j\in I_j)
  \steprel{1}{=}\sum_{j=1}^{M}\mathbb{E}\left[\mathds{1}\{X_j\in I_j\}\right]
  \steprel{2}{=}\mathbb{E}\left[\sum_{j=1}^{M}\mathds{1}\{X_j\in I_j\}\right]
  \eqsteprel{eq:focus-scale-count}{\leq}2^T,
\end{equation*}
where \proofstep{1} uses the identity $\mathbb{P}(A)=\mathbb{E}[\mathds{1}\{A\}]$ and \proofstep{2} follows from linearity of expectation. Taking logarithms and using the integrality of $T$, we obtain
\begin{equation}
  \label{eq:focus-scale-common-budget}
  T\geq\lceil\log_2 M\rceil-1.
\end{equation}

The same argument extends to instance-dependent budgets. Suppose that a separate integer budget $t\in\{0,\ldots,T\}$ may be supplied for each objective. For each fixed $\omega$ and $t$, the corresponding decision tree has at most $2^t$ leaves. Counting the outputs across all these trees in~\eqref{eq:focus-scale-count} and taking expectations as above gives
\begin{equation}
  \label{eq:focus-scale-instance-budget}
  \frac{M}{2}\leq\sum_{t=0}^{T}2^t=2^{T+1}-1,
  \qquad\text{hence}\qquad
  T\geq\left\lceil\log_2\left(1+\frac{M}{2}\right)\right\rceil-1.
\end{equation}

Finally, since $d=1$, a uniform bound of the claimed order would give
\begin{equation*}
  T=O\!\left(\sqrt{\frac{L_jR_j^2}{\varepsilon}}\right)
  \eqsteprel{eq:focus-scale-product}{=}O\!\left(\sqrt{\frac{2F_0}{\varepsilon}}\right).
\end{equation*}
For fixed $F_0$ and $\varepsilon$, this bound is independent of $M$, contradicting~\eqref{eq:focus-scale-common-budget} and~\eqref{eq:focus-scale-instance-budget} as $M\to\infty$. This completes the proof of Proposition~\ref{prop:focus-unknown-smoothness-distance}.
\end{proof}

\section{Missing Proofs for the Additional Results}
\label{app:focus-extensions}

\subsection{Proof of Theorem~\ref{thm:focus-strongly-convex}}
\label{app:focus-strongly-convex}

\begin{proof}[Proof of Theorem~\ref{thm:focus-strongly-convex}]
\setlength{\jot}{2pt}
\setlength{\abovedisplayskip}{6pt plus 2pt minus 2pt}
\setlength{\belowdisplayskip}{6pt plus 2pt minus 2pt}
Consider an arbitrary stage of \focus{}. Let $X$ and $Y$ denote its initial and final points, respectively, and let $r$ and $r_+$ denote the current and subsequent radii. By Theorem~\ref{thm:focus-strongly-convex},
\begin{equation}
  \label{eq:focus-sc-radius}
  r_+=
  \begin{cases}
    2r, & \|Y-X\|\geq r/2,\\
    r/2, & \|Y-X\|<r/2.
  \end{cases}
\end{equation}
Each stage consists of $m=\lceil256\sigma^2\sqrt{L/\mu}\rceil$ iterations of Algorithm~\ref{alg:focus} with local indices $k=0,\ldots,m-1$, initial point $x^0=z^0=X$, and anchor $X$. We use the parameters of Theorem~\ref{thm:focus-standard-smoothness} with $r$ in place of $R$. Throughout the analysis of a single stage, we condition on the history at its start. As in Appendix~\ref{app:focus-convergence}, $\mathbb{E}_k$ additionally conditions on the history before sampling $u^k$ and $p^k$.

We first recall two consequences of Assumptions~\ref{ass:standard-smoothness} and~\ref{ass:strong-convexity}. For any $x\in\mathbb{R}^d$,
\begin{align}
  \frac{\mu}{2}\|x-x^\star\|^2&\steprel{1}{\leq}F(x)\steprel{2}{\leq}\frac{L}{2}\|x-x^\star\|^2,\label{eq:focus-sc-distance}\\
  2\mu F(x)&\steprel{3}{\leq}\|\nabla f(x)\|^2\steprel{4}{\leq}2LF(x),\label{eq:focus-sc-gradient}
\end{align}
where \proofstep{1} and \proofstep{2} follow from Assumptions~\ref{ass:strong-convexity} and~\ref{ass:standard-smoothness}, respectively, and $\nabla f(x^\star)=0$. Next, \proofstep{3} follows by minimizing the lower bound in Assumption~\ref{ass:strong-convexity} over $y$,
\begin{equation*}
  f^\star\geq\min_{y\in\mathbb{R}^d}\left\{f(x)+\langle\nabla f(x),y-x\rangle+\frac{\mu}{2}\|y-x\|^2\right\}
  =f(x)-\frac{\|\nabla f(x)\|^2}{2\mu},
\end{equation*}
and \proofstep{4} follows from Assumption~\ref{ass:standard-smoothness}, which gives
\begin{equation*}
  f^\star\leq f\left(x-\frac{1}{L}\nabla f(x)\right)\leq f(x)-\frac{\|\nabla f(x)\|^2}{2L}.
\end{equation*}
Moreover, the monotone selection step in line~4 of Algorithm~\ref{alg:focus} guarantees
\begin{equation}
  \label{eq:focus-sc-monotonicity}
  0\leq F(Y)\leq F(X).
\end{equation}

\proofheading{Case 1. The radius is sufficiently large.} Suppose that $\|X-x^\star\|\leq r$. We can directly apply the analysis of Theorem~\ref{thm:focus-standard-smoothness} with $r$ in place of $R$. In particular, the initial potential satisfies
\begin{equation*}
  V_0\eqsteprel{eq:focus-potential}{=}F(X)\left(1+\frac{\|X-x^\star\|^2}{2r^2}\right)
  \leq\frac{3}{2}F(X)\eqsteprel{eq:focus-sc-distance}{\leq}\frac{3}{4}Lr^2.
\end{equation*}
Summing~\eqref{eq:focus-telescoping} over $k=0,\ldots,m-1$, we obtain
\begingroup
\postdisplaypenalty=10000
\begin{align}
  \mathbb{E}[F(Y)]
  &\eqsteprel{eq:focus-potential}{\leq}\mathbb{E}[V_m]\notag\\
  &\eqsteprel{eq:focus-telescoping}{\leq}\frac{31\cdot30\cdot29\,V_0+125mLr^2\sigma^4}{(m+31)(m+30)(m+29)}\notag\\[2pt]
  &\leq\frac{\frac{3}{4}\cdot31\cdot30\cdot29+125m\sigma^4}{m^3}Lr^2\notag\\[2pt]
  &=\left(\frac{\frac{3}{4}\cdot31\cdot30\cdot29}{m^3}+\frac{125\sigma^4}{m^2}\right)Lr^2\notag\\[2pt]
  &\steprel{1}{\leq}\left(\frac{\frac{3}{4}\cdot31\cdot30\cdot29}{256^3}+\frac{125}{256^2}\right)\mu r^2\notag\\[2pt]
  &\steprel{2}{\leq}\frac{\mu r^2}{256},
  \label{eq:focus-sc-large-radius}
\end{align}
\endgroup
where \proofstep{1} uses $m\geq256\sigma^2\sqrt{L/\mu}$, $\sigma\geq1$ by~\eqref{eq:focus-spherical-moment}, and $L\geq\mu$ by~\eqref{eq:focus-sc-distance}, and \proofstep{2} uses $\frac{3}{4}\cdot31\cdot30\cdot29+125\cdot256\leq256^2$.

\proofheading{Case 2. The radius is underestimated.} Suppose that $\|X-x^\star\|>r$. We will show that the stage increases the radius with high probability. To this end, consider the following auxiliary problem, used only in the analysis,
\begin{equation}
  \label{eq:focus-sc-ball}
  \bar x\coloneqq\operatorname*{arg\,min}_{\|x-X\|\leq r} f(x).
\end{equation}
Since $x^\star$ lies outside the ball, $\nabla f(\bar x)\neq0$. The first-order optimality condition for~\eqref{eq:focus-sc-ball} implies that $\bar x$ minimizes $\langle\nabla f(\bar x),x-X\rangle$ over the ball. Hence,
\begin{equation}
  \label{eq:focus-sc-boundary}
  \|\bar x-X\|=r,\qquad
  \nabla f(\bar x)=\frac{\|\nabla f(\bar x)\|}{r}(X-\bar x).
\end{equation}
We first bound the gap relative to $f(\bar x)$ for points close to $X$. For any $x$ satisfying $\|x-X\|\leq r/2$, we have
\begingroup
\postdisplaypenalty=10000
\begin{align}
  f(x)-f(\bar x)
  &\steprel{1}{\geq}\langle\nabla f(\bar x),x-\bar x\rangle+\frac{\mu}{2}\|x-\bar x\|^2\notag\\
  &=\langle\nabla f(\bar x),X-\bar x\rangle+\langle\nabla f(\bar x),x-X\rangle+\frac{\mu}{2}\|x-\bar x\|^2\notag\\
  &\eqsteprel{eq:focus-sc-boundary}{=}r\|\nabla f(\bar x)\|+\langle\nabla f(\bar x),x-X\rangle+\frac{\mu}{2}\|x-\bar x\|^2\notag\\
  &\steprel{2}{\geq}r\|\nabla f(\bar x)\|-\|\nabla f(\bar x)\|\|x-X\|+\frac{\mu}{2}(r-\|x-X\|)^2\notag\\
  &\steprel{3}{\geq}\frac{r}{2}\|\nabla f(\bar x)\|+\frac{\mu r^2}{8}\notag\\
  &\eqqcolon\Delta,
  \label{eq:focus-sc-threshold}
\end{align}
\endgroup
where \proofstep{1} follows from Assumption~\ref{ass:strong-convexity}, \proofstep{2} uses Cauchy--Schwarz and the reverse triangle inequality, and \proofstep{3} uses $\|x-X\|\leq r/2$.

Following the proof of Theorem~\ref{thm:focus-standard-smoothness}, we introduce the truncated objective gap
\begin{equation}
  \label{eq:focus-sc-truncation}
  G(x)\coloneqq(f(x)-f(\bar x))\mathds{1}\{f(x)-f(\bar x)\geq\Delta\}
\end{equation}
and consider the potential function
\begin{equation}
  \label{eq:focus-sc-local-potential}
  V_k\coloneqq G(x^k)\left(1+\frac{\|z^k-\bar x\|^2}{2r^2}\right).
\end{equation}
The truncation in~\eqref{eq:focus-sc-truncation} allows us to control the probability of decreasing an underestimated radius. In particular,
\begin{equation}
  \label{eq:focus-sc-short-move}
  \postdisplaypenalty=10000
  \mathbb{P}(r_+=r/2)
  \eqsteprel{eq:focus-sc-radius}{=}\mathbb{P}(\|Y-X\|<r/2)
  \eqsteprel{eq:focus-sc-threshold}{\leq}\mathbb{P}(f(Y)-f(\bar x)\geq\Delta)
  \eqsteprel{eq:focus-sc-truncation}{=}\mathbb{P}(G(Y)\geq\Delta)
  \steprel{1}{\leq}\frac{\mathbb{E}[G(Y)]}{\Delta},
\end{equation}
where \proofstep{1} follows from Markov's inequality.

We next bound $\mathbb{E}[G(Y)]$ by adapting the analysis of Theorem~\ref{thm:focus-standard-smoothness}. If $G(x^k)=0$ or $G(y^k)=0$, then line~4 of Algorithm~\ref{alg:focus} implies $G(x^{k+1})=0$. Otherwise, $f(y^k)-f(\bar x)\geq\Delta$, and
\begingroup
\postdisplaypenalty=10000
\begin{align}
  \|\nabla f(y^k)\|^2
  &\eqsteprel{eq:focus-sc-gradient}{\leq}2LF(y^k)\notag\\
  &=2L\left(f(y^k)-f(\bar x)+F(\bar x)\right)\notag\\
  &\eqsteprel{eq:focus-sc-gradient}{\leq}2L\left(f(y^k)-f(\bar x)+\frac{\|\nabla f(\bar x)\|^2}{2\mu}\right)\notag\\
  &\steprel{1}{\leq}2L\left(1+\frac{\|\nabla f(\bar x)\|}{\mu r}\right)(f(y^k)-f(\bar x)),
  \label{eq:focus-sc-local-gradient}
\end{align}
\endgroup
where \proofstep{1} uses $f(y^k)-f(\bar x)\geq\Delta\geq r\|\nabla f(\bar x)\|/2$ by~\eqref{eq:focus-sc-threshold}.

\filbreak
For $G(x^k)>0$ and $G(y^k)>0$, the $\operatorname{Best}$ operation gives the following analogue of~\eqref{eq:focus-main-descent} for the truncated gap,
\begingroup
\small
\setlength{\jot}{2pt}
\begingroup
\postdisplaypenalty=10000
\begin{align}
  \mathbb{E}_k[G(x^{k+1})]
  &\steprel{1}{\leq}\mathbb{E}_k\left[\left(f(y^k)-f(\bar x)-s_k\sigma|\langle\nabla f(y^k),u^k\rangle|
  +\frac{Ls_k^2\sigma^2}{2}\right)_+\right]\notag\\
  &\steprel{2}{\leq}f(y^k)-f(\bar x)-s_k\sigma\mathbb{E}_k|\langle\nabla f(y^k),u^k\rangle|
  +\frac{Ls_k^2\sigma^2}{2}+\frac{s_k^2\sigma^2\|\nabla f(y^k)\|^2}{4(f(y^k)-f(\bar x))}\notag\\
  &\eqsteprel{eq:focus-spherical-moment}{=}f(y^k)-f(\bar x)-s_k\|\nabla f(y^k)\|
  +\frac{Ls_k^2\sigma^2}{2}+\frac{s_k^2\sigma^2\|\nabla f(y^k)\|^2}{4(f(y^k)-f(\bar x))}\notag\\
  &\eqsteprel{eq:focus-sc-local-gradient}{\leq}f(y^k)-f(\bar x)-s_k\|\nabla f(y^k)\|
  +\frac{Ls_k^2\sigma^2}{2}\left(2+\frac{\|\nabla f(\bar x)\|}{\mu r}\right)\notag\\
  &\steprel{3}{\leq}G(x^k)-\langle\nabla f(y^k),x^k-y^k\rangle-s_k\|\nabla f(y^k)\|
  +\frac{Ls_k^2\sigma^2}{2}\left(2+\frac{\|\nabla f(\bar x)\|}{\mu r}\right)\notag\\
  &\steprel{4}{=}G(x^k)-\frac{\beta_k}{1-\beta_k}
  \left(\langle\nabla f(y^k),y^k-z^k\rangle+\lambda_k\|\nabla f(y^k)\|\right)
  +\frac{Ls_k^2\sigma^2}{2}\left(2+\frac{\|\nabla f(\bar x)\|}{\mu r}\right),
  \label{eq:focus-sc-truncated-descent}
\end{align}
\endgroup
\endgroup
where \proofstep{1} uses $G(x)\leq(f(x)-f(\bar x))_+$ and the same bound on the two symmetric trials as in~\eqref{eq:focus-main-descent}. Next, \proofstep{2} uses $\|u^k\|=1$ and, for $a>0$ and $b,c\geq0$,
\begin{equation*}
  (a-b+c)_+=a-b+c+(b-a-c)_+\leq a-b+c+(b-a)_+\leq a-b+c+\frac{b^2}{4a},
\end{equation*}
since $4a(b-a)\leq b^2$. Finally, \proofstep{3} uses convexity and $G(x^k)=f(x^k)-f(\bar x)$, and \proofstep{4} substitutes $x^k-y^k=\frac{\beta_k}{1-\beta_k}(y^k-z^k)$ and $s_k=\frac{\beta_k\lambda_k}{1-\beta_k}$.

Since $G$ is nondecreasing in the objective value, the other two candidates in line~4 of Algorithm~\ref{alg:focus} give
\begingroup
\postdisplaypenalty=10000
\begin{align}
  \mathbb{E}_k[G(x^{k+1})]
  &\leq\min\{G(x^k),G(y^k)\}\notag\\
  &\eqsteprel{eq:focus-sc-truncation}{=}\min\{f(x^k)-f(\bar x),f(y^k)-f(\bar x)\}\notag\\
  &\steprel{1}{\leq}G(x^k)-\frac{\beta_k}{1-\beta_k}\bigl(\langle\nabla f(y^k),y^k-z^k\rangle\bigr)_+,
  \label{eq:focus-sc-truncated-monotonicity}
\end{align}
\endgroup
where \proofstep{1} follows from the same convexity argument as in~\eqref{eq:focus-monotone-descent}.

The bias estimate~\eqref{eq:focus-weighted-bias} also holds with $G$, $\bar x$, and $r$ in place of $F$, $x^\star$, and $R$, respectively. Indeed, $G(y^k)>0$ implies $\nabla f(y^k)\neq0$, and
\begin{equation*}
  \mathbb{E}_k[G(x^{k+1})]\leq G(y^k)
  \eqsteprel{eq:focus-sc-truncation}{=}f(y^k)-f(\bar x)
  \steprel{1}{\leq}\langle\nabla f(y^k),y^k-\bar x\rangle
  \steprel{2}{\leq}\|\nabla f(y^k)\|\|y^k-\bar x\|,
\end{equation*}
where \proofstep{1} follows from convexity and \proofstep{2} uses Cauchy--Schwarz. Furthermore, by~\eqref{eq:focus-sc-boundary},
\begin{equation*}
  \|v-\bar x\|\leq r+\|v-X\|,\qquad v\in\{y^k,z^k\}.
\end{equation*}
As in~\eqref{eq:focus-potential-recursion}, $G(x^{k+1})$ and $\|z^{k+1}-\bar x\|^2$ are conditionally independent since they depend on the independent draws $u^k$ and $p^k$, respectively. Thus, repeating the derivation of~\eqref{eq:focus-potential-recursion} with~\eqref{eq:focus-sc-truncated-descent} and~\eqref{eq:focus-sc-truncated-monotonicity} in place of~\eqref{eq:focus-main-descent} and~\eqref{eq:focus-monotone-descent}, we obtain
\begingroup
\postdisplaypenalty=10000
\begin{align}
  \mathbb{E}_k[V_{k+1}]
  &\leq(1-\gamma_k)V_k+
  \frac{49(1-\gamma_k)}{80q_k}L\lambda_ks_k\sigma^2\left(2+\frac{\|\nabla f(\bar x)\|}{\mu r}\right)
  +\frac{Lr^2\sigma^4}{320q_k^3}\notag\\
  &\steprel{1}{=}\left(1-\frac{3}{q_k}\right)V_k+
  \frac{245Lr^2\sigma^4}{2q_k^3}\left(2+\frac{\|\nabla f(\bar x)\|}{\mu r}\right)
  +\frac{Lr^2\sigma^4}{320q_k^3}\notag\\
  &\steprel{2}{\leq}\left(1-\frac{3}{q_k}\right)V_k+
  \frac{125Lr^2\sigma^4}{q_k^3}\left(2+\frac{\|\nabla f(\bar x)\|}{\mu r}\right),
  \label{eq:focus-sc-local-recursion}
\end{align}
\endgroup
where \proofstep{1} substitutes the parameters of Theorem~\ref{thm:focus-standard-smoothness} with $r$ in place of $R$, and \proofstep{2} uses $245/2+1/320\leq125$. The recursion also holds when $G(x^k)=0$ or $G(y^k)=0$, since $V_{k+1}=0$ in either case.

We next bound the initial potential. Applying~\eqref{eq:focus-sc-threshold} at $x=X$ gives $f(X)-f(\bar x)\geq\Delta$. Hence,
\begingroup
\postdisplaypenalty=10000
\begin{align}
  V_0
  &\eqsteprel{eq:focus-sc-local-potential}{=}G(X)\left(1+\frac{\|X-\bar x\|^2}{2r^2}\right)\notag\\
  &\eqsteprel{eq:focus-sc-boundary}{=}\frac{3}{2}G(X)\notag\\
  &\eqsteprel{eq:focus-sc-truncation}{=}\frac{3}{2}(f(X)-f(\bar x))\notag\\
  &\steprel{1}{\leq}\frac{3}{2}\left(\langle\nabla f(\bar x),X-\bar x\rangle+\frac{L}{2}\|X-\bar x\|^2\right)\notag\\
  &\eqsteprel{eq:focus-sc-boundary}{=}\frac{3}{2}\left(r\|\nabla f(\bar x)\|+\frac{Lr^2}{2}\right),
  \label{eq:focus-sc-local-initial}
\end{align}
\endgroup
where \proofstep{1} follows from Assumption~\ref{ass:standard-smoothness}.

Taking expectations conditional on the start of the stage in~\eqref{eq:focus-sc-local-recursion}, multiplying by $q_k(q_k-1)(q_k-2)$, and summing over $k=0,\ldots,m-1$ as in~\eqref{eq:focus-telescoping}, we obtain
\begingroup
\postdisplaypenalty=10000
\begin{align}
  \mathbb{E}[G(Y)]
  &\eqsteprel{eq:focus-sc-local-potential}{\leq}\mathbb{E}[V_m]\notag\\
  &\eqsteprel{eq:focus-sc-local-recursion}{\leq}
  \frac{31\cdot30\cdot29\,V_0+125mLr^2\sigma^4\left(2+\frac{\|\nabla f(\bar x)\|}{\mu r}\right)}
  {(m+31)(m+30)(m+29)}\notag\\[2pt]
  &\eqsteprel{eq:focus-sc-local-initial}{\leq}
  \frac{40455}{m^3}\left(r\|\nabla f(\bar x)\|+\frac{Lr^2}{2}\right)
  +\frac{125Lr^2\sigma^4}{m^2}\left(2+\frac{\|\nabla f(\bar x)\|}{\mu r}\right)\notag\\[2pt]
  &\steprel{1}{\leq}\left(\frac{40455}{256^3}+\frac{125}{256^2}\right)r\|\nabla f(\bar x)\|
  +\left(\frac{40455}{2\cdot256^3}+\frac{250}{256^2}\right)\mu r^2\notag\\[2pt]
  &\steprel{2}{\leq}\frac{r\|\nabla f(\bar x)\|+\mu r^2}{128}\notag\\[2pt]
  &\eqsteprel{eq:focus-sc-threshold}{\leq}\frac{\Delta}{16},
  \label{eq:focus-sc-local-bound}
\end{align}
\endgroup
where \proofstep{1} uses $m\geq256\sigma^2\sqrt{L/\mu}$, $\sigma\geq1$, and $L\geq\mu$, and \proofstep{2} uses $40455/256^3+250/256^2\leq1/128$.

Combining~\eqref{eq:focus-sc-short-move} and~\eqref{eq:focus-sc-local-bound}, we conclude that
\begin{equation}
  \label{eq:focus-sc-shrink-probability}
  \mathbb{P}(r_+=r/2)\eqsteprel{eq:focus-sc-short-move}{\leq}\frac{\mathbb{E}[G(Y)]}{\Delta}
  \eqsteprel{eq:focus-sc-local-bound}{\leq}\frac{1}{16}.
\end{equation}

\proofheading{Contraction across stages.} We now combine the two cases using the following potential function
\begin{equation}
  \label{eq:focus-sc-potential}
  \Phi(x,r)\coloneqq F(x)+\frac{32F(x)^2}{\mu r^2}+\frac{\mu r^2}{128}.
\end{equation}
By the arithmetic--geometric mean inequality,
\begin{equation}
  \label{eq:focus-sc-potential-gap}
  \Phi(x,r)\eqsteprel{eq:focus-sc-potential}{=}F(x)+\frac{32F(x)^2}{\mu r^2}+\frac{\mu r^2}{128}
  \geq F(x)+2\sqrt{\frac{32F(x)^2}{\mu r^2}\frac{\mu r^2}{128}}=2F(x).
\end{equation}
We will show that, for every current radius $r>0$,
\begin{equation}
  \label{eq:focus-sc-contraction}
  \mathbb{E}[\Phi(Y,r_+)]\leq\frac{3}{4}\Phi(X,r).
\end{equation}
Suppose first that $\|X-x^\star\|\leq r$. Then
\begingroup
\postdisplaypenalty=10000
\begin{align}
  \mathbb{E}[\Phi(Y,r_+)]
  &\eqsteprel{eq:focus-sc-potential}{=}\mathbb{E}[F(Y)]+\frac{32}{\mu}\mathbb{E}\left[\frac{F(Y)^2}{r_+^2}\right]
  +\frac{\mu}{128}\mathbb{E}[r_+^2]\notag\\
  &\steprel{1}{\leq}\mathbb{E}[F(Y)]+\frac{128F(X)}{\mu r^2}\mathbb{E}[F(Y)]
  +\frac{\mu}{128}\mathbb{E}[r_+^2]\notag\\
  &\eqsteprel{eq:focus-sc-large-radius}{\leq}\frac{\mu r^2}{256}+\frac{F(X)}{2}+\frac{\mu}{128}\mathbb{E}[r_+^2],
  \label{eq:focus-sc-large-potential}
\end{align}
\endgroup
where \proofstep{1} uses $r_+\geq r/2$ by~\eqref{eq:focus-sc-radius} and $F(Y)^2\leq F(X)F(Y)$ by~\eqref{eq:focus-sc-monotonicity}.

If $F(X)<\mu r^2/32$, then
\begin{equation*}
  \|Y-X\|\leq\|Y-x^\star\|+\|X-x^\star\|
  \eqsteprel{eq:focus-sc-distance}{\leq}\sqrt{\frac{2F(Y)}{\mu}}+\sqrt{\frac{2F(X)}{\mu}}
  \eqsteprel{eq:focus-sc-monotonicity}{\leq}2\sqrt{\frac{2F(X)}{\mu}}<\frac{r}{2}.
\end{equation*}
Consequently, $r_+=r/2$ by~\eqref{eq:focus-sc-radius}, and
\begin{equation}
  \label{eq:focus-sc-small-gap}
  \mathbb{E}[\Phi(Y,r_+)]\eqsteprel{eq:focus-sc-large-potential}{\leq}\frac{\mu r^2}{256}+\frac{F(X)}{2}+\frac{\mu r^2}{512}
  =\frac{F(X)}{2}+\frac{3\mu r^2}{512}
  \eqsteprel{eq:focus-sc-potential}{\leq}\frac{3}{4}\Phi(X,r).
\end{equation}
Otherwise, $F(X)\geq\mu r^2/32$, and
\begin{equation}
  \label{eq:focus-sc-large-gap}
  \postdisplaypenalty=10000
  \mathbb{E}[\Phi(Y,r_+)]
  \eqsteprel{eq:focus-sc-large-potential}{\leq}\frac{\mu r^2}{256}+\frac{F(X)}{2}+\frac{\mu r^2}{32}
  \steprel{1}{\leq}\frac{\mu r^2}{256}+\frac{3}{2}F(X)
  \steprel{2}{\leq}\frac{\mu r^2}{256}+\frac{3}{4}F(X)+\frac{24F(X)^2}{\mu r^2}
  \eqsteprel{eq:focus-sc-potential}{\leq}\frac{3}{4}\Phi(X,r),
\end{equation}
where the first inequality also uses $r_+\leq2r$ by~\eqref{eq:focus-sc-radius}, \proofstep{1} uses $\mu r^2/32\leq F(X)$, and \proofstep{2} uses $F(X)\leq32F(X)^2/(\mu r^2)$.

Suppose now that $\|X-x^\star\|>r$. In this case, \eqref{eq:focus-sc-distance} implies $F(X)>\mu r^2/2$. Furthermore,
\begin{equation}
  \label{eq:focus-sc-inverse-radius}
  \mathbb{E}\left[\frac{1}{r_+^2}\right]
  \eqsteprel{eq:focus-sc-radius}{=}\frac{1}{4r^2}\mathbb{P}(r_+=2r)+\frac{4}{r^2}\mathbb{P}(r_+=r/2)
  \eqsteprel{eq:focus-sc-shrink-probability}{\leq}\frac{1}{4r^2}+\frac{4}{16r^2}
  =\frac{1}{2r^2}.
\end{equation}
Consequently,
\begingroup
\postdisplaypenalty=10000
\begin{align}
  \mathbb{E}[\Phi(Y,r_+)]
  &\eqsteprel{eq:focus-sc-potential}{=}\mathbb{E}[F(Y)]+\frac{32}{\mu}\mathbb{E}\left[\frac{F(Y)^2}{r_+^2}\right]
  +\frac{\mu}{128}\mathbb{E}[r_+^2]\notag\\
  &\steprel{1}{\leq}F(X)+\frac{32F(X)^2}{\mu}\mathbb{E}\left[\frac{1}{r_+^2}\right]+\frac{\mu r^2}{32}\notag\\
  &\eqsteprel{eq:focus-sc-inverse-radius}{\leq}F(X)+\frac{16F(X)^2}{\mu r^2}+\frac{\mu r^2}{32}\notag\\
  &\steprel{2}{\leq}\frac{19F(X)^2}{\mu r^2}\notag\\
  &\eqsteprel{eq:focus-sc-potential}{\leq}\frac{3}{4}\Phi(X,r),
  \label{eq:focus-sc-small-radius}
\end{align}
\endgroup
where \proofstep{1} uses~\eqref{eq:focus-sc-monotonicity} and $r_+\leq2r$ by~\eqref{eq:focus-sc-radius}, and \proofstep{2} follows from $F(X)>\mu r^2/2$, which implies
\begin{equation*}
  F(X)\leq\frac{2F(X)^2}{\mu r^2},\qquad \frac{\mu r^2}{32}\leq\frac{F(X)^2}{8\mu r^2}.
\end{equation*}
Combining~\eqref{eq:focus-sc-small-gap}, \eqref{eq:focus-sc-large-gap}, and~\eqref{eq:focus-sc-small-radius} establishes~\eqref{eq:focus-sc-contraction}.

\filbreak
\proofheading{Final convergence bound.} Returning to the global iteration count, let $x^{jm}$ and $r_j$ denote the point and radius after $j$ stages, with $r_0=R$. We bound the potential after the first stage separately to avoid a dependence on $F_0^2/(\mu R^2)$. Since $r_0=\|x^0-x^\star\|$, we can apply~\eqref{eq:focus-sc-large-potential} to the first stage and obtain
\begin{align}
  \mathbb{E}[\Phi(x^m,r_1)]
  &\eqsteprel{eq:focus-sc-large-potential}{\leq}\frac{\mu R^2}{256}+\frac{F_0}{2}+\frac{\mu}{128}\mathbb{E}[r_1^2]\notag\\
  &\eqsteprel{eq:focus-sc-radius}{\leq}\frac{\mu R^2}{256}+\frac{F_0}{2}+\frac{\mu R^2}{32}\notag\\
  &=\frac{F_0}{2}+\frac{9\mu R^2}{256}\notag\\
  &\eqsteprel{eq:focus-sc-distance}{\leq}\frac{73}{128}F_0\notag\\
  &\leq F_0.
  \label{eq:focus-sc-first-stage}
\end{align}
Taking full expectations in~\eqref{eq:focus-sc-contraction} and iterating the resulting inequality gives, for every $j\geq1$,
\begin{equation}
  \label{eq:focus-sc-rate}
  \mathbb{E}[f(x^{jm})-f^\star]
  \eqsteprel{eq:focus-sc-potential-gap}{\leq}\frac{1}{2}\mathbb{E}[\Phi(x^{jm},r_j)]
  \eqsteprel{eq:focus-sc-contraction}{\leq}\frac{1}{2}\left(\frac{3}{4}\right)^{j-1}\mathbb{E}[\Phi(x^m,r_1)]
  \eqsteprel{eq:focus-sc-first-stage}{\leq}\frac{1}{2}\left(\frac{3}{4}\right)^{j-1}F_0.
\end{equation}
Therefore, for $0<\varepsilon\leq F_0/2$, it suffices to perform
\begin{equation*}
  j=1+\left\lceil\frac{\log(F_0/(2\varepsilon))}{\log(4/3)}\right\rceil
\end{equation*}
stages of Algorithm~\ref{alg:focus} to guarantee $\mathbb{E}[f(x^N)-f^\star]\leq\varepsilon$. The resulting iteration complexity is
\begin{equation*}
  N=mj=\left\lceil256\sigma^2\sqrt{\frac{L}{\mu}}\right\rceil
  \left(1+\left\lceil\frac{\log(F_0/(2\varepsilon))}{\log(4/3)}\right\rceil\right)
  \eqsteprel{eq:focus-directional-norm}{=}O\!\left(d\sqrt{\frac{L}{\mu}}\log\frac{F_0}{\varepsilon}\right).
\end{equation*}
For $F_0/2<\varepsilon<F_0$, a single stage suffices by~\eqref{eq:focus-sc-rate}. Finally, since Algorithm~\ref{alg:focus} uses four comparisons per iteration, its oracle complexity for $0<\varepsilon\leq F_0/2$ satisfies
\begin{equation*}
  T=4N=O\!\left(d\sqrt{\frac{L}{\mu}}\log\frac{F_0}{\varepsilon}\right).
\end{equation*}
This completes the proof of Theorem~\ref{thm:focus-strongly-convex}.
\end{proof}

\begin{remark}[Upper bound on the initial distance]
  \label{rem:focus-sc-upper-distance}
  Under the assumptions of Theorem~\ref{thm:focus-strongly-convex}, initializing \focus{} with any radius $U\geq R>0$ and keeping the remaining parameters unchanged guarantees $\mathbb{E}[f(x^N)-f^\star]\leq\varepsilon$ for any desired accuracy $0<\varepsilon\leq F_0/2$ with oracle complexity (comparison)
  \begin{equation*}
    T=4N=O\!\left(d\sqrt{\frac{L}{\mu}}\left(\log\frac{F_0}{\varepsilon}+\log\frac{U}{R}\right)\right).
  \end{equation*}
\end{remark}

\begin{proof}[Proof of Remark~\ref{rem:focus-sc-upper-distance}]
\setlength{\jot}{2pt}
\setlength{\abovedisplayskip}{6pt plus 2pt minus 2pt}
\setlength{\belowdisplayskip}{6pt plus 2pt minus 2pt}
We follow the proof of Theorem~\ref{thm:focus-strongly-convex} with $r_0=U$. Since the contraction inequality~\eqref{eq:focus-sc-contraction} holds for every $r>0$, it suffices to revisit the bound on the potential after the first stage in~\eqref{eq:focus-sc-first-stage}.

\proofheading{Initial potential bound.} Since $\|x^0-x^\star\|=R\leq U$, we can apply~\eqref{eq:focus-sc-large-potential} to the first stage and obtain
\begingroup
\postdisplaypenalty=10000
\begin{align}
  \mathbb{E}[\Phi(x^m,r_1)]
  &\eqsteprel{eq:focus-sc-large-potential}{\leq}\frac{\mu U^2}{256}+\frac{F_0}{2}+\frac{\mu}{128}\mathbb{E}[r_1^2]\notag\\
  &\eqsteprel{eq:focus-sc-radius}{\leq}\frac{\mu U^2}{256}+\frac{F_0}{2}+\frac{\mu U^2}{32}\notag\\
  &=\frac{F_0}{2}+\frac{9\mu U^2}{256}\notag\\
  &\steprel{1}{=}\frac{F_0}{2}+\frac{9\mu R^2}{256}\frac{U^2}{R^2}\notag\\
  &\eqsteprel{eq:focus-sc-distance}{\leq}\frac{F_0}{2}+\frac{9F_0}{128}\frac{U^2}{R^2}\notag\\
  &\steprel{2}{\leq}\frac{73F_0}{128}\frac{U^2}{R^2}\notag\\
  &\leq F_0\frac{U^2}{R^2},
  \label{eq:focus-sc-upper-first-stage}
\end{align}
\endgroup
where \proofstep{1} uses $U^2=R^2(U/R)^2$, and \proofstep{2} follows from $U\geq R$, which implies $F_0/2\leq F_0U^2/(2R^2)$.

\proofheading{Final convergence bound.} Taking full expectations in~\eqref{eq:focus-sc-contraction} and iterating the resulting inequality gives, for every $j\geq1$,
\begin{align}
  \mathbb{E}[f(x^{jm})-f^\star]
  &\eqsteprel{eq:focus-sc-potential-gap}{\leq}\frac12\mathbb{E}[\Phi(x^{jm},r_j)]\notag\\
  &\eqsteprel{eq:focus-sc-contraction}{\leq}\frac12\left(\frac34\right)^{j-1}\mathbb{E}[\Phi(x^m,r_1)]\notag\\
  &\eqsteprel{eq:focus-sc-upper-first-stage}{\leq}\frac{F_0}{2}\left(\frac34\right)^{j-1}\frac{U^2}{R^2}.
  \label{eq:focus-sc-upper-rate}
\end{align}
Therefore, for $0<\varepsilon\leq F_0/2$, it suffices to perform
\begin{equation*}
  j=1+\left\lceil\frac{\log(F_0/(2\varepsilon))+2\log(U/R)}{\log(4/3)}\right\rceil
\end{equation*}
stages of Algorithm~\ref{alg:focus} to guarantee $\mathbb{E}[f(x^N)-f^\star]\leq\varepsilon$. The resulting iteration complexity is
\begingroup
\postdisplaypenalty=10000
\begin{align}
  N&=mj\notag\\
  &\steprel{1}{=}\left\lceil256\sigma^2\sqrt{\frac{L}{\mu}}\right\rceil
  \left(1+\left\lceil\frac{\log(F_0/(2\varepsilon))+2\log(U/R)}{\log(4/3)}\right\rceil\right)\notag\\
  &\steprel{2}{=}O\!\left(d\sqrt{\frac{L}{\mu}}\left(\log\frac{F_0}{\varepsilon}+\log\frac{U}{R}\right)\right),
  \label{eq:focus-sc-upper-iterations}
\end{align}
\endgroup
where \proofstep{1} substitutes the stage length from Theorem~\ref{thm:focus-strongly-convex} and the choice of $j$, and \proofstep{2} uses $\sigma^2\leq\pi d/2$ from Lemma~\ref{lem:focus-directional-estimate}, $L\geq\mu$, $U\geq R$, and $\log(F_0/\varepsilon)\geq\log2$.

Finally, since Algorithm~\ref{alg:focus} uses four comparisons per iteration, its oracle complexity satisfies
\begin{equation*}
  T=4N=O\!\left(d\sqrt{\frac{L}{\mu}}\left(\log\frac{F_0}{\varepsilon}+\log\frac{U}{R}\right)\right).
\end{equation*}
This completes the proof of Remark~\ref{rem:focus-sc-upper-distance}.
\end{proof}

Thus, overestimating the initial distance incurs at most a logarithmic overhead, preserving the order of the comparison complexity in Theorem~\ref{thm:focus-strongly-convex} whenever $U=O(R)$.

\subsection{Proof of Theorem~\ref{thm:focus-gap-dependent-smoothness}}
\label{app:focus-gap-dependent-smoothness}

\begin{proof}[Proof of Theorem~\ref{thm:focus-gap-dependent-smoothness}]
\setlength{\jot}{2pt}
If $R=0$, the initial point is already optimal and we return $x^0$. For $R>0$, we use the same potential as in~\eqref{eq:focus-potential},
\begin{equation}
  \label{eq:focus-h-potential}
  V_k\coloneqq F(x^k)\left(1+\frac{\|z^k-x^\star\|^2}{2R^2}\right).
\end{equation}
We first verify that the two symmetric trial points $y^k\pm s_k\sigma u^k$ in line~4 and the auxiliary probe $w^k$ in line~7 of Algorithm~\ref{alg:focus} lie within distance $r_1$ of $y^k$, as required by Assumption~\ref{ass:gap-dependent-smoothness}. By the parameter choices in Theorem~\ref{thm:focus-gap-dependent-smoothness},
\begin{equation}
  \label{eq:focus-h-q-lower}
  q_k\geq\frac{m}{2}\geq\max\{32,80\sigma^2R\sqrt{H_1}\}.
\end{equation}
For $H_1>0$, we have
\begingroup
\postdisplaypenalty=10000
\begin{align}
  \|(y^k\pm s_k\sigma u^k)-y^k\|
  &\steprel{1}{=}s_k\sigma\notag\\
  &\steprel{2}{=}\frac{\beta_k\lambda_k\sigma}{1-\beta_k}\notag\\
  &\steprel{3}{=}\frac{40R\sigma^2}{(q_k-3)\sqrt{q_k}}\notag\\
  &\eqsteprel{eq:focus-h-q-lower}{\leq}\frac{\sqrt{q_k}}{2(q_k-3)\sqrt{H_1}}\notag\\
  &\steprel{4}{\leq}\frac{\sqrt{32}}{58\sqrt{H_1}}\notag\\
  &\leq\frac{1}{(2\sqrt{3}+\sqrt{6})\sqrt{H_1}}\notag\\
  &=r_1,
  \label{eq:focus-h-trial-distance}
\end{align}
\endgroup
where \proofstep{1} uses $\|u^k\|=1$, \proofstep{2} uses the definition of $s_k$, \proofstep{3} substitutes $\beta_k=8/(q_k+5)$ and $\lambda_k=5R\sigma/\sqrt{q_k}$, and \proofstep{4} uses $q_k\geq32$ and the fact that $\sqrt{q}/(q-3)$ decreases for $q>3$. Similarly, for the auxiliary probe, we have
\begin{equation}
  \label{eq:focus-h-probe-distance}
  \postdisplaypenalty=10000
  \|w^k-y^k\|
  \steprel{1}{=}\left\|\delta_k\frac{A_k^{1/2}\widetilde p^k}{\|A_k^{1/2}\widetilde p^k\|}\right\|
  =\delta_k
  \steprel{2}{\leq}r_1,
\end{equation}
where \proofstep{1} uses line~7 of Algorithm~\ref{alg:focus} and \proofstep{2} follows from the choice of $\delta_k$. Both distance bounds hold trivially for $H_1=0$, since $r_1=+\infty$. We will also use
\begin{equation}
  \label{eq:focus-h-curvature}
  H_1\lambda_ks_k\sigma^2
  =\frac{200H_1R^2\sigma^4}{q_k(q_k-3)}
  \eqsteprel{eq:focus-h-q-lower}{\leq}\frac{q_k}{32(q_k-3)}
  \eqsteprel{eq:focus-h-q-lower}{\leq}\frac{1}{29}.
\end{equation}

\proofheading{Expected decrease in the objective.} Applying Assumption~\ref{ass:gap-dependent-smoothness} at $y^k$ to the two symmetric trial points gives
\begingroup
\postdisplaypenalty=10000
\begin{align}
  \mathbb{E}_k[F(x^{k+1})]
  &\steprel{1}{=}\mathbb{E}_k\left[\min\left\{F(x^k),F(y^k),F(y^k+s_k\sigma u^k),F(y^k-s_k\sigma u^k)\right\}\right]\notag\\
  &\steprel{2}{\leq}\mathbb{E}_k\left[\min\left\{F(y^k+s_k\sigma u^k),F(y^k-s_k\sigma u^k)\right\}\right]\notag\\
  &\steprel{3}{\leq}F(y^k)-s_k\sigma\mathbb{E}_k|\langle\nabla f(y^k),u^k\rangle|+(H_0+H_1F(y^k))s_k^2\sigma^2\notag\\
  &\eqsteprel{eq:focus-spherical-moment}{=}F(y^k)-s_k\|\nabla f(y^k)\|+(H_0+H_1F(y^k))s_k^2\sigma^2\notag\\
  &\steprel{4}{\leq}F(x^k)-\langle\nabla f(y^k),x^k-y^k\rangle-s_k\|\nabla f(y^k)\|+(H_0+H_1F(y^k))s_k^2\sigma^2\notag\\
  &\steprel{5}{=}F(x^k)-\frac{s_k}{\lambda_k}\left(\langle\nabla f(y^k),y^k-z^k\rangle+\lambda_k\|\nabla f(y^k)\|\right)
  +(H_0+H_1F(y^k))s_k^2\sigma^2,
  \label{eq:focus-h-main-descent}
\end{align}
\endgroup
where \proofstep{1} follows from line~4 of Algorithm~\ref{alg:focus}, \proofstep{2} restricts the minimum to the two symmetric trials, \proofstep{3} uses~\eqref{eq:focus-h-trial-distance} and $\min\{a+b,a-b\}=a-|b|$, \proofstep{4} applies Assumption~\ref{ass:convexity}, and \proofstep{5} uses $x^k-y^k=\frac{\beta_k}{1-\beta_k}(y^k-z^k)=\frac{s_k}{\lambda_k}(y^k-z^k)$. For the other two candidates, convexity alone gives
\begin{equation}
  \label{eq:focus-h-monotone-descent}
  \mathbb{E}_k[F(x^{k+1})]
  \eqsteprel{eq:focus-monotone-descent}{\leq}F(x^k)-\frac{s_k}{\lambda_k}\bigl(\langle\nabla f(y^k),y^k-z^k\rangle\bigr)_+.
\end{equation}
Since $F(x^k)-\mathbb{E}_k[F(x^{k+1})]\geq0$, rearranging the two bounds and taking positive parts gives
\begin{equation}
  \label{eq:focus-h-positive-projection}
  \bigl(\langle\nabla f(y^k),y^k-z^k\rangle\bigr)_+
  \eqsteprel{eq:focus-h-monotone-descent}{\leq}\frac{\lambda_k}{s_k}\left(F(x^k)-\mathbb{E}_k[F(x^{k+1})]\right)
\end{equation}
and
\begin{equation}
  \label{eq:focus-h-positive-sum}
  \left(\langle\nabla f(y^k),y^k-z^k\rangle+\lambda_k\|\nabla f(y^k)\|\right)_+
  \eqsteprel{eq:focus-h-main-descent}{\leq}\frac{\lambda_k}{s_k}\left(F(x^k)-\mathbb{E}_k[F(x^{k+1})]\right)
  +(H_0+H_1F(y^k))\lambda_ks_k\sigma^2.
\end{equation}

\proofheading{Controlling the bias of the directional estimate.} If $\nabla f(y^k)=0$, then $y^k$ is a global minimizer by convexity, so line~4 gives $V_{k+1}=0$. Otherwise, we have
\begin{equation}
  \label{eq:focus-h-remainder}
  \postdisplaypenalty=10000
  0\steprel{1}{\leq}f(w^k)-f(y^k)-\langle\nabla f(y^k),w^k-y^k\rangle
  \steprel{2}{\leq}(H_0+H_1F(y^k))\|w^k-y^k\|^2
  \eqsteprel{eq:focus-h-probe-distance}{=}(H_0+H_1F(y^k))\delta_k^2,
\end{equation}
where \proofstep{1} follows from Assumption~\ref{ass:convexity} and \proofstep{2} applies Assumption~\ref{ass:gap-dependent-smoothness} using~\eqref{eq:focus-h-probe-distance}. In the proof of Lemma~\ref{lem:focus-directional-estimate}, smoothness is used only in step~\proofstep{5} of~\eqref{eq:focus-sign-disagreement}. Replacing $L/2$ there by $H_0+H_1F(y^k)$ using~\eqref{eq:focus-h-remainder} leaves~\eqref{eq:focus-directional-norm} unchanged and gives
\begin{equation}
  \label{eq:focus-h-directional-bias}
  \left\|\mathbb{E}_k[\widehat g^k]-\frac{\nabla f(y^k)}{\|A_k^{1/2}\nabla f(y^k)\|}\right\|
  \leq\frac{2\sigma(H_0+H_1F(y^k))\delta_k\|A_k^{1/2}\|_{\mathrm{op}}}{\|\nabla f(y^k)\|}.
\end{equation}
To see how the potential controls both terms in this bound, observe that
\begin{equation}
  \label{eq:focus-h-gap-gradient}
  \postdisplaypenalty=10000
  \mathbb{E}_k[F(x^{k+1})]\steprel{1}{\leq}F(y^k)
  \steprel{2}{\leq}\langle\nabla f(y^k),y^k-x^\star\rangle
  \steprel{3}{\leq}\|\nabla f(y^k)\|\|y^k-x^\star\|,
\end{equation}
where \proofstep{1} uses line~4 of Algorithm~\ref{alg:focus}, \proofstep{2} applies Assumption~\ref{ass:convexity}, and \proofstep{3} uses Cauchy--Schwarz. In particular,
\begin{align}
  \frac{\mathbb{E}_k[F(x^{k+1})](H_0+H_1F(y^k))}{\|\nabla f(y^k)\|}
  &=H_0\frac{\mathbb{E}_k[F(x^{k+1})]}{\|\nabla f(y^k)\|}+H_1\mathbb{E}_k[F(x^{k+1})]\frac{F(y^k)}{\|\nabla f(y^k)\|}\notag\\
  &\eqsteprel{eq:focus-h-gap-gradient}{\leq}\bigl(H_0+H_1\mathbb{E}_k[F(x^{k+1})]\bigr)\|y^k-x^\star\|.
  \label{eq:focus-h-bias-factor}
\end{align}
Consequently, the contribution of the bias to the potential satisfies
\begingroup
\postdisplaypenalty=10000
\begin{align}
  &\frac{\eta_k \mathbb{E}_k[F(x^{k+1})]}{R^2}\left|\left\langle\mathbb{E}_k[\widehat g^k]-\frac{\nabla f(y^k)}{\|A_k^{1/2}\nabla f(y^k)\|},z^k-x^\star\right\rangle\right|\notag\\
  &\steprel{1}{\leq}\frac{\eta_k \mathbb{E}_k[F(x^{k+1})]}{R^2}\left\|\mathbb{E}_k[\widehat g^k]-\frac{\nabla f(y^k)}{\|A_k^{1/2}\nabla f(y^k)\|}\right\|\|z^k-x^\star\|\notag\\
  &\eqsteprel{eq:focus-h-directional-bias}{\leq}\frac{2\eta_k\sigma\delta_k\|A_k^{1/2}\|_{\mathrm{op}}}{R^2}
  \frac{\mathbb{E}_k[F(x^{k+1})](H_0+H_1F(y^k))}{\|\nabla f(y^k)\|}\|z^k-x^\star\|\notag\\
  &\eqsteprel{eq:focus-h-bias-factor}{\leq}\frac{2\eta_k\sigma\delta_k\|A_k^{1/2}\|_{\mathrm{op}}}{R^2}
  (H_0+H_1\mathbb{E}_k[F(x^{k+1})])\|y^k-x^\star\|\|z^k-x^\star\|\notag\\
  &\steprel{2}{=}\frac{4\delta_k\|A_k^{1/2}\|_{\mathrm{op}}}{R\sqrt{q_k}}
  (H_0+H_1\mathbb{E}_k[F(x^{k+1})])\|y^k-x^\star\|\|z^k-x^\star\|\notag\\
  &\steprel{3}{\leq}\frac{4(H_0+H_1\mathbb{E}_k[F(x^{k+1})])}{R\sqrt{q_k}}
  \delta_k\|A_k^{1/2}\|_{\mathrm{op}}(R+\|y^k-x^0\|)(R+\|z^k-x^0\|)\notag\\
  &\steprel{4}{\leq}\frac{4(H_0+H_1\mathbb{E}_k[F(x^{k+1})])}{R\sqrt{q_k}}\cdot
  \frac{R^3\sigma^4}{640\sqrt{q_k}(q_k^2+H_1R^2\sigma^4)}\notag\\
  &=\frac{(H_0+H_1\mathbb{E}_k[F(x^{k+1})])R^2\sigma^4}{160q_k(q_k^2+H_1R^2\sigma^4)}\notag\\
  &\steprel{5}{\leq}\frac{H_0R^2\sigma^4}{160q_k^3}+\frac{\mathbb{E}_k[F(x^{k+1})]}{160q_k},
  \label{eq:focus-h-weighted-bias}
\end{align}
\endgroup
where \proofstep{1} uses Cauchy--Schwarz, \proofstep{2} substitutes $\eta_k=2R/(\sigma\sqrt{q_k})$, \proofstep{3} applies the triangle inequality $\|u-x^\star\|\leq R+\|u-x^0\|$ for $u\in\{y^k,z^k\}$, and \proofstep{4} uses the third argument of the minimum defining $\delta_k$ in Theorem~\ref{thm:focus-gap-dependent-smoothness}. Finally, \proofstep{5} uses $q_k^2+H_1R^2\sigma^4\geq q_k^2$ for the first term and $H_1R^2\sigma^4/(q_k^2+H_1R^2\sigma^4)\leq1$ for the second.

\proofheading{Main recursion.} Expanding the potential as in~\eqref{eq:focus-potential-recursion}, we obtain
\begingroup
\postdisplaypenalty=10000
\begin{align}
  \mathbb{E}_k[V_{k+1}]
  &\eqsteprel{eq:focus-h-potential}{=}\mathbb{E}_k\left[F(x^{k+1})\left(1+\frac{\|z^{k+1}-x^\star\|^2}{2R^2}\right)\right]\notag\\
  &\steprel{1}{=}\mathbb{E}_k[F(x^{k+1})]\left(1+\frac{\mathbb{E}_k\|z^{k+1}-x^\star\|^2}{2R^2}\right)\notag\\
  &\steprel{2}{\leq}\mathbb{E}_k[F(x^{k+1})]\left(1+\frac{1-\gamma_k}{2R^2}\mathbb{E}_k\|z^k-x^\star-\eta_k\widehat g^k\|^2+\frac{\gamma_k}{2}\right)\notag\\
  &\steprel{3}{\leq}\mathbb{E}_k[F(x^{k+1})]\Bigg(1+\frac{(1-\gamma_k)\|z^k-x^\star\|^2}{2R^2}+\frac{\gamma_k}{2}
  +\frac{(1-\gamma_k)\eta_k^2\sigma^2}{2R^2}\notag\\
  &\hspace{8em}{}-\frac{(1-\gamma_k)\eta_k}{R^2}\langle\mathbb{E}_k[\widehat g^k],z^k-x^\star\rangle\Bigg)\notag\\
  &\steprel{4}{\leq}(1-\gamma_k)V_k-(1-\gamma_k)(F(x^k)-\mathbb{E}_k[F(x^{k+1})])\notag\\
  &\quad{}+\mathbb{E}_k[F(x^{k+1})]\left(\frac{3\gamma_k}{2}+\frac{(1-\gamma_k)\eta_k^2\sigma^2}{2R^2}
  -\frac{(1-\gamma_k)\eta_k}{R^2}\langle\mathbb{E}_k[\widehat g^k],z^k-x^\star\rangle\right)\notag\\
  &\eqsteprel{eq:focus-h-weighted-bias}{\leq}(1-\gamma_k)V_k-(1-\gamma_k)(F(x^k)-\mathbb{E}_k[F(x^{k+1})])\notag\\
  &\quad{}+\mathbb{E}_k[F(x^{k+1})]\left(\frac{3\gamma_k}{2}+\frac{(1-\gamma_k)\eta_k^2\sigma^2}{2R^2}
  -\frac{(1-\gamma_k)\eta_k\langle\nabla f(y^k),z^k-x^\star\rangle}{R^2\|A_k^{1/2}\nabla f(y^k)\|}\right)\notag\\
  &\quad{}+\frac{H_0R^2\sigma^4}{160q_k^3}+\frac{\mathbb{E}_k[F(x^{k+1})]}{160q_k}\notag\\
  &\steprel{5}{=}(1-\gamma_k)V_k-(1-\gamma_k)(F(x^k)-\mathbb{E}_k[F(x^{k+1})])\notag\\
  &\quad{}+\frac{1-\gamma_k}{q_k}\mathbb{E}_k[F(x^{k+1})]\left(2+\frac{9/2+1/160}{1-\gamma_k}
  -\frac{10\langle\nabla f(y^k),z^k-x^\star\rangle}{\lambda_k\|A_k^{1/2}\nabla f(y^k)\|}\right)
  +\frac{H_0R^2\sigma^4}{160q_k^3},
  \label{eq:focus-h-potential-expansion}
\end{align}
\endgroup
where \proofstep{1} uses conditional independence, since $F(x^{k+1})$ depends only on $u^k$ and $z^{k+1}$ only on $p^k$ given the history before line~3 of Algorithm~\ref{alg:focus}. In \proofstep{2}, we apply convexity of the squared norm to line~9 and use $\|x^0-x^\star\|=R$. Next, \proofstep{3} expands the square and uses~\eqref{eq:focus-directional-norm}, and \proofstep{4} bounds $\mathbb{E}_k[F(x^{k+1})]\|z^k-x^\star\|^2$ by $F(x^k)\|z^k-x^\star\|^2$. The bias bound~\eqref{eq:focus-h-weighted-bias} enters with a factor $1-\gamma_k\leq1$. Finally, \proofstep{5} uses $q_k\gamma_k=3$, $q_k\eta_k^2\sigma^2/(2R^2)=2$, and $q_k\eta_k\lambda_k/R^2=10$.

To absorb the term involving $H_1F(y^k)$ in~\eqref{eq:focus-h-positive-sum}, we first bound the constant terms in the last parentheses of~\eqref{eq:focus-h-potential-expansion}. Since $\gamma_k=3/q_k$, we have
\begin{equation}
  \label{eq:focus-h-coefficient}
  2+\frac{9/2+1/160}{1-\gamma_k}+1.24H_1\lambda_ks_k\sigma^2
  \overset{\text{\eqref{eq:focus-h-q-lower}, \eqref{eq:focus-h-curvature}}}{\leq}
  2+\frac{9/2+1/160}{1-3/32}+\frac{1.24}{29}
  \leq7.02.
\end{equation}
By the rank-one structure of $A_k$ in line~5 of Algorithm~\ref{alg:focus}, we have
\begin{align}
  \lambda_k^2\|A_k^{1/2}\nabla f(y^k)\|^2
  &=\lambda_k^2\langle\nabla f(y^k),A_k\nabla f(y^k)\rangle\notag\\
  &=\lambda_k^2\left\langle\nabla f(y^k),\left(I+\frac{(y^k-z^k)(y^k-z^k)^\top}{\lambda_k^2}\right)\nabla f(y^k)\right\rangle\notag\\
  &=\lambda_k^2\|\nabla f(y^k)\|^2+\langle\nabla f(y^k),y^k-z^k\rangle^2.
  \label{eq:focus-h-geometry}
\end{align}
Completing the square as in step~\proofstep{6} of~\eqref{eq:focus-potential-recursion}, now with respect to $F(y^k)$, gives
\begingroup
\postdisplaypenalty=10000
\begin{align}
  &F(y^k)\left(7.02+\frac{10\langle\nabla f(y^k),y^k-z^k\rangle-10F(y^k)}{\lambda_k\|A_k^{1/2}\nabla f(y^k)\|}\right)\notag\\
  &\steprel{1}{\leq}\frac{\left(7.02\lambda_k\|A_k^{1/2}\nabla f(y^k)\|+10\langle\nabla f(y^k),y^k-z^k\rangle\right)_+^2}
  {40\lambda_k\|A_k^{1/2}\nabla f(y^k)\|}\notag\\
  &\steprel{2}{\leq}\frac{7.02}{40}\left(7.02\lambda_k\|A_k^{1/2}\nabla f(y^k)\|+10\langle\nabla f(y^k),y^k-z^k\rangle\right)_+
  +\frac{17.02}{4}\bigl(\langle\nabla f(y^k),y^k-z^k\rangle\bigr)_+\notag\\
  &\steprel{3}{\leq}\left(\frac{7.02}{4}+\frac{17.02}{4}\right)\bigl(\langle\nabla f(y^k),y^k-z^k\rangle\bigr)_+
  +\frac{7.02^2}{40}\left(\langle\nabla f(y^k),y^k-z^k\rangle+\lambda_k\|\nabla f(y^k)\|\right)_+\notag\\
  &\steprel{4}{\leq}6.01\bigl(\langle\nabla f(y^k),y^k-z^k\rangle\bigr)_+
  +1.24\left(\langle\nabla f(y^k),y^k-z^k\rangle+\lambda_k\|\nabla f(y^k)\|\right)_+,
  \label{eq:focus-h-square}
\end{align}
\endgroup
where \proofstep{1} uses $t(v-10t)\leq(v)_+^2/40$ for $t\geq0$, since $F(y^k)\geq0$, and \proofstep{2} uses $(v)_+^2=v(v)_+$ and $|\langle\nabla f(y^k),y^k-z^k\rangle|\leq\lambda_k\|A_k^{1/2}\nabla f(y^k)\|$ by~\eqref{eq:focus-h-geometry}. Next, \proofstep{3} uses $\lambda_k\|A_k^{1/2}\nabla f(y^k)\|\leq\bigl(\langle\nabla f(y^k),y^k-z^k\rangle+\lambda_k\|\nabla f(y^k)\|\bigr)_++\sqrt{2}\bigl(\langle\nabla f(y^k),z^k-y^k\rangle\bigr)_+$ from step~\proofstep{6}(iv) of~\eqref{eq:focus-potential-recursion} and $7.02\sqrt{2}\leq10$. Finally, \proofstep{4} uses $(7.02+17.02)/4=6.01$ and $7.02^2/40\leq1.24$.

Keeping $F(y^k)$ in the previous bound allows us to cancel the terms proportional to $H_1F(y^k)$. Indeed,
\begingroup
\postdisplaypenalty=10000
\begin{align}
  &\mathbb{E}_k[F(x^{k+1})]\left(2+\frac{9/2+1/160}{1-\gamma_k}
  -\frac{10\langle\nabla f(y^k),z^k-x^\star\rangle}{\lambda_k\|A_k^{1/2}\nabla f(y^k)\|}\right)\notag\\
  &\steprel{1}{\leq}\mathbb{E}_k[F(x^{k+1})]\left(2+\frac{9/2+1/160}{1-\gamma_k}
  +\frac{10\langle\nabla f(y^k),y^k-z^k\rangle-10F(y^k)}{\lambda_k\|A_k^{1/2}\nabla f(y^k)\|}\right)\notag\\
  &\steprel{2}{\leq}\left[F(y^k)\left(2+\frac{9/2+1/160}{1-\gamma_k}
  +\frac{10\langle\nabla f(y^k),y^k-z^k\rangle-10F(y^k)}{\lambda_k\|A_k^{1/2}\nabla f(y^k)\|}\right)\right]_+\notag\\
  &\eqsteprel{eq:focus-h-coefficient}{\leq}\left[F(y^k)\left(7.02+
  \frac{10\langle\nabla f(y^k),y^k-z^k\rangle-10F(y^k)}{\lambda_k\|A_k^{1/2}\nabla f(y^k)\|}\right)
  -1.24H_1\lambda_ks_k\sigma^2 F(y^k)\right]_+\notag\\
  &\eqsteprel{eq:focus-h-square}{\leq}\left[6.01\bigl(\langle\nabla f(y^k),y^k-z^k\rangle\bigr)_+
  +1.24\left(\langle\nabla f(y^k),y^k-z^k\rangle+\lambda_k\|\nabla f(y^k)\|\right)_+
  -1.24H_1\lambda_ks_k\sigma^2 F(y^k)\right]_+\notag\\
  &\overset{\text{\eqref{eq:focus-h-positive-projection}, \eqref{eq:focus-h-positive-sum}}}{\leq}
  \left[7.25\frac{\lambda_k}{s_k}(F(x^k)-\mathbb{E}_k[F(x^{k+1})])+1.24(H_0+H_1F(y^k))\lambda_ks_k\sigma^2
  -1.24H_1\lambda_ks_k\sigma^2 F(y^k)\right]_+\notag\\
  &\steprel{3}{=}7.25\frac{\lambda_k}{s_k}(F(x^k)-\mathbb{E}_k[F(x^{k+1})])+1.24H_0\lambda_ks_k\sigma^2,
  \label{eq:focus-h-cancellation}
\end{align}
\endgroup
where \proofstep{1} uses $\langle\nabla f(y^k),z^k-x^\star\rangle=\langle\nabla f(y^k),y^k-x^\star\rangle-\langle\nabla f(y^k),y^k-z^k\rangle\geq F(y^k)-\langle\nabla f(y^k),y^k-z^k\rangle$ by Assumption~\ref{ass:convexity}. In \proofstep{2}, we use $0\leq\mathbb{E}_k[F(x^{k+1})]\leq F(y^k)$ from~\eqref{eq:focus-h-gap-gradient} and take the positive part since the factor in parentheses may be negative. Finally, \proofstep{3} cancels the two terms containing $H_1F(y^k)$ and uses $F(x^k)-\mathbb{E}_k[F(x^{k+1})]\geq0$.

Substituting~\eqref{eq:focus-h-cancellation} into~\eqref{eq:focus-h-potential-expansion}, we conclude that
\begingroup
\postdisplaypenalty=10000
\begin{align}
  \mathbb{E}_k[V_{k+1}]
  &\eqsteprel{eq:focus-h-cancellation}{\leq}(1-\gamma_k)V_k-(1-\gamma_k)(F(x^k)-\mathbb{E}_k[F(x^{k+1})])\notag\\
  &\quad{}+\frac{1-\gamma_k}{q_k}\left(7.25\frac{\lambda_k}{s_k}(F(x^k)-\mathbb{E}_k[F(x^{k+1})])+1.24H_0\lambda_ks_k\sigma^2\right)
  +\frac{H_0R^2\sigma^4}{160q_k^3}\notag\\
  &\steprel{1}{=}(1-\gamma_k)V_k-(1-\gamma_k)\left(1-\frac{7.25(q_k-3)}{8q_k}\right)(F(x^k)-\mathbb{E}_k[F(x^{k+1})])\notag\\
  &\quad{}+\frac{1.24(1-\gamma_k)}{q_k}H_0\lambda_ks_k\sigma^2+\frac{H_0R^2\sigma^4}{160q_k^3}\notag\\
  &\steprel{2}{\leq}(1-\gamma_k)V_k+\frac{1.24(1-\gamma_k)}{q_k}H_0\lambda_ks_k\sigma^2+\frac{H_0R^2\sigma^4}{160q_k^3}\notag\\
  &\steprel{3}{=}\left(1-\frac{3}{q_k}\right)V_k+\left(248+\frac{1}{160}\right)\frac{H_0R^2\sigma^4}{q_k^3}\notag\\
  &\steprel{4}{\leq}\left(1-\frac{3}{q_k}\right)V_k+\frac{250H_0R^2\sigma^4}{q_k^3},
  \label{eq:focus-h-recursion}
\end{align}
\endgroup
where \proofstep{1} uses $\lambda_k/s_k=(q_k-3)/8$, \proofstep{2} uses $7.25(q_k-3)/(8q_k)<1$ and $\mathbb{E}_k[F(x^{k+1})]\leq F(x^k)$, \proofstep{3} substitutes $1-\gamma_k=(q_k-3)/q_k$ and $\lambda_ks_k\sigma^2=200R^2\sigma^4/(q_k(q_k-3))$, and \proofstep{4} uses $248+1/160\leq250$. This recursion also holds when $\nabla f(y^k)=0$, since then $V_{k+1}=0$.

\proofheading{Analysis of the parameter schedule.} The sequence $q_k$ can decrease when $k+1$ reaches a power of two. Since $\lceil\frac65\,2^{\lfloor\log_2(k+1)\rfloor}\rceil$ is nondecreasing, the schedule in Theorem~\ref{thm:focus-gap-dependent-smoothness} satisfies
\begin{equation}
  \label{eq:focus-h-q-growth}
  \frac{m}{2}\leq q_{k+1}\leq q_k+1.
\end{equation}
To separate the contribution of the initial gap from that of the additive term in~\eqref{eq:focus-h-recursion}, observe that
\begin{equation}
  \label{eq:focus-h-shift}
  \postdisplaypenalty=10000
  \left(1-\frac{3}{q_k}\right)\frac{1}{q_k^2}+\frac{1}{q_k^3}
  =\frac{q_k-2}{q_k^3}
  \leq\frac{1}{(q_k+1)^2},
\end{equation}
where the inequality follows from $(q_k-2)(q_k+1)^2=q_k^3-3q_k-2\leq q_k^3$.

Taking full expectations in~\eqref{eq:focus-h-recursion} and subtracting $250H_0R^2\sigma^4/(q_k+1)^2$ gives, for $k\geq1$,
\begin{align}
  &\mathbb{E}[V_{k+1}]-\frac{250H_0R^2\sigma^4}{(q_k+1)^2}\notag\\
  &\eqsteprel{eq:focus-h-recursion}{\leq}\left(1-\frac{3}{q_k}\right)\mathbb{E}[V_k]
  +250H_0R^2\sigma^4\left(\frac{1}{q_k^3}-\frac{1}{(q_k+1)^2}\right)\notag\\
  &\eqsteprel{eq:focus-h-shift}{\leq}\left(1-\frac{3}{q_k}\right)\left(\mathbb{E}[V_k]-\frac{250H_0R^2\sigma^4}{q_k^2}\right)\notag\\
  &\eqsteprel{eq:focus-h-q-growth}{\leq}\left(1-\frac{3}{q_k}\right)\left(\mathbb{E}[V_k]-\frac{250H_0R^2\sigma^4}{(q_{k-1}+1)^2}\right).
  \label{eq:focus-h-shifted-recursion}
\end{align}
The first two inequalities also hold for $k=0$. Iterating~\eqref{eq:focus-h-shifted-recursion} and using $V_0-250H_0R^2\sigma^4/q_0^2\leq V_0$, we obtain, for every $j\geq1$,
\begin{equation}
  \label{eq:focus-h-iterate}
  \mathbb{E}[V_j]\leq\frac{250H_0R^2\sigma^4}{(q_{j-1}+1)^2}
  +V_0\prod_{k=0}^{j-1}\left(1-\frac{3}{q_k}\right).
\end{equation}

To bound the product, we count the indices at which $q_k=m/2$. For each power of two $B$, the block $B\leq k+1<2B$ starts with $\lceil6B/5\rceil-B=\lceil B/5\rceil$ such indices. Thus at least one fifth of the indices in any nonempty prefix of the block satisfy $q_k=m/2$. Counting $k=0$ separately gives
\begin{equation}
  \label{eq:focus-h-count}
  P_j\coloneqq\sum_{k=0}^{j-1}\mathds{1}\{q_k=m/2\}
  \geq1+\frac{j-1}{5}=\frac{j+4}{5}.
\end{equation}
It follows that
\begin{equation}
  \label{eq:focus-h-product}
  \postdisplaypenalty=10000
  \prod_{k=0}^{j-1}\left(1-\frac{3}{q_k}\right)
  \steprel{1}{\leq}\left(1-\frac{6}{m}\right)^{P_j}
  \steprel{2}{\leq}\left(1-\frac{3}{4m}\right)^{8P_j},
\end{equation}
where \proofstep{1} retains only the factors with $q_k=m/2$, since all factors lie in $(0,1)$, and \proofstep{2} uses Bernoulli's inequality $(1-3/(4m))^8\geq1-6/m$.

\proofheading{Final convergence bound.} For $N=0$, the result follows from $F(x^0)=F_0$. For $N\geq1$, we use monotonicity of $F(x^k)$ to evaluate~\eqref{eq:focus-h-iterate} at an index $j\leq N$ for which both $j+1$ and $q_{j-1}+1$ are sufficiently large. Let
\begin{equation}
  \label{eq:focus-h-index}
  B\coloneqq2^{\lfloor\log_2(N+1)\rfloor},
  \qquad
  j\coloneqq
  \begin{cases}
    B-1,& N+1\leq8B/5,\\
    N,& N+1>8B/5.
  \end{cases}
\end{equation}
Since $2\leq B\leq N+1<2B$, both choices satisfy
\begin{equation}
  \label{eq:focus-h-index-size}
  1\leq j\leq N,\qquad j+1\geq\frac{5}{8}(N+1).
\end{equation}
If $N+1\leq8B/5$, then $B/2\leq j=B-1<B$, so
\begin{equation}
  \label{eq:focus-h-previous-block}
  \postdisplaypenalty=10000
  q_{j-1}+1
  \steprel{1}{=}\frac{m}{2}+1+\max\left\{0,B-1-\left\lceil\frac{3B}{5}\right\rceil\right\}
  \steprel{2}{\geq}\frac{m}{2}+\frac{2B}{5}-1
  \steprel{3}{\geq}\frac{2B}{5}
  \steprel{4}{\geq}\frac{N+1}{4},
\end{equation}
where \proofstep{1} uses $2^{\lfloor\log_2 j\rfloor}=B/2$ in the definition of $q_{j-1}$, \proofstep{2} uses $\max\{0,t\}\geq t$ and $\lceil t\rceil\leq t+1$, \proofstep{3} uses $m\geq64$, and \proofstep{4} uses $N+1\leq8B/5$. If $N+1>8B/5$, then $B\leq j=N<2B$, so
\begin{equation}
  \label{eq:focus-h-current-block}
  \postdisplaypenalty=10000
  q_{j-1}+1
  \steprel{1}{=}\frac{m}{2}+1+\max\left\{0,N-\left\lceil\frac{6B}{5}\right\rceil\right\}
  \steprel{2}{\geq}\frac{m}{2}+N-\frac{6B}{5}
  \steprel{3}{\geq}\frac{m}{2}-1+\frac{N+1}{4}
  \steprel{4}{\geq}\frac{N+1}{4},
\end{equation}
where \proofstep{1} uses $2^{\lfloor\log_2 j\rfloor}=B$, \proofstep{2} uses $\max\{0,t\}\geq t$ and $\lceil t\rceil\leq t+1$, \proofstep{3} uses $6B/5<3(N+1)/4$, and \proofstep{4} uses $m\geq64$. In both cases,
\begin{equation}
  \label{eq:focus-h-exponent}
  8P_j\eqsteprel{eq:focus-h-count}{\geq}\frac{8(j+4)}{5}
  \eqsteprel{eq:focus-h-index-size}{\geq}N.
\end{equation}
Combining these estimates gives
\begingroup
\postdisplaypenalty=10000
\begin{align*}
  \mathbb{E}[f(x^N)-f^\star]
  &\steprel{1}{\leq}\mathbb{E}[F(x^j)]\\
  &\eqsteprel{eq:focus-h-potential}{\leq}\mathbb{E}[V_j]\\
  &\eqsteprel{eq:focus-h-iterate}{\leq}\frac{250H_0R^2\sigma^4}{(q_{j-1}+1)^2}
  +V_0\prod_{k=0}^{j-1}\left(1-\frac{3}{q_k}\right)\\
  &\eqsteprel{eq:focus-h-product}{\leq}\frac{250H_0R^2\sigma^4}{(q_{j-1}+1)^2}
  +\left(1-\frac{3}{4m}\right)^{8P_j}V_0\\
  &\steprel{2}{\leq}\frac{4000H_0R^2\sigma^4}{(N+1)^2}+\left(1-\frac{3}{4m}\right)^N V_0\\
  &\steprel{3}{\leq}\frac{1000\pi^2d^2H_0R^2}{(N+1)^2}+\left(1-\frac{3}{4m}\right)^N\frac{3}{2}F_0,
\end{align*}
\endgroup
where \proofstep{1} uses $j\leq N$ and monotonicity from line~4 of Algorithm~\ref{alg:focus}, \proofstep{2} uses $q_{j-1}+1\geq(N+1)/4$ from~\eqref{eq:focus-h-previous-block}--\eqref{eq:focus-h-current-block} and $8P_j\geq N$ from~\eqref{eq:focus-h-exponent}, and \proofstep{3} uses $\sigma^2\leq\pi d/2$ from~\eqref{eq:focus-directional-norm} and $V_0=3F_0/2$ from~\eqref{eq:focus-h-potential} since $z^0=x^0$.

\proofheading{Oracle complexity.} For any desired accuracy $0<\varepsilon<F_0$, taking
\begin{equation*}
  N=\left\lceil\max\left\{
    \pi d\sqrt{\frac{4000H_0R^2}{\varepsilon}},
    \frac{4m}{3}\log\frac{2F_0}{\varepsilon}
  \right\}\right\rceil
\end{equation*}
in the convergence bound above yields
\begingroup
\postdisplaypenalty=10000
\begin{align*}
  \mathbb{E}[f(x^N)-f^\star]
  &\leq\frac{1000\pi^2d^2H_0R^2}{(N+1)^2}+\left(1-\frac{3}{4m}\right)^N\frac{3}{2}F_0\\
  &\steprel{1}{\leq}\frac{1000\pi^2d^2H_0R^2}{(N+1)^2}+\exp\left(-\frac{3N}{4m}\right)\frac{3}{2}F_0\\
  &\steprel{2}{\leq}\frac{\varepsilon}{4}+\frac{\varepsilon}{2F_0}\frac{3}{2}F_0\\
  &=\varepsilon,
\end{align*}
\endgroup
where \proofstep{1} uses $1-t\leq e^{-t}$, and \proofstep{2} follows from the choice of $N$. Moreover, using $\sigma^2\leq\pi d/2$ from~\eqref{eq:focus-directional-norm}, we obtain
\begin{align*}
  m&=\left\lceil\max\{64,160\sigma^2R\sqrt{H_1}\}\right\rceil\\
  &\leq65+80\pi d\sqrt{H_1R^2}.
\end{align*}
To account for the constant term, we distinguish two cases. If $R\leq r_1$, Assumption~\ref{ass:gap-dependent-smoothness} applied at $x=x^\star$ and $y=x^0$ gives
\begingroup
\postdisplaypenalty=10000
\begin{align*}
  F_0&\leq\langle\nabla f(x^\star),x^0-x^\star\rangle+(H_0+H_1F(x^\star))R^2\\
  &=H_0R^2,
\end{align*}
\endgroup
since $\nabla f(x^\star)=0$ and $F(x^\star)=0$. Consequently,
\begin{equation*}
  \log\frac{2F_0}{\varepsilon}
  \leq\sqrt{\frac{2F_0}{\varepsilon}}
  \leq\sqrt{\frac{2H_0R^2}{\varepsilon}},
\end{equation*}
where the first inequality uses $\log t\leq\sqrt{t}$ for $t\geq1$. Otherwise, $R>r_1$ implies
\begin{equation*}
  1<(2\sqrt{3}+\sqrt{6})\sqrt{H_1R^2}.
\end{equation*}
Combining both cases and recalling that each iteration of Algorithm~\ref{alg:focus} requires four comparisons, we obtain the following oracle complexity
\begin{equation*}
  T=4N=O\!\left(d\sqrt{\frac{H_0R^2}{\varepsilon}}+d\sqrt{H_1R^2}\log\frac{2F_0}{\varepsilon}\right).
\end{equation*}
For $0<\varepsilon\leq F_0/2$, the bound stated in Section~\ref{sec:gap-dependent-smoothness} follows from $\log(2F_0/\varepsilon)\leq2\log(F_0/\varepsilon)$. This completes the proof of Theorem~\ref{thm:focus-gap-dependent-smoothness}.
\end{proof}

\subsection{Proof of Theorem~\ref{thm:focus-gradient-dependent-smoothness}}
\label{app:focus-gradient-dependent-smoothness}

\begin{proof}[Proof of Theorem~\ref{thm:focus-gradient-dependent-smoothness}]
\setlength{\jot}{2pt}
If $R=0$, the initial point is already optimal and we return $x^0$. For $R>0$, we use the same potential as in the proofs of Theorems~\ref{thm:focus-standard-smoothness} and~\ref{thm:focus-gap-dependent-smoothness},
\begin{equation}
  \label{eq:focus-l-potential}
  V_k\coloneqq F(x^k)\left(1+\frac{\|z^k-x^\star\|^2}{2R^2}\right).
\end{equation}
We first verify that the two symmetric trial points $y^k\pm s_k\sigma u^k$ in line~4 and the auxiliary probe $w^k$ in line~7 of Algorithm~\ref{alg:focus} lie within distance $1/L_1$ of $y^k$, as required by Assumption~\ref{ass:gradient-dependent-smoothness}. By the parameter choices in Theorem~\ref{thm:focus-gradient-dependent-smoothness},
\begin{equation}
  \label{eq:focus-l-q-lower}
  q_k\geq\frac{m}{2}\geq32\max\{1,\sigma^2(L_1R)^{2/3}\}.
\end{equation}
Consequently,
\begingroup
\postdisplaypenalty=10000
\begin{align}
  L_1s_k\sigma^2
  &\steprel{1}{=}\frac{L_1\beta_k\lambda_k\sigma^2}{1-\beta_k}\notag\\
  &\steprel{2}{=}\frac{40L_1R\sigma^3}{(q_k-3)\sqrt{q_k}}\notag\\
  &\eqsteprel{eq:focus-l-q-lower}{\leq}\frac{40q_k}{32^{3/2}(q_k-3)}\notag\\
  &\eqsteprel{eq:focus-l-q-lower}{\leq}\frac{40}{29\sqrt{32}}\notag\\
  &\leq\frac14,
  \label{eq:focus-l-step}
\end{align}
\endgroup
where \proofstep{1} uses the definition of $s_k$ and \proofstep{2} substitutes $\beta_k=8/(q_k+5)$ and $\lambda_k=5R\sigma/\sqrt{q_k}$. For $L_1>0$, we therefore have
\begingroup
\postdisplaypenalty=10000
\begin{align}
  \|(y^k\pm s_k\sigma u^k)-y^k\|
  &\steprel{1}{=}s_k\sigma\notag\\
  &\steprel{2}{\leq}s_k\sigma^2\notag\\
  &\eqsteprel{eq:focus-l-step}{\leq}\frac{1}{4L_1}\notag\\
  &\leq\frac{1}{L_1},
  \label{eq:focus-l-trial-distance}
\end{align}
\endgroup
where \proofstep{1} uses $\|u^k\|=1$ and \proofstep{2} follows from $\sigma=(\mathbb{E}|u_1^k|)^{-1}\geq1$ by~\eqref{eq:focus-spherical-moment}. Similarly, for the auxiliary probe, we have
\begingroup
\postdisplaypenalty=10000
\begin{align}
  \|w^k-y^k\|
  &\steprel{1}{=}\left\|\delta_k\frac{A_k^{1/2}\widetilde p^k}{\|A_k^{1/2}\widetilde p^k\|}\right\|\notag\\
  &=\delta_k\notag\\
  &\steprel{2}{\leq}\min\left\{R,\frac{R\sigma^4}{640q_k^{5/2}}\right\}\notag\\
  &\eqsteprel{eq:focus-l-q-lower}{\leq}\min\left\{R,\frac{R}{640\cdot32^2\sqrt{q_k}(L_1R)^{4/3}}\right\}\notag\\
  &\steprel{3}{\leq}\frac{1}{L_1},
  \label{eq:focus-l-probe-distance}
\end{align}
\endgroup
where \proofstep{1} uses line~7 of Algorithm~\ref{alg:focus}, \proofstep{2} follows from the choice of $\delta_k$ in Theorem~\ref{thm:focus-standard-smoothness} and $\|A_k^{1/2}\|_{\mathrm{op}}\geq1$, and \proofstep{3} uses the first argument of the minimum when $L_1R\leq1$ and the second when $L_1R>1$. Both distance bounds hold trivially for $L_1=0$.

\proofheading{Expected decrease in the objective.} Applying Assumption~\ref{ass:gradient-dependent-smoothness} at $y^k$ to the two symmetric trial points gives
\begingroup
\postdisplaypenalty=10000
\begin{align}
  &\mathbb{E}_k[F(x^{k+1})]\notag\\
  &\steprel{1}{=}\mathbb{E}_k\left[\min\left\{F(x^k),F(y^k),F(y^k+s_k\sigma u^k),F(y^k-s_k\sigma u^k)\right\}\right]\notag\\
  &\steprel{2}{\leq}\mathbb{E}_k\left[\min\left\{F(y^k+s_k\sigma u^k),F(y^k-s_k\sigma u^k)\right\}\right]\notag\\
  &\steprel{3}{\leq}F(y^k)-s_k\sigma\mathbb{E}_k|\langle\nabla f(y^k),u^k\rangle|
  +\frac{L_0+L_1\|\nabla f(y^k)\|}{2}s_k^2\sigma^2\notag\\
  &\eqsteprel{eq:focus-spherical-moment}{=}F(y^k)-s_k\|\nabla f(y^k)\|+\frac{L_0+L_1\|\nabla f(y^k)\|}{2}s_k^2\sigma^2\notag\\
  &=F(y^k)-\left(1-\frac{L_1s_k\sigma^2}{2}\right)s_k\|\nabla f(y^k)\|+\frac{L_0s_k^2\sigma^2}{2}\notag\\
  &\eqsteprel{eq:focus-l-step}{\leq}F(y^k)-\frac78s_k\|\nabla f(y^k)\|+\frac{L_0s_k^2\sigma^2}{2}\notag\\
  &\steprel{4}{\leq}F(x^k)-\langle\nabla f(y^k),x^k-y^k\rangle-\frac78s_k\|\nabla f(y^k)\|+\frac{L_0s_k^2\sigma^2}{2}\notag\\
  &\steprel{5}{=}F(x^k)-\frac{s_k}{\lambda_k}\left(\langle\nabla f(y^k),y^k-z^k\rangle+\frac78\lambda_k\|\nabla f(y^k)\|\right)
  +\frac{L_0s_k^2\sigma^2}{2},
  \label{eq:focus-l-main-descent}
\end{align}
\endgroup
where \proofstep{1} follows from line~4 of Algorithm~\ref{alg:focus}, \proofstep{2} restricts the minimum to the two symmetric trials, \proofstep{3} uses Assumption~\ref{ass:gradient-dependent-smoothness} together with~\eqref{eq:focus-l-trial-distance} and $\min\{a+b,a-b\}=a-|b|$, \proofstep{4} applies Assumption~\ref{ass:convexity}, and \proofstep{5} uses $x^k-y^k=\frac{\beta_k}{1-\beta_k}(y^k-z^k)=\frac{s_k}{\lambda_k}(y^k-z^k)$.

The other two candidates give the same monotonicity bound as in the proof of Theorem~\ref{thm:focus-standard-smoothness}. Since $F(x^k)-\mathbb{E}_k[F(x^{k+1})]\geq0$, rearranging the two bounds and taking positive parts gives
\begin{equation}
  \label{eq:focus-l-positive-projection}
  \bigl(\langle\nabla f(y^k),y^k-z^k\rangle\bigr)_+
  \eqsteprel{eq:focus-monotone-descent}{\leq}\frac{\lambda_k}{s_k}\left(F(x^k)-\mathbb{E}_k[F(x^{k+1})]\right)
\end{equation}
and
\begin{equation}
  \label{eq:focus-l-positive-sum}
  \left(\langle\nabla f(y^k),y^k-z^k\rangle+\frac78\lambda_k\|\nabla f(y^k)\|\right)_+
  \eqsteprel{eq:focus-l-main-descent}{\leq}\frac{\lambda_k}{s_k}\left(F(x^k)-\mathbb{E}_k[F(x^{k+1})]\right)
  +\frac{L_0\lambda_ks_k\sigma^2}{2}.
\end{equation}

\proofheading{Controlling the bias of the directional estimate.} If $\nabla f(y^k)=0$, then $y^k$ is a global minimizer by convexity, so line~4 gives $V_{k+1}=0$. Otherwise,
\begingroup
\postdisplaypenalty=10000
\begin{align}
  0&\steprel{1}{\leq}f(w^k)-f(y^k)-\langle\nabla f(y^k),w^k-y^k\rangle\notag\\
  &\steprel{2}{\leq}\frac{L_0+L_1\|\nabla f(y^k)\|}{2}\|w^k-y^k\|^2\notag\\
  &\eqsteprel{eq:focus-l-probe-distance}{=}\frac{L_0+L_1\|\nabla f(y^k)\|}{2}\delta_k^2,
  \label{eq:focus-l-remainder}
\end{align}
\endgroup
where \proofstep{1} follows from Assumption~\ref{ass:convexity} and \proofstep{2} applies Assumption~\ref{ass:gradient-dependent-smoothness} using~\eqref{eq:focus-l-probe-distance}. As in the proof of Theorem~\ref{thm:focus-gap-dependent-smoothness}, we use the fact that the proof of Lemma~\ref{lem:focus-directional-estimate} requires smoothness only in step~\proofstep{5} of~\eqref{eq:focus-sign-disagreement}. Replacing $L$ there by $L_0+L_1\|\nabla f(y^k)\|$ using~\eqref{eq:focus-l-remainder} leaves~\eqref{eq:focus-directional-norm} unchanged and gives
\begin{equation}
  \label{eq:focus-l-directional-bias}
  \left\|\mathbb{E}_k[\widehat g^k]-\frac{\nabla f(y^k)}{\|A_k^{1/2}\nabla f(y^k)\|}\right\|
  \leq\frac{\sigma\delta_k\|A_k^{1/2}\|_{\mathrm{op}}(L_0+L_1\|\nabla f(y^k)\|)}{\|\nabla f(y^k)\|}.
\end{equation}
Consequently, the contribution of the bias to the potential satisfies
\begingroup
\postdisplaypenalty=10000
\begin{align}
  &\frac{\eta_k}{R^2}\mathbb{E}_k[F(x^{k+1})]\left|\left\langle\mathbb{E}_k[\widehat g^k]-\frac{\nabla f(y^k)}{\|A_k^{1/2}\nabla f(y^k)\|},z^k-x^\star\right\rangle\right|\notag\\
  &\steprel{1}{\leq}\frac{\eta_k}{R^2}\mathbb{E}_k[F(x^{k+1})]\left\|\mathbb{E}_k[\widehat g^k]-\frac{\nabla f(y^k)}{\|A_k^{1/2}\nabla f(y^k)\|}\right\|\|z^k-x^\star\|\notag\\
  &\eqsteprel{eq:focus-l-directional-bias}{\leq}\frac{\eta_k\sigma\delta_k\|A_k^{1/2}\|_{\mathrm{op}}}{R^2}
  \left(\frac{L_0\mathbb{E}_k[F(x^{k+1})]}{\|\nabla f(y^k)\|}+L_1\mathbb{E}_k[F(x^{k+1})]\right)\|z^k-x^\star\|\notag\\
  &\eqsteprel{eq:focus-h-gap-gradient}{\leq}\frac{\eta_k\sigma\delta_k\|A_k^{1/2}\|_{\mathrm{op}}}{R^2}
  \left(L_0\|y^k-x^\star\|+L_1\mathbb{E}_k[F(x^{k+1})]\right)\|z^k-x^\star\|\notag\\
  &\steprel{2}{\leq}\frac{2\delta_k\|A_k^{1/2}\|_{\mathrm{op}}}{R\sqrt{q_k}}
  \left(L_0+\frac{L_1}{R}\mathbb{E}_k[F(x^{k+1})]\right)(R+\|y^k-x^0\|)(R+\|z^k-x^0\|)\notag\\
  &\steprel{3}{\leq}\frac{2}{R\sqrt{q_k}}\left(L_0+\frac{L_1}{R}\mathbb{E}_k[F(x^{k+1})]\right)
  \frac{R^3\sigma^4}{640q_k^{5/2}}\notag\\
  &=\frac{L_0R^2\sigma^4}{320q_k^3}+\frac{L_1R\sigma^4}{320q_k^3}\mathbb{E}_k[F(x^{k+1})],
  \label{eq:focus-l-bias-expansion}
\end{align}
\endgroup
where \proofstep{1} uses Cauchy--Schwarz, \proofstep{2} substitutes $\eta_k=2R/(\sigma\sqrt{q_k})$ and uses the triangle inequality together with $R+\|y^k-x^0\|\geq R$, and \proofstep{3} applies the second argument of the minimum defining $\delta_k$ in Theorem~\ref{thm:focus-standard-smoothness}.

To control the second term in~\eqref{eq:focus-l-bias-expansion}, we distinguish two cases. If $L_1R\leq1$, then
\begingroup
\postdisplaypenalty=10000
\begin{align}
  \mathbb{E}_k[F(x^{k+1})]
  &\steprel{1}{\leq}F_0\notag\\
  &\steprel{2}{\leq}\langle\nabla f(x^\star),x^0-x^\star\rangle+\frac{L_0+L_1\|\nabla f(x^\star)\|}{2}R^2\notag\\
  &\steprel{3}{=}\frac{L_0R^2}{2},
  \label{eq:focus-l-small-radius}
\end{align}
\endgroup
where \proofstep{1} uses monotonicity from line~4 of Algorithm~\ref{alg:focus}, \proofstep{2} applies Assumption~\ref{ass:gradient-dependent-smoothness} at $x^\star$ since $R\leq1/L_1$, and \proofstep{3} uses $\nabla f(x^\star)=0$. If $L_1R>1$, then
\begin{equation}
  \label{eq:focus-l-large-radius}
  \frac{L_1R\sigma^4}{q_k^2}
  \eqsteprel{eq:focus-l-q-lower}{\leq}\frac{1}{32^2(L_1R)^{1/3}}
  \leq\frac{1}{1024}.
\end{equation}
Combining~\eqref{eq:focus-l-bias-expansion}--\eqref{eq:focus-l-large-radius}, we obtain in both cases
\begin{align}
  &\frac{\eta_k}{R^2}\mathbb{E}_k[F(x^{k+1})]\left|\left\langle\mathbb{E}_k[\widehat g^k]-\frac{\nabla f(y^k)}{\|A_k^{1/2}\nabla f(y^k)\|},z^k-x^\star\right\rangle\right|\notag\\
  &\overset{\text{\eqref{eq:focus-l-small-radius}, \eqref{eq:focus-l-large-radius}}}{\leq}
  \frac{L_0R^2\sigma^4}{320q_k^3}+
  \begin{cases}
    \dfrac{L_0R^2\sigma^4}{640q_k^3}, & L_1R\leq1,\\[5pt]
    \dfrac{\mathbb{E}_k[F(x^{k+1})]}{320\cdot1024q_k}, & L_1R>1,
  \end{cases}\notag\\
  &\leq\frac{L_0R^2\sigma^4}{160q_k^3}+\frac{\mathbb{E}_k[F(x^{k+1})]}{160q_k}.
  \label{eq:focus-l-weighted-bias}
\end{align}

\proofheading{Main recursion.} Expanding the potential as in~\eqref{eq:focus-h-potential-expansion}, we obtain
\begingroup
\postdisplaypenalty=10000
\begin{align}
  \mathbb{E}_k[V_{k+1}]
  &\eqsteprel{eq:focus-l-potential}{=}\mathbb{E}_k\left[F(x^{k+1})\left(1+\frac{\|z^{k+1}-x^\star\|^2}{2R^2}\right)\right]\notag\\
  &\steprel{1}{=}\mathbb{E}_k[F(x^{k+1})]\left(1+\frac{\mathbb{E}_k\|z^{k+1}-x^\star\|^2}{2R^2}\right)\notag\\
  &\steprel{2}{\leq}\mathbb{E}_k[F(x^{k+1})]\left(1+\frac{1-\gamma_k}{2R^2}\mathbb{E}_k\|z^k-x^\star-\eta_k\widehat g^k\|^2+\frac{\gamma_k}{2}\right)\notag\\
  &\steprel{3}{\leq}\mathbb{E}_k[F(x^{k+1})]\Bigg(1+\frac{(1-\gamma_k)\|z^k-x^\star\|^2}{2R^2}+\frac{\gamma_k}{2}
  +\frac{(1-\gamma_k)\eta_k^2\sigma^2}{2R^2}\notag\\
  &\hspace{8em}{}-\frac{(1-\gamma_k)\eta_k}{R^2}\langle\mathbb{E}_k[\widehat g^k],z^k-x^\star\rangle\Bigg)\notag\\
  &\steprel{4}{\leq}(1-\gamma_k)V_k-(1-\gamma_k)(F(x^k)-\mathbb{E}_k[F(x^{k+1})])\notag\\
  &\quad{}+\mathbb{E}_k[F(x^{k+1})]\left(\frac{3\gamma_k}{2}+\frac{(1-\gamma_k)\eta_k^2\sigma^2}{2R^2}
  -\frac{(1-\gamma_k)\eta_k}{R^2}\langle\mathbb{E}_k[\widehat g^k],z^k-x^\star\rangle\right)\notag\\
  &\eqsteprel{eq:focus-l-weighted-bias}{\leq}(1-\gamma_k)V_k-(1-\gamma_k)(F(x^k)-\mathbb{E}_k[F(x^{k+1})])\notag\\
  &\quad{}+\mathbb{E}_k[F(x^{k+1})]\left(\frac{3\gamma_k}{2}+\frac{(1-\gamma_k)\eta_k^2\sigma^2}{2R^2}
  -\frac{(1-\gamma_k)\eta_k\langle\nabla f(y^k),z^k-x^\star\rangle}{R^2\|A_k^{1/2}\nabla f(y^k)\|}\right)\notag\\
  &\quad{}+\frac{L_0R^2\sigma^4}{160q_k^3}+\frac{\mathbb{E}_k[F(x^{k+1})]}{160q_k}\notag\\
  &\steprel{5}{=}(1-\gamma_k)V_k-(1-\gamma_k)(F(x^k)-\mathbb{E}_k[F(x^{k+1})])\notag\\
  &\quad{}+\frac{1-\gamma_k}{q_k}\mathbb{E}_k[F(x^{k+1})]\left(2+\frac{9/2+1/160}{1-\gamma_k}
  -\frac{10\langle\nabla f(y^k),z^k-x^\star\rangle}{\lambda_k\|A_k^{1/2}\nabla f(y^k)\|}\right)
  +\frac{L_0R^2\sigma^4}{160q_k^3},
  \label{eq:focus-l-potential-expansion}
\end{align}
\endgroup
where \proofstep{1} uses conditional independence, since $F(x^{k+1})$ depends only on $u^k$ and $z^{k+1}$ only on $p^k$ given the history before line~3 of Algorithm~\ref{alg:focus}. In \proofstep{2}, we apply convexity of the squared norm to line~9 and use $\|x^0-x^\star\|=R$. Next, \proofstep{3} expands the square and uses~\eqref{eq:focus-directional-norm}, and \proofstep{4} bounds $\mathbb{E}_k[F(x^{k+1})]\|z^k-x^\star\|^2$ by $F(x^k)\|z^k-x^\star\|^2$. The bias bound~\eqref{eq:focus-l-weighted-bias} enters with a factor $1-\gamma_k\leq1$. Finally, \proofstep{5} uses $q_k\gamma_k=3$, $q_k\eta_k^2\sigma^2/(2R^2)=2$, and $q_k\eta_k\lambda_k/R^2=10$.

Since $q_k\geq32$ by~\eqref{eq:focus-l-q-lower}, we have
\begin{align}
  2+\frac{9/2+1/160}{1-\gamma_k}
  &=6.5+\frac{1}{160}+\frac{3(9/2+1/160)}{q_k-3}\notag\\
  &\eqsteprel{eq:focus-l-q-lower}{\leq}6.5+\frac{1}{160}+\frac{3\cdot32(9/2+1/160)}{29q_k}\notag\\
  &\leq6.51+\frac{15}{q_k}\notag\\
  &\eqsteprel{eq:focus-l-q-lower}{\leq}6.55+\frac{14}{q_k}\notag\\
  &\eqsteprel{eq:focus-l-q-lower}{\leq}7.
  \label{eq:focus-l-coefficient}
\end{align}
The main difference from the proof of Theorem~\ref{thm:focus-standard-smoothness} is the factor $7/8$ in~\eqref{eq:focus-l-positive-sum}. To compensate for this factor, we strengthen the convexity bound used in step~\proofstep{6} of~\eqref{eq:focus-potential-recursion} by exploiting Assumption~\ref{ass:gradient-dependent-smoothness} at the minimizer.

\proofheading{Case 1.} Suppose that $\|\nabla f(y^k)\|\leq L_0s_k\sigma^2/2$. In this case, the argument in step~\proofstep{6} of~\eqref{eq:focus-potential-recursion} gives
\begingroup
\small
\setlength{\jot}{1pt}
\begingroup
\postdisplaypenalty=10000
\begin{align}
  &\mathbb{E}_k[F(x^{k+1})]\left(2+\frac{9/2+1/160}{1-\gamma_k}
  -\frac{10\langle\nabla f(y^k),z^k-x^\star\rangle}{\lambda_k\|A_k^{1/2}\nabla f(y^k)\|}\right)\notag\\
  &\eqsteprel{eq:focus-l-coefficient}{\leq}\mathbb{E}_k[F(x^{k+1})]\left(7-\frac{10\langle\nabla f(y^k),z^k-x^\star\rangle}{\lambda_k\|A_k^{1/2}\nabla f(y^k)\|}\right)\notag\\
  &\steprel{1}{\leq}6\bigl(\langle\nabla f(y^k),y^k-z^k\rangle\bigr)_++\frac{49}{40}\left(\langle\nabla f(y^k),y^k-z^k\rangle+\lambda_k\|\nabla f(y^k)\|\right)_+\notag\\
  &\steprel{2}{\leq}\frac{289}{40}\bigl(\langle\nabla f(y^k),y^k-z^k\rangle\bigr)_++\frac{49}{40}\lambda_k\|\nabla f(y^k)\|\notag\\
  &\steprel{3}{\leq}\frac{289}{40}\frac{\lambda_k}{s_k}\left(F(x^k)-\mathbb{E}_k[F(x^{k+1})]\right)+\frac{49}{80}L_0\lambda_ks_k\sigma^2\notag\\
  &\leq7.5\frac{\lambda_k}{s_k}\left(F(x^k)-\mathbb{E}_k[F(x^{k+1})]\right)+0.62L_0\lambda_ks_k\sigma^2,
  \label{eq:focus-l-small-gradient}
\end{align}
\endgroup
\endgroup
where \proofstep{1} follows from step~\proofstep{6} of~\eqref{eq:focus-potential-recursion}, which uses only convexity, the bound~\eqref{eq:focus-h-gap-gradient}, and the rank-one structure of $A_k$. Next, \proofstep{2} uses $(u+v)_+\leq(u)_++v$ for $v\geq0$, and \proofstep{3} applies~\eqref{eq:focus-l-positive-projection} and the condition of Case~1.

\proofheading{Case 2.} Suppose that $\|\nabla f(y^k)\|>L_0s_k\sigma^2/2$. For any $0\leq t\leq1/L_1$, we have
\begingroup
\postdisplaypenalty=10000
\begin{align}
  &F(y^k)+\left\langle\nabla f(y^k),x^\star+t\frac{\nabla f(y^k)}{\|\nabla f(y^k)\|}-y^k\right\rangle\notag\\
  &\steprel{1}{\leq}F\left(x^\star+t\frac{\nabla f(y^k)}{\|\nabla f(y^k)\|}\right)\notag\\
  &\steprel{2}{\leq}F(x^\star)+t\left\langle\nabla f(x^\star),\frac{\nabla f(y^k)}{\|\nabla f(y^k)\|}\right\rangle
  +\frac{L_0+L_1\|\nabla f(x^\star)\|}{2}t^2\notag\\
  &\steprel{3}{=}\frac{L_0t^2}{2},
  \label{eq:focus-l-minimizer-test}
\end{align}
\endgroup
where \proofstep{1} applies Assumption~\ref{ass:convexity} at $y^k$, \proofstep{2} applies Assumption~\ref{ass:gradient-dependent-smoothness} at $x^\star$, and \proofstep{3} uses $F(x^\star)=0$ and $\nabla f(x^\star)=0$.

Choosing $t=s_k\sigma^2/2$, which is admissible by~\eqref{eq:focus-l-step}, and rearranging~\eqref{eq:focus-l-minimizer-test}, we obtain
\begingroup
\postdisplaypenalty=10000
\begin{align}
  \langle\nabla f(y^k),y^k-x^\star\rangle
  &\eqsteprel{eq:focus-l-minimizer-test}{\geq}F(y^k)+\frac{s_k\sigma^2}{2}\|\nabla f(y^k)\|-\frac{L_0s_k^2\sigma^4}{8}\notag\\
  &\steprel{1}{\geq}F(y^k)+\frac{s_k\sigma^2}{4}\|\nabla f(y^k)\|\notag\\
  &\steprel{2}{=}F(y^k)+\frac{2\sigma^2\lambda_k}{q_k-3}\|\nabla f(y^k)\|\notag\\
  &\steprel{3}{\geq}F(y^k)+\frac{2\lambda_k}{q_k}\|\nabla f(y^k)\|\notag\\
  &\eqsteprel{eq:focus-h-gap-gradient}{\geq}\mathbb{E}_k[F(x^{k+1})]+\frac{2\lambda_k}{q_k}\|\nabla f(y^k)\|,
  \label{eq:focus-l-strengthened-convexity}
\end{align}
\endgroup
where \proofstep{1} uses the condition of Case~2, \proofstep{2} substitutes $s_k=8\lambda_k/(q_k-3)$, and \proofstep{3} uses $\sigma^2\geq1$.

The additional term in~\eqref{eq:focus-l-strengthened-convexity} offsets $14/q_k$ in~\eqref{eq:focus-l-coefficient} through the rank-one identity~\eqref{eq:focus-h-geometry}. More precisely, we have
\begingroup
\postdisplaypenalty=10000
\begin{align}
  &\left(\left(6.55+\frac{14}{q_k}\right)\lambda_k\|A_k^{1/2}\nabla f(y^k)\|+10\langle\nabla f(y^k),y^k-z^k\rangle-\frac{20\lambda_k}{q_k}\|\nabla f(y^k)\|\right)_+\notag\\
  &\steprel{1}{\leq}\left(6.55\lambda_k\|A_k^{1/2}\nabla f(y^k)\|+10\langle\nabla f(y^k),y^k-z^k\rangle+0.5\bigl(\langle\nabla f(y^k),y^k-z^k\rangle\bigr)_+\right)_+,
  \label{eq:focus-l-absorption}
\end{align}
\endgroup
where \proofstep{1} follows from~\eqref{eq:focus-h-geometry}. If $\langle\nabla f(y^k),y^k-z^k\rangle<-\lambda_k\|\nabla f(y^k)\|$, then $\lambda_k\|A_k^{1/2}\nabla f(y^k)\|\leq\sqrt{2}|\langle\nabla f(y^k),y^k-z^k\rangle|$, so the left-hand side is zero since $6.55+14/q_k\leq7$ and $7\sqrt{2}\leq10$. Otherwise, $\lambda_k\|A_k^{1/2}\nabla f(y^k)\|\leq\sqrt{2}\lambda_k\|\nabla f(y^k)\|+\bigl(\langle\nabla f(y^k),y^k-z^k\rangle\bigr)_+$, and the claim follows from $14\sqrt{2}\leq20$ and $14/q_k\leq0.5$.

We next adapt the geometric bound used in step~\proofstep{6}(iv) of~\eqref{eq:focus-potential-recursion} to the factor $7/8$ in~\eqref{eq:focus-l-positive-sum}. By~\eqref{eq:focus-h-geometry},
\begingroup
\postdisplaypenalty=10000
\begin{align}
  &\lambda_k\|A_k^{1/2}\nabla f(y^k)\|\notag\\
  &\eqsteprel{eq:focus-h-geometry}{=}\sqrt{\lambda_k^2\|\nabla f(y^k)\|^2+\langle\nabla f(y^k),y^k-z^k\rangle^2}\notag\\
  &\steprel{1}{\leq}\frac87\left(\langle\nabla f(y^k),y^k-z^k\rangle+\frac78\lambda_k\|\nabla f(y^k)\|\right)_++\frac{\sqrt{113}}7\bigl(\langle\nabla f(y^k),z^k-y^k\rangle\bigr)_+,
  \label{eq:focus-l-geometry}
\end{align}
\endgroup
where \proofstep{1} applies the elementary inequality $\sqrt{1+t^2}\leq\frac87(t+7/8)_++\frac{\sqrt{113}}7(-t)_+$ to $t=\langle\nabla f(y^k),y^k-z^k\rangle/(\lambda_k\|\nabla f(y^k)\|)$. For $t\geq0$, this follows from $\sqrt{1+t^2}\leq1+t$. For $t\leq-7/8$, it follows from $1\leq64t^2/49$. On the remaining interval $[-7/8,0]$, convexity of $t\mapsto\sqrt{1+t^2}$ bounds it by the line segment joining its values at the endpoints.

Consequently,
\begingroup
\postdisplaypenalty=10000
\begin{align}
  &\left(6.55\lambda_k\|A_k^{1/2}\nabla f(y^k)\|+10\langle\nabla f(y^k),y^k-z^k\rangle+0.5\bigl(\langle\nabla f(y^k),y^k-z^k\rangle\bigr)_+\right)_+\notag\\
  &\eqsteprel{eq:focus-l-geometry}{\leq}\frac{8\cdot6.55}{7}\left(\langle\nabla f(y^k),y^k-z^k\rangle+\frac78\lambda_k\|\nabla f(y^k)\|\right)_++10.5\bigl(\langle\nabla f(y^k),y^k-z^k\rangle\bigr)_+\notag\\
  &\steprel{1}{\leq}7.5\left(\langle\nabla f(y^k),y^k-z^k\rangle+\frac78\lambda_k\|\nabla f(y^k)\|\right)_++10.5\bigl(\langle\nabla f(y^k),y^k-z^k\rangle\bigr)_+,
  \label{eq:focus-l-positive-numerator}
\end{align}
\endgroup
where the first inequality also uses $6.55\sqrt{113}/7\leq10$ and $t=(t)_+-(-t)_+$, and \proofstep{1} uses $8\cdot6.55/7\leq7.5$.

We now establish the counterpart of~\eqref{eq:focus-l-small-gradient} in Case~2. Combining~\eqref{eq:focus-l-strengthened-convexity}--\eqref{eq:focus-l-positive-numerator} and completing the square with respect to $\mathbb{E}_k[F(x^{k+1})]$, we obtain
\begingroup
\small
\setlength{\jot}{1pt}
\begingroup
\postdisplaypenalty=10000
\begin{align}
  &\mathbb{E}_k[F(x^{k+1})]\left(2+\frac{9/2+1/160}{1-\gamma_k}
  -\frac{10\langle\nabla f(y^k),z^k-x^\star\rangle}{\lambda_k\|A_k^{1/2}\nabla f(y^k)\|}\right)\notag\\
  &\steprel{1}{\leq}\mathbb{E}_k[F(x^{k+1})]\left(6.55+\frac{14}{q_k}
  +\frac{10\langle\nabla f(y^k),y^k-z^k\rangle-10\mathbb{E}_k[F(x^{k+1})]-\frac{20\lambda_k}{q_k}\|\nabla f(y^k)\|}{\lambda_k\|A_k^{1/2}\nabla f(y^k)\|}\right)\notag\\
  &\steprel{2}{\leq}\frac{\left(\left(6.55+\frac{14}{q_k}\right)\lambda_k\|A_k^{1/2}\nabla f(y^k)\|+10\langle\nabla f(y^k),y^k-z^k\rangle-\frac{20\lambda_k}{q_k}\|\nabla f(y^k)\|\right)_+^2}{40\lambda_k\|A_k^{1/2}\nabla f(y^k)\|}\notag\\
  &\eqsteprel{eq:focus-l-absorption}{\leq}\frac{\left(6.55\lambda_k\|A_k^{1/2}\nabla f(y^k)\|+10\langle\nabla f(y^k),y^k-z^k\rangle+0.5\bigl(\langle\nabla f(y^k),y^k-z^k\rangle\bigr)_+\right)_+^2}{40\lambda_k\|A_k^{1/2}\nabla f(y^k)\|}\notag\\
  &\steprel{3}{\leq}\frac{6.55}{40}\left(6.55\lambda_k\|A_k^{1/2}\nabla f(y^k)\|+10\langle\nabla f(y^k),y^k-z^k\rangle+0.5\bigl(\langle\nabla f(y^k),y^k-z^k\rangle\bigr)_+\right)_+\notag\\
  &\quad{}+\frac{10.5\cdot17.05}{40}\bigl(\langle\nabla f(y^k),y^k-z^k\rangle\bigr)_+\notag\\
  &\eqsteprel{eq:focus-l-positive-numerator}{\leq}\frac{6.55\cdot7.5}{40}\left(\langle\nabla f(y^k),y^k-z^k\rangle+\frac78\lambda_k\|\nabla f(y^k)\|\right)_+
  +\frac{10.5(6.55+17.05)}{40}\bigl(\langle\nabla f(y^k),y^k-z^k\rangle\bigr)_+\notag\\
  &\steprel{4}{\leq}1.24\left(\langle\nabla f(y^k),y^k-z^k\rangle+\frac78\lambda_k\|\nabla f(y^k)\|\right)_++6.2\bigl(\langle\nabla f(y^k),y^k-z^k\rangle\bigr)_+\notag\\
  &\overset{\text{\eqref{eq:focus-l-positive-projection}, \eqref{eq:focus-l-positive-sum}}}{\leq}
  7.44\frac{\lambda_k}{s_k}\left(F(x^k)-\mathbb{E}_k[F(x^{k+1})]\right)+0.62L_0\lambda_ks_k\sigma^2\notag\\
  &\leq7.5\frac{\lambda_k}{s_k}\left(F(x^k)-\mathbb{E}_k[F(x^{k+1})]\right)+0.62L_0\lambda_ks_k\sigma^2,
  \label{eq:focus-l-large-gradient}
\end{align}
\endgroup
\endgroup
where \proofstep{1} combines~\eqref{eq:focus-l-coefficient} and~\eqref{eq:focus-l-strengthened-convexity} with the identity $\langle\nabla f(y^k),z^k-x^\star\rangle=\langle\nabla f(y^k),y^k-x^\star\rangle-\langle\nabla f(y^k),y^k-z^k\rangle$, and \proofstep{2} uses $t(v-10t)\leq(v)_+^2/40$ for $t\geq0$. In \proofstep{3}, we use $(v)_+^2=v(v)_+$ and $|\langle\nabla f(y^k),y^k-z^k\rangle|\leq\lambda_k\|A_k^{1/2}\nabla f(y^k)\|$ from~\eqref{eq:focus-h-geometry}, so the positive part in the numerator is at most $17.05\lambda_k\|A_k^{1/2}\nabla f(y^k)\|$. Finally, \proofstep{4} uses $6.55\cdot7.5/40\leq1.24$ and $10.5(6.55+17.05)/40\leq6.2$.

Substituting~\eqref{eq:focus-l-small-gradient} and~\eqref{eq:focus-l-large-gradient} into~\eqref{eq:focus-l-potential-expansion}, we obtain in both cases
\begingroup
\postdisplaypenalty=10000
\begin{align}
  \mathbb{E}_k[V_{k+1}]
  &\overset{\text{\eqref{eq:focus-l-small-gradient}, \eqref{eq:focus-l-large-gradient}}}{\leq}(1-\gamma_k)V_k-(1-\gamma_k)(F(x^k)-\mathbb{E}_k[F(x^{k+1})])\notag\\
  &\quad{}+\frac{1-\gamma_k}{q_k}\left(7.5\frac{\lambda_k}{s_k}(F(x^k)-\mathbb{E}_k[F(x^{k+1})])+0.62L_0\lambda_ks_k\sigma^2\right)
  +\frac{L_0R^2\sigma^4}{160q_k^3}\notag\\
  &\steprel{1}{=}(1-\gamma_k)V_k-(1-\gamma_k)\left(1-\frac{7.5(q_k-3)}{8q_k}\right)(F(x^k)-\mathbb{E}_k[F(x^{k+1})])\notag\\
  &\quad{}+\frac{0.62(1-\gamma_k)}{q_k}L_0\lambda_ks_k\sigma^2+\frac{L_0R^2\sigma^4}{160q_k^3}\notag\\
  &\steprel{2}{\leq}(1-\gamma_k)V_k+\frac{0.62(1-\gamma_k)}{q_k}L_0\lambda_ks_k\sigma^2+\frac{L_0R^2\sigma^4}{160q_k^3}\notag\\
  &\steprel{3}{=}\left(1-\frac{3}{q_k}\right)V_k+\left(124+\frac{1}{160}\right)\frac{L_0R^2\sigma^4}{q_k^3}\notag\\
  &\steprel{4}{\leq}\left(1-\frac{3}{q_k}\right)V_k+\frac{125L_0R^2\sigma^4}{q_k^3},
  \label{eq:focus-l-recursion}
\end{align}
\endgroup
where \proofstep{1} uses $\lambda_k/s_k=(q_k-3)/8$, \proofstep{2} uses $7.5(q_k-3)/(8q_k)<1$ and $\mathbb{E}_k[F(x^{k+1})]\leq F(x^k)$, \proofstep{3} substitutes $1-\gamma_k=(q_k-3)/q_k$ and $\lambda_ks_k\sigma^2=200R^2\sigma^4/(q_k(q_k-3))$, and \proofstep{4} uses $124+1/160\leq125$. This recursion also holds when $\nabla f(y^k)=0$, since then $V_{k+1}=0$.

\proofheading{Final convergence bound.} The recursion in~\eqref{eq:focus-l-recursion} has the same form as~\eqref{eq:focus-h-recursion}, with $250H_0$ replaced by $125L_0$. Since the parameter schedule in Theorem~\ref{thm:focus-gradient-dependent-smoothness} differs from that in Theorem~\ref{thm:focus-gap-dependent-smoothness} only through the choice of $m\geq64$, the argument in~\eqref{eq:focus-h-q-growth}--\eqref{eq:focus-h-iterate} applies directly. Taking full expectations and iterating~\eqref{eq:focus-l-recursion}, we obtain, for every $j\geq1$,
\begin{equation}
  \label{eq:focus-l-iterate}
  \mathbb{E}[V_j]\leq\frac{125L_0R^2\sigma^4}{(q_{j-1}+1)^2}
  +V_0\prod_{k=0}^{j-1}\left(1-\frac{3}{q_k}\right).
\end{equation}
For $N=0$, the result follows from $F(x^0)=F_0$. For $N\geq1$, choosing $j$ as in~\eqref{eq:focus-h-index} and applying~\eqref{eq:focus-h-count}--\eqref{eq:focus-h-exponent}, we conclude that
\begingroup
\postdisplaypenalty=10000
\begin{align*}
  \mathbb{E}[f(x^N)-f^\star]
  &\steprel{1}{\leq}\mathbb{E}[F(x^j)]\\
  &\eqsteprel{eq:focus-l-potential}{\leq}\mathbb{E}[V_j]\\
  &\eqsteprel{eq:focus-l-iterate}{\leq}\frac{125L_0R^2\sigma^4}{(q_{j-1}+1)^2}
  +V_0\prod_{k=0}^{j-1}\left(1-\frac{3}{q_k}\right)\\
  &\eqsteprel{eq:focus-h-product}{\leq}\frac{125L_0R^2\sigma^4}{(q_{j-1}+1)^2}
  +\left(1-\frac{3}{4m}\right)^{8P_j}V_0\\
  &\steprel{2}{\leq}\frac{2000L_0R^2\sigma^4}{(N+1)^2}+\left(1-\frac{3}{4m}\right)^N V_0\\
  &\steprel{3}{\leq}\frac{500\pi^2d^2L_0R^2}{(N+1)^2}+\left(1-\frac{3}{4m}\right)^N\frac{3}{2}F_0,
\end{align*}
\endgroup
where \proofstep{1} uses $j\leq N$ and monotonicity from line~4 of Algorithm~\ref{alg:focus}, \proofstep{2} uses $q_{j-1}+1\geq(N+1)/4$ from~\eqref{eq:focus-h-previous-block}--\eqref{eq:focus-h-current-block} and $8P_j\geq N$ from~\eqref{eq:focus-h-exponent}, and \proofstep{3} uses $\sigma^2\leq\pi d/2$ from~\eqref{eq:focus-directional-norm} and $V_0=3F_0/2$ from~\eqref{eq:focus-l-potential} since $z^0=x^0$.

\proofheading{Oracle complexity.} For any desired accuracy $0<\varepsilon<F_0$, taking
\begin{equation*}
  N=\left\lceil\max\left\{
    \pi d\sqrt{\frac{2000L_0R^2}{\varepsilon}},
    \frac{4m}{3}\log\frac{2F_0}{\varepsilon}
  \right\}\right\rceil
\end{equation*}
in the convergence bound above yields
\begingroup
\postdisplaypenalty=10000
\begin{align*}
  \mathbb{E}[f(x^N)-f^\star]
  &\leq\frac{500\pi^2d^2L_0R^2}{(N+1)^2}+\left(1-\frac{3}{4m}\right)^N\frac{3}{2}F_0\\
  &\steprel{1}{\leq}\frac{500\pi^2d^2L_0R^2}{(N+1)^2}+\exp\left(-\frac{3N}{4m}\right)\frac{3}{2}F_0\\
  &\steprel{2}{\leq}\frac{\varepsilon}{4}+\frac{\varepsilon}{2F_0}\frac{3}{2}F_0\\
  &=\varepsilon,
\end{align*}
\endgroup
where \proofstep{1} uses $1-t\leq e^{-t}$, and \proofstep{2} follows from the choice of $N$. Moreover, using $\sigma^2\leq\pi d/2$ from~\eqref{eq:focus-directional-norm}, we obtain
\begin{align*}
  m&=\left\lceil64\max\{1,\sigma^2(L_1R)^{2/3}\}\right\rceil\\
  &\leq65+32\pi d(L_1R)^{2/3}.
\end{align*}
As in Appendix~\ref{app:focus-gap-dependent-smoothness}, we distinguish two cases. If $R\leq1/L_1$, Assumption~\ref{ass:gradient-dependent-smoothness} applied at $x=x^\star$ and $y=x^0$ gives
\begingroup
\postdisplaypenalty=10000
\begin{align*}
  F_0&\leq\langle\nabla f(x^\star),x^0-x^\star\rangle+\frac{L_0+L_1\|\nabla f(x^\star)\|}{2}R^2\\
  &=\frac{L_0R^2}{2},
\end{align*}
\endgroup
since $\nabla f(x^\star)=0$. Consequently,
\begin{equation*}
  \log\frac{2F_0}{\varepsilon}
  \leq\sqrt{\frac{2F_0}{\varepsilon}}
  \leq\sqrt{\frac{L_0R^2}{\varepsilon}}.
\end{equation*}
Otherwise, $R>1/L_1$ implies $1<(L_1R)^{2/3}$. Combining both cases and recalling that each iteration of Algorithm~\ref{alg:focus} requires four comparisons, we obtain the following oracle complexity
\begin{equation*}
  T=4N=O\!\left(d\sqrt{\frac{L_0R^2}{\varepsilon}}+d(L_1R)^{2/3}\log\frac{2F_0}{\varepsilon}\right).
\end{equation*}
For $0<\varepsilon\leq F_0/2$, the bound stated in Section~\ref{sec:gradient-dependent-smoothness} follows from $\log(2F_0/\varepsilon)\leq2\log(F_0/\varepsilon)$. This completes the proof of Theorem~\ref{thm:focus-gradient-dependent-smoothness}.
\end{proof}


\section{Lower Bounds under Different Smoothness Assumptions}

Throughout this section, we consider adaptive randomized algorithms whose queries, stopping decisions, and output are Borel measurable functions of the preceding responses and an independent random seed on a standard Borel probability space. These functions are defined on every response history, and a deterministic budget $T$ bounds the number of comparisons on every run.

\subsection{\texorpdfstring{$L$}{L}-Smooth (Strongly-) Convex Setting}
\label{app:focus-standard-lower-bound}

We establish comparison lower bounds for the convex and strongly convex settings of Sections~\ref{sec:accelerated-comparison} and~\ref{sec:strongly-convex}. We adapt the quadratic construction of \citet[Appendix~B]{dorn2026lowerbounds} by adding a radial penalty that fixes the exact initial distance while preserving strong convexity.

\begingroup
\tcbset{statement box/.append style={unbreakable}}
\begin{theorem}[Lower bounds under $L$-smoothness]
  \label{thm:focus-standard-lower-bound}
  Let $d\geq2$, $L>0$, and $R>0$. Suppose an algorithm uses only the comparison oracle~\eqref{eq:comparison-oracle} and guarantees $\mathbb{E}[f(x_{\mathrm{out}})-f^\star]\leq\varepsilon$ for every objective in the corresponding class with a minimizer $x^\star$ at distance $R=\|x^0-x^\star\|$. The following lower bounds on the worst-case number of comparisons hold even if the algorithm is given the exact values of $R$ and $F_0$ for each instance.

  \noindent\textup{(i) Convex setting.} Under Assumptions~\ref{ass:convexity} and~\ref{ass:standard-smoothness}, for $0<\varepsilon\leq LR^2/32$,
  \begin{equation*}
    T=\Omega\!\left(d\min\left\{d,\sqrt{\frac{LR^2}{\varepsilon}}\right\}\right).
  \end{equation*}

  \noindent\textup{(ii) Strongly convex setting at constant relative accuracy.} Under Assumptions~\ref{ass:standard-smoothness} and~\ref{ass:strong-convexity}, for $0<\mu\leq L$ and $\varepsilon=\mu R^2/100$, the worst case over objectives with $F_0\leq128\mu R^2$ satisfies
  \begin{equation*}
    T=\Omega\!\left(d\min\left\{d,\sqrt{\frac{L}{\mu}}\right\}\right).
  \end{equation*}

  \noindent\textup{(iii) Strongly convex setting at high accuracy.} Under Assumptions~\ref{ass:standard-smoothness} and~\ref{ass:strong-convexity}, for $0<\mu\leq L$, every fixed $F_0\in[\mu R^2/2,LR^2/2]$, and $0<\varepsilon\leq F_0/16$,
  \begin{equation*}
    T=\Omega\!\left(d\log\frac{F_0}{\varepsilon}\right).
  \end{equation*}
\end{theorem}
\endgroup

\begin{proof}[Proof of Theorem~\ref{thm:focus-standard-lower-bound}]
\setlength{\jot}{2pt}
By translation, we may take $x^0=0$. We first prove part~\textup{(iii)} by packing minimizers on the sphere of radius $R$. We then prove part~\textup{(ii)} and deduce part~\textup{(i)} by choosing $\mu$ as a function of $\varepsilon$. All the objectives constructed below have a unique minimizer.

\proofheading{Lower bound for translated quadratic objectives.} For a fixed $F_0>0$, consider the family
\begin{equation}
  \label{eq:focus-standard-lb-quadratic}
  f_\theta(x)\coloneqq\frac{F_0}{R^2}\|x-\theta\|^2,\qquad \|\theta\|=R.
\end{equation}
For every member of this family,
\begin{equation}
  \label{eq:focus-standard-lb-quadratic-properties}
  x^\star=\theta,\qquad f^\star=0,\qquad f_\theta(x^0)-f^\star=F_0,\qquad \nabla^2 f_\theta(x)=\frac{2F_0}{R^2}I.
\end{equation}
In particular, the initial distance and the initial gap are identical across all instances.

Suppose that $0<\varepsilon\leq F_0/16$. We construct a finite family of objectives with pairwise disjoint $3\varepsilon$-optimal sets. Let $\rho\coloneqq R\sqrt{3\varepsilon/F_0}$ and choose a maximal set $u_1,\ldots,u_M$ in the Euclidean ball of radius $R$ centered at the origin in $\mathbb{R}^{d-1}$ such that $\|u_i-u_j\|>2\rho$ for all $i\neq j$. By maximality, the balls of radius $2\rho$ centered at these points cover the original ball. Comparing their volumes gives
\begin{equation}
  \label{eq:focus-standard-lb-volume}
  \postdisplaypenalty=10000
  M\steprel{1}{\geq}\left(\frac{R}{2\rho}\right)^{d-1}
  \steprel{2}{=}\left(\frac{F_0}{12\varepsilon}\right)^{(d-1)/2},
\end{equation}
where \proofstep{1} uses the scaling of the volume of a $(d-1)$-dimensional ball with its radius, and \proofstep{2} substitutes the definition of $\rho$.

We lift these points to the sphere of radius $R$ in $\mathbb{R}^d$ by setting $\theta_i\coloneqq(u_i,\sqrt{R^2-\|u_i\|^2})$ for $i=1,\ldots,M$. Then $\|\theta_i\|=R$ and, for $i\neq j$,
\begingroup
\postdisplaypenalty=10000
\begin{align}
  \|\theta_i-\theta_j\|^2
  &\steprel{1}{=}\|u_i-u_j\|^2+\left(\sqrt{R^2-\|u_i\|^2}-\sqrt{R^2-\|u_j\|^2}\right)^2\notag\\
  &\geq\|u_i-u_j\|^2\notag\\
  &\steprel{2}{>}4\rho^2,
  \label{eq:focus-standard-lb-separation}
\end{align}
\endgroup
where \proofstep{1} expands the squared Euclidean distance, and \proofstep{2} uses the separation of the points $u_1,\ldots,u_M$. By~\eqref{eq:focus-standard-lb-quadratic}, the $3\varepsilon$-optimal set of $f_{\theta_i}$ is the closed ball of radius $\rho$ centered at $\theta_i$. These balls are pairwise disjoint by~\eqref{eq:focus-standard-lb-separation}.

We now adapt the binary decision-tree argument of \citet[Theorem~5.2]{anikin2026greedy}. Let $x_{\mathrm{out}}^{(i)}(\omega)$ denote the output of the algorithm on $f_{\theta_i}$ for the same random seed $\omega$ across all $M$ instances. For every $i=1,\ldots,M$,
\begingroup
\postdisplaypenalty=10000
\begin{align}
  \mathbb{P}_\omega\!\left(f_{\theta_i}(x_{\mathrm{out}}^{(i)}(\omega))-f^\star\leq3\varepsilon\right)
  &\steprel{1}{\geq}1-\frac{\mathbb{E}_\omega[f_{\theta_i}(x_{\mathrm{out}}^{(i)}(\omega))-f^\star]}{3\varepsilon}\notag\\
  &\steprel{2}{\geq}1-\frac{\varepsilon}{3\varepsilon}\notag\\
  &=\frac23,
  \label{eq:focus-standard-lb-success}
\end{align}
\endgroup
where \proofstep{1} applies Markov's inequality, and \proofstep{2} uses the assumed accuracy guarantee.

For each fixed $\omega$, all instances share the same initial information, so the algorithm follows a single binary decision tree of depth at most $T$. The tree has at most $2^T$ leaves and therefore at most $2^T$ possible outputs. Each output can be $3\varepsilon$-optimal for at most one objective. Averaging over $\omega$ yields
\begingroup
\postdisplaypenalty=10000
\begin{align}
  \frac{2M}{3}
  &\eqsteprel{eq:focus-standard-lb-success}{\leq}\sum_{i=1}^M\mathbb{P}_\omega\!\left(f_{\theta_i}(x_{\mathrm{out}}^{(i)}(\omega))-f^\star\leq3\varepsilon\right)\notag\\
  &\steprel{1}{=}\mathbb{E}_\omega\!\left[\sum_{i=1}^M\mathds{1}\!\left\{f_{\theta_i}(x_{\mathrm{out}}^{(i)}(\omega))-f^\star\leq3\varepsilon\right\}\right]\notag\\
  &\steprel{2}{\leq}2^T,
  \label{eq:focus-standard-lb-tree}
\end{align}
\endgroup
where \proofstep{1} uses linearity of expectation, and \proofstep{2} follows from the preceding decision-tree argument.

Since $F_0/\varepsilon\geq16$ and $d\geq2$, \eqref{eq:focus-standard-lb-volume} implies $M\geq2$, so~\eqref{eq:focus-standard-lb-tree} gives $T\geq1$. Consequently,
\begingroup
\postdisplaypenalty=10000
\begin{align}
  2T
  &\steprel{1}{\geq}T+\log_2\frac32\notag\\
  &\eqsteprel{eq:focus-standard-lb-tree}{\geq}\log_2 M\notag\\
  &\eqsteprel{eq:focus-standard-lb-volume}{\geq}\frac{d-1}{2}\log_2\frac{F_0}{12\varepsilon}\notag\\
  &\steprel{2}{\geq}\frac{d}{40}\log_2\frac{F_0}{\varepsilon},
  \label{eq:focus-standard-lb-log}
\end{align}
\endgroup
where \proofstep{1} uses $T\geq1$, and \proofstep{2} follows from $d-1\geq d/2$ and $\log_2(F_0/(12\varepsilon))\geq\frac1{10}\log_2(F_0/\varepsilon)$ for $F_0/\varepsilon\geq16$. Thus, for the family~\eqref{eq:focus-standard-lb-quadratic},
\begin{equation}
  \label{eq:focus-standard-lb-accuracy}
  T\eqsteprel{eq:focus-standard-lb-log}{\geq}\frac{d}{80}\log_2\frac{F_0}{\varepsilon}
  =\Omega\!\left(d\log\frac{F_0}{\varepsilon}\right).
\end{equation}
Whenever $\mu R^2/2\leq F_0\leq LR^2/2$, \eqref{eq:focus-standard-lb-quadratic-properties} gives $\mu I\preceq\nabla^2 f_\theta(x)\preceq LI$. Hence, each member of this family satisfies Assumptions~\ref{ass:standard-smoothness} and~\ref{ass:strong-convexity}. This proves part~\textup{(iii)}.

\proofheading{Construction of the strongly convex hard instances.} We now prove part~\textup{(ii)}. First suppose that $\min\{d,\sqrt{L/\mu}\}\geq50000$ and let
\begin{equation}
  \label{eq:focus-standard-lb-dimensions}
  k=\left\lfloor\frac{\min\{d,\sqrt{L/\mu}\}}{1000}\right\rfloor,\qquad
  m=\left\lfloor\frac{d-1}{k}\right\rfloor,\qquad p=km,\qquad n=p+m.
\end{equation}
Here $k\geq50$, $m\geq999$, and $d-k\leq p\leq d-1$. We use $p$ as the dimension in \citet[Appendix~B]{dorn2026lowerbounds}, so their conditions $m\geq64$ and $p\geq8m$ hold.

Let $X\in\mathbb{R}^{n\times p}$ have independent standard Gaussian entries, let $W=X^\top X$, and fix a deterministic unit vector $u\in\mathbb{R}^p$. Using \citet[Eq.~(35)]{dorn2026lowerbounds}, we set
\begin{equation}
  \label{eq:focus-standard-lb-moments}
  Y=W^{-1}u,\qquad a^2=\mathbb{E}\|Y\|^2=\frac{n-1}{m(m-1)(m-3)},\qquad t=\frac{7a}{2R}.
\end{equation}
By \citet[Lemmas~B.9 and B.10]{dorn2026lowerbounds}, we have
\begin{equation}
  \label{eq:focus-h-lb-radial}
  \mathbb{E}\|Y\|\geq\frac{39a}{40}
\end{equation}
and
\begin{equation}
  \label{eq:focus-h-lb-spectrum}
  \mathbb{P}\left(\|Y\|\leq\frac{7a}{4},\quad\frac{m^2}{10n}I\preceq W\preceq5nI\right)\geq\frac{49}{50}.
\end{equation}
To control the initial gap, we also use $(u^\top W^{-1}u)^{-1}\sim\chi^2_{m+1}$ \citep[Appendix~B.4]{dorn2026lowerbounds}. Chebyshev's inequality gives
\begin{equation*}
  \postdisplaypenalty=10000
  \mathbb{P}\!\left((u^\top W^{-1}u)^{-1}\notin[m/2,2m]\right)
  \steprel{1}{\leq}\frac{2(m+1)}{(m/2)^2}
  \steprel{2}{\leq}\frac1{100},
\end{equation*}
where \proofstep{1} uses the mean $m+1$ and variance $2(m+1)$ of $\chi^2_{m+1}$ and $m-1\geq m/2$, and \proofstep{2} uses $m\geq999$. The union bound therefore gives
\begin{align}
  \mathcal{E}&\coloneqq\left\{\|Y\|\leq\frac{7a}{4},\quad\frac{m^2}{10n}I\preceq W\preceq5nI,\quad
  \frac1{2m}\leq u^\top W^{-1}u\leq\frac2m\right\},\notag\\
  \mathbb{P}(\mathcal{E})&\geq\frac{49}{50}-\frac1{100}=\frac{97}{100}.
  \label{eq:focus-standard-lb-event}
\end{align}

For each realization of $W$ in $\mathcal{E}$, consider the quadratic objective
\begin{equation}
  \label{eq:focus-standard-lb-wishart}
  Q_W(\xi)\coloneqq\frac{1}{10n}\left(\xi-\frac{Y}{t}\right)^\top W\left(\xi-\frac{Y}{t}\right),
  \qquad \xi\in\mathbb{R}^p.
\end{equation}
Its unique minimizer satisfies
\begin{equation}
  \label{eq:focus-standard-lb-radius}
  \|\xi^\star\|\eqsteprel{eq:focus-standard-lb-wishart}{=}\frac{\|Y\|}{t}
  \eqsteprel{eq:focus-standard-lb-moments}{=}\frac{2R\|Y\|}{7a}
  \eqsteprel{eq:focus-standard-lb-event}{\leq}\frac R2.
\end{equation}
Moreover,
\begin{equation}
  \label{eq:focus-standard-lb-spectrum}
  \frac{1}{50(k+1)^2}I
  \eqsteprel{eq:focus-standard-lb-dimensions}{=}\frac{m^2}{50n^2}I
  \eqsteprel{eq:focus-standard-lb-event}{\preceq}\frac{W}{5n}
  \eqsteprel{eq:focus-standard-lb-wishart}{=}\nabla^2 Q_W(\xi)
  \preceq I.
\end{equation}
To bound the initial value, we compute
\begingroup
\postdisplaypenalty=10000
\begin{align*}
  Q_W(0)
  &\eqsteprel{eq:focus-standard-lb-wishart}{=}\frac{Y^\top WY}{10nt^2}\\
  &\steprel{1}{=}\frac{2R^2}{245na^2}u^\top W^{-1}u\\
  &\eqsteprel{eq:focus-standard-lb-moments}{=}\frac{2R^2m(m-1)(m-3)}{245n(n-1)}u^\top W^{-1}u,
\end{align*}
\endgroup
where \proofstep{1} uses $WY=u$ and $t=7a/(2R)$. Thus,
\begin{equation}
  \label{eq:focus-standard-lb-initial}
  \postdisplaypenalty=10000
  \begin{aligned}
    Q_W(0)
    &\eqsteprel{eq:focus-standard-lb-event}{\geq}\frac{R^2(m-1)(m-3)}{245n(n-1)}\\
    &\steprel{1}{\geq}\frac{R^2}{400k^2},
  \end{aligned}
  \qquad
  \begin{aligned}
    Q_W(0)
    &\eqsteprel{eq:focus-standard-lb-event}{\leq}\frac{4R^2(m-1)(m-3)}{245n(n-1)}\\
    &\steprel{2}{\leq}\frac{R^2}{40k^2},
  \end{aligned}
\end{equation}
where \proofstep{1} uses $n=m(k+1)$, $m\geq999$, and $k\geq50$, and \proofstep{2} uses $n-1\geq mk$ and $(m-1)(m-3)\leq m^2$.

\proofheading{Preserving strong convexity and the initial distance.} Extending $Q_W$ to $\mathbb{R}^d$ by leaving the last $d-p$ coordinates free would allow us to choose a minimizer at distance $R$ but would violate strong convexity. We therefore add a radial penalty to place the minimizer on the sphere of radius $R$ and a one-sided penalty to ensure positive curvature in the additional coordinate.

Write $x=(\xi,z,w)$, where $\xi\in\mathbb{R}^p$, $z\in\mathbb{R}$, and $w\in\mathbb{R}^{d-p-1}$, omitting the $w$ block if $p=d-1$. Define
\begin{equation}
  \label{eq:focus-standard-lb-radial}
  D(\xi,z)\coloneqq
  \begin{cases}
    \displaystyle\frac{(\|\xi\|^2+z^2-R^2)^2}{2R^2}, & \|\xi\|^2+z^2\leq2R^2,\\[6pt]
    \displaystyle\|\xi\|^2+z^2-\frac{3R^2}{2}, & \|\xi\|^2+z^2>2R^2,
  \end{cases}
\end{equation}
and consider
\begin{equation}
  \label{eq:focus-standard-lb-penalty}
  P_W(x)\coloneqq1000(k+1)^2Q_W(\xi)+D(\xi,z)+2\left(\frac{3R}{4}-z\right)_+^2+\frac12\|w\|^2.
\end{equation}
All terms in~\eqref{eq:focus-standard-lb-penalty} are nonnegative. At
\begin{equation}
  \label{eq:focus-standard-lb-minimizer}
  x^\star=\left(\frac Yt,\sqrt{R^2-\left\|\frac Yt\right\|^2},0\right),
\end{equation}
we have
\begin{equation*}
  \sqrt{R^2-\left\|\frac Yt\right\|^2}
  \eqsteprel{eq:focus-standard-lb-radius}{\geq}\frac{\sqrt3R}{2}>\frac{3R}{4}.
\end{equation*}
Consequently, all terms in~\eqref{eq:focus-standard-lb-penalty} vanish at $x^\star$, and
\begin{equation}
  \label{eq:focus-standard-lb-minimum}
  P_W(x^\star)=0,\qquad \|x^0-x^\star\|=R.
\end{equation}

\proofheading{Curvature of the penalized objective.} The two pieces in~\eqref{eq:focus-standard-lb-radial} agree in value and first derivative at $\|\xi\|^2+z^2=2R^2$. The squared positive-part term in~\eqref{eq:focus-standard-lb-penalty} is also continuously differentiable at $z=3R/4$. We first establish the Hessian bounds away from these two interfaces. Direct differentiation gives
\begin{equation}
  \label{eq:focus-standard-lb-hessian}
  \nabla^2 D(\xi,z)=
  \begin{cases}
    \displaystyle 2\left(\frac{\|\xi\|^2+z^2}{R^2}-1\right)I
    +\frac4{R^2}\begin{pmatrix}\xi\\z\end{pmatrix}\begin{pmatrix}\xi\\z\end{pmatrix}^{\!\top},
    & \|\xi\|^2+z^2<2R^2,\\[8pt]
    2I, & \|\xi\|^2+z^2>2R^2.
  \end{cases}
\end{equation}
Inside the ball, the rank-one term in~\eqref{eq:focus-standard-lb-hessian} is positive semidefinite with operator norm $4(\|\xi\|^2+z^2)/R^2\leq8$, while the coefficient of $I$ lies in $[-2,2]$. Thus, in both regions,
\begin{equation}
  \label{eq:focus-standard-lb-radial-bounds}
  -2I\preceq\nabla^2 D(\xi,z)\preceq10I.
\end{equation}
For the mixed derivatives in the first region of~\eqref{eq:focus-standard-lb-hessian}, we have
\begin{equation}
  \label{eq:focus-standard-lb-mixed}
  \postdisplaypenalty=10000
  \|\nabla^2_{\xi z}D(\xi,z)\|
  \eqsteprel{eq:focus-standard-lb-hessian}{=}\frac{4|z|\|\xi\|}{R^2}
  \steprel{1}{\leq}\frac{2(\|\xi\|^2+z^2)}{R^2}
  \steprel{2}{\leq}4,
\end{equation}
where \proofstep{1} uses $2|z|\|\xi\|\leq\|\xi\|^2+z^2$, and \proofstep{2} follows from $\|\xi\|^2+z^2<2R^2$. In the second region, the mixed derivatives vanish.

When $z>3R/4$ and $\|\xi\|^2+z^2<2R^2$, we obtain
\begin{equation}
  \label{eq:focus-standard-lb-positive-z}
  \postdisplaypenalty=10000
  \nabla^2_{zz}D(\xi,z)
  \eqsteprel{eq:focus-standard-lb-hessian}{=}\frac{2\|\xi\|^2+6z^2}{R^2}-2
  \geq\frac{6z^2}{R^2}-2
  \steprel{1}{\geq}\frac{11}{8},
\end{equation}
where \proofstep{1} uses $z>3R/4$. The same lower bound holds in the second region since $\nabla^2_{zz}D(\xi,z)=2$.

When $z<3R/4$, the squared positive-part term contributes $4$ to the second derivative with respect to $z$. Hence,
\begin{equation}
  \label{eq:focus-standard-lb-negative-z}
  \nabla^2_{zz}P_W(x)
  \eqsteprel{eq:focus-standard-lb-penalty}{=}\nabla^2_{zz}D(\xi,z)+4
  \eqsteprel{eq:focus-standard-lb-radial-bounds}{\geq}-2+4
  \geq\frac{11}{8}.
\end{equation}
Combining these estimates, for every $h=(h_\xi,h_z,h_w)\in\mathbb{R}^d$, we obtain
\begingroup
\postdisplaypenalty=10000
\begin{align}
  \langle h,\nabla^2P_W(x)h\rangle
  &\steprel{1}{\geq}(20-2)\|h_\xi\|^2-8\|h_\xi\||h_z|+\frac{11}{8}h_z^2+\|h_w\|^2\notag\\
  &\steprel{2}{=}2\|h_\xi\|^2+\frac38h_z^2+\|h_w\|^2+\left(4\|h_\xi\|-|h_z|\right)^2\notag\\
  &\geq\frac38\|h\|^2,
  \label{eq:focus-standard-lb-lower-curvature}
\end{align}
\endgroup
where \proofstep{1} uses $1000(k+1)^2\nabla^2 Q_W(\xi)\succeq20I$ from~\eqref{eq:focus-standard-lb-spectrum}, the bounds~\eqref{eq:focus-standard-lb-radial-bounds}--\eqref{eq:focus-standard-lb-negative-z}, and the Cauchy--Schwarz inequality for the mixed term, and \proofstep{2} completes the square. Similarly,
\begin{equation}
  \label{eq:focus-standard-lb-upper-curvature}
  \postdisplaypenalty=10000
  \nabla^2P_W(x)
  \steprel{1}{\preceq}\max\{1000(k+1)^2+10+4,1\}I
  =\left(1000(k+1)^2+14\right)I,
\end{equation}
where \proofstep{1} bounds the $(\xi,z)$ block using~\eqref{eq:focus-standard-lb-spectrum}, \eqref{eq:focus-standard-lb-radial-bounds}, and the upper bound $4$ on the second derivative of the squared positive-part term, while the separate $w$ block, when present, is the identity.

Since $P_W$ is continuously differentiable, integrating~\eqref{eq:focus-standard-lb-lower-curvature} and~\eqref{eq:focus-standard-lb-upper-curvature} along the finitely many smooth portions of a line segment gives the global strong convexity and gradient Lipschitz inequalities. For segments contained in either interface, the same inequalities follow by continuity from nearby segments.

\proofheading{Normalization of the objective.} Evaluating~\eqref{eq:focus-standard-lb-penalty} at the origin gives
\begin{equation*}
  P_W(0)
  \eqsteprel{eq:focus-standard-lb-radial}{=}1000(k+1)^2Q_W(0)+\frac{R^2}{2}+2\left(\frac{3R}{4}\right)^2
  =1000(k+1)^2Q_W(0)+\frac{13R^2}{8}.
\end{equation*}
Consequently,
\begin{equation}
  \label{eq:focus-standard-lb-origin}
  \postdisplaypenalty=10000
  \begin{aligned}
    P_W(0)
    &\eqsteprel{eq:focus-standard-lb-initial}{\geq}\left(\frac52\frac{(k+1)^2}{k^2}+\frac{13}{8}\right)R^2\\
    &\geq4R^2,
  \end{aligned}
  \qquad
  \begin{aligned}
    P_W(0)
    &\eqsteprel{eq:focus-standard-lb-initial}{\leq}\left(25\frac{(k+1)^2}{k^2}+\frac{13}{8}\right)R^2\\
    &\steprel{1}{\leq}28R^2,
  \end{aligned}
\end{equation}
where \proofstep{1} uses $k\geq50$. We now define
\begin{equation}
  \label{eq:focus-standard-lb-objective}
  f_W(x)\coloneqq\frac{128\mu R^2}{P_W(0)}P_W(x).
\end{equation}
By~\eqref{eq:focus-standard-lb-origin},
\begin{equation}
  \label{eq:focus-standard-lb-scale}
  4\mu\leq\frac{128\mu R^2}{P_W(0)}\leq32\mu.
\end{equation}
At every point away from the two interfaces, we have
\begin{equation}
  \label{eq:focus-standard-lb-strong-convexity}
  \nabla^2 f_W(x)
  \eqsteprel{eq:focus-standard-lb-objective}{=}\frac{128\mu R^2}{P_W(0)}\nabla^2 P_W(x)
  \eqsteprel{eq:focus-standard-lb-lower-curvature}{\succeq}\frac{128\mu R^2}{P_W(0)}\cdot\frac38 I
  \eqsteprel{eq:focus-standard-lb-scale}{\succeq}\frac32\mu I
  \succeq\mu I
\end{equation}
and
\begingroup
\postdisplaypenalty=10000
\begin{align}
  \nabla^2 f_W(x)
  &\steprel{1}{\preceq}32\mu\left(1000(k+1)^2+14\right)I\notag\\
  &\steprel{2}{\preceq}10^6\mu k^2I\notag\\
  &\eqsteprel{eq:focus-standard-lb-dimensions}{\preceq}LI,
  \label{eq:focus-standard-lb-smoothness}
\end{align}
\endgroup
where \proofstep{1} combines~\eqref{eq:focus-standard-lb-upper-curvature}, \eqref{eq:focus-standard-lb-objective}, and~\eqref{eq:focus-standard-lb-scale}, and \proofstep{2} uses $k\geq50$. By the same integration argument, $f_W$ satisfies Assumptions~\ref{ass:standard-smoothness} and~\ref{ass:strong-convexity} globally. Thus, $x^\star$ in~\eqref{eq:focus-standard-lb-minimizer} is the unique minimizer, and~\eqref{eq:focus-standard-lb-minimum} and~\eqref{eq:focus-standard-lb-objective} imply
\begin{equation}
  \label{eq:focus-standard-lb-gap}
  f_W^\star=0,\qquad \|x^0-x^\star\|=R,\qquad F_0=128\mu R^2.
\end{equation}
In particular, the exact initial distance and the initial gap are independent of the realization of $W$ on $\mathcal{E}$.

\proofheading{Simulation of the comparison oracle.} Suppose an algorithm $\mathcal{A}$ achieves the desired accuracy $\varepsilon=\mu R^2/100$ using at most $T$ comparisons on every admissible instance. Since the normalization factor in~\eqref{eq:focus-standard-lb-objective} is positive, for every $x,y\in\mathbb{R}^d$,
\begin{equation}
  \label{eq:focus-standard-lb-comparison}
  \mathcal{C}_{f_W}(x,y)
  \eqsteprel{eq:comparison-oracle}{=}\mathds{1}\{f_W(x)\geq f_W(y)\}
  \eqsteprel{eq:focus-standard-lb-objective}{=}\mathds{1}\{P_W(x)\geq P_W(y)\}.
\end{equation}
All terms in~\eqref{eq:focus-standard-lb-penalty} except $Q_W$ are deterministic and known. For every $\xi,\widetilde\xi\in\mathbb{R}^p$,
\begingroup
\postdisplaypenalty=10000
\begin{align}
  Q_W(\xi)-Q_W(\widetilde\xi)
  &\eqsteprel{eq:focus-standard-lb-wishart}{=}\frac1{10n}\left(\xi^\top W\xi-\widetilde\xi^\top W\widetilde\xi-\frac2t Y^\top W(\xi-\widetilde\xi)\right)\notag\\
  &\steprel{1}{=}\frac1{10n}\left(\xi^\top W\xi-\widetilde\xi^\top W\widetilde\xi-\frac2t u^\top(\xi-\widetilde\xi)\right),
  \label{eq:focus-standard-lb-measurements}
\end{align}
\endgroup
where \proofstep{1} uses $WY=u$. Thus, two scalar quadratic measurements of $W$ suffice to simulate each comparison, including ties, without access to $Y$ or the normalization factor in~\eqref{eq:focus-standard-lb-objective}.

We run the simulator under the unconditional distribution of $W$. For every realization, including those outside $\mathcal{E}$, we supply $\mathcal{A}$ with the same deterministic values $R$ and $F_0=128\mu R^2$ and generate replies using~\eqref{eq:focus-standard-lb-comparison} and~\eqref{eq:focus-standard-lb-measurements} without testing membership in $\mathcal{E}$. We stop after $T$ comparisons and return zero if $\mathcal{A}$ has not terminated. Padding earlier termination with zero measurements gives a deterministic budget of $2T$ adaptive scalar quadratic measurements. On $\mathcal{E}$, the simulator reproduces the output of $\mathcal{A}$ on $f_W$.

\proofheading{Accuracy of the simulated output.} Let $\xi_{\mathrm{out}}=(x_{\mathrm{out}})_{1:p}$ and let $\mathbb{E}_{\mathcal{A}}$ denote expectation over the algorithmic seed for fixed $W$. For every $W\in\mathcal{E}$,
\begingroup
\postdisplaypenalty=10000
\begin{align}
  \frac{\mu R^2}{100}
  &\steprel{1}{\geq}\mathbb{E}_{\mathcal{A}}[f_W(x_{\mathrm{out}})]\notag\\
  &\eqsteprel{eq:focus-standard-lb-objective}{=}\frac{128\mu R^2}{P_W(0)}\mathbb{E}_{\mathcal{A}}[P_W(x_{\mathrm{out}})]\notag\\
  &\eqsteprel{eq:focus-standard-lb-scale}{\geq}4\mu\mathbb{E}_{\mathcal{A}}[P_W(x_{\mathrm{out}})]\notag\\
  &\eqsteprel{eq:focus-standard-lb-penalty}{\geq}4000\mu(k+1)^2\mathbb{E}_{\mathcal{A}}[Q_W(\xi_{\mathrm{out}})],
  \label{eq:focus-standard-lb-output}
\end{align}
\endgroup
where \proofstep{1} uses the assumed accuracy guarantee with $\varepsilon=\mu R^2/100$ and $f_W^\star=0$ from~\eqref{eq:focus-standard-lb-gap}. Rearranging~\eqref{eq:focus-standard-lb-output} gives
\begin{equation}
  \label{eq:focus-standard-lb-conditional}
  \mathbb{E}_{\mathcal{A}}[Q_W(\xi_{\mathrm{out}})]\leq\frac{R^2}{400000(k+1)^2}.
\end{equation}
Therefore, on $\mathcal{E}$,
\begingroup
\postdisplaypenalty=10000
\begin{align}
  \mathbb{E}_{\mathcal{A}}\!\left[\|t\xi_{\mathrm{out}}-Y\|^2\right]
  &\steprel{1}{\leq}100(k+1)^2t^2\mathbb{E}_{\mathcal{A}}[Q_W(\xi_{\mathrm{out}})]\notag\\
  &\eqsteprel{eq:focus-standard-lb-conditional}{\leq}100(k+1)^2t^2\frac{R^2}{400000(k+1)^2}\notag\\
  &=\frac{t^2R^2}{4000}\notag\\
  &\eqsteprel{eq:focus-standard-lb-moments}{=}\frac{49a^2}{16000}\notag\\
  &\leq\frac{a^2}{25},
  \label{eq:focus-standard-lb-mse}
\end{align}
\endgroup
where \proofstep{1} follows from~\eqref{eq:focus-standard-lb-wishart} and~\eqref{eq:focus-standard-lb-spectrum}, since $Q_W(\xi)\geq\|\xi-Y/t\|^2/(100(k+1)^2)$.

\proofheading{Lower bound on the number of comparisons.} From the simulated output, form the observable estimator
\begin{equation*}
  \widehat h\coloneqq a\frac{\xi_{\mathrm{out}}}{\|\xi_{\mathrm{out}}\|},
\end{equation*}
with the convention $v/\|v\|=0$ at $v=0$. Then $\|\widehat h\|\leq a$. For $v\neq0$, we have
\begingroup
\postdisplaypenalty=10000
\begin{align}
  \left\langle\frac{v}{\|v\|},Y\right\rangle
  &=\|v\|+\left\langle\frac{v}{\|v\|},Y-v\right\rangle\notag\\
  &\steprel{1}{\geq}\|v\|-\|Y-v\|\notag\\
  &\steprel{2}{\geq}\|Y\|-2\|Y-v\|,
  \label{eq:focus-h-lb-direction}
\end{align}
\endgroup
where \proofstep{1} uses the Cauchy--Schwarz inequality and \proofstep{2} uses the triangle inequality. The final bound also holds at $v=0$ under our convention.

Taking expectations over the unconditional distribution of $W$ and the independent randomness of $\mathcal{A}$, we obtain
\begingroup
\postdisplaypenalty=10000
\begin{align}
  \frac1a\mathbb{E}\langle\widehat h,Y\rangle
  &\steprel{1}{\geq}\mathbb{E}\|Y\|-2\mathbb{E}\!\left[\|Y\|\mathds{1}\{\mathcal{E}^c\}\right]
  -2\mathbb{E}\!\left[\|t\xi_{\mathrm{out}}-Y\|\mathds{1}\{\mathcal{E}\}\right]\notag\\
  &\steprel{2}{\geq}\mathbb{E}\|Y\|-2\sqrt{\mathbb{E}\|Y\|^2\,\mathbb{P}(\mathcal{E}^c)}-\frac{2a}{5}\notag\\
  &\steprel{3}{\geq}\left(\frac{39}{40}-2\sqrt{\frac{3}{100}}-\frac25\right)a\notag\\
  &\geq\frac a5,
  \label{eq:focus-standard-lb-correlation}
\end{align}
\endgroup
where \proofstep{1} applies~\eqref{eq:focus-h-lb-direction} with $v=t\xi_{\mathrm{out}}$ on $\mathcal{E}$ and uses $\langle\widehat h,Y\rangle\geq-a\|Y\|$ on $\mathcal{E}^c$, \proofstep{2} uses the Cauchy--Schwarz inequality and~\eqref{eq:focus-standard-lb-mse} conditional on $W\in\mathcal{E}$, and \proofstep{3} follows from~\eqref{eq:focus-h-lb-radial}, \eqref{eq:focus-standard-lb-moments}, and~\eqref{eq:focus-standard-lb-event}.

The estimator $\widehat h$ is measurable with respect to the seed and the measurement history. Since $\|\widehat h\|\leq a$ and~\eqref{eq:focus-standard-lb-correlation} gives $\mathbb{E}\langle\widehat h,Y\rangle\geq a^2/5$, we can apply \citet[Lemma~B.8]{dorn2026lowerbounds} with $c=1/5$. Its parameter $B$ satisfies
\begingroup
\postdisplaypenalty=10000
\begin{align}
  B&=\frac{(m-1)^2a^2}{25}\notag\\
  &\eqsteprel{eq:focus-standard-lb-moments}{=}\frac{(n-1)(m-1)}{25m(m-3)}\notag\\
  &\steprel{1}{\geq}\frac{k}{25}\notag\\
  &\steprel{2}{\geq}2,
  \label{eq:focus-standard-lb-budget}
\end{align}
\endgroup
where \proofstep{1} uses $(n-1)(m-1)-km(m-3)=2km+(m-1)^2\geq0$, and \proofstep{2} uses $k\geq50$. Consequently,
\begingroup
\postdisplaypenalty=10000
\begin{align}
  2T
  &\steprel{1}{\geq}\frac{n(B-1)^2}{4B}\notag\\
  &\steprel{2}{\geq}\frac{nB}{16}\notag\\
  &\eqsteprel{eq:focus-standard-lb-budget}{\geq}\frac{nk}{400}\notag\\
  &\steprel{3}{=}\Omega\!\left(d\min\left\{d,\sqrt{\frac{L}{\mu}}\right\}\right),
  \label{eq:focus-standard-lb-large}
\end{align}
\endgroup
where \proofstep{1} combines the simulation in~\eqref{eq:focus-standard-lb-comparison}--\eqref{eq:focus-standard-lb-measurements} with \citet[Eq.~(33)]{dorn2026lowerbounds}, \proofstep{2} uses $B-1\geq B/2$, and \proofstep{3} follows from $n\geq p\geq d-k\geq999d/1000$ and $k\geq\min\{d,\sqrt{L/\mu}\}/2000$.

\proofheading{Remaining parameter regime.} Suppose that $\min\{d,\sqrt{L/\mu}\}<50000$. Taking $F_0=\mu R^2/2$ in~\eqref{eq:focus-standard-lb-quadratic} gives $f_\theta(x)=\mu\|x-\theta\|^2/2$ with $\|\theta\|=R$. These objectives satisfy Assumptions~\ref{ass:standard-smoothness} and~\ref{ass:strong-convexity} and have $F_0\leq128\mu R^2$. Since $\varepsilon=\mu R^2/100$, we obtain
\begingroup
\postdisplaypenalty=10000
\begin{align}
  T
  &\eqsteprel{eq:focus-standard-lb-accuracy}{\geq}\frac{d}{80}\log_2\frac{F_0}{\varepsilon}\notag\\
  &=\frac{d}{80}\log_2 50\notag\\
  &\steprel{1}{=}\Omega\!\left(d\min\left\{d,\sqrt{\frac{L}{\mu}}\right\}\right),
  \label{eq:focus-standard-lb-small}
\end{align}
\endgroup
where \proofstep{1} uses the upper bound $50000$ on $\min\{d,\sqrt{L/\mu}\}$. Combining~\eqref{eq:focus-standard-lb-large} and~\eqref{eq:focus-standard-lb-small} proves part~\textup{(ii)}.

\proofheading{Lower bound for smooth convex objectives.} Suppose first that $0<\varepsilon\leq LR^2/100$. Set $\mu=100\varepsilon/R^2$, so that $0<\mu\leq L$ and $\varepsilon=\mu R^2/100$. Every objective in the class considered in part~\textup{(ii)} satisfies Assumptions~\ref{ass:convexity} and~\ref{ass:standard-smoothness}. Hence, even on this subclass of objectives with a unique minimizer,
\begingroup
\postdisplaypenalty=10000
\begin{align}
  T
  &\steprel{1}{=}\Omega\!\left(d\min\left\{d,\sqrt{\frac{L}{\mu}}\right\}\right)\notag\\
  &\steprel{2}{=}\Omega\!\left(d\min\left\{d,\sqrt{\frac{LR^2}{100\varepsilon}}\right\}\right)\notag\\
  &\steprel{3}{=}\Omega\!\left(d\min\left\{d,\sqrt{\frac{LR^2}{\varepsilon}}\right\}\right),
  \label{eq:focus-standard-lb-convex-large}
\end{align}
\endgroup
where \proofstep{1} applies part~\textup{(ii)}, \proofstep{2} substitutes $\mu=100\varepsilon/R^2$, and \proofstep{3} uses $\min\{d,s/10\}\geq\min\{d,s\}/10$ for $s\geq0$.

It remains to consider $32\leq LR^2/\varepsilon<100$. For this regime, take $F_0=LR^2/2$ in~\eqref{eq:focus-standard-lb-quadratic}. By~\eqref{eq:focus-standard-lb-quadratic-properties}, the resulting objectives are convex and $L$-smooth. Since $F_0/\varepsilon\geq16$,
\begingroup
\postdisplaypenalty=10000
\begin{align}
  T
  &\eqsteprel{eq:focus-standard-lb-accuracy}{\geq}\frac{d}{80}\log_2\frac{LR^2}{2\varepsilon}\notag\\
  &\steprel{1}{\geq}\frac{d}{20}\notag\\
  &\steprel{2}{=}\Omega\!\left(d\min\left\{d,\sqrt{\frac{LR^2}{\varepsilon}}\right\}\right),
  \label{eq:focus-standard-lb-convex-small}
\end{align}
\endgroup
where \proofstep{1} uses $LR^2/(2\varepsilon)\geq16$, and \proofstep{2} follows from $\sqrt{LR^2/\varepsilon}<10$. Combining~\eqref{eq:focus-standard-lb-convex-large} and~\eqref{eq:focus-standard-lb-convex-small} proves part~\textup{(i)}. This completes the proof of Theorem~\ref{thm:focus-standard-lower-bound}.
\end{proof}

\proofheading{Optimality of Theorem~\ref{thm:focus-standard-smoothness}.} For $LR^2/d^2\leq\varepsilon\leq LR^2/32$, Theorem~\ref{thm:focus-standard-lower-bound}\textup{(i)} gives
\begin{equation*}
  T=\Omega\!\left(d\sqrt{\frac{LR^2}{\varepsilon}}\right),
\end{equation*}
which matches the comparison complexity of Theorem~\ref{thm:focus-standard-smoothness} up to absolute constants.

\proofheading{Optimality of Theorem~\ref{thm:focus-strongly-convex}.} For $L/\mu\leq d^2$, $F_0\leq128\mu R^2$, and $\varepsilon=\mu R^2/100$, strong convexity gives $F_0\geq\mu R^2/2$, so $50\leq F_0/\varepsilon\leq12800$. Thus, Theorem~\ref{thm:focus-standard-lower-bound}\textup{(ii)} gives
\begin{equation*}
  T=\Omega\!\left(d\sqrt{\frac{L}{\mu}}\right),
\end{equation*}
which matches the comparison complexity of Theorem~\ref{thm:focus-strongly-convex} up to absolute constants. Furthermore, for every fixed $F_0\in[\mu R^2/2,LR^2/2]$ and $0<\varepsilon\leq F_0/16$, Theorem~\ref{thm:focus-standard-lower-bound}\textup{(iii)} gives
\begin{equation*}
  T=\Omega\!\left(d\log\frac{F_0}{\varepsilon}\right).
\end{equation*}
This matches the comparison complexity of Theorem~\ref{thm:focus-strongly-convex} up to constants whenever $L/\mu$ is bounded by an absolute constant.

\subsection{\texorpdfstring{$(H_0,H_1)$}{(H0,H1)}-Smooth Convex Setting}
\label{app:focus-h-lower-bound}

We derive a lower bound for the comparison oracle~\eqref{eq:comparison-oracle} by applying a strictly increasing transformation to the quadratic objectives of \citet[Appendix~B]{dorn2026lowerbounds}. The transformation preserves every comparison and allows us to fix the same initial gap for all instances.

\begingroup
\tcbset{statement box/.append style={unbreakable}}
\begin{theorem}[Lower bound under $(H_0,H_1)$-smoothness]
  \label{thm:focus-h-lower-bound}
  Let $H_0>0$, $H_1\geq0$, $R>0$, and $\varepsilon>0$ satisfy
  \begin{equation*}
    \max\left\{\sqrt{\frac{H_0R^2}{\varepsilon}},\frac{\sqrt{H_1R^2}}{\log(2+H_1\varepsilon/H_0)}\right\}\geq128.
  \end{equation*}
  Suppose an algorithm uses only the comparison oracle~\eqref{eq:comparison-oracle} and guarantees $\mathbb{E}[f(x_{\mathrm{out}})-f^\star]\leq\varepsilon$ for every objective satisfying Assumptions~\ref{ass:convexity} and~\ref{ass:gap-dependent-smoothness} with a minimizer $x^\star$ at distance $R=\|x^0-x^\star\|$ and initial gap $F_0=2000\varepsilon$. Then, even if $R$ and $F_0$ are known, the worst-case number of comparisons satisfies
  \begin{equation*}
    T=\Omega\!\left(d\min\left\{d,\sqrt{\frac{H_0R^2}{\varepsilon}}+\frac{\sqrt{H_1R^2}}{\log(2+H_1\varepsilon/H_0)}\right\}\right).
  \end{equation*}
\end{theorem}
\endgroup

\begin{proof}[Proof of Theorem~\ref{thm:focus-h-lower-bound}]
\setlength{\jot}{2pt}
By translation, we may take $x^0=0$. Let
\begin{equation*}
  S\coloneqq\max\left\{\sqrt{\frac{H_0R^2}{\varepsilon}},\frac{\sqrt{H_1R^2}}{\log(2+H_1\varepsilon/H_0)}\right\}.
\end{equation*}
We first show how to transform a quadratic objective while preserving its comparisons. We then construct two families of quadratics for which the desired accuracy requires $\Omega(d\min\{d,S\})$ comparisons.

\proofheading{Construction of the objective.} Consider a quadratic function $Q\colon\mathbb{R}^d\to\mathbb{R}$ with a minimizer $x^\star$ satisfying $\|x^\star\|=R$ and
\begin{equation}
  \label{eq:focus-h-lb-quadratic}
  Q(x^\star)=0,\qquad 0\preceq\nabla^2Q\preceq I,\qquad 100\delta\leq Q(0)\leq1000\delta,
\end{equation}
where $\delta>0$ satisfies
\begin{equation}
  \label{eq:focus-h-lb-scale}
  \delta\geq\frac{64R^2}{S^2}.
\end{equation}
For $H_1>0$, define $\varphi$ on $[0,\delta/2]$ and extend it by its tangent at $\delta/2$,
\begin{equation}
  \label{eq:focus-h-lb-transform}
  \varphi(t)\coloneqq
  \begin{cases}
    \displaystyle\frac{H_0}{H_1}\left(\cosh\sqrt{2H_1t}-1\right), & 0\leq t\leq\delta/2,\\[6pt]
    \displaystyle\varphi(\delta/2)+\varphi'(\delta/2)(t-\delta/2), & t>\delta/2.
  \end{cases}
\end{equation}
For $H_1=0$, take $\varphi(t)=H_0t$, the limit of~\eqref{eq:focus-h-lb-transform} as $H_1\downarrow0$. For $H_1>0$ and $0<t<\delta/2$, direct differentiation gives
\begingroup
\postdisplaypenalty=10000
\begin{align*}
  \varphi'(t)&=H_0\frac{\sinh\sqrt{2H_1t}}{\sqrt{2H_1t}}>0,\\
  \varphi''(t)&=H_0H_1\frac{\sqrt{2H_1t}\cosh\sqrt{2H_1t}-\sinh\sqrt{2H_1t}}{(2H_1t)^{3/2}}\steprel{1}{\geq}0,
\end{align*}
\endgroup
where \proofstep{1} follows from $(s\cosh s-\sinh s)'=s\sinh s\geq0$ for $s\geq0$. The expansion $\varphi(t)=H_0t+H_0H_1t^2/6+O(t^3)$ at zero gives $\varphi'(0)=H_0$ and $\varphi''(0)=H_0H_1/3$. Since the two pieces agree in value and first derivative at $\delta/2$, $\varphi$ is continuously differentiable, strictly increasing, and convex on $[0,\infty)$.

We claim that
\begin{equation}
  \label{eq:focus-h-lb-threshold}
  \varphi(\delta/2)\geq32\varepsilon.
\end{equation}
If $S=\sqrt{H_0R^2/\varepsilon}$, then
\begin{equation*}
  \postdisplaypenalty=10000
  \varphi(\delta/2)\steprel{1}{\geq}\frac{H_0\delta}{2}
  \eqsteprel{eq:focus-h-lb-scale}{\geq}\frac{32H_0R^2}{S^2}
  =32\varepsilon,
\end{equation*}
where \proofstep{1} uses $\varphi(t)\geq\varphi(0)+\varphi'(0)t=H_0t$. Otherwise, $H_1>0$ and $S=\sqrt{H_1R^2}/\log(2+H_1\varepsilon/H_0)$, so
\begingroup
\postdisplaypenalty=10000
\begin{align*}
  \varphi(\delta/2)
  &\eqsteprel{eq:focus-h-lb-transform}{=}\frac{H_0}{H_1}\left(\cosh\sqrt{H_1\delta}-1\right)\\
  &\eqsteprel{eq:focus-h-lb-scale}{\geq}\frac{H_0}{H_1}\left(\cosh\left(8\log\left(2+\frac{H_1\varepsilon}{H_0}\right)\right)-1\right)\\
  &\steprel{1}{\geq}\frac{H_0}{H_1}\left(\frac12\left(2+\frac{H_1\varepsilon}{H_0}\right)^8-1\right)\\
  &\steprel{2}{\geq}32\varepsilon,
\end{align*}
\endgroup
where \proofstep{1} uses $\cosh s\geq e^s/2$ and \proofstep{2} follows from $(2+s)^8/2-1\geq127+512s\geq32s$ for $s\geq0$.

We now normalize the transformed objective by setting
\begin{equation}
  \label{eq:focus-h-lb-objective}
  f(x)\coloneqq\frac{2000\varepsilon}{\varphi(Q(0))}\varphi(Q(x)).
\end{equation}
The convexity and monotonicity of $\varphi$ imply that $f$ is convex. Moreover, $f$ is differentiable, has the same minimizers as $Q$, and satisfies $f^\star=0$ and $F_0=2000\varepsilon$. To control the normalization factor, observe that
\begin{equation*}
  \postdisplaypenalty=10000
  \varphi(Q(0))
  \eqsteprel{eq:focus-h-lb-quadratic}{\geq}\varphi(100\delta)
  \steprel{1}{\geq}100\varphi(\delta)
  \geq100\varphi(\delta/2)
  \eqsteprel{eq:focus-h-lb-threshold}{\geq}3200\varepsilon,
\end{equation*}
where \proofstep{1} follows from convexity and $\varphi(0)=0$. Consequently,
\begin{equation}
  \label{eq:focus-h-lb-normalization}
  0<\frac{2000\varepsilon}{\varphi(Q(0))}\leq\frac58\leq1.
\end{equation}

\proofheading{Verification of Assumption~\ref{ass:gap-dependent-smoothness}.} For $H_1=0$, equations~\eqref{eq:focus-h-lb-quadratic}, \eqref{eq:focus-h-lb-objective}, and~\eqref{eq:focus-h-lb-normalization} give $\nabla^2f\preceq H_0I$, which suffices. Suppose that $H_1>0$. Substituting the derivatives of $\varphi$ for $0\leq t<\delta/2$, we obtain
\begin{equation*}
  \varphi'(t)+2t\varphi''(t)=H_0\cosh\sqrt{2H_1t}\eqsteprel{eq:focus-h-lb-transform}{=}H_0+H_1\varphi(t).
\end{equation*}
For $t>\delta/2$, we have
\begin{equation*}
  \postdisplaypenalty=10000
  \varphi'(t)+2t\varphi''(t)
  \eqsteprel{eq:focus-h-lb-transform}{=}\varphi'(\delta/2)
  \steprel{1}{\leq}H_0+H_1\varphi(\delta/2)
  \leq H_0+H_1\varphi(t),
\end{equation*}
where \proofstep{1} follows by taking the left limit in the preceding identity and using $\varphi''\geq0$. Thus,
\begin{equation}
  \label{eq:focus-h-lb-curvature}
  \varphi'(t)+2t\varphi''(t)\leq H_0+H_1\varphi(t),\qquad t\geq0,\quad t\neq\delta/2.
\end{equation}
Since $Q$ is quadratic, we also have
\begingroup
\postdisplaypenalty=10000
\begin{align}
  \|\nabla Q(x)\|^2
  &\steprel{1}{=}\langle x-x^\star,(\nabla^2Q)^2(x-x^\star)\rangle\notag\\
  &\eqsteprel{eq:focus-h-lb-quadratic}{\leq}\langle x-x^\star,(\nabla^2Q)(x-x^\star)\rangle\notag\\
  &\steprel{2}{=}2Q(x),
  \label{eq:focus-h-lb-q-gradient}
\end{align}
\endgroup
where \proofstep{1} uses $\nabla Q(x^\star)=0$ and \proofstep{2} follows from the quadratic expansion at $x^\star$ and $Q(x^\star)=0$. For every $x$ with $Q(x)\neq\delta/2$, it follows that
\begingroup
\postdisplaypenalty=10000
\begin{align}
  \|\nabla^2f(x)\|_{\mathrm{op}}
  &\steprel{1}{=}\frac{2000\varepsilon}{\varphi(Q(0))}
  \left\|\varphi''(Q(x))\nabla Q(x)\nabla Q(x)^\top+\varphi'(Q(x))\nabla^2Q\right\|_{\mathrm{op}}\notag\\
  &\steprel{2}{\leq}\frac{2000\varepsilon}{\varphi(Q(0))}
  \left(\varphi''(Q(x))\|\nabla Q(x)\|^2+\varphi'(Q(x))\right)\notag\\
  &\eqsteprel{eq:focus-h-lb-q-gradient}{\leq}\frac{2000\varepsilon}{\varphi(Q(0))}
  \left(2Q(x)\varphi''(Q(x))+\varphi'(Q(x))\right)\notag\\
  &\eqsteprel{eq:focus-h-lb-curvature}{\leq}\frac{2000\varepsilon}{\varphi(Q(0))}\left(H_0+H_1\varphi(Q(x))\right)\notag\\
  &\eqsteprel{eq:focus-h-lb-normalization}{\leq}H_0+H_1f(x),
  \label{eq:focus-h-lb-hessian}
\end{align}
\endgroup
where \proofstep{1} applies the chain rule to~\eqref{eq:focus-h-lb-objective} and \proofstep{2} uses the triangle inequality, $\|vv^\top\|_{\mathrm{op}}=\|v\|^2$, and~\eqref{eq:focus-h-lb-quadratic}.

To control the variation of the right-hand side of~\eqref{eq:focus-h-lb-hessian} along a line segment, observe that for $t\neq\delta/2$,
\begin{align*}
  &\frac{\mathrm{d}}{\mathrm{d}t}\left[(H_0+H_1\varphi(t))^2-2H_1t(\varphi'(t))^2\right]\\
  &\quad=2H_1\varphi'(t)\left(H_0+H_1\varphi(t)-\varphi'(t)-2t\varphi''(t)\right)
  \eqsteprel{eq:focus-h-lb-curvature}{\geq}0.
\end{align*}
The expression in brackets is continuous at $\delta/2$ and equals $H_0^2$ at zero. Integrating on each of the two smooth pieces gives
\begin{equation}
  \label{eq:focus-h-lb-scalar-gradient}
  2H_1t(\varphi'(t))^2\leq(H_0+H_1\varphi(t))^2-H_0^2,\qquad t\geq0.
\end{equation}
Consequently,
\begin{align*}
  \|\nabla f(x)\|
  &\eqsteprel{eq:focus-h-lb-objective}{=}\frac{2000\varepsilon}{\varphi(Q(0))}\varphi'(Q(x))\|\nabla Q(x)\|\\
  &\eqsteprel{eq:focus-h-lb-q-gradient}{\leq}\frac{2000\varepsilon}{\varphi(Q(0))}\varphi'(Q(x))\sqrt{2Q(x)}\\
  &\eqsteprel{eq:focus-h-lb-scalar-gradient}{\leq}\frac{2000\varepsilon}{\varphi(Q(0))}\frac{H_0+H_1\varphi(Q(x))}{\sqrt{H_1}}\\
  &\eqsteprel{eq:focus-h-lb-normalization}{\leq}\frac{H_0+H_1f(x)}{\sqrt{H_1}}.
\end{align*}
Hence, for all $x\in\mathbb{R}^d$,
\begin{equation}
  \label{eq:focus-h-lb-log-gradient}
  \|\nabla\log(H_0+H_1f(x))\|=\frac{H_1\|\nabla f(x)\|}{H_0+H_1f(x)}\leq\sqrt{H_1}.
\end{equation}
For $\|y-x\|\leq r_1$ and $t\in[0,1]$, we obtain
\begingroup
\postdisplaypenalty=10000
\begin{align}
  H_0+H_1f(x+t(y-x))
  &\steprel{1}{\leq}(H_0+H_1f(x))e^{t\sqrt{H_1}\|y-x\|}\notag\\
  &\steprel{2}{\leq}(H_0+H_1f(x))e^{1/(2\sqrt{3}+\sqrt{6})}\notag\\
  &\leq2(H_0+H_1f(x)),
  \label{eq:focus-h-lb-local-growth}
\end{align}
\endgroup
where \proofstep{1} follows by integrating~\eqref{eq:focus-h-lb-log-gradient} along the segment and exponentiating, and \proofstep{2} uses the definition of $r_1$ in Assumption~\ref{ass:gap-dependent-smoothness}.

If $Q(x+t(y-x))$ is constant on $[0,1]$, then $f$ is constant along the segment and $\langle\nabla f(x),y-x\rangle=0$, so the desired inequality holds immediately. Otherwise, the equation $Q(x+t(y-x))=\delta/2$ has at most two solutions in $[0,1]$. The restriction of $f$ to the segment is continuously differentiable and twice continuously differentiable on each of the resulting open subintervals. Thus,
\begingroup
\postdisplaypenalty=10000
\begin{align}
  &f(y)-f(x)-\langle\nabla f(x),y-x\rangle\notag\\
  &\quad\steprel{1}{=}\int_0^1(1-t)\langle y-x,\nabla^2f(x+t(y-x))(y-x)\rangle\,\mathrm{d}t\notag\\
  &\quad\eqsteprel{eq:focus-h-lb-hessian}{\leq}\|y-x\|^2\int_0^1(1-t)(H_0+H_1f(x+t(y-x)))\,\mathrm{d}t\notag\\
  &\quad\eqsteprel{eq:focus-h-lb-local-growth}{\leq}2(H_0+H_1f(x))\|y-x\|^2\int_0^1(1-t)\,\mathrm{d}t\notag\\
  &\quad\steprel{2}{=}(H_0+H_1F(x))\|y-x\|^2,
  \label{eq:focus-h-lb-local-smoothness}
\end{align}
\endgroup
where \proofstep{1} follows from Taylor's formula with integral remainder applied piecewise, since the first derivative is continuous across the junctions and the one-sided second derivatives are finite, and \proofstep{2} uses $f^\star=0$. This proves Assumption~\ref{ass:gap-dependent-smoothness}.

\proofheading{Reduction to quadratic optimization.} For all $x,y\in\mathbb{R}^d$, we have
\begin{equation}
  \label{eq:focus-h-lb-comparison}
  \postdisplaypenalty=10000
  \mathcal{C}_f(x,y)
  \eqsteprel{eq:comparison-oracle}{=}\mathds{1}\{f(x)\geq f(y)\}
  \eqsteprel{eq:focus-h-lb-objective}{=}\mathds{1}\{\varphi(Q(x))\geq\varphi(Q(y))\}
  \steprel{1}{=}\mathcal{C}_Q(x,y),
\end{equation}
where \proofstep{1} uses the strict monotonicity of $\varphi$. Thus, every comparison of $f$ can be simulated by a single comparison of $Q$, including ties. The linear continuation in~\eqref{eq:focus-h-lb-transform} gives
\begingroup
\postdisplaypenalty=10000
\begin{align}
  \varphi(Q(0))
  &\eqsteprel{eq:focus-h-lb-quadratic}{\leq}\varphi(1000\delta)\notag\\
  &\eqsteprel{eq:focus-h-lb-transform}{=}\varphi(\delta/2)+\frac{1999\delta}{2}\varphi'(\delta/2)\notag\\
  &\steprel{1}{\leq}2000\left(\varphi(\delta/2)+\frac{\delta}{2}\varphi'(\delta/2)\right)\notag\\
  &\eqsteprel{eq:focus-h-lb-transform}{=}2000\varphi(\delta),
  \label{eq:focus-h-lb-linear-tail}
\end{align}
\endgroup
where \proofstep{1} uses $\varphi(\delta/2)\geq0$ and $\varphi'(\delta/2)>0$.

Suppose that $\mathbb{E}[f(x_{\mathrm{out}})-f^\star]\leq\varepsilon$. Since $\varphi(t)\geq H_0t$ for $t\geq0$ and the normalization factor in~\eqref{eq:focus-h-lb-objective} is positive, $\mathbb{E}[Q(x_{\mathrm{out}})]<\infty$. We therefore have
\begingroup
\postdisplaypenalty=10000
\begin{align*}
  \varphi(\mathbb{E}[Q(x_{\mathrm{out}})])
  &\steprel{1}{\leq}\mathbb{E}[\varphi(Q(x_{\mathrm{out}}))]\\
  &\eqsteprel{eq:focus-h-lb-objective}{=}\frac{\varphi(Q(0))}{2000\varepsilon}\mathbb{E}[f(x_{\mathrm{out}})]\\
  &\steprel{2}{\leq}\frac{\varphi(Q(0))}{2000}\\
  &\eqsteprel{eq:focus-h-lb-linear-tail}{\leq}\varphi(\delta),
\end{align*}
\endgroup
where \proofstep{1} follows from Jensen's inequality and \proofstep{2} uses the accuracy guarantee and $f^\star=0$. By strict monotonicity,
\begin{equation}
  \label{eq:focus-h-lb-target}
  \mathbb{E}[Q(x_{\mathrm{out}})]\leq\delta.
\end{equation}

\proofheading{Construction of the quadratic hard instances.} First suppose that $\min\{d,S\}\geq50000$. Following \citet[Appendix~B.4--B.5]{dorn2026lowerbounds}, let
\begin{equation*}
  k=\left\lfloor\frac{\min\{d,S\}}{1000}\right\rfloor,\qquad
  m=\left\lfloor\frac{d-1}{k}\right\rfloor,\qquad p=km,\qquad n=p+m.
\end{equation*}
Here $k\geq50$, $m\geq999$, and $d-k\leq p\leq d-1$. We use $p$ as the dimension in the results of \citet{dorn2026lowerbounds}, so their conditions $m\geq64$ and $p\geq8m$ hold.

Let $X\in\mathbb{R}^{n\times p}$ have independent standard Gaussian entries, let $W=X^\top X$, and fix a deterministic unit vector $u\in\mathbb{R}^p$. Using \citet[Eq.~(35)]{dorn2026lowerbounds}, we set
\begin{equation}
  \label{eq:focus-h-lb-moments}
  Y=W^{-1}u,\qquad a^2=\mathbb{E}\|Y\|^2=\frac{n-1}{m(m-1)(m-3)},\qquad t=\frac{7a}{4R}.
\end{equation}
The bounds~\eqref{eq:focus-h-lb-radial} and~\eqref{eq:focus-h-lb-spectrum} from Appendix~\ref{app:focus-standard-lower-bound} apply here as well, since they are independent of $t$. To control the initial gap, we also use the identity $(u^\top W^{-1}u)^{-1}\sim\chi^2_{m+1}$ from \citet[Appendix~B.4]{dorn2026lowerbounds}. In particular,
\begingroup
\postdisplaypenalty=10000
\begin{align*}
  \mathbb{P}\left((u^\top W^{-1}u)^{-1}\notin[m/2,2m]\right)
  &\steprel{1}{\leq}\mathbb{P}\left(\left|(u^\top W^{-1}u)^{-1}-(m+1)\right|\geq m/2\right)\\
  &\steprel{2}{\leq}\frac{2(m+1)}{(m/2)^2}\\
  &\steprel{3}{\leq}\frac1{100},
\end{align*}
\endgroup
where \proofstep{1} uses $m-1\geq m/2$, \proofstep{2} follows from Chebyshev's inequality since the mean and variance of $\chi^2_{m+1}$ are $m+1$ and $2(m+1)$, and \proofstep{3} uses $m\geq999$. Combining this bound with~\eqref{eq:focus-h-lb-spectrum} by the union bound gives
\begin{equation}
  \label{eq:focus-h-lb-event}
  \mathbb{P}(\mathcal{E})\geq\frac{97}{100},\qquad
  \mathcal{E}\coloneqq\left\{\|Y\|\leq\frac{7a}{4},\quad\frac{m^2}{10n}I\preceq W\preceq5nI,\quad
  \frac1{2m}\leq u^\top W^{-1}u\leq\frac2m\right\}.
\end{equation}

For each realization of $W$ in $\mathcal{E}$, consider
\begin{equation}
  \label{eq:focus-h-lb-wishart}
  Q_W(x)\coloneqq\frac1{10n}\left(x_{1:p}-\frac{Y}{t}\right)^\top W\left(x_{1:p}-\frac{Y}{t}\right),
\end{equation}
where $x_{1:p}$ denotes the first $p$ coordinates of $x\in\mathbb{R}^d$. Since $p\leq d-1$ and $\|Y/t\|\leq R$, we may choose a minimizer at the prescribed distance by setting
\begin{equation*}
  x^\star=\left(\frac{Y}{t},\sqrt{R^2-\|Y/t\|^2},0,\ldots,0\right).
\end{equation*}
Then $Q_W(x^\star)=0$ and $\|x^0-x^\star\|=R$. The Hessian has leading block $W/(5n)$ and zeros elsewhere, so~\eqref{eq:focus-h-lb-event} implies $0\preceq\nabla^2Q_W\preceq I$. Moreover,
\begingroup
\postdisplaypenalty=10000
\begin{align*}
  Q_W(0)
  &\eqsteprel{eq:focus-h-lb-wishart}{=}\frac{Y^\top WY}{10nt^2}\\
  &\steprel{1}{=}\frac{8R^2}{245na^2}u^\top W^{-1}u\\
  &\eqsteprel{eq:focus-h-lb-moments}{=}\frac{8R^2m(m-1)(m-3)}{245n(n-1)}u^\top W^{-1}u,
\end{align*}
\endgroup
where \proofstep{1} uses $WY=u$ and $t=7a/(4R)$. Thus, on $\mathcal{E}$,
\begin{equation*}
  \postdisplaypenalty=10000
  \begin{aligned}
    Q_W(0)
    &\eqsteprel{eq:focus-h-lb-event}{\geq}\frac{4R^2(m-1)(m-3)}{245n(n-1)}\\
    &\steprel{1}{\geq}\frac{R^2}{100k^2},
  \end{aligned}
  \qquad
  \begin{aligned}
    Q_W(0)
    &\eqsteprel{eq:focus-h-lb-event}{\leq}\frac{16R^2(m-1)(m-3)}{245n(n-1)}\\
    &\steprel{2}{\leq}\frac{R^2}{10k^2},
  \end{aligned}
\end{equation*}
where \proofstep{1} uses $n=m(k+1)$, $m\geq999$, and $k\geq50$, and \proofstep{2} uses $n-1\geq mk$ and $(m-1)(m-3)\leq m^2$. Choosing
\begin{equation}
  \label{eq:focus-h-lb-delta}
  \delta=\frac{R^2}{10000k^2}
\end{equation}
gives $100\delta\leq Q_W(0)\leq1000\delta$. Since $k\leq S/1000$, we also have $\delta\geq100R^2/S^2\geq64R^2/S^2$. This verifies~\eqref{eq:focus-h-lb-quadratic} and~\eqref{eq:focus-h-lb-scale}.

\proofheading{Lower bound on the number of comparisons.} Suppose an algorithm $\mathcal{A}$ achieves the desired accuracy using at most $T$ comparisons on every transformed instance. By~\eqref{eq:focus-h-lb-comparison} and~\eqref{eq:focus-h-lb-target}, its output satisfies
\begin{equation}
  \label{eq:focus-h-lb-conditional}
  \mathbb{E}_{\mathcal{A}}[Q_W(x_{\mathrm{out}})]\leq\delta,\qquad\forall W\in\mathcal{E},
\end{equation}
where $\mathbb{E}_{\mathcal{A}}$ denotes expectation over the internal randomness of the algorithm for fixed $W$. For every $x,y\in\mathbb{R}^d$,
\begin{equation}
  \label{eq:focus-h-lb-measurements}
  \postdisplaypenalty=10000
  Q_W(x)-Q_W(y)
  \steprel{1}{=}\frac{1}{10n}\left(x_{1:p}^\top Wx_{1:p}-y_{1:p}^\top Wy_{1:p}-\frac{2}{t}u^\top(x_{1:p}-y_{1:p})\right),
\end{equation}
where \proofstep{1} expands~\eqref{eq:focus-h-lb-wishart} and uses $WY=u$. Since $u$, $t$, and $n$ are deterministic, two scalar quadratic measurements of $W$ suffice per comparison, without access to $Y$ or the normalization factor in~\eqref{eq:focus-h-lb-objective}. We use the same simulation for every $W$, without testing membership in $\mathcal{E}$. Padding early termination with zero queries gives a budget of $2T$ adaptive scalar quadratic measurements.

On $\mathcal{E}$, we have
\begingroup
\postdisplaypenalty=10000
\begin{align}
  \mathbb{E}_{\mathcal{A}}\!\left[\|t(x_{\mathrm{out}})_{1:p}-Y\|^2\right]
  &\steprel{1}{\leq}\frac{100n^2t^2}{m^2}\mathbb{E}_{\mathcal{A}}[Q_W(x_{\mathrm{out}})]\notag\\
  &\eqsteprel{eq:focus-h-lb-conditional}{\leq}\frac{100n^2t^2}{m^2}\delta\notag\\
  &\steprel{2}{=}\frac{1225a^2}{40000}\frac{(k+1)^2}{k^2}\notag\\
  &\steprel{3}{\leq}\frac{a^2}{25},
  \label{eq:focus-h-lb-mse}
\end{align}
\endgroup
where \proofstep{1} follows from~\eqref{eq:focus-h-lb-wishart} and $W\succeq m^2I/(10n)$, \proofstep{2} substitutes~\eqref{eq:focus-h-lb-moments}, \eqref{eq:focus-h-lb-delta}, and $n=m(k+1)$, and \proofstep{3} uses $k\geq50$.

From the simulated output, form the observable estimator
\begin{equation*}
  \widehat h\coloneqq a\frac{(x_{\mathrm{out}})_{1:p}}{\|(x_{\mathrm{out}})_{1:p}\|},
\end{equation*}
with the convention $v/\|v\|=0$ at $v=0$. Then $\|\widehat h\|\leq a$. Taking expectations over the unconditional distribution of $W$ and the independent randomness of $\mathcal{A}$, we obtain
\begingroup
\postdisplaypenalty=10000
\begin{align}
  \frac1a\mathbb{E}\langle\widehat h,Y\rangle
  &\steprel{1}{\geq}\mathbb{E}\|Y\|-2\mathbb{E}\!\left[\|Y\|\mathds{1}\{\mathcal{E}^c\}\right]
  -2\mathbb{E}\!\left[\|t(x_{\mathrm{out}})_{1:p}-Y\|\mathds{1}\{\mathcal{E}\}\right]\notag\\
  &\steprel{2}{\geq}\mathbb{E}\|Y\|-2\sqrt{\mathbb{E}\|Y\|^2\,\mathbb{P}(\mathcal{E}^c)}-\frac{2a}{5}\notag\\
  &\steprel{3}{\geq}\left(\frac{39}{40}-2\sqrt{\frac{3}{100}}-\frac25\right)a\notag\\
  &\geq\frac{a}{5},
  \label{eq:focus-h-lb-correlation}
\end{align}
\endgroup
where \proofstep{1} applies~\eqref{eq:focus-h-lb-direction} with $v=t(x_{\mathrm{out}})_{1:p}$ on $\mathcal{E}$ and uses $\langle\widehat h,Y\rangle\geq-a\|Y\|$ on $\mathcal{E}^c$, \proofstep{2} uses the Cauchy--Schwarz inequality and~\eqref{eq:focus-h-lb-mse} conditional on $W$ in $\mathcal{E}$, and \proofstep{3} follows from~\eqref{eq:focus-h-lb-moments}, \eqref{eq:focus-h-lb-radial}, and~\eqref{eq:focus-h-lb-event}.

The estimator $\widehat h$ is measurable with respect to the seed and the measurement history. Since $\|\widehat h\|\leq a$ and~\eqref{eq:focus-h-lb-correlation} gives $\mathbb{E}\langle\widehat h,Y\rangle\geq a^2/5$, we can apply \citet[Lemma~B.8]{dorn2026lowerbounds} with $c=1/5$. Its parameter $B$ satisfies
\begin{equation*}
  \postdisplaypenalty=10000
  B=\frac{(m-1)^2a^2}{25}
  \eqsteprel{eq:focus-h-lb-moments}{=}\frac{(n-1)(m-1)}{25m(m-3)}
  \steprel{1}{\geq}\frac{k}{25}
  \steprel{2}{\geq}2,
\end{equation*}
where \proofstep{1} uses $(n-1)(m-1)-km(m-3)=2km+(m-1)^2$ and \proofstep{2} uses $k\geq50$. Consequently,
\begin{equation}
  \label{eq:focus-h-lb-large}
  \postdisplaypenalty=10000
  2T\steprel{1}{\geq}\frac{n(B-1)^2}{4B}
  \steprel{2}{\geq}\frac{nB}{16}
  \geq\frac{nk}{400}
  \steprel{3}{=}\Omega(d\min\{d,S\}),
\end{equation}
where \proofstep{1} combines the simulation in~\eqref{eq:focus-h-lb-measurements} with \citet[Eq.~(33)]{dorn2026lowerbounds}, \proofstep{2} uses $B-1\geq B/2$, and \proofstep{3} follows from $n\geq p\geq d-k\geq999d/1000$ and $k\geq\min\{d,S\}/2000$.

\proofheading{Remaining parameter regime.} Suppose that $\min\{d,S\}<50000$. It suffices to prove a lower bound of $\Omega(d)$ comparisons. Let $v$ be uniformly distributed on $\{-1,1\}^d$, independently of the algorithmic seed, and consider
\begin{equation*}
  Q_v(x)\coloneqq\frac12\left\|x-\frac{R}{\sqrt d}v\right\|^2,\qquad
  \delta=\frac{R^2}{200}.
\end{equation*}
Here $x^\star=Rv/\sqrt d$, $\|x^\star\|=R$, $\nabla^2Q_v=I$, and $Q_v(0)=100\delta$. Since $S\geq128$, we have $\delta\geq64R^2/S^2$. Thus, $Q_v$ satisfies~\eqref{eq:focus-h-lb-quadratic} and~\eqref{eq:focus-h-lb-scale}. Applying~\eqref{eq:focus-h-lb-target} for each $v$ and averaging over $v$ gives
\begin{equation*}
  \mathbb{E}\left\|x_{\mathrm{out}}-\frac{R}{\sqrt d}v\right\|^2\leq2\delta=\frac{R^2}{100}.
\end{equation*}
By Markov's inequality,
\begin{equation}
  \label{eq:focus-h-lb-success}
  \mathbb{P}\left(\left\|x_{\mathrm{out}}-\frac{R}{\sqrt d}v\right\|\leq\frac R2\right)
  \geq1-\frac{4}{R^2}\mathbb{E}\left\|x_{\mathrm{out}}-\frac{R}{\sqrt d}v\right\|^2
  \geq\frac{24}{25}.
\end{equation}
On the other hand, for any fixed $x\neq0$,
\begingroup
\postdisplaypenalty=10000
\begin{align}
  \mathbb{P}_v\left(\left\|x-\frac{R}{\sqrt d}v\right\|\leq\frac R2\right)
  &\steprel{1}{=}\mathbb{P}_v\left(\left\langle\frac{x}{\|x\|},v\right\rangle\geq\sqrt d\left(\frac{\|x\|}{2R}+\frac{3R}{8\|x\|}\right)\right)\notag\\
  &\steprel{2}{\leq}\mathbb{P}_v\left(\left\langle\frac{x}{\|x\|},v\right\rangle\geq\frac{\sqrt d}{2}\right)\notag\\
  &\steprel{3}{\leq}e^{-d/8},
  \label{eq:focus-h-lb-hoeffding}
\end{align}
\endgroup
where \proofstep{1} expands the squared distance using $\|v\|^2=d$, \proofstep{2} uses $\|x\|/(2R)+3R/(8\|x\|)\geq\sqrt{3}/2$, and \proofstep{3} applies Hoeffding's inequality to the independent Rademacher variables $v_i$ with weights $x_i/\|x\|$. The probability on the left is zero when $x=0$.

For each fixed seed, the binary decision tree of depth at most $T$ has at most $2^T$ leaves and therefore at most $2^T$ possible outputs. Taking a union bound over these outputs in~\eqref{eq:focus-h-lb-hoeffding} and averaging over the independent seed gives
\begin{equation*}
  \frac{24}{25}\eqsteprel{eq:focus-h-lb-success}{\leq}
  \mathbb{P}\left(\left\|x_{\mathrm{out}}-\frac{R}{\sqrt d}v\right\|\leq\frac R2\right)
  \leq2^Te^{-d/8}.
\end{equation*}
Taking logarithms yields
\begin{equation}
  \label{eq:focus-h-lb-small}
  T\geq\frac{d/8-\log(25/24)}{\log2}\geq\frac{d}{10}.
\end{equation}

\proofheading{Final lower bound.} Combining~\eqref{eq:focus-h-lb-large} and~\eqref{eq:focus-h-lb-small}, we conclude that
\begingroup
\postdisplaypenalty=10000
\begin{align*}
  T&=\Omega(d\min\{d,S\})\\
  &\steprel{1}{=}\Omega\!\left(d\min\left\{d,\sqrt{\frac{H_0R^2}{\varepsilon}}+\frac{\sqrt{H_1R^2}}{\log(2+H_1\varepsilon/H_0)}\right\}\right),
\end{align*}
\endgroup
where \proofstep{1} uses the fact that the sum of two nonnegative numbers lies between their maximum and twice their maximum. This completes the proof of Theorem~\ref{thm:focus-h-lower-bound}.
\end{proof}

\proofheading{Optimality of the two terms in Theorem~\ref{thm:focus-gap-dependent-smoothness}.} For $H_1=0$ and $128\leq\sqrt{H_0R^2/\varepsilon}\leq d$, Theorem~\ref{thm:focus-h-lower-bound} gives
\begin{equation*}
  T=\Omega\!\left(d\sqrt{\frac{H_0R^2}{\varepsilon}}\right),
\end{equation*}
which matches the first term up to absolute constants. To isolate the second term, take $\varepsilon=H_0R^2$ and assume that $128\leq\sqrt{H_1R^2}/\log(2+H_1R^2)\leq d$. Since $\log(2+H_1R^2)\leq2\log(2+\sqrt{H_1R^2})$, Theorem~\ref{thm:focus-h-lower-bound} yields
\begin{equation*}
  T=\Omega\!\left(\frac{d\sqrt{H_1R^2}}{\log(2+\sqrt{H_1R^2})}\right).
\end{equation*}
On these instances, $F_0/\varepsilon=2000$, so Theorem~\ref{thm:focus-gap-dependent-smoothness} gives $O(d\sqrt{H_1R^2})$ comparisons. Thus, the joint dependence on $d$ and $\sqrt{H_1R^2}$ is optimal up to a single logarithmic factor in this regime. Whether the factor $\log(F_0/\varepsilon)$ in the upper bound is necessary remains open.

\subsection{\texorpdfstring{$(L_0,L_1)$}{(L0,L1)}-Smooth Convex Setting}
\label{app:focus-l-lower-bound}

We adapt the equal-slope chain and the random orthogonal embedding of \citet[Section~4.1 and Appendices~A.6 and~B.1]{rudomanov2026descending} to the comparison oracle~\eqref{eq:comparison-oracle}. We place the chain in a random subspace and bound the number of comparisons needed to find sufficiently many linearly independent points near it.

\begingroup
\tcbset{statement box/.append style={unbreakable}}
\begin{theorem}[Lower bound under $(L_0,L_1)$-smoothness]
  \label{thm:focus-l-lower-bound}
  Let $L_0>0$, $L_1\geq0$, $R>0$, and $\varepsilon>0$ satisfy
  \begin{equation*}
    \max\left\{\sqrt{\frac{L_0R^2}{\varepsilon}},\left(\frac{L_1R}{\log(2+L_1^2\varepsilon/L_0)}\right)^{2/3}\right\}\geq2048.
  \end{equation*}
  Suppose an algorithm uses only the comparison oracle~\eqref{eq:comparison-oracle} and guarantees $\mathbb{E}[f(x_{\mathrm{out}})-f^\star]\leq\varepsilon$ for every objective satisfying Assumptions~\ref{ass:convexity} and~\ref{ass:gradient-dependent-smoothness} with a minimizer $x^\star$ at distance $R=\|x^0-x^\star\|$ and initial gap $F_0=2000\varepsilon$. Then, even if $R$ and $F_0$ are known, the worst-case number of comparisons satisfies
  \begin{equation*}
    T=\Omega\!\left(d\min\left\{d,\sqrt{\frac{L_0R^2}{\varepsilon}}\right\}
    +d\min\left\{d^{1/4},\left(\frac{L_1R}{\log(2+L_1^2\varepsilon/L_0)}\right)^{2/3}\right\}\right).
  \end{equation*}
\end{theorem}
\endgroup

\begin{proof}[Proof of Theorem~\ref{thm:focus-l-lower-bound}]
\setlength{\jot}{2pt}
By translation, we may take $x^0=0$. We first obtain the term involving $L_0$ from Theorem~\ref{thm:focus-h-lower-bound}. For the term involving $L_1$, we construct a chain of length $n$ and show that achieving the desired accuracy requires a budget of $\Omega(dn)$ comparisons.

\proofheading{Lower bound for the first term.} With $H_0=L_0/2$ and $H_1=0$, Assumption~\ref{ass:gap-dependent-smoothness} gives $f(y)\leq f(x)+\langle\nabla f(x),y-x\rangle+(L_0/2)\|y-x\|^2$ for all $x,y\in\mathbb{R}^d$. Thus, Assumption~\ref{ass:gradient-dependent-smoothness} holds for any $L_1\geq0$. Whenever $\sqrt{L_0R^2/\varepsilon}\geq128\sqrt{2}$, Theorem~\ref{thm:focus-h-lower-bound} yields
\begin{equation}
  \label{eq:focus-l-lb-standard}
  T=\Omega\!\left(d\min\left\{d,\sqrt{\frac{L_0R^2}{2\varepsilon}}\right\}\right)
  =\Omega\!\left(d\min\left\{d,\sqrt{\frac{L_0R^2}{\varepsilon}}\right\}\right).
\end{equation}
If $\sqrt{L_0R^2/\varepsilon}$ is the larger of the two quantities in the hypothesis, then~\eqref{eq:focus-l-lb-standard} already implies the claim since $d^{1/4}\leq d$. It therefore remains to consider
\begin{equation}
  \label{eq:focus-l-lb-regime}
  \left(\frac{L_1R}{\log(2+L_1^2\varepsilon/L_0)}\right)^{2/3}
  \geq\max\left\{2048,\sqrt{\frac{L_0R^2}{\varepsilon}}\right\}.
\end{equation}
In particular, $L_1>0$. If $\sqrt{L_0R^2/\varepsilon}<128\sqrt{2}$, the first term is at most $128\sqrt{2}\,d$, so a lower bound of order $d$ will also cover this case.

\proofheading{Construction of the objective.} Set
\begin{equation}
  \label{eq:focus-l-lb-length}
  n\coloneqq\max\left\{1,\left\lfloor\min\left\{
  \frac1{2048}\left(\frac{L_1R}{\log(2+L_1^2\varepsilon/L_0)}\right)^{2/3},
  \frac{d^{1/4}}{64}\right\}\right\rfloor\right\}.
\end{equation}
For $d\geq8$, draw a uniformly random $\lfloor d/8\rfloor$-dimensional subspace $U$ of $\mathbb{R}^d$ and, conditionally on $U$, a uniformly random orthonormal frame $v_1,\ldots,v_n$ in $U$, independently of the algorithmic seed. This is possible since $n\leq\lfloor d/8\rfloor$ when $n=1$ and $d\geq2^{24}n^4$ when $n\geq2$. For $d<8$, take $U=\mathbb{R}^d$ and any unit vector $v_1$, as $n=1$. Write $P_U$ for the orthogonal projection onto $U$. Define
\begin{equation}
  \label{eq:focus-l-lb-scale}
  b\coloneqq\frac{R}{128\sqrt{\sum_{k=n}^{2n-1}k^2}},
  \qquad
  \frac{R}{256n^{3/2}}\leq b\leq\frac{R}{128n^{3/2}},
\end{equation}
where the bounds follow from $n^3\leq\sum_{k=n}^{2n-1}k^2\leq4n^3$. For $x\in\mathbb{R}^d$, let
\begin{align}
  h_i(x)&\coloneqq128(2n-i)b+\langle v_i,x\rangle,\qquad i=1,\ldots,n,\notag\\
  h_{n+1}(x)&\coloneqq\|P_{U^\perp}x\|-2b,\qquad
  h_{n+2}(x)\coloneqq\|x\|-4R.
  \label{eq:focus-l-lb-components}
\end{align}
The first $n$ components form the chain. The last two limit the information that queries far from $U$ or far from the origin can reveal about the frame. Define the regularizer $r$ on $[0,1]$ by
\begin{equation}
  \label{eq:focus-l-lb-regularizer}
  r(0)=0,\qquad r'(p)=\frac{32}{L_1}\log\left(1+\left(e^{L_1b/32}-1\right)p\right).
\end{equation}
Since $r'$ is strictly increasing with $r'(0)=0$ and $r'(1)=b$, we have $0<r(1)<b$. Choose
\begin{equation}
  \label{eq:focus-l-lb-weights}
  w_1=\cdots=w_n\coloneqq\frac{2000\varepsilon}{128(2n-1)b-r(1)},
  \qquad w_{n+1}=w_{n+2}\coloneqq\frac{4R}{b}w_1
\end{equation}
and set
\begin{equation}
  \label{eq:focus-l-lb-objective}
  f(x)\coloneqq\max_{\substack{p\in\mathbb{R}^{n+2}_+\\\sum_{i=1}^{n+2}p_i\leq1}}
  \sum_{i=1}^{n+2}w_i\big(p_i h_i(x)-r(p_i)\big).
\end{equation}
The function $f$ is convex as a pointwise maximum of convex functions and nonnegative since $p=0$ is feasible. The feasible set is compact and the maximand is strictly concave in $p$, so the maximizer $p(x)$ exists and is unique. For any $i$ with $p_i(x)>0$ and any $j$, we have
\begingroup
\postdisplaypenalty=10000
\begin{align}
  w_i h_i(x)
  &\steprel{1}{>}w_i\big(h_i(x)-r'(p_i(x))\big)\notag\\
  &\steprel{2}{\geq}\max\left\{0,w_j\big(h_j(x)-r'(p_j(x))\big)\right\}\notag\\
  &\steprel{3}{\geq}\max\{0,w_j(h_j(x)-b)\},
  \label{eq:focus-l-lb-active}
\end{align}
\endgroup
where \proofstep{1} uses $r'(p_i(x))>0$, \proofstep{2} follows from the nonpositive directional derivatives of the maximand at $p(x)$ along the feasible directions $-e_i$ and $e_j-e_i$, and \proofstep{3} uses $r'(p_j(x))\leq b$.

Whenever either norm in~\eqref{eq:focus-l-lb-components} is nondifferentiable, its component is strictly negative in a neighborhood of the point. By~\eqref{eq:focus-l-lb-active}, the corresponding coordinate of the maximizer vanishes throughout that neighborhood, so we can omit the component locally before applying Danskin's theorem. Thus, $f$ is differentiable and
\begin{equation}
  \label{eq:focus-l-lb-gradient}
  \nabla f(x)=\sum_{i=1}^{n+2}w_i p_i(x)\nabla h_i(x),
\end{equation}
where a term with $p_i(x)=0$ is understood to be zero. This proves Assumption~\ref{ass:convexity}.

\proofheading{Initial distance and objective gap.} Since $r'(0)=0$, we have $f(x)=0$ if and only if $h_i(x)\leq0$ for every $i$. Indeed, if $h_i(x)>0$, taking $p=t e_i$ for sufficiently small $t>0$ gives a positive value in~\eqref{eq:focus-l-lb-objective}. Conversely, if all components are nonpositive, $p=0$ is optimal. Hence,
\begingroup
\postdisplaypenalty=10000
\begin{align}
  x^\star&\coloneqq-128b\sum_{i=1}^n(2n-i)v_i,\qquad
  \|x^\star\|^2\steprel{1}{=}128^2b^2\sum_{k=n}^{2n-1}k^2\eqsteprel{eq:focus-l-lb-scale}{=}R^2,\notag\\
  f^\star&=f(x^\star)\steprel{2}{=}0,\qquad
  F_0=f(0)\steprel{3}{=}w_1\big(128(2n-1)b-r(1)\big)\eqsteprel{eq:focus-l-lb-weights}{=}2000\varepsilon,
  \label{eq:focus-l-lb-minimum}
\end{align}
\endgroup
where \proofstep{1} uses orthonormality, \proofstep{2} follows from $h_i(x^\star)=0$ for $i\leq n$, $h_{n+1}(x^\star)=-2b$, and $h_{n+2}(x^\star)=-3R$, and \proofstep{3} uses $p(0)=e_1$ since~\eqref{eq:focus-l-lb-active} excludes all other components and $h_1(0)>r'(1)$. In fact, any minimizer $x$ satisfies $\|x\|^2\geq\sum_{i=1}^n\langle v_i,x\rangle^2\geq128^2b^2\sum_{k=n}^{2n-1}k^2=R^2$.

\proofheading{Verification of Assumption~\ref{ass:gradient-dependent-smoothness}.} We first bound the weights relative to the curvature of $r$. By~\eqref{eq:focus-l-lb-regime} and~\eqref{eq:focus-l-lb-length},
\begingroup
\postdisplaypenalty=10000
\begin{align}
  L_1R&\geq(2048n)^{3/2}\log(2+L_1^2\varepsilon/L_0),\notag\\
  \frac{L_1^2\varepsilon}{L_0}
  &\steprel{1}{\geq}\left(\frac{L_1R}{\log(2+L_1^2\varepsilon/L_0)}\right)^{2/3}\log^2(2+L_1^2\varepsilon/L_0)\notag\\
  &\geq2048n\log^2(2+L_1^2\varepsilon/L_0)\steprel{2}{\geq}2048n,\notag\\
  \frac{L_1b}{32}
  &\eqsteprel{eq:focus-l-lb-scale}{\geq}\frac{L_1R}{8192n^{3/2}}
  \geq 8\sqrt{2}\log(2+L_1^2\varepsilon/L_0)
  \geq2\log(2+L_1^2\varepsilon/L_0),
  \label{eq:focus-l-lb-parameters}
\end{align}
\endgroup
where \proofstep{1} follows by squaring~\eqref{eq:focus-l-lb-regime} and using $L_1^2\varepsilon/L_0=(L_1R)^2/(L_0R^2/\varepsilon)$, and \proofstep{2} first uses $L_1^2\varepsilon/L_0\geq2048n\log^2 2>1$, which implies $\log(2+L_1^2\varepsilon/L_0)>1$. In particular, $L_1b\geq64$. The weights satisfy
\begingroup
\postdisplaypenalty=10000
\begin{align}
  w_1
  &\eqsteprel{eq:focus-l-lb-weights}{=}\frac{2000\varepsilon}{128(2n-1)b-r(1)}
  \steprel{1}{\leq}\frac{2000\varepsilon}{127(2n-1)b}
  \steprel{2}{\leq}\frac{2048\varepsilon\sqrt n}{R},\notag\\
  \max_i w_i
  &\eqsteprel{eq:focus-l-lb-weights}{=}\frac{4R}{b}w_1
  \eqsteprel{eq:focus-l-lb-scale}{\leq}1024n^{3/2}w_1
  \leq\frac{2^{21}\varepsilon n^2}{R},
  \label{eq:focus-l-lb-weight-bound}
\end{align}
\endgroup
where \proofstep{1} uses $r(1)<b$ and \proofstep{2} follows from $128(2n-1)b\geq R/\sqrt n$ since $\sum_{k=n}^{2n-1}k^2\leq n(2n-1)^2$. Consequently, for every $i$,
\begingroup
\postdisplaypenalty=10000
\begin{align}
  \frac{L_1w_i}{L_0}
  &\eqsteprel{eq:focus-l-lb-weight-bound}{\leq}\frac{2^{21}n^2}{L_1R}\frac{L_1^2\varepsilon}{L_0}\notag\\
  &\eqsteprel{eq:focus-l-lb-parameters}{\leq}\frac{(L_1^2\varepsilon/L_0)^{3/2}}{2\log(2+L_1^2\varepsilon/L_0)}\notag\\
  &\steprel{1}{\leq}(2+L_1^2\varepsilon/L_0)^2-1
  \eqsteprel{eq:focus-l-lb-parameters}{\leq}e^{L_1b/32}-1,
  \label{eq:focus-l-lb-weight-ratio}
\end{align}
\endgroup
where \proofstep{1} uses $L_1^2\varepsilon/L_0\geq1$ and $\log(2+L_1^2\varepsilon/L_0)\geq1$.

We next show that the gradient contributions of the two norms cannot cancel the contribution of the chain. For brevity, write $p=p(x)$ and $q=p(y)$. By~\eqref{eq:focus-l-lb-active}, $p_i>0$ for $i\leq n$ implies $\langle v_i,x\rangle>-128(2n-i)b$. Thus,
\begingroup
\postdisplaypenalty=10000
\begin{align}
  \left\langle\sum_{i=1}^n w_i p_i v_i,x\right\rangle
  &\geq-128b\sum_{i=1}^n(2n-i)w_i p_i\notag\\
  &\steprel{1}{\geq}-128b\left(\sum_{k=n}^{2n-1}k^2\right)^{1/2}
  \left(\sum_{i=1}^n w_i^2p_i^2\right)^{1/2}\notag\\
  &\eqsteprel{eq:focus-l-lb-scale}{=}-R\left(\sum_{i=1}^n w_i^2p_i^2\right)^{1/2},
  \label{eq:focus-l-lb-cross}
\end{align}
\endgroup
where \proofstep{1} applies the Cauchy--Schwarz inequality. If $p_{n+2}>0$, then $\|x\|>4R$ by~\eqref{eq:focus-l-lb-active}. Moreover, $P_{U^\perp}x$ is orthogonal to each $v_i$ and $\langle P_{U^\perp}x,x\rangle=\|P_{U^\perp}x\|^2\geq0$. Expanding the squared norm in~\eqref{eq:focus-l-lb-gradient} gives
\begingroup
\postdisplaypenalty=10000
\begin{align}
  \|\nabla f(x)\|^2
  &\steprel{1}{\geq}\sum_{i=1}^{n+2}w_i^2p_i^2
    -\frac{w_{n+2}p_{n+2}}2\left(\sum_{i=1}^nw_i^2p_i^2\right)^{1/2}\notag\\
  &\steprel{2}{\geq}\frac34\sum_{i=1}^{n+2}w_i^2p_i^2,
  \qquad\text{and hence}\qquad \max_i w_ip_i\leq2\|\nabla f(x)\|,
  \label{eq:focus-l-lb-gradient-bound}
\end{align}
\endgroup
where \proofstep{1} uses orthonormality and bounds the only potentially negative cross term by~\eqref{eq:focus-l-lb-cross} and $2R/\|x\|<1/2$ when $p_{n+2}>0$, and \proofstep{2} uses $2ab\leq a^2+b^2$.

We now control the change in the maximizer from $p$ to $q$. For $s\in\mathbb{R}$ with $|s|\leq1/L_1$, put $u=(1+(e^{L_1b/32}-1)q_i)/(1+(e^{L_1b/32}-1)p_i)$ and $v=L_1s/32$. Then
\begingroup
\postdisplaypenalty=10000
\begin{align}
  &(q_i-p_i)s-r(q_i)+r(p_i)+r'(p_i)(q_i-p_i)\notag\\
  &\quad\steprel{1}{=}\frac{32}{L_1}\left(p_i+\frac1{e^{L_1b/32}-1}\right)
  (uv-u\log u+u-v-1)\notag\\
  &\quad\steprel{2}{\leq}\frac{32}{L_1}\left(p_i+\frac1{e^{L_1b/32}-1}\right)(e^v-1-v)\notag\\
  &\quad\steprel{3}{\leq}\frac{L_1}{32}\left(p_i+\frac1{e^{L_1b/32}-1}\right)s^2,
  \label{eq:focus-l-lb-regularizer-bound}
\end{align}
\endgroup
where \proofstep{1} integrates $r'(t)-r'(p_i)$ from $p_i$ to $q_i$ using~\eqref{eq:focus-l-lb-regularizer}, \proofstep{2} uses $\max_{u>0}(uv-u\log u+u)=e^v$, and \proofstep{3} uses $e^v-1-v\leq e^{|v|}v^2/2\leq v^2$ for $|v|\leq1/32$.

Fix $\|y-x\|\leq1/L_1$. Each $h_i$ is $1$-Lipschitz, so we can take $s=h_i(y)-h_i(x)$ in~\eqref{eq:focus-l-lb-regularizer-bound}. Subtracting the linear combination of the component increments yields
\begingroup
\postdisplaypenalty=10000
\begin{align}
  &f(y)-f(x)-\sum_{i=1}^{n+2}w_ip_i\big(h_i(y)-h_i(x)\big)\notag\\
  &\quad\eqsteprel{eq:focus-l-lb-objective}{=}
  \sum_{i=1}^{n+2}w_i\big((q_i-p_i)h_i(y)-r(q_i)+r(p_i)\big)\notag\\
  &\quad\steprel{1}{\leq}
  \sum_{i=1}^{n+2}w_i\big((q_i-p_i)(h_i(y)-h_i(x)+r'(p_i))-r(q_i)+r(p_i)\big)\notag\\
  &\quad\eqsteprel{eq:focus-l-lb-regularizer-bound}{\leq}
  \frac{L_1}{32}\sum_{i=1}^{n+2}w_i\left(p_i+\frac1{e^{L_1b/32}-1}\right)(h_i(y)-h_i(x))^2\notag\\
  &\quad\steprel{2}{\leq}
  \frac{L_0+2L_1\|\nabla f(x)\|}{32}\sum_{i=1}^{n+2}(h_i(y)-h_i(x))^2,
  \label{eq:focus-l-lb-variation}
\end{align}
\endgroup
where \proofstep{1} uses the optimality condition $\sum_i w_i(q_i-p_i)(h_i(x)-r'(p_i))\leq0$ at $p$ in the feasible direction $q-p$, and \proofstep{2} combines~\eqref{eq:focus-l-lb-weight-ratio} and~\eqref{eq:focus-l-lb-gradient-bound}. Furthermore,
\begingroup
\postdisplaypenalty=10000
\begin{align}
  \sum_{i=1}^{n+2}(h_i(y)-h_i(x))^2
  &\steprel{1}{\leq}\sum_{i=1}^n\langle v_i,y-x\rangle^2
  +\|P_{U^\perp}(y-x)\|^2+\|y-x\|^2\notag\\
  &\steprel{2}{\leq}3\|y-x\|^2,
  \label{eq:focus-l-lb-increments}
\end{align}
\endgroup
where \proofstep{1} applies the reverse triangle inequality to both norms and \proofstep{2} uses orthonormality and the nonexpansiveness of $P_{U^\perp}$.

For $a\neq0$, the inequality $\sqrt{1+t}\leq1+t/2$ for $t\geq-1$ gives
\begin{equation*}
  \|a+h\|-\|a\|-\left\langle\frac{a}{\|a\|},h\right\rangle
  \leq\frac{\|h\|^2}{2\|a\|}.
\end{equation*}
By~\eqref{eq:focus-l-lb-active}, $p_{n+1}>0$ implies $\|P_{U^\perp}x\|>2b$ and $p_{n+2}>0$ implies $\|x\|>4R$. Applying the preceding inequality only to active norm components, we obtain
\begingroup
\postdisplaypenalty=10000
\begin{align}
  &f(y)-f(x)-\langle\nabla f(x),y-x\rangle\notag\\
  &\quad\steprel{1}{\leq}
  \left(\frac{3(L_0+2L_1\|\nabla f(x)\|)}{32}
  +\frac{w_{n+1}p_{n+1}}{4b}+\frac{w_{n+2}p_{n+2}}{8R}\right)\|y-x\|^2\notag\\
  &\quad\eqsteprel{eq:focus-l-lb-gradient-bound}{\leq}
  \left(\frac{3(L_0+2L_1\|\nabla f(x)\|)}{32}
  +2\|\nabla f(x)\|\left(\frac1{4b}+\frac1{8R}\right)\right)\|y-x\|^2\notag\\
  &\quad\steprel{2}{\leq}\left(\frac3{32}L_0+\frac{51}{256}L_1\|\nabla f(x)\|\right)\|y-x\|^2\notag\\
  &\quad\leq\frac{L_0+L_1\|\nabla f(x)\|}{2}\|y-x\|^2,
  \label{eq:focus-l-lb-smoothness}
\end{align}
\endgroup
where \proofstep{1} combines~\eqref{eq:focus-l-lb-gradient}, \eqref{eq:focus-l-lb-variation}, and~\eqref{eq:focus-l-lb-increments} with the two norm remainders, and \proofstep{2} uses $b\leq R$ and $L_1b\geq64$ to obtain $2(1/(4b)+1/(8R))\leq3L_1/256$. This proves Assumption~\ref{ass:gradient-dependent-smoothness}.

\proofheading{Information revealed by a query point.} First consider a point $x$ outside the region
\begin{equation}
  \label{eq:focus-l-lb-tube}
  \|x\|<10R,\qquad \|P_{U^\perp}x\|<8b.
\end{equation}
For $i\leq n$, we have $h_i(x)\leq R+\|x\|$ by~\eqref{eq:focus-l-lb-scale}. On the other hand,
\begingroup
\postdisplaypenalty=10000
\begin{align}
  \max_{\ell\in\{n+1,n+2\}}w_\ell(h_\ell(x)-b)
  &\steprel{1}{\geq}\frac{4Rw_1}{b}
  \begin{cases}
    \|x\|-5R,&\|x\|\geq10R,\\
    5b,&\|x\|<10R,\ \|P_{U^\perp}x\|\geq8b
  \end{cases}\notag\\
  &\steprel{2}{\geq}w_1\max\{20R,R+\|x\|\},
  \label{eq:focus-l-lb-suppression}
\end{align}
\endgroup
where \proofstep{1} uses~\eqref{eq:focus-l-lb-components}, \eqref{eq:focus-l-lb-weights}, and $b\leq R$, and \proofstep{2} uses $\|x\|-5R\geq\|x\|/2$ in the first case and $R+\|x\|<11R$ in the second. By~\eqref{eq:focus-l-lb-active}, $p_i(x)=0$ for every $i\leq n$. Hence, given $U$, we can evaluate $f(x)$ using only the two norm components. Moreover,
\begin{equation}
  \label{eq:focus-l-lb-outside}
  \postdisplaypenalty=10000
  f(x)\steprel{1}{\geq}\max_{\ell\in\{n+1,n+2\}}w_\ell(h_\ell(x)-b)
  \eqsteprel{eq:focus-l-lb-suppression}{\geq}20Rw_1
  \steprel{2}{\geq}40000\varepsilon,
\end{equation}
where \proofstep{1} takes $p=e_\ell$ in~\eqref{eq:focus-l-lb-objective} and uses $r(1)<b$, and \proofstep{2} uses $128(2n-1)b-r(1)\leq R$ in~\eqref{eq:focus-l-lb-weights}.

Now suppose that $x$ satisfies~\eqref{eq:focus-l-lb-tube} and, for some $0\leq j<n$,
\begin{equation}
  \label{eq:focus-l-lb-hidden}
  |\langle v_i,x\rangle|\leq48b,\qquad j<i\leq n.
\end{equation}
For every $j+1<i\leq n$, we have
\begin{equation}
  \label{eq:focus-l-lb-chain}
  h_{j+1}(x)-h_i(x)
  \eqsteprel{eq:focus-l-lb-components}{=}128(i-j-1)b+\langle v_{j+1}-v_i,x\rangle
  \eqsteprel{eq:focus-l-lb-hidden}{\geq}128b-96b=32b>b.
\end{equation}
Since the first $n$ weights are equal, \eqref{eq:focus-l-lb-active} implies $p_i(x)=0$ for $j+1<i\leq n$. Thus, $U$ and $v_1,\ldots,v_{j+1}$ suffice to evaluate $f(x)$. Also,
\begingroup
\postdisplaypenalty=10000
\begin{align}
  f(x)
  &\steprel{1}{\geq}w_1\big(h_{j+1}(x)-r(1)\big)\notag\\
  &\steprel{2}{\geq}w_1(128n-49)b\notag\\
  &\eqsteprel{eq:focus-l-lb-weights}{=}1000\varepsilon+w_1\big(15b+r(1)/2\big)
  >1000\varepsilon,
  \label{eq:focus-l-lb-inside}
\end{align}
\endgroup
where \proofstep{1} takes $p=e_{j+1}$ in~\eqref{eq:focus-l-lb-objective} and \proofstep{2} uses $2n-j-1\geq n$, \eqref{eq:focus-l-lb-hidden}, and $r(1)<b$.

\proofheading{Simulation of adaptive comparisons.} Assume $d\geq8$. We couple the algorithm with a simulator using the same seed, subspace, and frame. The simulator initially knows $U$ and $v_1$. It processes the two points of each comparison in order and processes the output as one additional point. Only the binary comparison responses are passed to the algorithm. Let $V_0=\{0\}$ and let $V_j$ be the span of the first $j$ recorded points. With $j<n$ points already recorded, the simulator records the current point $x$ precisely when
\begin{equation}
  \label{eq:focus-l-lb-record}
  \|x\|<10R,\qquad \|P_{U^\perp}x\|<8b,\qquad
  \operatorname{dist}(x,V_j)>32b.
\end{equation}
Upon recording $x$, the simulator adds $x$ to the span and increments $j$. It stops at the $n$-th record. Immediately after each earlier record, the simulator learns $v_{j+1}$. With the updated count $j<n$, it evaluates a point satisfying~\eqref{eq:focus-l-lb-tube} by setting $p_i=0$ for $j+1<i\leq n$ in~\eqref{eq:focus-l-lb-objective}. Outside~\eqref{eq:focus-l-lb-tube}, it uses only the norm components. If fewer than $n$ points are recorded, the simulation ends after processing the output.

The event that the $j$-th record is reached and the resulting $V_j$ are measurable with respect to the seed, $U$, and $v_1,\ldots,v_j$. Indeed, the decision to record the point precedes the disclosure of $v_{j+1}$, and all earlier simulated comparisons use only these data. Conditional on this information, each $v_i$ with $i>j$ is uniform on the unit sphere of $U\cap\operatorname{span}\{v_1,\ldots,v_j\}^{\perp}$. We impose no conditioning on agreement with the actual responses.

For $1\leq j<n$ with the $j$-th record reached, write $W=U\cap\operatorname{span}\{v_1,\ldots,v_j\}^{\perp}$ and $a=16b/(10R)$. Although $V_j$ need not lie in $W$, for $i>j$ we have
\begin{equation*}
  \postdisplaypenalty=10000
  \|P_{V_j}v_i\|
  =\sup_{\substack{z\in V_j\\\|z\|=1}}|\langle P_Wz,v_i\rangle|
  \leq\|P_{P_W V_j}v_i\|,\qquad \dim(P_W V_j)\leq j,
\end{equation*}
where the equality uses $v_i\in W$ and the inequality uses $\|P_Wz\|\leq1$. Enlarge $P_W V_j$ to a $j$-dimensional subspace of $W$. For independent $X\sim\chi^2_j$ and $Y\sim\chi^2_{\lfloor d/8\rfloor-2j}$, the conditional probability satisfies
\begingroup
\postdisplaypenalty=10000
\begin{align}
  \mathbb{P}\big(\|P_{V_j}v_i\|>a\mid\text{seed},U,v_1,\ldots,v_j\big)
  &\steprel{1}{\leq}\mathbb{P}\big((1-a^2)X-a^2Y\geq0\big)\notag\\
  &\steprel{2}{\leq}\mathbb{E}\exp\left(\frac{(1-a^2)X-a^2Y}{4}\right)\notag\\
  &\steprel{3}{=}\left(\frac2{1+a^2}\right)^{j/2}
  (1+a^2/2)^{-(\lfloor d/8\rfloor-2j)/2}\notag\\
  &\steprel{4}{\leq}2^{j/2}\exp\left(-\frac{d}{3276800n^3}\right),
  \label{eq:focus-l-lb-projection}
\end{align}
\endgroup
where \proofstep{1} represents a uniform unit vector in $W$ by a normalized standard Gaussian, so the squared projection onto the enlarged subspace has distribution $X/(X+Y)$, \proofstep{2} applies Markov's inequality, \proofstep{3} uses $\mathbb{E}e^{t\chi^2_k}=(1-2t)^{-k/2}$ for $t<1/2$, and \proofstep{4} uses $\log(1+a^2/2)\geq a^2/4$, $1/(160n^{3/2})\leq a<1$ by~\eqref{eq:focus-l-lb-scale}, and $\lfloor d/8\rfloor-2j\geq d/16$ by~\eqref{eq:focus-l-lb-length} for $n\geq2$.

Let $\mathcal{E}$ be the event that $\|P_{V_j}v_i\|\leq16b/(10R)$ for every reached $j<n$ and every $j<i\leq n$. The condition at $j=0$ is automatic, so $\mathbb{P}(\mathcal{E})=1$ for $n=1$. For $n\geq2$,
\begin{equation}
  \label{eq:focus-l-lb-good}
  \postdisplaypenalty=10000
  \mathbb{P}(\mathcal{E}^c)
  \steprel{1}{\leq}n^2 2^{n/2}\exp\left(-\frac{d}{3276800n^3}\right)
  \steprel{2}{\leq}n^2 2^{n/2}e^{-5n}
  \steprel{3}{\leq}8e^{-10}<\frac1{16},
\end{equation}
where \proofstep{1} averages~\eqref{eq:focus-l-lb-projection} over the conditioning variables on the event that record $j$ is reached and takes a union bound over $(j,i)$, \proofstep{2} uses $d\geq2^{24}n^4$, and \proofstep{3} uses that $n^2 2^{n/2}e^{-5n}$ decreases for $n\geq2$.

On $\mathcal{E}$, any point $x$ satisfying~\eqref{eq:focus-l-lb-tube} with updated count $j<n$ satisfies, for $i>j$,
\begingroup
\postdisplaypenalty=10000
\begin{align}
  |\langle v_i,x\rangle|
  &\steprel{1}{\leq}\|P_{V_j}v_i\|\,\|x\|+\operatorname{dist}(x,V_j)\notag\\
  &\steprel{2}{\leq}\frac{16b}{10R}\,10R+32b=48b,
  \label{eq:focus-l-lb-agreement}
\end{align}
\endgroup
where \proofstep{1} decomposes $x$ into its projection onto $V_j$ and its orthogonal residual, and \proofstep{2} uses $\mathcal{E}$ and~\eqref{eq:focus-l-lb-record} since a newly recorded point belongs to the updated $V_j$ and an unrecorded point in~\eqref{eq:focus-l-lb-tube} is within $32b$ of $V_j$.

On $\mathcal{E}$, \eqref{eq:focus-l-lb-agreement} implies~\eqref{eq:focus-l-lb-hidden} at each point in~\eqref{eq:focus-l-lb-tube}. By~\eqref{eq:focus-l-lb-suppression} and~\eqref{eq:focus-l-lb-chain}, both endpoints of every completed comparison have their true values. Thus, by induction, the simulated and actual histories agree until the $n$-th record or termination. If the simulator finishes with fewer than $n$ records on $\mathcal{E}$, the actual output $x_{\mathrm{out}}$ satisfies $f(x_{\mathrm{out}})>2\varepsilon$ by~\eqref{eq:focus-l-lb-outside} and~\eqref{eq:focus-l-lb-inside}. Therefore,
\begingroup
\postdisplaypenalty=10000
\begin{align}
  \mathbb{P}(\text{the simulator records }n\text{ points})
  &\geq1-\mathbb{P}(\mathcal{E}^c)-\mathbb{P}\big(f(x_{\mathrm{out}})>2\varepsilon\big)\notag\\
  &\steprel{1}{\geq}1-\frac1{16}-\frac{\mathbb{E}[f(x_{\mathrm{out}})]}{2\varepsilon}
  \steprel{2}{\geq}\frac7{16},
  \label{eq:focus-l-lb-success}
\end{align}
\endgroup
where \proofstep{1} uses~\eqref{eq:focus-l-lb-good} and Markov's inequality for the actual output, and \proofstep{2} averages the algorithm's guarantee over the random instance using $f^\star=0$.

\proofheading{Probability of recording a fixed sequence.} We next bound the probability that a fixed sequence of $n$ points can be recorded. Fix $x_1,\ldots,x_n$ independently of $U$ and the frame, and write $V_j=\operatorname{span}\{x_1,\ldots,x_j\}$ with $V_0=\{0\}$. By~\eqref{eq:focus-l-lb-record}, we need only consider sequences satisfying
\begin{equation}
  \label{eq:focus-l-lb-separation}
  \operatorname{dist}(x_j,V_{j-1})>32b,\qquad j=1,\ldots,n.
\end{equation}
For $j=1,\ldots,n$, let
\begin{equation}
  \label{eq:focus-l-lb-hits}
  \mathcal{H}_j\coloneqq\bigcap_{\ell=1}^j\{\|P_{U^\perp}x_\ell\|\leq8b\},
  \qquad \mathcal{H}_0\coloneqq\text{the whole sample space}.
\end{equation}
We condition only on $\mathcal{H}_{j-1}$ for these fixed points, without conditioning on a comparison history or on $\mathcal{E}$. If $\mathbb{P}(\mathcal{H}_{j-1})=0$, then $\mathbb{P}(\mathcal{H}_n)=0$. Otherwise, every orthogonal transformation fixing $V_{j-1}$ pointwise preserves $\mathcal{H}_{j-1}$ and the law of $U$. Since $\dim V_{j-1}=j-1$ and $\lfloor d/8\rfloor+j-1\leq d$, a uniformly random $U$ intersects this fixed span only at zero almost surely. This follows by spanning $U$ with independent standard Gaussian vectors whose projections onto $V_{j-1}^{\perp}$ have full column rank almost surely. The same holds after conditioning on $\mathcal{H}_{j-1}$. Thus, by rotational invariance, $(U+V_{j-1})^\perp$ is conditionally uniform among subspaces of $V_{j-1}^\perp$ of dimension $d-j+1-\lfloor d/8\rfloor$.

On $\mathcal{H}_j$, the unit vector along the orthogonal residual of $x_j$ satisfies
\begingroup
\postdisplaypenalty=10000
\begin{align}
  \left\|P_{(U+V_{j-1})^\perp}
  \frac{x_j-P_{V_{j-1}}x_j}{\|x_j-P_{V_{j-1}}x_j\|}\right\|
  &\steprel{1}{=}\frac{\|P_{(U+V_{j-1})^\perp}x_j\|}{\operatorname{dist}(x_j,V_{j-1})}\notag\\
  &\steprel{2}{\leq}\frac{\|P_{U^\perp}x_j\|}{\operatorname{dist}(x_j,V_{j-1})}
  \steprel{3}{\leq}\frac{8b}{32b}=\frac14,
  \label{eq:focus-l-lb-residual}
\end{align}
\endgroup
where \proofstep{1} uses $P_{(U+V_{j-1})^\perp}P_{V_{j-1}}=0$, \proofstep{2} follows from $(U+V_{j-1})^\perp\subseteq U^\perp$, and \proofstep{3} combines~\eqref{eq:focus-l-lb-separation} and~\eqref{eq:focus-l-lb-hits}.

For independent $X\sim\chi^2_{d-j+1-\lfloor d/8\rfloor}$ and $Y\sim\chi^2_{\lfloor d/8\rfloor}$, we obtain
\begingroup
\postdisplaypenalty=10000
\begin{align}
  \mathbb{P}(\mathcal{H}_j\mid\mathcal{H}_{j-1})
  &\steprel{1}{\leq}\mathbb{P}\left(\frac{X}{X+Y}\leq\frac1{16}\right)
  =\mathbb{P}(15X\leq Y)\notag\\
  &\steprel{2}{\leq}\mathbb{E}\exp\left(\frac{Y-15X}{4}\right)\notag\\
  &\steprel{3}{=}2^{\lfloor d/8\rfloor/2}
  \left(\frac2{17}\right)^{(d-j+1-\lfloor d/8\rfloor)/2}\notag\\
  &\steprel{4}{\leq}2^{-(d-j+1)}
  \leq2^{-d/2},
  \label{eq:focus-l-lb-hit-probability}
\end{align}
\endgroup
where \proofstep{1} uses~\eqref{eq:focus-l-lb-residual} and the normalized Gaussian representation of a uniform direction as in~\eqref{eq:focus-l-lb-projection}, \proofstep{2} applies Markov's inequality, \proofstep{3} uses the moment generating functions of $X$ and $Y$, and \proofstep{4} uses $\lfloor d/8\rfloor\leq(d-j+1)/4$ and $2^{1/8}(2/17)^{3/8}\leq1/2$. For positive conditioning probabilities, the chain rule gives
\begin{equation}
  \label{eq:focus-l-lb-sequence}
  \mathbb{P}(\mathcal{H}_n)
  =\prod_{j=1}^n\mathbb{P}(\mathcal{H}_j\mid\mathcal{H}_{j-1})
  \eqsteprel{eq:focus-l-lb-hit-probability}{\leq}2^{-dn/2}.
\end{equation}

\proofheading{Lower bound on the number of comparisons.} Fix the algorithmic seed. A binary decision tree of depth at most $T$ has at most $2^T$ leaves. Each path fixes at most $2T+1$ points, including both endpoints of each comparison and the output. If the simulator stops during a comparison, its response history can be extended to a leaf without changing any points already processed. The recorded points thus form an ordered subsequence of one of these paths. Discarding subsequences that violate~\eqref{eq:focus-l-lb-separation}, taking a union bound, and averaging over the independent seed gives
\begingroup
\postdisplaypenalty=10000
\begin{align}
  \frac7{16}
  &\eqsteprel{eq:focus-l-lb-success}{\leq}\mathbb{P}(\text{the simulator records }n\text{ points})\notag\\
  &\steprel{1}{\leq}2^T\binom{2T+1}{n}2^{-dn/2}\notag\\
  &\steprel{2}{\leq}2^{3T+1-dn/2},
  \label{eq:focus-l-lb-histories}
\end{align}
\endgroup
where \proofstep{1} applies~\eqref{eq:focus-l-lb-sequence} to each fixed subsequence since recording it requires $\mathcal{H}_n$, and \proofstep{2} uses $\binom{2T+1}{n}\leq2^{2T+1}$. Taking logarithms gives
\begin{equation}
  \label{eq:focus-l-lb-count}
  \postdisplaypenalty=10000
  T\eqsteprel{eq:focus-l-lb-histories}{\geq}\frac{dn}{6}-\frac{1+\log_2(16/7)}{3}
  \steprel{1}{\geq}\frac{dn}{16},
\end{equation}
where \proofstep{1} uses $dn\geq8$. For $d<8$, consider $f(x)$ and $f(-x)$ from the construction with $n=1$. Both have the same $R$ and $F_0$. With zero comparisons the output has the same distribution on both instances, but convexity gives $(f(x)+f(-x))/2\geq f(0)=2000\varepsilon$ for every $x$. Hence $T\geq1\geq dn/16$ in this case as well.

\proofheading{Final lower bound.} Substituting~\eqref{eq:focus-l-lb-length} into~\eqref{eq:focus-l-lb-count}, we obtain
\begin{equation}
  \label{eq:focus-l-lb-generalized}
  \postdisplaypenalty=10000
  T\geq\frac{dn}{16}
  \steprel{1}{\geq}\frac{d}{65536}
  \min\left\{d^{1/4},\left(\frac{L_1R}{\log(2+L_1^2\varepsilon/L_0)}\right)^{2/3}\right\},
\end{equation}
where \proofstep{1} uses $\max\{1,\lfloor t\rfloor\}\geq t/2$ for $t\geq0$. Under~\eqref{eq:focus-l-lb-regime}, this bound is at least $d/65536$ and thus covers the first term when $\sqrt{L_0R^2/\varepsilon}<128\sqrt{2}$. Otherwise, both~\eqref{eq:focus-l-lb-standard} and~\eqref{eq:focus-l-lb-generalized} hold for the same worst-case budget. Since the maximum of two nonnegative numbers is at least half their sum, we conclude that
\begin{equation*}
  T=\Omega\!\left(d\min\left\{d,\sqrt{\frac{L_0R^2}{\varepsilon}}\right\}
  +d\min\left\{d^{1/4},\left(\frac{L_1R}{\log(2+L_1^2\varepsilon/L_0)}\right)^{2/3}\right\}\right).
\end{equation*}
This completes the proof of Theorem~\ref{thm:focus-l-lower-bound}.
\end{proof}

\proofheading{Optimality of the two terms in Theorem~\ref{thm:focus-gradient-dependent-smoothness}.} For $L_1=0$ and $2048\leq\sqrt{L_0R^2/\varepsilon}\leq d$, Theorem~\ref{thm:focus-l-lower-bound} gives
\begin{equation*}
  T=\Omega\!\left(d\sqrt{\frac{L_0R^2}{\varepsilon}}\right),
\end{equation*}
which matches the first term up to absolute constants. To isolate the second term, take $\varepsilon=L_0R^2$ and assume that $2048\leq(L_1R/\log(2+L_1^2R^2))^{2/3}\leq d^{1/4}$. Since $\log(2+L_1^2R^2)\leq2\log(2+L_1R)$, Theorem~\ref{thm:focus-l-lower-bound} yields
\begin{equation*}
  T=\Omega\!\left(\frac{d(L_1R)^{2/3}}{\log^{2/3}(2+L_1R)}\right).
\end{equation*}
On these instances, $F_0/\varepsilon=2000$, so Theorem~\ref{thm:focus-gradient-dependent-smoothness} gives $O(d(L_1R)^{2/3})$ comparisons. Thus, the joint dependence on $d$ and $L_1R$ is optimal up to a logarithmic factor in this regime. Whether the factor $\log(F_0/\varepsilon)$ in the upper bound is necessary remains open.

\section{Additional Experiments and Reproducibility Details}
\label{app:focus-experiments}

In this appendix, we first describe our experimental setup and evaluation protocol (Section~\ref{app:reproducibility}) and explain how our analysis motivates the parameter choices in Practical \focus{} (Section~\ref{app:practical-focus}). We then evaluate \focus{} in the strongly convex and $(L_0,L_1)$-smooth convex settings (Section~\ref{app:additional-experiments}). Finally, we supplement the results in Section~\ref{sec:numerical-experiments} with tables for the synthetic problems and convergence plots for all four GPT-2 models (Section~\ref{app:supplementary-results}).

\subsection{Reproducibility Details}
\label{app:reproducibility}

\relatedparagraph{Experimental setup.} We implemented the optimization algorithms and comparison oracles for the synthetic experiments in C++17 and compiled them with GCC 13.3.0 under Linux. Each run used a single thread on an Intel Xeon Gold 6348 CPU (2.60~GHz), with independent runs executed in parallel. We used double-precision arithmetic, with higher precision for the inner searches of CNSM \citep{richtarik2026near} and numerically sensitive comparisons in NGD \citep{kovalev2026normalized}. Wall-clock time includes all optimization steps and oracle calls but excludes initialization, convergence checks, and logging. For the reward modeling experiments, we extracted frozen GPT-2 representations on an NVIDIA A100 GPU (80~GB) using PyTorch 2.10.0 and Transformers 5.8.0, with FP16 inference and FP32 mean pooling. We implemented both \focus{} variants (Algorithm~\ref{alg:focus}) and \mbox{$\beta$-NGD} \citep{saha2021dueling} in CUDA C++ using cuBLAS and FP64 arithmetic, while CNSM \citep{richtarik2026near} ran on a single CPU thread.

\relatedparagraph{Evaluation protocol.} We measure progress by the relative objective gap $F(x^k)/F_0$ and count each pairwise comparison as one oracle call, including those performed in batches, gradient-direction estimation, and inner searches. For each synthetic problem, we use six pairs of data and solver seeds, $(271830+i,4101+i)$ for $i=0,\ldots,5$, with all methods initialized at the same point on each instance. We record the number of iterations, comparisons, and elapsed time required to first reach $F(x^k)/F_0\leq 10^{-3}$ for the two pseudo-Huber regression problems and $F(x^k)/F_0\leq 10^{-5}$ for the two Poisson regression problems. Curves and shaded regions represent pointwise medians and interquartile ranges, while filled markers indicate the median cost of reaching the target. For each GPT-2 model, we fix the dataset and evaluate the last iterate completed within a budget of $450{,}000$ comparisons. We use seeds $4102$--$4106$ for randomized methods and run deterministic CNSM \citep{richtarik2026near} once per model.

\relatedparagraph{Numerically stable comparisons.} For sufficiently small perturbations, the trial points $x\pm hu$ may coincide in floating-point arithmetic, particularly for \mbox{$\beta$-NGD} \citep{saha2021dueling}. To mitigate cancellation, we retain the perturbation separately and evaluate objective differences using algebraically equivalent expressions. For the group pseudo-Huber loss in Figure~\ref{fig:focus-group}, rationalizing the difference of square roots gives, for $h>0$,
\begin{equation*}
  \frac{f(x+hu)-f(x-hu)}{4\delta h}
  =\sum_{j=1}^{8}
  \frac{\langle A_jx,A_ju\rangle}
  {\sqrt{\delta^2+\|A_j(x+hu)\|^2}+\sqrt{\delta^2+\|A_j(x-hu)\|^2}}.
\end{equation*}
Since $4\delta h>0$, the sign of the right-hand side determines the comparison. Similarly, in the GPT-2 experiments (Table~\ref{tab:focus-gpt2}), both variants of \focus{} (Algorithm~\ref{alg:focus}) and \mbox{$\beta$-NGD} evaluate changes in the logistic loss $\ell(z)=\log(1+e^{-z})$ using the margin increment $t$ computed directly from the perturbation. For $|t|\leq 1/2$, we use the identity
\begin{equation*}
  \ell(z+t)-\ell(z)
  =\operatorname{log1p}\!\left(\frac{\operatorname{expm1}(-t)}{1+e^z}\right),
\end{equation*}
where $\operatorname{log1p}(x)=\log(1+x)$ and $\operatorname{expm1}(x)=e^x-1$. For larger increments, we directly subtract the two numerically stable evaluations of $\ell$. Each oracle call returns only the comparison bit~\eqref{eq:comparison-oracle}, with ties mapped to $1$.

\relatedparagraph{Synthetic problems.} All four synthetic problems have dimension $d=1024$, with $x^\star=0$ and $f^\star=0$. We generate the problem instances using the \texttt{std::mt19937\_64} random number generator with the data seeds specified above. For both pseudo-Huber regression problems, we draw independent Rademacher signs $s_i$ and define \mbox{$u_i=(s_{2i-1}x_{2i-1}+s_{2i}x_{2i})/\sqrt{2}$} and \mbox{$v_i=(s_{2i-1}x_{2i-1}-s_{2i}x_{2i})/\sqrt{2}$} for $i=1,\ldots,m$, where $m=d/2$. For the problem in Figure~\ref{fig:focus-group}, each $A_jx$ concatenates the pairs $(u_i,a_iv_i)$ with $i\equiv j\pmod{8}$, where $\log a_i$ is sampled uniformly from the midpoints of $10^4$ equal subintervals of $[\log 0.12,\log 0.85]$. We initialize $(u_i,v_i)$ with independent Gaussian entries of standard deviations $0.55$ and $1$, respectively, and normalize $x^0$ to unit norm. For the strongly convex problem in Section~\ref{app:additional-experiments}, we set $P=I-2\,\mathbf{1}\mathbf{1}^\top/m$ and $f(x)=\frac12\|x\|^2+\frac1m\sum_{i=1}^m(\sqrt{1+4095m(Pu)_i^2}-1)$, yielding $L=4096$ and $\mu=1$. We initialize $u=tPr/\sqrt m$ and $v=q/\sqrt m$, where $r,q$ are independent Rademacher vectors and $t>0$ is chosen such that $F_0=1$. Both Poisson regression problems use $f(x)=\sum_{i=1}^dw_i\phi((Qx)_i)$, where $Q$ is a normalized Hadamard matrix with independent Rademacher column signs. For Figure~\ref{fig:focus-bounded}, we use the function $\phi$ defined in Section~\ref{sec:numerical-experiments}, set $w_1=1$, sample the remaining weights uniformly from $\{1/4,1/2,3/4,1\}$, and initialize $Qx^0=(4.8,3.6g/\|g\|)$, where $g\sim\mathcal N(0,I_{d-1})$. For the imbalanced Poisson regression problem in Section~\ref{app:additional-experiments}, we use $\phi(t)=e^t-1-t$, set $c_1=10^6$, sample $c_i$ uniformly from $\{1,2,3,4\}$ for $i>1$, and set $w_i=c_i/10^6$. We initialize $Qx^0=6h/\|h\|$, where $h_i\sim\mathcal N(0,1/c_i)$ independently. Both Poisson regression problems have $R=6$ and satisfy Assumptions~\ref{ass:gap-dependent-smoothness} and~\ref{ass:gradient-dependent-smoothness} with $H_0=H_1=2$ and $L_0=L_1=4/3$.

\relatedparagraph{Reward modeling with GPT-2.} We use the same preference pairs across all four GPT-2 models \citep{radford2019language}. We shuffle the TL;DR comparisons \citep{stiennon2020learning} using seed $271855$ and select the first $4096$ eligible training pairs from batches $3,4,5$ and $1024$ validation pairs from batches $6,10,11$. We retain at most one pair per post and exclude empty or identical summaries and those exceeding $96$ tokens. Each input consists of the title, post, TL;DR marker, and candidate summary. For prompts exceeding $384$ tokens, we retain the first and last $192$ tokens. We represent each summary by averaging the final-layer hidden states over its tokens. We compute the feature differences between preferred and rejected summaries and divide each coordinate by its root mean square $s_j$ over the training set. We then project the resulting vectors onto $v^\perp$, where $v_j=s_j/\gamma_j$ and $\gamma_j$ denotes the corresponding scale parameter of the final LayerNorm. All methods operate in the original dimension $d$ and start from $x^0=0$. We estimate $f^\star$ using Newton's method restricted to $v^\perp$, with a gradient norm tolerance of $10^{-12}$. For methods requiring problem parameters, we use $L=\|A\|_{\mathrm{op}}^2/(4n)$, where $A$ has rows $a_i^\top$, and initial radius bounds $R=3.5,6,7$, and $16.5$ for GPT-2 Small, Medium, Large, and XL, respectively.

\relatedparagraph{Accuracy of the reference solution.} To assess the accuracy of the reference solutions used in Table~\ref{tab:focus-gpt2} and Figure~\ref{fig:focus-gpt2}, we derive an upper bound on the optimization error of Newton's method. Let $\widehat{x}$ denote its final iterate. Since $a_i\in v^\perp$ for all $i$, we have $f(x+tv)=f(x)$ for any $t\in\mathbb R$. Hence, it suffices to consider the restriction of $f$ to $v^\perp$, and all gradients and Hessians below are understood on this subspace. For the logistic loss $\ell(z)=\log(1+e^{-z})$, we have
\begin{equation*}
  \ell''(z)=\frac{e^z}{(1+e^z)^2},
  \qquad
  \left|\frac{d}{dz}\log\ell''(z)\right|
  =\left|\frac{1-e^z}{1+e^z}\right|\leq 1.
\end{equation*}
Consequently, for any $h\in v^\perp$ with $\|h\|\leq\rho\coloneqq 10^{-4}$, we obtain
\begin{align*}
  \nabla^2 f(\widehat{x}+h)
  &=\frac{1}{n}\sum_{i=1}^{n}\ell''(\langle a_i,\widehat{x}+h\rangle)a_i a_i^\top\\
  &\succeq\frac{1}{n}\sum_{i=1}^{n}e^{-|\langle a_i,h\rangle|}\ell''(\langle a_i,\widehat{x}\rangle)a_i a_i^\top\\
  &\succeq e^{-\rho\max_i\|a_i\|}\nabla^2 f(\widehat{x})\succeq mI,
\end{align*}
where $m\coloneqq e^{-\rho\max_i\|a_i\|}\lambda_{\min}(\nabla^2 f(\widehat{x}))$. For all four models, we numerically verify that $m>0$ and $g\coloneqq\|\nabla f(\widehat{x})\|<m\rho/2$ (see Table~\ref{tab:focus-gpt2-reference}). Thus, for any $h\in v^\perp$ with $\|h\|=\rho$, local strong convexity yields
\begin{equation*}
  f(\widehat{x}+h)-f(\widehat{x})
  \geq\langle\nabla f(\widehat{x}),h\rangle+\frac{m}{2}\rho^2
  \geq\rho\left(\frac{m\rho}{2}-g\right)>0.
\end{equation*}
Therefore, the minimum over the closed ball of radius $\rho$ centered at $\widehat{x}$ is attained in its interior and, by convexity, is also a global minimum. Since $x^0=0$, this justifies the initial radius bounds used in our experiments,
\begin{equation*}
  \|x^0-x^\star\|\leq\|\widehat{x}\|+\rho
  \leq R\coloneqq\frac{\lceil 2(\|\widehat{x}\|+\rho)\rceil}{2}.
\end{equation*}
Applying the same local strong convexity inequality at $x^\star$ and completing the square, we obtain
\begin{align*}
  0\leq f(\widehat{x})-f^\star
  &\leq\langle\nabla f(\widehat{x}),\widehat{x}-x^\star\rangle-\frac{m}{2}\|\widehat{x}-x^\star\|^2\\
  &\leq g\|\widehat{x}-x^\star\|-\frac{m}{2}\|\widehat{x}-x^\star\|^2
  \leq\frac{g^2}{2m}.
\end{align*}

\begingroup
\setlength{\intextsep}{3pt}
\begin{table}[htbp]
  \vspace{3pt}
  \captionsetup{font=smalltablecaption,labelfont={it,smalltablecaption},skip=3pt}
  \caption{Reference solutions and estimated upper bounds on the optimization error for GPT-2 reward modeling.}
  \label{tab:focus-gpt2-reference}
  \centering
  \begin{tabular}{|l|c|c|c|c|c|c|}\toprule
    Model & $f(\widehat{x})$ & $\|\widehat{x}\|$ & $R$ & $m$ & $g$ & $g^2/(2m)$ \\ \midrule
    GPT-2 Small & $0.49843765$ & $3.3444$ & $3.5$ & $4.020\cdot 10^{-4}$ & $7.115\cdot 10^{-15}$ & $6.296\cdot 10^{-26}$ \\
    GPT-2 Medium & $0.44718189$ & $5.7834$ & $6$ & $2.213\cdot 10^{-4}$ & $3.332\cdot 10^{-16}$ & $2.510\cdot 10^{-28}$ \\
    GPT-2 Large & $0.38385667$ & $6.5783$ & $7$ & $1.213\cdot 10^{-3}$ & $2.773\cdot 10^{-13}$ & $3.171\cdot 10^{-23}$ \\
    GPT-2 XL & $0.27750975$ & $16.2822$ & $16.5$ & $2.576\cdot 10^{-4}$ & $3.726\cdot 10^{-13}$ & $2.695\cdot 10^{-22}$ \\ \bottomrule
  \end{tabular}
\end{table}
\endgroup

Across all four models, the estimated optimization error is below $3\cdot 10^{-22}$, several orders of magnitude smaller than the objective gaps reported in our experiments. These estimates are computed using unrounded FP64 quantities and exclude floating-point roundoff errors in evaluating the objective and its derivatives.

\relatedparagraph{Baseline implementations.} We use the target accuracy $\varepsilon=10^{-3}F_0$ in Figure~\ref{fig:focus-group} and set $\varepsilon=10^{-2}F_0$ to configure the same two baselines under the fixed comparison budget in Table~\ref{tab:focus-gpt2}. For \mbox{$\beta$-NGD}, we follow \citet[Theorem~5 and proof of Lemma~6]{saha2021dueling}, setting $\beta=L$, $D=R^2$, and $\eta=\sqrt{\varepsilon/(Ld)}/20$ and using $T=\lceil400dLR^2/((\sqrt{2}-1)\varepsilon)\rceil$ to compute the prescribed perturbation radius. Each iteration uses one comparison to determine the step direction and one to update the best iterate. For CNSM, we use the horizon $K=\lceil10\sqrt{LR^2/\varepsilon}\rceil$ and the tolerances for gradient-direction estimation and both inner searches prescribed by \citet[Algorithms~2--4]{richtarik2026near}. For OrderRCD and OrderARCD, orthogonality of $P$ gives $\|\partial(Pu)/\partial x_i\|^2=1/2$ for every coordinate, so $L_i=\sup_x\partial_{ii}^2 f(x)=\partial_{ii}^2 f(0)=1+4095/2=2048.5$. Since all $L_i$ coincide, we sample coordinates uniformly ($\alpha=0$). We adopt the experimental settings of \citet{lobanov2024acceleration}. OrderRCD starts its golden-section search from $[-1,1]$, doubles the radius until neither endpoint improves the objective, and reduces the interval width to $10^{-8}$. For OrderARCD, we use the initial gap bound $B=1.001>F_0=1$, the internal accuracy $10^{-8}$, and the multiplier $\gamma=16384$ selected by the authors from 14 candidates in their preliminary experiments. Each outer iteration comprises three coordinate updates. For NGD \citep[Algorithm~1]{kovalev2026normalized}, we set $\varepsilon=10^{-5}F_0$. Under the Hessian bound $\|\nabla^2 f(x)\|_{\mathrm{op}}\leq 1+\|\nabla f(x)\|$ for the imbalanced Poisson problem, substituting $\widehat\beta=R/2=3$ into the more restrictive of the two horizon conditions in \citet[Sections~3 and~6.2]{kovalev2026normalized} gives $N+1=\lceil576/\varepsilon\rceil$ and $\beta=3/\sqrt{N+1}$. To meet the prescribed direction error tolerance $\delta$, we implement the normalized gradient oracle using \textsf{Direction} \citep[Algorithm~3]{richtarik2026near} with $\gamma=\varepsilon/(2R)$, $\xi=2\delta=99/[12(18+576/\sqrt{\varepsilon})]$, and $L_{\mathrm{loc}}=e(1+\gamma)$. This requires $33{,}760$ comparisons per iteration, processed in batches with shared cached computations.

\subsection{From Theory to Practical \texorpdfstring{\focus{}}{FOCUS}}
\label{app:practical-focus}

To motivate the parameter choices in Practical \focus{}, we first examine the theoretical parameters of Algorithm~\ref{alg:focus}. Theorems~\ref{thm:focus-standard-smoothness}, \ref{thm:focus-gap-dependent-smoothness}, and~\ref{thm:focus-gradient-dependent-smoothness} prescribe \[ \beta_k=\frac{8}{q_k+5}, \qquad \lambda_k=\frac{5R\sigma}{\sqrt{q_k}}, \qquad \eta_k=\frac{2R}{\sigma\sqrt{q_k}}, \qquad s_k=\frac{\beta_k\lambda_k}{1-\beta_k}. \] These choices imply $\eta_k/s_k=(q_k-3)/(20\sigma^2)$. To derive a practical parameterization, we consider the regime $q_k=\Theta(d)$.\footnote{For positive functions $a$ and $b$, we write $a(d)=\Theta(b(d))$ if there exist constants $0<c_1\leq c_2$ such that $c_1 b(d)\leq a(d)\leq c_2 b(d)$ for all sufficiently large $d$.} Since $\sigma^2=\Theta(d)$, the theoretical parameters satisfy \[ \beta_k=\Theta(1/d), \qquad \lambda_k=\Theta(ds_k), \qquad \eta_k=\Theta(s_k). \] Guided by these scaling relations, \textbf{in Practical \focus{}, we choose} \[ \beta_k=\frac{1}{8d}, \qquad \lambda_k=(8d-1)s_k, \qquad \eta_k=4s_k. \] The numerical coefficients were selected in preliminary experiments, while the coupling identity $s_k=\beta_k\lambda_k/(1-\beta_k)$ is preserved exactly. The rank-one geometry used in the proof of Theorem~\ref{thm:focus-standard-smoothness} thus remains unchanged. In particular, substituting the definition of $y^k$ into line~5 of Algorithm~\ref{alg:focus} gives \[ A_k=I+\frac{(y^k-x^k)(y^k-x^k)^\top}{s_k^2}. \] Thus, the geometry of the auxiliary probe automatically adjusts to the displacement of the search center relative to the current step size.

To eliminate the dependence on $R$ and the smoothness constants, we adapt $s_k$ using the outcomes of the comparisons in line~\ref{line:focus-best} of Algorithm~\ref{alg:focus}. We initialize $s_0=1/(\sigma\sqrt{d})$, so that the initial trial radius is $1/\sqrt{d}$. The multiplicative update introduced in Section~\ref{sec:numerical-experiments} increases the step size whenever a symmetric trial improves upon $y^k$ and decreases it otherwise. Indeed, over any block of $d$ iterations, \[ \log\frac{s_{k+d}}{s_k}=\frac{1}{\sqrt{d}}\left(\sum_{j=k}^{k+d-1}I_j-\frac{d}{2}\right). \] Consequently, the update targets a success rate of $1/2$. We also set $\delta_k=10^{-3}\sigma s_k$, keeping the auxiliary probe radius proportional to, and substantially smaller than, the main trial radius.

Finally, we set $\gamma_k=0$ and control the separation between the two sequences through an adaptive reset. A successful trial rejected in favor of $x^k$ satisfies \[ f(x^k)<\min_{\pm}f(y^k\pm s_k\sigma u^k)<f(y^k). \] In this case, the improvement obtained by the symmetric trials is insufficient to compensate for the increase in the objective caused by moving the search center from $x^k$ to $y^k$. If this occurs for more than half of the successful trials within a block of $d$ iterations, we reset the auxiliary iterate to the main iterate. This ensures that the next iteration starts with $y^k=x^k$ and $A_k=I$, while retaining the adapted step size. Both adaptive mechanisms reuse the comparisons already performed by Algorithm~\ref{alg:focus}, preserving its cost of four comparisons per iteration.

\subsection{Additional Numerical Experiments}
\label{app:additional-experiments}

\relatedparagraph{Strongly convex setting.} We evaluate \focus{} (Algorithm~\ref{alg:focus}) with the parameter choices of Theorem~\ref{thm:focus-strongly-convex} on the ridge-regularized pseudo-Huber regression problem with collinear features described in Section~\ref{app:reproducibility}. The objective is $L$-smooth and $\mu$-strongly convex with $L=4096$ and $\mu=1$. We set $d=1024$ and compare \focus{} against the nonaccelerated OrderRCD and accelerated OrderARCD of \citet{lobanov2024acceleration}. Each outer iteration of OrderARCD comprises three coordinate updates. Figure~\ref{fig:focus-ridge} and Table~\ref{tab:focus-ridge} summarize the results following the evaluation protocol of Section~\ref{app:reproducibility}.

\begingroup
\setlength{\intextsep}{3pt}
\begin{figure}[htbp]
  \centering
  \captionsetup{skip=3pt}
  \includegraphics[width=\linewidth]{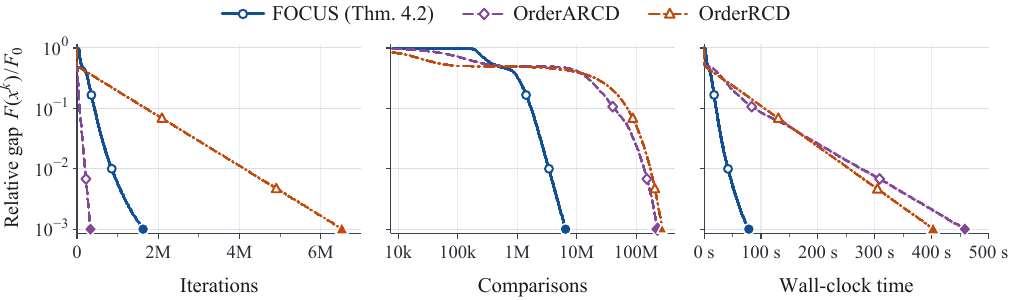}
  \caption{Comparison of optimization methods on a synthetic $L$-smooth strongly convex regression problem.}
  \label{fig:focus-ridge}
\end{figure}
\endgroup

\begingroup
\setlength{\intextsep}{3pt}
\begin{table}[htbp]
  \vspace{3pt}
  \captionsetup{font=smalltablecaption,labelfont={it,smalltablecaption},skip=3pt}
  \caption{Median costs of reaching $F(x^k)/F_0\leq 10^{-3}$ over six runs. Comparisons per iteration are averaged over all iterations.}
  \label{tab:focus-ridge}
  \centering
  \begin{tabular}{|l|c|c|c|c|}\toprule
    Method & Outer iterations & Comparisons per iteration & Total comparisons & Time (s) \\ \midrule
    OrderRCD & $6{,}517{,}747.5$ & $42$ & $273{,}745{,}395$ & $402.51$ \\
    OrderARCD & $\mathbf{329{,}290}$ & $695.95$ & $229{,}167{,}547.5$ & $458.42$ \\
    \focus{} (Thm.~\ref{thm:focus-strongly-convex}) & $1{,}625{,}657.5$ & $\mathbf{4}$ & $\mathbf{6{,}502{,}630}$ & $\mathbf{78.60}$ \\ \bottomrule
  \end{tabular}
\end{table}
\endgroup

Figure~\ref{fig:focus-ridge} and Table~\ref{tab:focus-ridge} highlight the importance of accounting for the oracle cost of each iteration. Although OrderARCD requires $4.9$ times fewer outer iterations than \focus{}, its inner searches bring the average cost to approximately $696$ comparisons per iteration. With only four comparisons per iteration, \focus{} reduces the median comparison count by factors of $35.2$ and $42.1$ relative to OrderARCD and OrderRCD, respectively. These savings translate into wall-clock speedups of $5.8\times$ and $5.1\times$, respectively. Interestingly, \focus{} reaches the desired accuracy within the first stage of Theorem~\ref{thm:focus-strongly-convex} in all six runs, with a median iteration count of only $6.17\%$ of the prescribed stage length.

\relatedparagraph{$(L_0,L_1)$-smooth setting.} We evaluate \focus{} (Algorithm~\ref{alg:focus}) with the parameter choices of Theorem~\ref{thm:focus-gradient-dependent-smoothness} on the Poisson regression problem with imbalanced counts described in Section~\ref{app:reproducibility}. The objective has unbounded curvature and satisfies Assumption~\ref{ass:gradient-dependent-smoothness} with $L_0=L_1=4/3$, providing an example beyond the scope of standard $L$-smoothness. We set $d=1024$ and $R=6$ and compare \focus{} against the nonaccelerated NGD of \citet{kovalev2026normalized}, equipped with the comparison-based gradient-direction estimator of \citet{richtarik2026near}. Figure~\ref{fig:focus-imbalanced} and Table~\ref{tab:focus-imbalanced} summarize the results following the evaluation protocol of Section~\ref{app:reproducibility}.

\begingroup
\setlength{\intextsep}{3pt}
\begin{figure}[htbp]
  \centering
  \captionsetup{skip=3pt}
  \includegraphics[width=\linewidth]{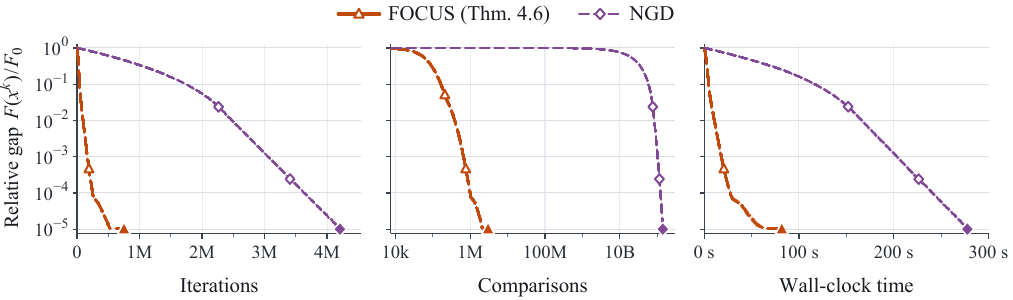}
  \caption{Comparison of optimization methods on a synthetic $(L_0,L_1)$-smooth convex regression problem.}
  \label{fig:focus-imbalanced}
\end{figure}
\endgroup

\begingroup
\setlength{\intextsep}{3pt}
\begin{table}[htbp]
  \vspace{3pt}
  \captionsetup{font=smalltablecaption,labelfont={it,smalltablecaption},skip=3pt}
  \caption{Median costs of reaching $F(x^k)/F_0\leq 10^{-5}$ over six runs. Comparisons per iteration are averaged over all iterations.}
  \label{tab:focus-imbalanced}
  \centering
  \begin{tabular}{|l|c|c|c|c|}\toprule
    Method & Outer iterations & Comparisons per iteration & Total comparisons & Time (s) \\ \midrule
    NGD & $4{,}205{,}223.5$ & $33{,}760$ & $141{,}968{,}345{,}360$ & $277.71$ \\
    \focus{} (Thm.~\ref{thm:focus-gradient-dependent-smoothness}) & $\mathbf{750{,}751}$ & $\mathbf{4}$ & $\mathbf{3{,}003{,}004}$ & $\mathbf{81.95}$ \\ \bottomrule
  \end{tabular}
\end{table}
\endgroup

\begin{samepage}
Figure~\ref{fig:focus-imbalanced} and Table~\ref{tab:focus-imbalanced} demonstrate the acceleration of \focus{} over NGD across all six problem instances. In particular, \focus{} reduces the median iteration count by a factor of $5.6$. Combined with the substantially lower comparison cost per iteration, this translates into a more than $47{,}000$-fold reduction in the total number of comparisons. Although our implementation of NGD efficiently processes comparisons in batches and reuses intermediate computations, \focus{} still achieves a $3.4\times$ wall-clock speedup.

\end{samepage}

\subsection{Supplementary Results for Section~\ref{sec:numerical-experiments}}
\label{app:supplementary-results}

\relatedparagraph{Synthetic experiments.} Tables~\ref{tab:focus-group} and~\ref{tab:focus-bounded} complement Figures~\ref{fig:focus-group} and~\ref{fig:focus-bounded}, respectively, by reporting the computational costs of reaching the desired accuracy for each method. We follow the evaluation protocol of Section~\ref{app:reproducibility} and use the same reporting conventions as in Tables~\ref{tab:focus-ridge} and~\ref{tab:focus-imbalanced}.

\begingroup
\setlength{\intextsep}{3pt}
\begin{table}[htbp]
  \vspace{3pt}
  \captionsetup{font=smalltablecaption,labelfont={it,smalltablecaption},skip=3pt}
  \caption{Median costs of reaching $F(x^k)/F_0\leq 10^{-3}$ over six runs. Comparisons per iteration are averaged over all iterations.}
  \label{tab:focus-group}
  \centering
  \begin{tabular}{|l|c|c|c|c|}\toprule
    Method & Outer iterations & Comparisons per iteration & Total comparisons & Time (s) \\ \midrule
    $\beta$-NGD & $2{,}689{,}779$ & $\mathbf{2}$ & $5{,}379{,}558$ & $47.58$ \\
    CNSM & $\mathbf{13}$ & $177{,}397.77$ & $2{,}301{,}382$ & $16.73$ \\
    \focus{} (Thm.~\ref{thm:focus-standard-smoothness}) & $88{,}240.5$ & $4$ & $\mathbf{352{,}962}$ & $\mathbf{3.78}$ \\ \bottomrule
  \end{tabular}
\end{table}
\endgroup

\begingroup
\setlength{\intextsep}{3pt}
\begin{table}[!htbp]
  \vspace{3pt}
  \captionsetup{font=smalltablecaption,labelfont={it,smalltablecaption},skip=3pt}
  \caption{Median costs of reaching $F(x^k)/F_0\leq 10^{-5}$ over six runs. Comparisons per iteration are averaged over all iterations.}
  \label{tab:focus-bounded}
  \centering
  \begin{tabular}{|l|c|c|c|c|}\toprule
    Method & Outer iterations & Comparisons per iteration & Total comparisons & Time (s) \\ \midrule
    \focus{} (Thm.~\ref{thm:focus-standard-smoothness}) & $126{,}146$ & $4$ & $504{,}584$ & $13.88$ \\
    \focus{} (Thm.~\ref{thm:focus-gap-dependent-smoothness}) & $333{,}084.5$ & $4$ & $1{,}332{,}338$ & $34.06$ \\
    \focus{} (Thm.~\ref{thm:focus-gradient-dependent-smoothness}) & $50{,}763.5$ & $4$ & $203{,}054$ & $5.47$ \\
    Practical \focus{} & $\mathbf{19{,}691}$ & $4$ & $\mathbf{78{,}764}$ & $\mathbf{2.28}$ \\ \bottomrule
  \end{tabular}
\end{table}
\endgroup

\begin{samepage}
The improvements reported in Table~\ref{tab:focus-group} are consistent across all six problem instances, with \focus{} reducing the comparison count by factors ranging from $15.07$ to $15.40$ relative to $\beta$-NGD and from $6.35$ to $6.68$ relative to CNSM. Similarly, Practical \focus{} outperforms all three theoretical variants in Table~\ref{tab:focus-bounded} across all six instances and all three performance metrics, achieving at least a $2.53$-fold reduction in the comparison count even relative to the best-performing theoretical variant (Theorem~\ref{thm:focus-gradient-dependent-smoothness}).

\end{samepage}

\relatedparagraph{Effect of adaptive resets.} To assess the contribution of the adaptive reset introduced in Section~\ref{app:practical-focus}, we conduct an exploratory ablation study comparing Practical \focus{} with a variant that disables this mechanism while retaining all other parameter choices. We evaluate both variants on all four synthetic problems using identical initial points and random seeds. The reset criterion was informed by preliminary experiments on these problems.

\begingroup
\setlength{\intextsep}{3pt}
\begin{table}[H]
  \vspace{3pt}
  \captionsetup{font=smalltablecaption,labelfont={it,smalltablecaption},skip=3pt}
  \caption{Effect of adaptive resets on the median number of comparisons required to reach the target accuracy over six paired runs.}
  \label{tab:focus-resets}
  \centering
  \begin{tabular}{|l|c|c|c|c|}\toprule
    Problem & Without resets & With resets & Reduction & Resets per run \\ \midrule
    Convex (Fig.~\ref{fig:focus-group}) & $412{,}072$ & $\mathbf{122{,}822}$ & $3.36\times$ & $2$ \\
    Bounded curvature (Fig.~\ref{fig:focus-bounded}) & $466{,}250$ & $\mathbf{78{,}764}$ & $5.92\times$ & $4$ \\
    Strongly convex (Fig.~\ref{fig:focus-ridge}) & $7{,}185{,}802$ & $\mathbf{6{,}731{,}092}$ & $1.07\times$ & $2$ \\
    Imbalanced counts (Fig.~\ref{fig:focus-imbalanced}) & $2{,}982{,}700$ & $2{,}982{,}700$ & $1.00\times$ & $0$ \\ \bottomrule
  \end{tabular}
\end{table}
\endgroup

Table~\ref{tab:focus-resets} shows that adaptive resets reduce the comparison count in 18 of the 24 paired runs, with identical comparison counts and final solutions in the remaining six. The largest improvement is observed on Poisson regression with bounded curvature, where only four resets reduce the median comparison count by a factor of $5.92$. Interestingly, without adaptive resets, Practical \focus{} requires more comparisons than the theoretical variant of Theorem~\ref{thm:focus-gradient-dependent-smoothness} on this problem. On the imbalanced Poisson regression problem, the reset condition is never triggered. These results illustrate the benefit of adapting the auxiliary sequence using information already available from the comparison oracle, without additional oracle calls.

\relatedparagraph{Reward modeling with GPT-2.} Figure~\ref{fig:focus-gpt2} complements Table~\ref{tab:focus-gpt2} by illustrating the convergence of \focus{} (Theorem~\ref{thm:focus-standard-smoothness}), Practical \focus{}, $\beta$-NGD, and CNSM throughout the budget of $450{,}000$ comparisons. For randomized methods, curves and shaded regions represent medians and interquartile ranges over the five runs specified in Section~\ref{app:reproducibility}. The staircase behavior of CNSM reflects the cost of gradient-direction estimation and inner searches, which allow only two complete outer iterations within the available budget for each model.

\begingroup
\setlength{\intextsep}{3pt}
\begin{figure}[htbp]
  \centering
  \captionsetup{skip=3pt}
  \includegraphics[width=\linewidth]{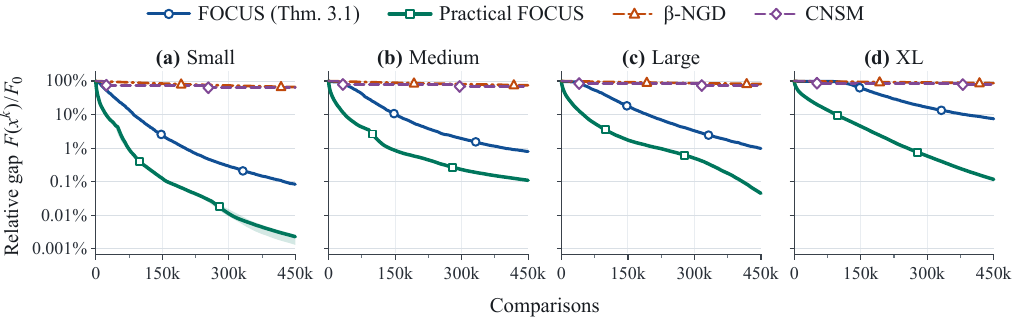}
  \caption{Comparison of optimization methods for reward modeling with four GPT-2 models.}
  \label{fig:focus-gpt2}
\end{figure}
\endgroup

Figure~\ref{fig:focus-gpt2} shows that both variants of \focus{} substantially outperform the competing methods across all four model sizes. To further assess the consistency of these results across individual runs, Table~\ref{tab:focus-gpt2-success} reports the number of runs in which each variant reduces the relative training loss gap below $1\%$ within $60\%$ and $100\%$ of the available comparison budget.

\begingroup
\setlength{\intextsep}{3pt}
\begin{table}[htbp]
  \vspace{3pt}
  \captionsetup{font=smalltablecaption,labelfont={it,smalltablecaption},skip=3pt}
  \caption{Number of runs achieving $F(x^k)/F_0<10^{-2}$ under two comparison budgets.}
  \label{tab:focus-gpt2-success}
  \centering
  \begin{tabular}{|l|c|c|c|c|}\toprule
    \multirow{2}{*}{Model} & \multicolumn{2}{c|}{$270{,}000$ comparisons} & \multicolumn{2}{c|}{$450{,}000$ comparisons} \\ \cline{2-5}
    & \focus{} (Thm.~\ref{thm:focus-standard-smoothness}) & Practical \focus{} & \focus{} (Thm.~\ref{thm:focus-standard-smoothness}) & Practical \focus{} \\ \midrule
    GPT-2 Small & $5/5$ & $\mathbf{5/5}$ & $5/5$ & $\mathbf{5/5}$ \\
    GPT-2 Medium & $0/5$ & $\mathbf{5/5}$ & $5/5$ & $\mathbf{5/5}$ \\
    GPT-2 Large & $0/5$ & $\mathbf{5/5}$ & $4/5$ & $\mathbf{5/5}$ \\
    GPT-2 XL & $0/5$ & $\mathbf{5/5}$ & $0/5$ & $\mathbf{5/5}$ \\ \midrule
    \textbf{Total} & $\mathbf{5/20}$ & $\mathbf{20/20}$ & $\mathbf{14/20}$ & $\mathbf{20/20}$ \\ \bottomrule
  \end{tabular}
\end{table}
\endgroup

Remarkably, Practical \focus{} reaches the desired accuracy in all 20 runs within $270{,}000$ comparisons, with a worst-case relative training loss gap of $0.9481\%$ across these runs. Under the parameter choices of Theorem~\ref{thm:focus-standard-smoothness}, \focus{} reaches the same accuracy in only 5 of the 20 runs within this budget and in 14 of the 20 runs within the full budget. Moreover, after $450{,}000$ comparisons, Practical \focus{} achieves at least a $6.17$-fold reduction in the final training loss gap relative to its theoretical counterpart in every model--seed pair.


\end{document}